\documentclass[11pt]{article}
\usepackage[margin=1in]{geometry}
\usepackage[T1]{fontenc}
\usepackage[dvipsnames]{xcolor}
\usepackage{lmodern,microtype,amsmath,amssymb,amsthm,mathtools,mathrsfs}
\usepackage{booktabs,longtable,enumitem,graphicx,tikz,float,xurl,hyperref}
\usetikzlibrary{arrows.meta,positioning,calc,decorations.pathreplacing,decorations.markings,patterns,shapes}
\usepackage{amsfonts,caption}
\usepackage[nameinlink,noabbrev]{cleveref}
\hypersetup{colorlinks=true,linkcolor=blue!50!black,citecolor=blue!50!black,urlcolor=blue!50!black,
 bookmarksdepth=2,pdftitle={Correspondence between open KPZ and JT gravity},
 pdfauthor={Promit Ghosal, Chihiro Matsui, Masataka Watanabe, Zongrui Yang, Zhengye Zhou}}
\allowdisplaybreaks
\numberwithin{equation}{section}
\newtheorem{theorem}{Theorem}[section]
\newtheorem{proposition}[theorem]{Proposition}
\newtheorem{lemma}[theorem]{Lemma}
\newtheorem{corollary}[theorem]{Corollary}

\theoremstyle{definition}
\newtheorem{definition}[theorem]{Definition}

\theoremstyle{remark}
\newtheorem{remark}[theorem]{Remark}
\theoremstyle{plain}

\ifdefined\RevisionColorOff
\colorlet{CommentBlue}{black}
\else
\colorlet{CommentBlue}{blue}
\fi
\definecolor{jtleft}{HTML}{285F8F}
\definecolor{jtright}{HTML}{287C78}
\definecolor{jtslice}{HTML}{B36B32}
\definecolor{jtink}{HTML}{263442}
\definecolor{jtfaint}{HTML}{A9B2BA}
\definecolor{jtfill}{HTML}{F3F7FA}

\newcommand{\Sexp}{\mathcal{S}_{\rm exp}}
\newcommand{\Nzero}{\mathbb{N}_{0}}
\newcommand{\dd}{\mathrm{d}}
\newcommand{\RR}{\mathbb{R}}
\newcommand{\ZZ}{\mathbb{Z}}
\newcommand{\NN}{\mathbb{N}}
\newcommand{\CC}{\mathbb{C}}
\newcommand{\EE}{\mathbb{E}}
\newcommand{\PP}{\mathbb{P}}

\newcommand{\cD}{\mathcal{D}}

\newcommand{\cH}{\mathcal{H}}

\newcommand{\cP}{\mathcal{P}}

\newcommand{\Qq}{\mathcal{Q}_q}
\newcommand{\Jq}{\mathcal{J}_q}
\newcommand{\supp}{\mathrm{supp}}

\newcommand{\Diff}{\mathrm{Diff}}
\newcommand{\PSL}{\mathrm{PSL}}
\newcommand{\Sch}{\mathrm{Sch}}

\newcommand{\JT}{\mathrm{JT}}

\newcommand{\BM}{\mathrm{BM}}

\newcommand{\eps}{\varepsilon}
\newcommand{\Id}{\mathbf 1}
\newcommand{\qbin}[2]{\genfrac{[}{]}{0pt}{}{#1}{#2}_{q}}

\DeclareMathOperator{\spec}{spec}
\DeclareMathOperator{\Res}{Res}
\DeclareMathOperator{\csch}{csch}

\newcommand{\del}[1]{}
\newcommand{\wbn}{\mathbf{n}}
\newcommand{\wbt}{\mathbf{t}}
\newcommand{\wby}{\mathbf{y}}
\newcommand{\wbm}{\mathbf{m}}
\newcommand{\wLq}{\Lambda_q}
\newcommand{\wLsf}{\mathsf{L}}
\newcommand{\wsD}{\mathsf{D}}
\newcommand{\wsE}{\mathsf{E}}
\newcommand{\wKin}{K_{\mathrm{in}}}
\newcommand{\wKout}{K_{\mathrm{out}}}
\newcommand{\wcR}{\mathcal{R}}
\newcommand{\wii}{\mathrm{i}}
\newcommand{\wre}{\operatorname{Re}}
\newcommand{\wim}{\operatorname{Im}}
\newcommand{\wInd}{\operatorname{Ind}}

\title{Correspondence between open KPZ equation and JT gravity}
\author{Promit Ghosal \and Chihiro Matsui \and Masataka Watanabe \and Zongrui Yang \and Zhengye Zhou}

\hypersetup{hidelinks}
\begin{document}
\maketitle
{\renewcommand{\thefootnote}{}%
 \footnotetext{P.~Ghosal: Department of Statistics, University of Chicago, Chicago, IL 60637, USA.
 Email: \href{mailto:promit@uchicago.edu}{\nolinkurl{promit@uchicago.edu}}}%
 \footnotetext{C.~Matsui: Graduate School of Mathematical Sciences, The University of Tokyo,
 3-8-1 Komaba, Meguro-ku, Tokyo 153-8914, Japan.
 Email: \href{mailto:matsui@ms.u-tokyo.ac.jp}{\nolinkurl{matsui@ms.u-tokyo.ac.jp}}}%
 \footnotetext{M.~Watanabe: Department of Physics, Graduate School of Science, The University of Tokyo,
 Hongo, Bunkyo-ku, Tokyo 113-0033, Japan.
 Email: \href{mailto:max.washton@gmail.com}{\nolinkurl{max.washton@gmail.com}}}
 \footnotetext{Z.~Yang: Department of Mathematics, University of California, Berkeley, CA 94720, USA.
 Email: \href{mailto:zongrui@berkeley.edu}{\nolinkurl{zongrui@berkeley.edu}}}%
 \footnotetext{Z.~Zhou: Department of Mathematics, University of Southern California, Los Angeles, CA 90089, USA.
 Email: \href{mailto:zhengyez@usc.edu}{\nolinkurl{zhengyez@usc.edu}}}%
}
\begin{abstract}
We study the stationary profile of the Kardar--Parisi--Zhang (KPZ) equation on an
interval and the boundary dynamics of Jackiw--Teitelboim (JT) gravity through the lens of Liouville quantum mechanics. We show that the joint exponential moments of
the stationary open KPZ height are ratios of JT boundary amplitudes between two
end-of-the-world branes, boundaries at which the
two-dimensional geometry ends. After division by explicit functions of boundary parameters $u,v$, the
amplitudes are entire functions implying that identity holds for all boundary parameters. We give two exact integral formulas for the amplitudes, one for the open asymmetric simple exclusion process (ASEP) at finite size,
and one in the continuum, and we show that the first converges exactly to the second. We also prove that the transfer operator of open ASEP converges to the JT Hamiltonian, and we find the limit of its boundary vectors, which gives the wavefunctions of the branes. We give a new proof of the convergence of stationary open ASEP to stationary open KPZ for all boundary parameters, in which the limit is identified through the exact formulas. Finally, the stationary two-layer gap associated with open KPZ defines a random reparametrization of the interval.
For a weighted version of this law we compute the exact distribution of its length. This law is not the Schwarzian measure on the circle. The standard circle Schwarzian measure is obtained by conditioning the gap to return to zero, removing its remaining area tilt, adding the positive Schwarzian weight and a uniform rotation, and factoring out Haar measure along the projective orbits.

\end{abstract}


\section{Introduction}\label{sec:intro}

 Random local growth events at a growing interface produce
height fluctuations that are correlated over long distances. The
Kardar--Parisi--Zhang (KPZ) equation~\cite{KPZ1986} is the canonical model
of such growth. In this paper, we study an interface that lives on a finite interval
$[0,L]$ and exchanges mass with two reservoirs placed at the endpoints.
The reservoirs fix the average slope of the interface at each end. After a
long time the height keeps growing, but the \emph{shape} of the profile,
that is, the height measured relative to its value at the left endpoint,
becomes statistically stationary. The law of this shape is the
\emph{stationary measure of the open KPZ equation}. Describing it has been
an active topic of research in recent years; see the
survey~\cite{CorwinSurvey2022}.

Much of what is known comes from a microscopic model, the open asymmetric
simple exclusion process (ASEP). In open ASEP, particles occupy the $N$
sites of a segment, at most one per site. They jump to the right at rate
$1$ and to the left at rate $q\in[0,1)$, and they enter and leave the
segment at its two ends with prescribed rates. The stationary measure of
open ASEP has an exact algebraic description, the \emph{matrix product
ansatz}, introduced by Derrida, Evans, Hakim and Pasquier~\cite{DEHP1993}.
It writes the probability of a configuration as a matrix element of a
product of two noncommuting matrices, one for each occupied site and one
for each empty site. Uchiyama, Sasamoto and
Wadati~\cite{UchiyamaSasamotoWadati2004} found matrices for which these
matrix elements are integrals against the Askey--Wilson weight, and Bryc
and Weso\l owski~\cite{BrycWesolowski2017} used Askey--Wilson processes to
write stationary generating functions. Under weak asymmetry, $q\to1$ with
$N$, the stationary height of open ASEP converges to the stationary open
KPZ measure. Corwin and Knizel~\cite{CorwinKnizel2021} proved this when
the boundary parameters lie in the fan region $u+v>0$, and
Himwich~\cite{Himwich2025,HimwichED2025} extended the convergence.
Barraquand and Le Doussal~\cite{BarraquandLeDoussal2022} and Bryc,
Kuznetsov, Wang and Weso\l owski~\cite{BrycKuznetsovWangWesolowski2023}
found that the limit has a simple Brownian description, i.e., the height is the
first of two Brownian paths, after their difference has been reweighted by
an exponential functional; see \eqref{eq:intro-gap} below. Dunlap, Gu, and Rosati~\cite{DunlapGuRosati2025} used stochastic analysis to prove that this two-layer Brownian law is stationary for every pair of real boundary parameters. Two recent alternative proofs proceed through the weakly open ASEP and use different representations of its stationary measure. Himwich and Wang~\cite{HimwichWang2026} use the Askey--Wilson signed measures developed in~\cite{WangWesolowskiYang2024}. Schmid and the fourth author~\cite{SchmidYang2026ShortProof} use the two-layer Gibbs representation of open ASEP~\cite{bryc2024two,bryc2024stationary} together with its interpretation in terms of birth--death chains~\cite{SchmidYang2026Shock}.

The same mathematics appears in two-dimensional quantum gravity that seems, at first sight,
unrelated. Jackiw--Teitelboim (JT)
gravity is a theory of random two-dimensional geometries in which an
auxiliary scalar field, the dilaton, forces the curvature of this two-dimensional geometry to be constant and negative, so that only the shape of the boundary remains random;
see the review~\cite{MertensTuriaci2023}. Fluctuations of JT gravity boundary are described by the Schwarzian theory, a measure
on reparametrizations of the boundary. On a disk, one may also follow the
length of the geodesic that joins a point on the left half of the boundary
to a point on the right half. As the two points move along the boundary,
this length evolves in Euclidean time according to \emph{Liouville quantum
mechanics}, that is, according to the Schr\"odinger operator
$-\partial_\phi^2+e^{-\phi}$. The two ends of this evolution can be fixed by
\emph{end-of-the-world (EOW) branes}, which in the length variable are
simply exponential functions $e^{-(\mu+1/2)\phi}$ with $\mu$ denoting the \emph{tension} of the brane; see~\cite{Okuyama2023}.

Liouville quantum mechanics also governs the stationary KPZ measure. The
exponential functional that reweights the Brownian gap is exactly the
Feynman--Kac weight of the Liouville
potential~\cite{BarraquandLeDoussal2022}. On the microscopic side, the
spatial transfer matrix of open ASEP is built from a $q$-oscillator. The
$q$-oscillator also generates the chord dynamics of the double-scaled
Sachdev--Ye--Kitaev (DSSYK) model, a microscopic model whose low-energy
limit is JT gravity~\cite{BerkoozIsachenkovNarovlanskyTorrents2019,Okuyama2023}.
Building on these observations, Watanabe~\cite{Watanabe2025} proposed a
correspondence between JT gravity and open KPZ, and Gorsky, Kovalenko and
Nechaev~\cite{GorskyKovalenkoNechaev26} studied the algebraic relation
between the ASEP transfer matrix and the DSSYK Hamiltonian.

These observations leave three questions open. The first concerns
normalizations and parameter ranges. A JT amplitude between two EOW branes
is a positive integral which converges only when the brane parameters are
large enough, whereas the stationary KPZ measure exists for every real
pair of boundary parameters. It is not clear which object on the gravity
side the stationary KPZ transform is, nor what replaces the gravity
amplitude when its integral diverges. The second question concerns the
microscopic origin of the correspondence. One would like to know whether
the transfer operator of open ASEP converges, as an operator, to the JT
Hamiltonian and if so, what becomes of its boundary vectors, especially which are not square
summable; and whether the finite-size stationary measure has an exact
formula with the same structure as a JT amplitude. The third question
concerns geometry. Both theories produce random reparametrizations of a
boundary, and one may ask whether the stationary KPZ measure induces the
Schwarzian measure. A detailed comparison with earlier work is given in
Subsection~\ref{subsec:comparison}.

The goal of this paper is to answer these questions by exact statements in
which every normalization is fixed. Our main results, stated precisely in
Subsection~\ref{subsec:main}, are as follows.
\begin{enumerate}[label=(\alph*)]
\item The joint exponential moments of stationary height increments are
ratios of Liouville boundary amplitudes between two EOW branes, for every real pair $(u,v)$ (Theorem~\ref{thm:main-amplitude}). The amplitude averages over the starting position of the Liouville path, which is free to move far away, as the Liouville potential vanishes there. This gives the factor $\Gamma(u+v)$. Once it is removed, the amplitude is an entire function of all its parameters, so the identity holds even where the
gravity integral diverges.
\item The amplitudes have two exact contour representations. At finite size, the stationary multipoint occupation generating function of open ASEP is a ratio of nested Askey--Wilson contour integrals on the admissible parameter domain (Theorem~\ref{thm:main-qcontour}). The normalized ratio has a unique removable continuation to the full closed physical range of boundary roots (Theorem~\ref{S-w-th:asep}). In the continuum, the amplitude is a nested Barnes integral of Gamma functions
(Theorem~\ref{thm:main-contour}). The two formulas correspond term by term as $q\to1$. For real tilts their excluded parameter sets agree, apart from the finite-size exclusions \eqref{eq:intro-negative-exclusions} attached to the negative roots; the pole strings that their contours must separate match locally, while the strings of the negative roots leave every compact set; and their normalized integrands agree in the limit. In the regimes of Theorem~\ref{thm:asep-limit}, at regular real tilts, the height-centered finite-size ratio converges to the continuum one
(Theorem~\ref{thm:main-dictionary}). In both formulas the integrand is a product of two EOW wavefunctions, a spectral density, and vertices attached to the changes of the height tilt.

\item The lifted $q$-oscillator transfer operator of open ASEP converges to the JT Hamiltonian, also after real exponential tilts, and its boundary vectors converge to the EOW boundary functions in the sense of distributions (Theorem~\ref{thm:main-transfer}). With the homogeneous boundary convention and nonzero-limit normalization
of that theorem, a uniform derivative-free $L^2$ bound with a sufficiently
large exponential weight holds on the left if and only if $r\ge u$, and
on the right if and only if $s\ge v$; otherwise the alternating component
obstructs the corresponding bound. The same matrix products, written in the representation of Enaud and Derrida and expanded over a simple random walk, give a new proof of the convergence of stationary open ASEP to stationary open KPZ, for every $L>0$ and all real $(u,v)$, with convergence of all exponential moments (Theorem~\ref{thm:asep-limit-all}). The sum over the starting point of the walk is a finite-size zero mode. After division by a $q$-Gamma function it is entire in $u+v$. The limit is identified with the Barnes ratio of Theorem~\ref{thm:main-contour} without using the invariance theorem of~\cite{DunlapGuRosati2025}.

\item The stationary gap between the two Brownian layers defines a random
reparametrization of the interval. For a suppressively weighted version
of this law we compute the exact distribution of its length
(Theorem~\ref{thm:main-length}). This interval measure is not the circle
Schwarzian measure. However, the standard circle Schwarzian measure is
obtained from the gap conditioned to return to zero, after an explicit
removal of the remaining endpoint tilt (Theorem~\ref{thm:main-circle}).
\end{enumerate}

\begin{figure}[htbp]
 \centering
 \includegraphics[width=1.0\textwidth]{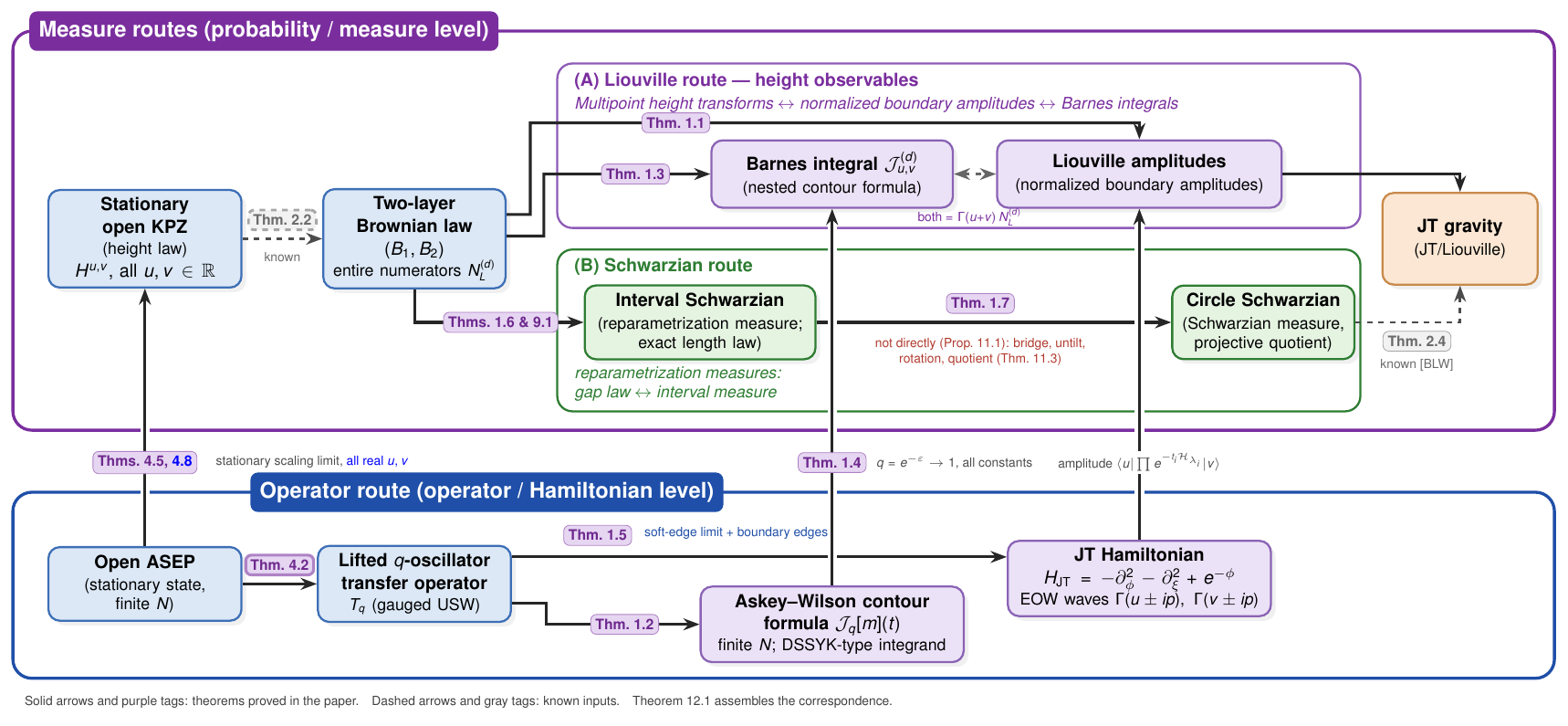}
 \caption{Schematic overview of the correspondence between stationary
 open KPZ and JT gravity. The measure route gives a direct correspondence
 through the two-layer Brownian law, Liouville amplitudes, and Schwarzian
 measures. The operator and contour routes give two complementary
 microscopic realizations through open ASEP: the lifted $q$-oscillator
 transfer operator, and the nested Askey--Wilson contour formula. The
 relevant results of this work are indicated along the arrows.}
 \label{fig:conceptual-map}
\end{figure}

Three kinds of statements are involved, and we keep them apart
throughout. Results (a) and (b) are identities between stationary
transforms and boundary amplitudes. Result (c) is a statement about
operators. Result (d) concerns probability measures on reparametrizations.
An identity at one level does not imply an identity at another. For
example, the spectral match in (a) explains why EOW Gamma factors appear
in the stationary transforms, but it does not force the induced interval
geometry to be Schwarzian, and (d) shows that it is not. These
distinctions are conclusions of the paper.
The relations among the objects, and the two routes from open ASEP to JT
gravity developed in this work, are summarized in
Figure~\ref{fig:conceptual-map}.

The rest of this section is organized as follows. In
Subsection~\ref{subsec:model} we define the models and the objects that
we compare. In Subsection~\ref{subsec:main} we state the main results. In
Subsection~\ref{subsec:comparison} we compare them with earlier work. In
Subsection~\ref{subsec:proof-ideas} we explain the main ideas of the
proofs, and in Subsection~\ref{subsec:organization} we describe the
organization of the paper and fix notation.

\subsection{The models and the objects that we compare}\label{subsec:model}

In this subsection we define the four objects that appear in our main
results. These are the stationary open KPZ measure, open ASEP and its transfer
matrix, the Liouville and JT boundary amplitudes, and random
reparametrizations of an interval. Each object is introduced together with
the normalization in which it is compared with the others.

\paragraph{The open KPZ equation and its stationary measure}
For $L>0$, the open KPZ equation on $[0,L]$ is written formally as
\begin{equation}\label{eq:intro-kpz}
 \partial_t h=\tfrac12\partial_x^2h+\tfrac12(\partial_xh)^2+\dot W,
 \qquad \partial_xh(t,0)=u,\quad \partial_xh(t,L)=-v.
\end{equation}
Here $\dot W$ is space--time white noise and $u,v\in\RR$ are the boundary
parameters. A large $u$ means that the left reservoir pushes the interface
up near $x=0$, and similarly for $v$ at $x=L$. The equation is made
rigorous through the Cole--Hopf transform: $h=\log Z$, where $Z$ solves
the stochastic heat equation $\partial_tZ=\tfrac12\partial_x^2Z+Z\dot W$
with the Robin boundary conditions
\begin{equation}\label{eq:intro-Robin}
 \partial_xZ(t,0)=(u-\tfrac12)Z(t,0),\qquad
 \partial_xZ(t,L)=(-v+\tfrac12)Z(t,L).
\end{equation}
The derivatives in \eqref{eq:intro-Robin} are understood through the Robin
heat semigroup. The half-unit shifts are part of the standard convention;
see \cite[Section~3.2]{CorwinSurvey2022}, \cite{CorwinKnizel2021}, and
\cite[(2.1b)]{DunlapGuRosati2025}.

The stationary measure is described by two Brownian paths. Under
$\PP_{\BM}$, let $B_1,B_2$ be independent standard Brownian motions on
$[0,L]$ started from zero. Set
\begin{equation}\label{eq:intro-gap}
\begin{gathered}
 X=B_1-B_2,\qquad Y=(B_1+B_2)/2,\qquad
 A_L=\int_0^L e^{-X(x)}\dd x,\\
 \frac{\dd\widetilde\PP^{u,v}}{\dd\PP_{\BM}}
 =\frac{A_L^{-u-v}e^{-vX(L)}}{Z_L(u,v)}.
\end{gathered}
\end{equation}
The constant $Z_L(u,v)$ is the expectation of the numerator. The law of
the path $B_1$ under $\widetilde\PP^{u,v}$ is denoted by $\PP^{u,v}$, and a
path with this law is denoted by $H^{u,v}$. In words, $H^{u,v}$ is the
upper of two Brownian layers whose gap $X$ is reweighted by a power of its
exponential area $A_L$ and by an endpoint factor. The sum $Y$ is not
reweighted; it remains a Brownian motion of variance $1/2$ per unit
length, independent of $X$. Dunlap, Gu and Rosati~\cite[Theorem~1.1 and
(1.3)]{DunlapGuRosati2025} proved that $\PP^{u,v}$ is the stationary law
of the height profile $x\mapsto h(t,x)-h(t,0)$ for every real pair
$(u,v)$. We record this input as Theorem~\ref{thm:known-stationarity}.
The normalization $Z_L(u,v)$ is finite and positive for all real $u,v$
(Proposition~\ref{prop:entire}). On the line $u+v=0$ the weight factorizes
and $H^{u,v}$ is a Brownian motion with drift $u$
(Proposition~\ref{prop:reflection}).

The observables that we compare are the joint exponential moments of
height increments. For a partition $0=x_0<x_1<\cdots<x_d=L$, write
$\tau_i=x_i-x_{i-1}$ and $\Delta_iH=H(x_i)-H(x_{i-1})$, and set
\begin{equation}\label{eq:intro-N}
 N_L^{(d)}(u,v;\lambda)
 =\EE_{\BM}\!\left[
 A_L^{-u-v}e^{-vX(L)}
 \exp\!\left\{\sum_{i=1}^d\lambda_i(B_1(x_i)-B_1(x_{i-1}))\right\}
 \right],\qquad\lambda\in\CC^d.
\end{equation}
Thus $Z_L(u,v)=N_L^{(1)}(u,v;0)$, and the stationary transform is
\[
 \EE\bigl[e^{\sum_i\lambda_i\Delta_iH^{u,v}}\bigr]
 =\frac{N_L^{(d)}(u,v;\lambda)}{Z_L(u,v)}.
\]

\paragraph{Open ASEP and its boundary roots}
Open ASEP on $\{1,\ldots,N\}$ has bulk jump rates $1$ to the right and
$q\in[0,1)$ to the left. At the left end particles enter at rate $\alpha$
and leave at rate $\gamma$; at the right end they leave at rate $\beta$
and enter at rate $\delta$. The generator is written in
\eqref{eq:asep-generator}. We parametrize the boundary rates by four
numbers $A,C\ge0$ and $-1<B,D\le0$, through
\begin{equation}\label{eq:intro-roots}
 \alpha=\frac{1-q}{(1+C)(1+D)},\quad\gamma=-CD\alpha,
 \qquad
 \beta=\frac{1-q}{(1+A)(1+B)},\quad\delta=-AB\beta.
\end{equation}
Every choice of rates with $\alpha,\beta>0$ and $\gamma,\delta\ge0$
arises in this way: $C$ and $D$ are the nonnegative and the nonpositive
roots of $\alpha x^2-(1-q-\alpha+\gamma)x-\gamma$, and $A,B$ are the roots
of the analogous right quadratic. This is the parametrization
of~\cite{UchiyamaSasamotoWadati2004}. We call $A,B,C,D$ the
\emph{boundary roots}. For a configuration $\tau\in\{0,1\}^N$ we use two
height functions,
\begin{equation}\label{eq:intro-heights}
 h_N(k)=\sum_{j\le k}(2\tau_j-1),\qquad
 \mathcal N_N(k)=\sum_{j\le k}\tau_j,\qquad
 h_N(k)=2\mathcal N_N(k)-k.
\end{equation}
The first is the usual interface height, and the second counts particles.

To reach the open KPZ equation on $[0,L]$, the asymmetry and the boundary
roots are scaled as
\begin{equation}\label{eq:intro-scaling}
\begin{gathered}
 q_N=e^{-\eps_N},\qquad N\eps_N^2=4L,\qquad
 (A,B,C,D)=(q_N^v,-q_N^s,q_N^u,-q_N^r),\\
 H_N(Lk/N)=\frac{\eps_N}{2}h_N(k),\qquad 0\le k\le N,
\end{gathered}
\end{equation}
with $r,s>0$ fixed and with linear interpolation between mesh points. For
exact finite-size identities we also use the step profile
\[
 H_N^{\rm step}(x)=H_N\bigl(L\lfloor Nx/L\rfloor/N\bigr),\qquad
 \|H_N-H_N^{\rm step}\|_\infty\le\eps_N/2.
\]
The positive roots carry the boundary parameters $u,v$. The negative roots
are auxiliary. Their exponents $r,s$ do not appear in the limit. The
factor $1/2$ in $H_N$ matches the height observable $\mathsf h$ in
\eqref{eq:intro-H} below. Using instead $\eps h_N(\lfloor x/\eps^2\rfloor)$
gives the differently normalized process $2H^{u,v}(x/4)$.

The stationary law $\mu_N$ of open ASEP is given by the matrix product
\eqref{eq:MPA}, in which an occupied site contributes a matrix $D$ and an
empty site a matrix $E$, subject to the relations \eqref{eq:DEHP}. In the
$q$-oscillator representation, $D$ and $E$ are, up to a common scalar,
constants plus the lowering and raising operators of a $q$-oscillator. We
add a second, free coordinate that records the deterministic part of the
height. On $\ell^2(\Nzero\times\ZZ)$, let $a,a^\dagger$ denote downward and
upward shifts in the first coordinate, with weights
$\sqrt{(1-q^n)/(1-q)}$, and let $b,b^\dagger$ denote shifts in the second
coordinate, each with weight $c_\infty=(1-q)^{-1/2}$. The \emph{lifted
transfer matrix} is
\begin{equation}\label{eq:intro-transfer}
 T_q=a\otimes I+a^\dagger\otimes I+I\otimes b+I\otimes b^\dagger.
\end{equation}
It assigns weights to nearest-neighbour paths on $\Nzero\times\ZZ$. It is
not the Markov generator of ASEP, which acts on the $2^N$ particle
configurations and evolves time; $T_q$ acts on an auxiliary space and
propagates the matrix product in space. The two operators are related
only through the stationary algebra (Remark~\ref{rem:two-operators}).
The \emph{DEHP boundary functionals} are the boundary vectors of the
matrix product in this representation; they depend on the roots $(C,D)$
on the left and $(A,B)$ on the right, and are given in
Lemma~\ref{lem:boundary-exact}. Their coefficients are not square
summable in general, so they must be treated as linear functionals on a
space of test functions.

\paragraph{Liouville quantum mechanics and JT boundary amplitudes}
The Liouville Hamiltonian and the JT Hamiltonian used in this paper are
\begin{equation}\label{eq:intro-HH}
 H_{\mathrm L}=-\partial_\phi^2+e^{-\phi},
\end{equation}
\begin{equation}\label{eq:intro-H}
 H_{\JT}=H_{\mathrm L}-\partial_\xi^2
 \quad\hbox{on }L^2(\RR^2),\qquad
 \mathsf h(\phi,\xi)=\frac{\phi+\xi}{2}.
\end{equation}
The semigroup $e^{-tH_{\mathrm L}}$ is the semigroup of a Brownian motion
of variance two, killed at rate $e^{-\phi}$. The coordinate $\xi$ is a
free Brownian coordinate, and $\mathsf h$ is the height observable on the
auxiliary space; it is not the solution $h(t,x)$ of the KPZ equation.

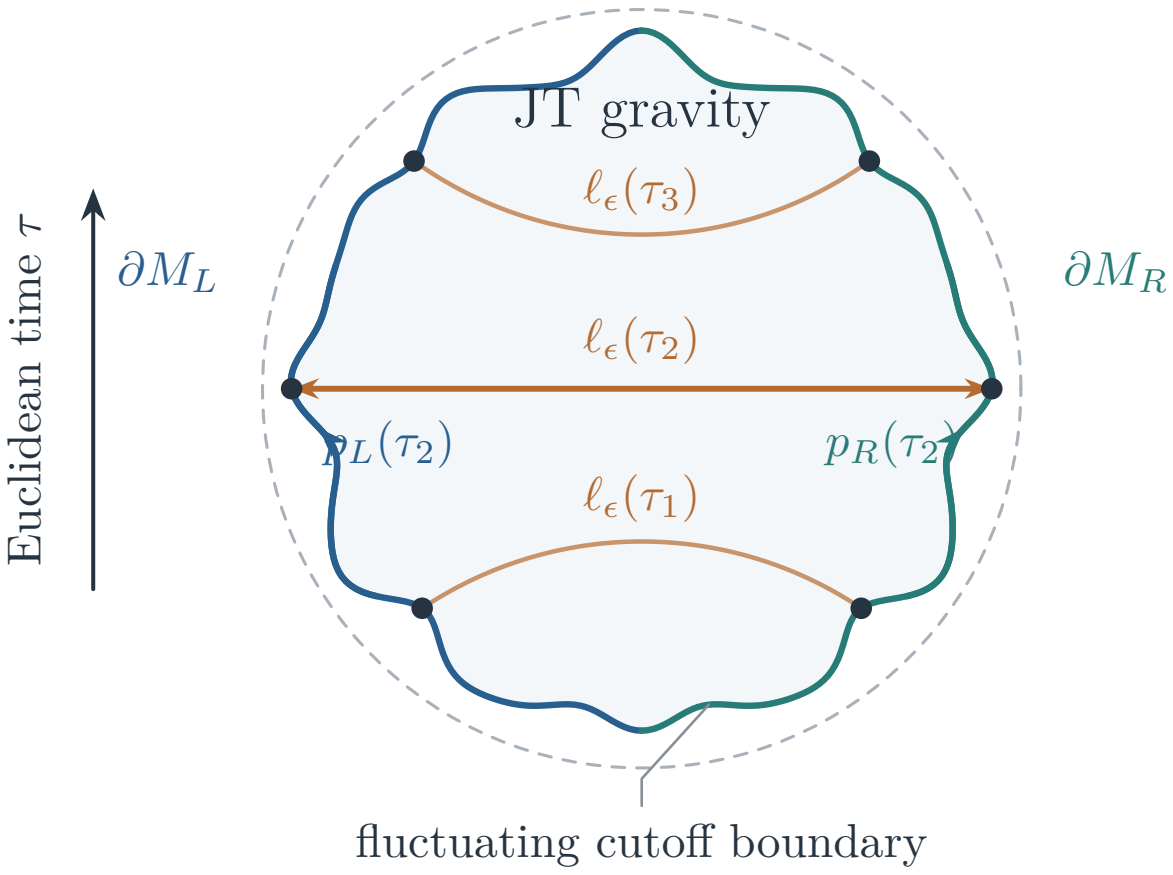
\begin{figure}[tbp]
\centering
\resizebox{0.5\linewidth}{!}{
\begin{tikzpicture}[
  font=\small,
  line cap=round,
  line join=round,
  >=Stealth,
  declare function={
    rb(\a)=2.46+0.100*cos(12*\a)+0.060*sin(9*\a)
                    +0.025*cos(20*\a);
  },
  endpoint/.style={circle,fill=jtink,inner sep=1.6pt},
  length label/.style={fill=jtfill,inner sep=2pt,text=jtslice},
  boundary arrow/.style={
    postaction={decorate},
    decoration={markings,mark=at position 0.52 with
      {\arrow{Stealth[length=2.2mm,width=1.6mm]}}}
  }
]
  \def\R{2.80}

  \fill[jtfill]
    plot[domain=0:360,samples=361,variable=\a]
      ({rb(\a)*cos(\a)},{rb(\a)*sin(\a)}) -- cycle;
  \draw[jtfaint,line width=0.65pt,dash pattern=on 2.7pt off 2.5pt]
    (0,0) circle[radius=\R];

  \foreach \ang/\idx in {-45/1,45/3}{
    \pgfmathsetmacro{\rr}{rb(\ang)}
    \pgfmathsetmacro{\xx}{\rr*cos(\ang)}
    \pgfmathsetmacro{\yy}{\rr*sin(\ang)}
    \pgfmathsetmacro{\cc}{(\rr*\rr+\R*\R)/(2*\yy)}
    \pgfmathsetmacro{\ss}{sign(\yy)}
    \pgfmathsetmacro{\bb}{\cc*\cc-\R*\R}
    \pgfmathsetmacro{\ymid}{\cc-\ss*sqrt(\bb)}
    \draw[jtslice!72,line width=0.95pt]
      plot[domain=-\xx:\xx,samples=101,variable=\x]
        (\x,{\cc-\ss*sqrt(\bb-\x*\x)});
    \node[length label,above=2pt] at (0,\ymid)
      {$\ell_\epsilon(\tau_{\idx})$};
    \coordinate (L\idx) at (-\xx,\yy);
    \coordinate (R\idx) at (\xx,\yy);
  }

  \pgfmathsetmacro{\rmid}{rb(0)}
  \coordinate (L2) at (-\rmid,0);
  \coordinate (R2) at (\rmid,0);
  \draw[jtslice,line width=1.25pt,
    {Stealth[length=2mm]}-{Stealth[length=2mm]}]
    (L2) -- (R2);
  \node[length label,above=3pt] at (0,0)
    {$\ell_\epsilon(\tau_2)$};

  \draw[jtleft,line width=1.35pt]
    plot[domain=90:270,samples=181,variable=\a]
      ({rb(\a)*cos(\a)},{rb(\a)*sin(\a)});
  \draw[jtright,line width=1.35pt]
    plot[domain=-90:90,samples=181,variable=\a]
      ({rb(\a)*cos(\a)},{rb(\a)*sin(\a)});

  \draw[jtleft,line width=1.35pt,boundary arrow]
    plot[domain=218:158,samples=81,variable=\a]
      ({rb(\a)*cos(\a)},{rb(\a)*sin(\a)});
  \draw[jtright,line width=1.35pt,boundary arrow]
    plot[domain=-38:22,samples=81,variable=\a]
      ({rb(\a)*cos(\a)},{rb(\a)*sin(\a)});

  \foreach \idx in {1,2,3}{
    \node[endpoint] at (L\idx) {};
    \node[endpoint] at (R\idx) {};
  }
  \node[text=jtleft,below right=4pt] at (L2) {$p_L(\tau_2)$};
  \node[text=jtright,below left=4pt] at (R2) {$p_R(\tau_2)$};

  \node[text=jtink,font=\large] at (0,2.04) {JT gravity};
  \node[text=jtleft,anchor=east] at (-2.98,0.86)
    {$\partial M_L$};
  \node[text=jtright,anchor=west] at (2.98,0.86)
    {$\partial M_R$};
  \draw[->,jtink,line width=0.85pt]
    (-4.05,-1.48) -- (-4.05,1.48)
    node[midway,left=7pt,rotate=90,anchor=south]
      {Euclidean time $\tau$};


  \node[text=jtink,anchor=north] (cutoff)
    at (0,-3.08) {fluctuating cutoff boundary};
  \draw[jtink!55,line width=0.55pt]
    (cutoff.north) -- (0,-2.88)
      -- ({rb(282)*cos(282)},{rb(282)*sin(282)});

\end{tikzpicture}
}
\caption{Schematic Euclidean JT geometry with a fluctuating
cutoff boundary. The left and right arcs are joined by geodesics
of regulated proper length
$\ell_\epsilon(\tau)=d_g(p_L(\tau),p_R(\tau))$,
shown at $\tau_1<\tau_2<\tau_3$. Euclidean time $\tau$ runs upward.}
\label{fig:jt-wormhole}
\end{figure}

We now explain, in physical terms, why $H_{\mathrm L}$ is the relevant
operator. The
Euclidean JT action~\eqref{eq:JT-premise} contains the dilaton only
linearly. Integrating out the dilaton therefore acts as a Lagrange
multiplier and restricts the geometry to the hyperbolic plane, with
curvature $R=-2$. What remains is the shape of a long boundary curve of
fixed length cut out of the hyperbolic plane, and its fluctuations are
governed by the Schwarzian theory~\cite[Sections~2--3]{MertensTuriaci2023}.
On a disk, mark a point on the left and a point on the right arc of the
boundary, and let $\ell$ be the renormalized length of the geodesic that
joins them (Figure~\ref{fig:jt-wormhole}). Moving both points upward along
the boundary is a Euclidean time evolution of $\ell$, and in the coordinate
convention of~\cite{Watanabe2025} it is generated by $H_{\mathrm L}$, with
$\phi=\ell$ up to an additive constant. An EOW brane is an additional
geodesic boundary on which the geometry may end. Its tension $\mu$
determines an exponential weight of the length, and in the representation
\eqref{eq:intro-HH} it becomes the boundary function $e^{-(\mu+1/2)\phi}$,
whose spectral transform is proportional to
$\Gamma(\mu+\tfrac12+ip)\Gamma(\mu+\tfrac12-ip)$, where $p^2$ is the
eigenvalue of $H_{\mathrm L}$ (\cite{Okuyama2023} and
Theorem~\ref{lem:KL}).

The coordinate $\xi\in\RR$ in \eqref{eq:intro-H} is an
\emph{auxiliary noncompact free coordinate}, supplying the
independent Gaussian component $Y$ of the KPZ height.
We use the auxiliary enlargement employed to organize reduced
non-BPS sector expressions in
\cite[Sections~4.4--4.5]{Watanabe2025}, where an additional free
coordinate keeps track of the charge-sector dependence.
The operator correspondence proved below concerns
$H_{\mathrm L}-\partial_\xi^2$ on $L^2(\RR^2)$, with the stated
boundary functionals. In the full $\mathcal N=2$ JT boundary
theory, the R-symmetry phase is periodic, and the Hamiltonian
also contains fermionic interaction terms. A selected component
at fixed charge reduces to Liouville dynamics with a
charge-dependent additive constant
\cite[Sections~2.1--2.2]{LinMaldacenaRozenbergShan2023}.
Our noncompact $\xi$ realization is an auxiliary extension of
this reduced description, and real exponential insertions in
$\xi$ are understood as Laplace weights on the auxiliary space.
The comparison with supersymmetric JT gravity is made in this
reduced auxiliary convention; a full identification of the
supersymmetric Hilbert space and supercharges is beyond the
correspondence established here.

To record height increments we tilt the Hamiltonian by the height
observable. For $\lambda\in\RR$ put
\begin{equation}\label{eq:intro-tilt}
 \mathcal H_\lambda
 =e^{-\lambda\mathsf h}H_{\JT}e^{\lambda\mathsf h}
 =H_{\JT}-\lambda(\partial_\phi+\partial_\xi)-\frac{\lambda^2}{2}.
\end{equation}
Its semigroup $e^{-t\mathcal H_\lambda}$ is a two-dimensional Brownian
motion with constant drift, killed at rate $e^{-\phi}$, and multiplied by
a scalar factor (Theorem~\ref{thm:bulk-tilted}). Let $K_t^\lambda$ denote
its transition kernel. The \emph{boundary amplitude} between the EOW
functions $e^{-u\phi}$ and $e^{-v\phi}$ is
\begin{equation}\label{eq:intro-amp-def}
 \langle u|e^{-t\mathcal H_\lambda}|v\rangle_{\mathrm{vol}}
 :=\int_{\RR^3}e^{-u\phi_0-v\phi_t}
 K_t^\lambda((\phi_0,0),(\phi_t,\xi_t))
 \,\dd\phi_0\,\dd\phi_t\,\dd\xi_t.
\end{equation}
Thus $\langle u|$ and $|v\rangle$ specify initial and terminal weights. The subscript $\mathrm{vol}$ means
that the initial free coordinate is pinned at $\xi_0=0$ and the terminal
one is integrated over $\RR$. This removes the infinite factor produced by
translation invariance in $\xi$ and computes the amplitude per unit
volume of the free coordinate. For products of semigroups the
intermediate coordinates are integrated by the Chapman--Kolmogorov
formula. In this normalization the boundary parameter $u$ corresponds to
the EOW tension
\begin{equation}\label{eq:intro-EOW}
 \mu_u=u-\tfrac12,\qquad\mu_v=v-\tfrac12.
\end{equation}

\paragraph{Random reparametrizations of an interval}
Let $\eta$ be a Brownian motion on $[0,L]$ with variance parameter
$\sigma^2$, started from zero, and set
\begin{equation}\label{eq:intro-clock}
 A=\int_0^Le^{\eta(x)}\dd x,\quad
 B=\int_0^Le^{2\eta(x)}\dd x,\quad
 \varphi(x)=\frac{\int_0^xe^{\eta(s)}\dd s}{A},
 \qquad \ell=\pi A.
\end{equation}
The map $\varphi$ is an increasing $C^1$ bijection of $[0,L]$ onto
$[0,1]$, a random reparametrization of the interval, while $\ell$ records
the total exponential area of the path. For the KPZ gap, $\eta=-X$ and
$\sigma^2=2$. The image of the Brownian law under $\eta\mapsto\varphi$ is
the interval Malliavin--Shavgulidze measure $\mathrm{MS}_{\sigma,L}$. We
also use the \emph{suppressively weighted} law
\begin{equation}\label{eq:intro-suppressive}
 \dd Q^-_{u,v}=\frac{1}{Z^-_{u,v}}
 A^{-u-v}\exp\!\left\{v\eta(L)
 -\frac{2\pi^2B}{\sigma^2A^2}\right\}
 \dd P_{\sigma,L},
\end{equation}
where $P_{\sigma,L}$ is the law of $\eta$. This law changes the path
probabilities through an endpoint weight, a power of the exponential
area, and a nonnegative path functional. When $\sigma^2=2$, it is a weighted version of the
stationary gap law, not that law itself. The circle Schwarzian measure of
Bauerschmidt, Losev and
Wildemann~\cite{BauerschmidtLosevWildemann2024}, a measure on circle
diffeomorphisms modulo the projective group $\PSL(2,\RR)$, is recalled in
Theorem~\ref{thm:known-Schwarzian}.

\subsection{Main results}\label{subsec:main}

We now state seven main theorems. Theorem~\ref{thm:main-amplitude}
identifies the stationary transform with a ratio of regularized Liouville amplitudes.
Theorems~\ref{thm:main-qcontour}--\ref{thm:main-dictionary} give exact
contour formulas at finite size and in the continuum, and relate them.
Theorem~\ref{thm:main-transfer} is the operator limit of the transfer
matrix. Theorems~\ref{thm:main-length} and~\ref{thm:main-circle} concern
the induced geometry.

\paragraph{Stationary transforms as Liouville amplitudes} The first
theorem says that the stationary transform of the open KPZ height is a
ratio of JT boundary amplitudes, with the normalization fixed by a
single Gamma factor.

\begin{theorem}[Stationary transforms and Liouville boundary amplitudes]
\label{thm:main-amplitude}
For every $L>0$ and every partition as above, $N_L^{(d)}$ is entire in
$(u,v,\lambda)\in\CC^{d+2}$. For real $u,v$ with $u+v>0$ and every real
$\lambda$, the Liouville boundary amplitude
\begin{equation}\label{eq:intro-amplitude}
 \mathcal A_L^{(d)}(u,v;\lambda)
 :=\left\langle u\left|
 \prod_{i=1}^d e^{-\tau_i\mathcal H_{\lambda_i}}
 \right|v\right\rangle_{\mathrm{vol}},
\end{equation}
with $\mathcal H_\lambda$ as in \eqref{eq:intro-tilt} and the amplitude as
in \eqref{eq:intro-amp-def}, is finite and satisfies
\begin{equation}\label{eq:intro-zero-mode}
 \mathcal A_L^{(d)}(u,v;\lambda)
 =\Gamma(u+v)N_L^{(d)}(u,v;\lambda).
\end{equation}
Consequently, with $\mathcal A_{L,\mathrm{reg}}=\mathcal A_L/\Gamma(u+v)$
on the convergent domain and its unique entire continuation elsewhere,
\begin{equation}\label{eq:intro-mgf}
 \EE\!\left[e^{\sum_i\lambda_i\Delta_iH^{u,v}}\right]
 =\frac{\mathcal A_{L,\mathrm{reg}}^{(d)}(u,v;\lambda)}
 {\mathcal A_{L,\mathrm{reg}}^{(1)}(u,v;0)},
 \qquad u,v\in\RR,\quad\lambda\in\CC^d.
\end{equation}
When $u+v\le0$ and $\lambda$ is real, the unregularized positive integral
in \eqref{eq:intro-amplitude} diverges.
\end{theorem}

Theorem~\ref{thm:main-amplitude} claims three things. First, in the range
$u+v>0$ the numerator of the stationary transform, multiplied by $\Gamma(u+v)$, \emph{is} a JT amplitude between two EOW
branes. This factor comes from
integrating over the starting point of the Liouville path, a direction in
which the Liouville potential $e^{-\phi}$ gives no decay. Second, the
amplitude divided by $\Gamma(u+v)$ is an entire function, given by the
Brownian expectation $N_L^{(d)}$. Third, the ratio of regularized
amplitudes gives the stationary transform for every real $(u,v)$,
including the range $u+v\le0$ in which the amplitude integral itself
diverges. In particular a pole of a Gamma factor in a spectral
formula does not signal a singularity of the stationary law. The theorem
is proved in Section~\ref{sec:contour}.

\paragraph{An exact contour formula at finite size} The second theorem
is a finite-size formula for open ASEP with the same structure as a JT
amplitude. For $a\in\CC$ and $0\le q<1$ write
$(a;q)_\infty=\prod_{j\ge0}(1-aq^j)$, use the shorthand
$(az^{\pm1};q)_\infty=(az,a/z;q)_\infty$, and similarly for four signs.
Define
\begin{equation}\label{eq:intro-aw-pieces}
\begin{aligned}
 \Psi_{a,b}(z)&=\frac{(ab;q)_\infty}{(az^{\pm1},bz^{\pm1};q)_\infty},&
 \mathcal V_\kappa(z,y)&=\frac{(\kappa^2;q)_\infty}
       {(\kappa z^{\pm1}y^{\pm1};q)_\infty},\\
 \Lambda_t(z)&=(1+tz)(1+t/z),&
 \varrho_q(z)&=\frac{(q,z^2,z^{-2};q)_\infty}{4\pi\sqrt{-1}\,z}.
\end{aligned}
\end{equation}
For $0=k_0<k_1<\cdots<k_d=N$, put $m_i=k_i-k_{i-1}$ and
$m=(m_1,\ldots,m_d)$, and for $t=(t_1,\ldots,t_d)\in(\CC^\times)^d$ set
\begin{multline}\label{eq:intro-aw-J}
 \Jq[m](t)=\frac{(AC,AD,BC,BD;q)_\infty}{(ABCD;q)_\infty}
 \int^{\mathrm{it}}_{\mathcal C}
 \Psi_{C/t_1,D/t_1}(z_1)
 \prod_{i=1}^{d-1}\mathcal V_{t_i/t_{i+1}}(z_i,z_{i+1})\\
 \times\Psi_{At_d,Bt_d}(z_d)
 \prod_{i=1}^d\Lambda_{t_i}(z_i)^{m_i}\varrho_q(z_i)
 \,\dd z_d\cdots\dd z_1.
\end{multline}
The contour family $\mathcal C$ is nested: $z_1$ runs over a positively
oriented Jordan contour $\Gamma_1$, and for $i\ge1$ the variable $z_{i+1}$
runs over a contour $\Gamma_{i+1}(z_1,\ldots,z_i)$ that may depend on the
earlier variables. For $a\in\CC$ put $S_q(a)=\{aq^j:j\in\Nzero\}$ if $0<q<1$ and $S_0(a)=\{a\}$, and
$S_q^\vee(a)=\{b^{-1}:b\in S_q(a),\ b\ne0\}$. Each contour surrounds $0$. The
contour of $z_i$ contains the strings $S_q(At_i)$ and $S_q(Bt_i)$ in its
interior, together with $S_q(C/t_1)$ and $S_q(D/t_1)$ if $i=1$, or
$S_q(t_{i-1}z_{i-1}/t_i)$ and $S_q(t_{i-1}/(t_iz_{i-1}))$ if $i\ge2$, and
it leaves the corresponding reciprocal strings in its exterior. It also
avoids a discrete set $\mathcal P_i$, which guarantees that the next
contour can be chosen. Such a family is called \emph{admissible}; the
precise definition is Definition~\ref{def:aw-contours}. Let
$\Qq=\{q^{-j}:j\in\Nzero\}$ for $0<q<1$, and $\mathcal Q_0=\{1\}$.

\begin{theorem}[Askey--Wilson contour formula for open ASEP]
\label{thm:main-qcontour}
Let $0\le q<1$, $A,C\ge0$ and $-1<B,D\le0$, and assume
$A^2,C^2,AC,ABCD\notin\Qq$. Let $\mu_N$ be the stationary law of open ASEP
with the rates \eqref{eq:intro-roots}. Let $t_1,\ldots,t_d\in\CC^\times$
satisfy
\begin{equation}\label{eq:intro-t-condition}
 \frac{t_i^2}{t_{i+1}^2}\notin\Qq\ (i<d),\qquad
 \frac{C^2}{t_1^2},\frac{D^2}{t_1^2},\frac{CD}{t_1^2}\notin\Qq,\qquad
 A^2t_i^2,B^2t_i^2,ABt_i^2\notin\Qq\ (i\le d).
\end{equation}
Then admissible contour families exist, the nested integral
\eqref{eq:intro-aw-J} converges absolutely and does not depend on the
admissible family, $\Jq[N](1)\ne0$, and
\begin{equation}\label{eq:qcontour-identity}
 \EE_{\mu_N}\!\left[\prod_{i=1}^d
 t_i^{2(\mathcal N_N(k_i)-\mathcal N_N(k_{i-1}))}\right]
 =\frac{\Jq[m](t)}{\Jq[N](1)}.
\end{equation}
Moreover $\Jq[m](t)=(1-q)^N\langle\mathbf W|\prod_i(\mathbf E+t_i^2\mathbf
D)^{m_i}|\mathbf V\rangle$, where $\mathbf D,\mathbf E,\langle\mathbf W|,
|\mathbf V\rangle$ is the gauged Uchiyama--Sasamoto--Wadati representation
of Subsection~\ref{subsec:usw}.
\end{theorem}

Theorem~\ref{thm:main-qcontour} claims an exact identity at every finite
$N$, on the closed range of boundary roots off a discrete resonance set.
This range includes the region $A>1$ or $C>1$, where the coefficients of
the $q$-oscillator boundary vectors grow geometrically and the matrix
elements of Section~\ref{sec:asep} may diverge, and it includes the endpoint
cases $q=0$ and $B=0$ or $D=0$. The integrand has the structure of a JT
amplitude. The functions $\Psi$ are the boundary wavefunctions of the
DEHP boundary vectors (Proposition~\ref{prop:boundary-spectral}), the
density $\varrho_q$ is the continuous $q$-Hermite weight, $\Lambda_t(z)$
is the eigenvalue of the tilted transfer matrix, and $\mathcal V_\kappa$
is a vertex that changes the tilt from $t_i$ to $t_{i+1}$;
see Remark~\ref{rem:aw-structure}. The deterministic part of the height
is explicit: since $h_N=2\mathcal N_N-k$, the left side of
\eqref{eq:qcontour-identity} equals
$\prod_it_i^{m_i}\,\EE_{\mu_N}[\prod_it_i^{h_N(k_i)-h_N(k_{i-1})}]$. At an
excluded value such as $AC\in\Qq$ two pole strings collide and no
admissible contour exists, while the prefactor $(AC;q)_\infty$ vanishes;
the matrix element on the right of the last identity remains finite
provided $ABCD\notin\Qq$ (Corollary~\ref{cor:usw-resonant}). The excluded values are removable for
the ratio: the parameters that satisfy the hypotheses are dense, and at an
excluded value the ratio, approached through such parameters, converges to
the left side of \eqref{eq:qcontour-identity}. A second proof of
\eqref{eq:qcontour-identity}, with separating cycles in place of Jordan
contours, which also covers these removable values and gives an exact
formula through unit circles at every rate, is given in
Supplement~\ref{S-sec:supp-cycles} (Theorem~\ref{S-w-th:asep}). The
theorem is proved in Section~\ref{sec:qcontour}.

\paragraph{The Barnes formula in the continuum} In the continuum the
role of \eqref{eq:intro-aw-J} is played by a nested Barnes integral. Put
$\delta_i=\lambda_i-\lambda_{i+1}$ and
\begin{multline}\label{eq:intro-Xi}
 \Xi_{u,v}^{(d)}(w;\lambda,x)
 =e^{\frac14\sum_i \tau_i(\lambda_i^2+w_i^2)}
 \prod_{i=1}^d\frac1{\Gamma(\pm w_i)}\\
 \times\Gamma\!\left(u+\tfrac{\lambda_1\pm w_1}{2}\right)
 \prod_{i=1}^{d-1}
 \Gamma\!\left(\tfrac{-\delta_i\pm w_i\pm w_{i+1}}2\right)
 \Gamma\!\left(v-\tfrac{\lambda_d\pm w_d}{2}\right),
\end{multline}
where $\Gamma(a\pm b)=\Gamma(a+b)\Gamma(a-b)$ and the signs in a multiple
product are independent; this is \eqref{eq:contour-Xi}. For parameters in
\begin{equation}\label{eq:intro-domain}
 \mathscr B^{(d)}=\left\{(u,v,\lambda)\in\CC^{d+2}:
 \begin{array}{l}
 2u+\lambda_1\notin-\Nzero,\quad
 2v-\lambda_i\notin-\Nzero\ (1\le i\le d),\\
 \delta_i\notin\Nzero\ (1\le i<d),\quad u+v\notin-\Nzero
 \end{array}\right\},
\end{equation}
set
\begin{equation}\label{eq:intro-J}
 \mathcal J_{u,v}^{(d)}(\lambda;x)
 =(8\pi i)^{-d}\prod_{i<d}\Gamma(-\delta_i)^{-1}
 \int_{\mathfrak C}^{\mathrm{it}}
 \Xi_{u,v}^{(d)}(w;\lambda,x)\dd w_d\cdots\dd w_1.
\end{equation}
Here $\mathfrak C$ is a nested family of upward contours with vertical
tails, each separating the left pole strings of the Gamma factors from the
right ones; the contour of $w_{i+1}$ may depend on $w_i$. The construction
is given in Supplement~\ref{S-sec:supp-contours}.

\begin{theorem}[Barnes formula and removal of parameter singularities]
\label{thm:main-contour}
The integral \eqref{eq:intro-J} exists, does not depend on the admissible
family, and is holomorphic on $\mathscr B^{(d)}$, where
\begin{equation}\label{eq:intro-J-N}
 \mathcal J_{u,v}^{(d)}(\lambda;x)
     =\Gamma(u+v)N_L^{(d)}(u,v;\lambda).
\end{equation}
Consequently $\widehat{\mathcal J}=\mathcal J/\Gamma(u+v)$ extends
uniquely to an entire function on $\CC^{d+2}$. Its normalized ratio
$\widehat{\mathcal J}^{(d)}_{u,v}(\lambda;x)/\widehat{\mathcal
J}^{(1)}_{u,v}(0;L)$ is the stationary transform \eqref{eq:intro-mgf} for
all real $u,v$ and complex $\lambda$, including coincident tilts and the
parameters $u+v\in-\Nzero$.
\end{theorem}

Theorem~\ref{thm:main-contour} gives an explicit formula for the joint
exponential moments of stationary height increments. It shows that the
contour integral and the Brownian expectation are the same function,
including their normalization, so that the poles of the Gamma factors do
not produce singularities of the stationary law. After the common factor
$\Gamma(u+v)$ is removed, the formula holds for all boundary parameters.
It is proved in Section~\ref{sec:contour}. The entire continuation of
$\widehat{\mathcal J}$ is also obtained from the finite-size side: it is
the locally uniform limit of explicit entire functions of $(u,v,\lambda)$
built from open ASEP (Theorem~\ref{thm:asep-limit-all}). At real
parameters with strictly increasing tilts it can be evaluated on vertical lines, with a finite number of
explicit residue terms, and at nongeneric points as the limit of such expressions (Propositions~\ref{prop:residue-evaluation} and~\ref{S-w-prop:bilateral}).

\paragraph{From the finite-size formula to the Barnes integral} The
fourth theorem shows that Theorem~\ref{thm:main-qcontour} is a
$q$-deformation of Theorem~\ref{thm:main-contour}, exactly and with all
constants. The left and right pole strings of the Barnes integrand are
written $\mathsf S^-(a)=a-2\Nzero$ and $\mathsf S^+(a)=a+2\Nzero$.

\begin{theorem}[From the Askey--Wilson formula to the Barnes integral]
\label{thm:main-dictionary}
Fix $u,v\in\RR$, $r,s>0$, and a partition $0=x_0<\cdots<x_d=L$.
Write $\tau_i=x_i-x_{i-1}$. For $\eps>0$ put $q=e^{-\eps}$, $(A,B,C,D)=(q^v,-q^s,q^u,-q^r)$,
$t_i=q^{-\lambda_i/2}=e^{\eps\lambda_i/2}$, and $z_i=e^{\eps w_i/2}$.
\begin{enumerate}[label=(\roman*)]
\item \emph{Excluded parameters.} Let $\lambda\in\RR^d$. The hypotheses of
Theorem~\ref{thm:main-qcontour} hold for one, equivalently for every,
$\eps>0$ if and only if $(u,v,\lambda)\in\mathscr B^{(d)}$,
$(u,v,0)\in\mathscr B^{(1)}$, and
\begin{equation}\label{eq:intro-negative-exclusions}
 u+v+r+s\notin-\Nzero,\qquad 2r+\lambda_1\notin-\Nzero,\qquad
 2s-\lambda_i\notin-\Nzero\ (1\le i\le d).
\end{equation}
\item \emph{Pole strings.} Let $\lambda\in\RR^d$. Under $z=e^{\eps w/2}$
the interior of a contour around $0$ corresponds to the left side of a
contour in the $w$-plane. Modulo $(4\pi i/\eps)\ZZ$, the string
$S_q(C/t_1)$ is carried onto $\mathsf S^-(-2u-\lambda_1)$, the string
$S_q(At_i)$ onto $\mathsf S^-(\lambda_i-2v)$, and the strings
$S_q(t_iz_i/t_{i+1})$, $S_q(t_i/(t_{i+1}z_i))$ onto
$\mathsf S^-(\delta_i+w_i)$, $\mathsf S^-(\delta_i-w_i)$. Each reciprocal
string is carried onto the right string $\mathsf S^+$ with the opposite
head, and $\mathcal P_i$ is carried onto
$\{\delta_i-k,-\delta_i+k:k\in\Nzero\}+(2\pi i/\eps)\ZZ$. On $\mathscr B^{(d)}$ these give, before periodization, the
pole strings and the transition part of the collision data of $\Xi^{(d)}_{u,v}$. The strings attached to
$B$ and $D$ are carried to points on the lines
$\Im w\in(2\pi/\eps)(2\ZZ+1)$, which leave every compact set as
$\eps\downarrow0$.
\item \emph{Integrands.} Let $\lambda\in\CC^d$, assume
$u+v+r+s\notin-\Nzero$, and let $m_i=m_i(\eps)\in\Nzero$ satisfy
$\eps^2m_i\to4\tau_i$; put $n=\sum_im_i$. Let $F_\eps(w)$ be the integrand of
\eqref{eq:intro-aw-J}, written in the variables $w_i$ and multiplied by
$\prod_i\dd z_i/\dd w_i$. Then
\begin{equation}\label{eq:intro-integrand-limit}
 \frac{F_\eps(w)}{4^ne^{\frac\eps2\sum_i\lambda_im_i}K_\eps}
 \longrightarrow
 \frac{(8\pi i)^{-d}}{\Gamma(u+v)}\prod_{i<d}\Gamma(-\delta_i)^{-1}\,
 \Xi^{(d)}_{u,v}(w;\lambda,x),
\end{equation}
where
\[
 K_\eps=\frac{(1-q)^{2(u+v)}\,\Gamma(u+v+r+s)}{4^{u+v}\,\Gamma(r+s)},
\]
locally uniformly on compact subsets of $\CC^d$ that avoid the poles of
$\Xi^{(d)}_{u,v}$.
\item \emph{Limit of the normalized formula.} Let $N\to\infty$ in one of
the two regimes of Theorem~\ref{thm:asep-limit}, with the scaling
\eqref{eq:intro-scaling}, $k_i=\lfloor Nx_i/L\rfloor$ and
$m_i=k_i-k_{i-1}$. Let $\lambda\in\RR^d$ satisfy the conditions in (i).
Then
\begin{equation}\label{eq:intro-dictionary-limit}
 \lim_{N\to\infty}
 e^{-\frac{\eps_N}{2}\sum_i\lambda_im_i}
 \frac{\mathcal J_{q_N}[m](t)}{\mathcal J_{q_N}[N](1)}
 =\frac{\widehat{\mathcal J}^{(d)}_{u,v}(\lambda;x)}
       {\widehat{\mathcal J}^{(1)}_{u,v}(0;L)}
 =\EE\!\left[e^{\sum_i\lambda_i\Delta_iH^{u,v}}\right].
\end{equation}
\end{enumerate}
\end{theorem}

Theorem~\ref{thm:main-dictionary} claims that the two contour formulas are
the same formula at two values of $q$. Part~(i) says that the finite-size
exclusions attached to the positive roots and to the tilts are exactly the
nonresonance conditions of the Barnes integral and of its normalization;
only the exclusions \eqref{eq:intro-negative-exclusions}, which involve
the auxiliary negative roots, have no continuum counterpart. Part~(ii)
says that the rules that select the contours match as well: enclosing a
string by a closed contour around $0$ becomes placing it to the left of a
vertical contour, and the avoidance sets become the transition parts of
the collision sets of the nested Barnes construction. Part~(iii) says that, after the explicit
factor $4^ne^{\frac\eps2\sum\lambda_im_i}K_\eps$, which does not depend on
$w$, the integrands converge, including the constant $(8\pi i)^{-d}$ and
the factors $\Gamma(-\delta_i)^{-1}$. The factor $1/\Gamma(u+v)$ comes from
the prefactor $(AC;q)_\infty$ of \eqref{eq:intro-aw-J}. Thus the
finite-size formula converges termwise to the \emph{regularized}
integrand of $\widehat{\mathcal J}$, not to that of $\mathcal J$. The
factor $e^{\frac\eps2\sum\lambda_im_i}$ is the deterministic height factor
$\prod_it_i^{m_i}$ mentioned after Theorem~\ref{thm:main-qcontour}.
Part~(iv) identifies the limit of the normalized finite-size formula. We
prove it by passing through the probability law: the finite-size ratio is
a stationary transform by Theorem~\ref{thm:main-qcontour}, its limit is
given by Theorem~\ref{thm:asep-limit}, and the limit is the Barnes ratio
by Theorem~\ref{thm:main-contour}. In regime~(i) of
Theorem~\ref{thm:asep-limit}, which contains all real $(u,v)$, the limit
of the stationary transforms is proved in Theorem~\ref{thm:asep-limit-all}
without any input on the stationary law of open KPZ. There the
finite-size formula is continued in the boundary parameters before the
limit is taken, through a regularized random-walk expectation that is
bounded uniformly in $N$; on the real chamber the limit is computed on unit
circles by dominated convergence (Supplement~\ref{S-sec:supp-unitlimit}).
The theorem is proved in Subsection~\ref{subsec:dictionary}
and Supplement~\ref{S-sec:supp-dictionary}.

\paragraph{The transfer operator and its two boundary edges} The fifth
theorem concerns the lifted transfer matrix \eqref{eq:intro-transfer}.
We study its \emph{generalized strong resolvent convergence}, that is,
convergence of resolvents after the lattice functions are embedded into
$L^2(\RR^2)$ by the cell embedding $J_\eps$ of \eqref{eq:bulk-embedding}.
The normalized DEHP boundary functionals have two contributions, a slowly
varying part and a part proportional to $(-1)^n$; we call them the two
\emph{boundary edges}. Their convergence is understood as convergence of
linear functionals on the space $\Sexp$ of smooth functions that decay
faster than every exponential, defined in \eqref{eq:boundary-test-space},
and uniform bounds are measured in the exponentially weighted discrete
Sobolev norms \eqref{eq:boundary-Sobolev}, which control both the weights
and their finite differences. The \emph{spectral wavefunction} is the
boundary functional evaluated on generalized eigenfunctions of the
transfer operator.

\begin{theorem}[Transfer limit and the two boundary edges]
\label{thm:main-transfer}
Put $q=e^{-\eps}$, $m_\eps=\lfloor2\eps^{-1}\log\eps^{-1}\rfloor$,
$\phi_n=\eps(n-m_\eps)$ and $\xi_\chi=\eps\chi$. For the cell embedding
$J_\eps$ defined in \eqref{eq:bulk-embedding}, set
\[
 P_\eps=\frac{\sqrt{1-q}}4T_q,\qquad
 H_\eps=4\eps^{-2}(I-P_\eps).
\]
Then $H_\eps$ converges to $H_{\JT}$ in generalized strong resolvent sense,
and $J_\eps P_\eps^{\lfloor4t/\eps^2\rfloor}J_\eps^*$ converges strongly
to $e^{-tH_{\JT}}$, locally uniformly in $t\ge0$. The corresponding
statement holds for every fixed real exponential height tilt $\lambda$ as in \eqref{eq:intro-tilt}, with resolvent shifts $z>\lambda^2/2$.

With the homogeneous free-coordinate convention of
\eqref{eq:boundary-functionals}, for boundary roots
$(C,D)=(q^u,-q^r)$, $u\in\RR$, $r>0$, the normalized DEHP boundary
functional converges to $e^{-u\phi}\dd\phi\dd\xi$ on $\Sexp$. Its alternating component has relative size
\begin{equation}\label{eq:intro-alternating}
 \zeta_\eps(u,r)=2^{2(u-r)}\eps^{2(r-u)}(1+O(\eps)).
\end{equation}
A uniform exponentially weighted Sobolev bound holds with any integer
$M>2(u-r)_+$. A derivative-free weighted $L^2$ bound holds if and only if
$r\ge u$. The homogeneous right boundary satisfies the same statements
with $(u,r)$ replaced by $(v,s)$. The pinned free coordinate in the
lifted finite amplitude is treated separately in
Remark~\ref{rem:boundary-volume}. In the positive spectral-edge scaling, the two
spectral wavefunctions tend, up to explicit scalar normalizations, to
$\Gamma(u+ip)\Gamma(u-ip)$ and $\Gamma(v+ip)\Gamma(v-ip)$. This gives the
EOW dictionary \eqref{eq:intro-EOW}.
\end{theorem}

Theorem~\ref{thm:main-transfer} gives two kinds of convergence. First, the
weighted lattice paths converge to a Brownian motion killed at an
exponential rate, also after tilting by the height. Second, the normalized
boundary weights converge when tested against smooth, rapidly decreasing
functions. The alternating term \eqref{eq:intro-alternating} explains why
convergence against test functions need not give uniform weighted $L^2$
bounds: when $r<u$ on the left or $s<v$ on the right, rapid oscillations
disappear under smooth testing while their normalized zero-order norms
diverge. At $r\ge u$ and $s\ge v$, respectively, a sufficiently large
exponential weight gives the derivative-free bounds in the theorem. The Gamma-function limits give ordinary spectral integrals for
$u,v>0$ and meromorphic continuations otherwise; the latter need not
define positive measures. The microscopic stationary convergence, in the
parameter ranges covered by existing results, is recorded separately in
Theorem~\ref{thm:asep-limit}. The bulk part of the theorem is proved in
Section~\ref{sec:bulk} and the boundary part in Section~\ref{sec:boundary}.

\paragraph{Interval reparametrizations and the length law} The sixth
theorem identifies the law of the reparametrization \eqref{eq:intro-clock}
under the suppressive weight \eqref{eq:intro-suppressive}, and computes
the law of its length.

\begin{theorem}[Exact length law]
\label{thm:main-length}
For every $L,\sigma^2>0$ and $u,v\in\RR$, \eqref{eq:intro-suppressive}
defines a probability measure. Its pushforward by \eqref{eq:intro-clock}
is the interval Malliavin--Shavgulidze measure weighted by
\[
 \varphi'(0)^u\varphi'(L)^v
 \exp\!\left\{-\frac{2\pi^2}{\sigma^2}\int_0^L\varphi'(x)^2\dd x\right\}.
\]
The density of $\ell$ is given exactly in \eqref{eq:length-density}. In
particular,
\begin{equation}\label{eq:intro-length-asymptotic}
 m^-_{u,v}(\ell)\sim C_{u,v,\sigma,L}\,
 \ell^{v-u-1}
 \exp\!\left\{-\frac{2\pi^2\coth\pi}{\sigma^2\ell}\right\},
 \qquad \ell\downarrow0,
\end{equation}
where $C_{u,v,\sigma,L}>0$ is explicit, and there is an expansion to every
finite order. The associated constrained variational constant equals
$2\pi\coth\pi$.
\end{theorem}

Theorem~\ref{thm:main-length} claims an exact formula, not an asymptotic
estimate obtained from a formal action. The density follows from known
identities for exponential functionals of Brownian motion; its proof uses
the Hartman--Watson function and a Bessel transition kernel, in the spirit
of Yor and of Matsumoto and Yor~\cite{Yor1992,MatsumotoYor2005}. The power
$\ell^{v-u-1}$ shows that the endpoint weight changes the small-length
behavior, so it must be kept when one conditions on the exponential area.
The variational constant is computed independently, by a calibration
argument. The theorem is proved in Sections~\ref{sec:reparam}
and~\ref{sec:length}.

\paragraph{The circle Schwarzian measure} The last theorem compares the
interval laws with the circle Schwarzian measure of
Theorem~\ref{thm:known-Schwarzian}. For $\theta\in[0,1)$ let
$\mathcal P_L(\eta,\theta)(t)=\theta+A^{-1}\int_0^{Lt}e^{\eta(x)}\dd x$
modulo one, for $t\in\RR/\ZZ$.

\begin{theorem}[Interval versus circle]\label{thm:main-circle}
Let $L,\sigma^2>0$ and $u,v\in\RR$, and put $S=u+v$ and $\Sigma=\sigma^2L$.
\begin{enumerate}[label=(\roman*)]
\item The interval laws obtained by pushing forward the raw gap law $Q^0_{u,v}$ of \eqref{eq:reparam-gap-laws}
and its suppressive version are not the circle Schwarzian measure: under
both, $\varphi'(L)\ne\varphi'(0)$ almost surely; the quadratic factor
$e^{-2\pi^2\sigma^{-2}\int\varphi'^2}$ of the suppressive law has the opposite sign to the
circle Schwarzian factor; and $\ell=\pi/\varphi'(0)$ is not invariant
under the projective action.
\item Let $Q^{\mathrm{br}}_{u,v}$ be the raw gap law conditioned on
$\eta(L)=0$, defined in \eqref{eq:bridge-tilt}, and let
$Z^{\mathrm{br}}_S$ be its normalization. Then
\[
 \frac{Z^{\mathrm{br}}_S}{\sqrt{2\pi\Sigma}}
 (\mathcal P_L)_\#\!\left[
 A^S\exp\!\left\{\frac{2\pi^2B}{\sigma^2A^2}\right\}
 \dd Q^{\mathrm{br}}_{u,v}(\eta)\dd\theta\right]
\]
is the unquotiented Schwarzian measure of~\cite{BauerschmidtLosevWildemann2024}.
Its projective quotient is finite, has mass
$(2\pi/\Sigma)^{3/2}e^{2\pi^2/\Sigma}$, and does not depend on $u,v$.
\end{enumerate}
\end{theorem}

Theorem~\ref{thm:main-circle} claims that the circle measure can be
reached from the stationary gap, but only after three explicit changes:
conditioning the gap to return to zero, which makes the endpoint
derivatives agree; multiplying by $A^S$, which removes the remaining
endpoint tilt; and multiplying by the positive Schwarzian factor, followed
by a uniform rotation and the projective quotient. The construction
removes the two endpoint labels rather than retaining them, and for $S\ne0$ retaining
the bare endpoint power would not give a projectively invariant measure
(Proposition~\ref{prop:bridge-parameters}). The theorem is proved in
Section~\ref{sec:circle}.

\subsection{Comparison with earlier results}\label{subsec:comparison}

In this subsection we compare Theorems~\ref{thm:main-amplitude}--\ref{thm:main-circle}
with earlier results. For each line of work we recall the setting and
the statement, and then explain how it relates to ours. Three features
matter throughout: the range of boundary parameters, whether the
normalization is kept, and whether a statement concerns observables,
operators, or measures on paths.

\paragraph{Stationary measures of open ASEP} The matrix product ansatz
of Derrida, Evans, Hakim and Pasquier~\cite{DEHP1993} expresses the
stationary probability of a configuration of the open exclusion process as
a matrix element $\langle W|\prod_i[\tau_iD+(1-\tau_i)E]|V\rangle$,
normalized by $\langle W|(D+E)^N|V\rangle$. For the partially asymmetric
process with four boundary rates, the algebra takes the form
\eqref{eq:DEHP}. Uchiyama, Sasamoto and
Wadati~\cite{UchiyamaSasamotoWadati2004} constructed tridiagonal matrices
satisfying \eqref{eq:DEHP}, whose entries are the recurrence coefficients
of the Askey--Wilson polynomials with parameters $(a,b,c,d)=(C,A,D,B)$.
With them, the partition function becomes a single integral over the
unit circle against the Askey--Wilson weight. In the notation of
\eqref{eq:intro-aw-pieces}, and when $|A|,|B|,|C|,|D|<1$,
\begin{equation}\label{eq:comparison-usw}
 (1-q)^N\langle W|(D+E)^N|V\rangle
 =\frac{(AC,AD,BC,BD;q)_\infty}{(ABCD;q)_\infty}
 \oint_{|z|=1}\Psi_{C,D}(z)\,\Psi_{A,B}(z)\,\Lambda_1(z)^N\,
 \varrho_q(z)\,\dd z .
\end{equation}
They used this representation to derive the phase diagram and the
current. Bryc and Weso\l owski~\cite{BrycWesolowski2017} showed that the
generating function of $\mu_N$ in the fan region $AC<1$ is an expectation
of an Askey--Wilson Markov process, using the connection formulas and the
quadratic harnesses of~\cite{BrycWesolowski2010}.

Theorem~\ref{thm:main-qcontour} is a multipoint and contour version of
these representations. Compared with \eqref{eq:comparison-usw}, the
multipoint function has a different tilt $t_i$ on each block, and it
becomes a nested integral,
\begin{align}\label{eq:comparison-nested}
 \Jq[m](t)\ \propto\ &\oint_{\Gamma_1}\oint_{\Gamma_2(z_1)}\!\!\cdots
 \oint_{\Gamma_d(z_{<d})}
 \Psi_{C/t_1,D/t_1}(z_1)\prod_{i=1}^{d-1}\mathcal V_{t_i/t_{i+1}}(z_i,z_{i+1})\,
 \Psi_{At_d,Bt_d}(z_d)\notag\\ & \times \prod_{i=1}^{d}\Lambda_{t_i}(z_i)^{m_i}\varrho_q(z_i)\,
 \dd z_d\cdots\dd z_1 .
\end{align}
Two features distinguish \eqref{eq:comparison-nested} from
\eqref{eq:comparison-usw}. First, the Askey--Wilson parameters change
from block to block: they are $C/t_1$ and $D/t_1$ at the left end,
$At_d$ and $Bt_d$ at the right end, and, in between, the vertex
$\mathcal V$ has poles that move with the previous variable $z_i$.
Second, the contour of $z_{i+1}$ depends on $z_i$, and the unit circle
need not separate the relevant pole strings. The classical orthogonality
on the unit circle requires all four parameters to have modulus less
than one, which fails here in general. We therefore prove the
orthogonality and projection identities on every separating contour, and
construct nested contours that depend measurably on the earlier
variables. To make every finite block continuous on the closed range
subject to $ABCD\notin\Qq$, including $q=0$ and vanishing roots, we also
use the USW matrices in a
diagonal gauge in which all entries are rational in $(A,B,C,D,q)$, with
denominators $1-ABCDq^k$ and $1-q$ only. The resulting identity holds
without the restriction $AC<1$. In particular it covers the parameters
$u+v<0$ of the scaling \eqref{eq:intro-scaling}, for which the stationary
measure is outside the fan region.

\paragraph{Stationary measures of open KPZ.} The stationary law of the
open KPZ equation now has several descriptions. They differ in the
observable they compute, in the range of boundary parameters they cover,
and in how they are proved. We recall each with one representative
identity, written as far as possible in the notation of this paper:
$H=H^{u,v}$ is the stationary height, $0=x_0<\cdots<x_d=L$,
$\tau_i=x_i-x_{i-1}$ and $\Delta_iH=H(x_i)-H(x_{i-1})$. Identities taken from
other papers are written schematically, up to their normalizations and
parameter conventions.

\smallskip\noindent\emph{(a) Laplace transforms through the continuous dual Hahn process.} Corwin and Knizel~\cite{CorwinKnizel2021} constructed
stationary measures as limits of weakly asymmetric open ASEP, starting
from the Askey--Wilson process formulas of Bryc and
Weso\l owski~\cite{BrycWesolowski2017}. For $u+v>0$ and $L=1$ they
characterized the law by a duality with the continuous dual Hahn process
$(\mathbb T_s)$. To retain the increment convention used here, take
$0<c_d<\cdots<c_1<\mathsf C_{u,v}$, where $\mathsf C_{u,v}=2u$ for
$0<u<1$ and $\mathsf C_{u,v}=2$ otherwise. Their
\cite[Theorem~1.2(5), Eq.~(1.10)]{CorwinKnizel2021} gives
\begin{equation}\label{eq:comparison-CK}
 \EE\Bigl[e^{-\sum_{i=1}^dc_i\Delta_iH}\Bigr]
 =\frac{\left\langle
       \exp\{\tfrac14\sum_{i=1}^d\tau_i(c_i^2-\mathbb T_{c_i})\}
       \right\rangle_{\mathbb T}}
       {\left\langle\exp\{-\mathbb T_0/4\}\right\rangle_{\mathbb T}} .
\end{equation}
The brackets on the right denote integration against the process started
at time zero from its infinite entrance measure $\mathfrak p_0$.
Thus the increment coefficients $c_i$ themselves are the process times.
For coefficients $a_i$ of height values, the corresponding times are
instead $c_i=\sum_{j=i}^da_j$, since
$\sum_i a_iH(x_i)=\sum_i c_i\Delta_iH$.
The transition kernels are probability measures in the stated fan region;
when $u$ or $v$ is negative, the entrance and transition measures can have
discrete atoms. Himwich~\cite{Himwich2025} showed that Liggett's condition
is not needed for the weak-asymmetry limit in the fan region.

\smallskip\noindent\emph{(b) Exponential functionals and Liouville
quantum mechanics.} Barraquand and Le Doussal~\cite{BarraquandLeDoussal2022}
inverted \eqref{eq:comparison-CK} using Liouville quantum mechanics and
obtained the two-layer description \eqref{eq:intro-gap}: $H=Y+\tfrac12X$
with $Y$ a Brownian motion independent of $X$, and the law of $X$ given by
the Radon--Nikodym derivative $A_L^{-u-v}e^{-vX(L)}/Z_L(u,v)$, for every
$L$ and conjecturally for all real $(u,v)$. Their multipoint formula is a
spectral integral over the eigenfunctions $K_{2ip}(2e^{-\phi/2})$ of the
Liouville Hamiltonian $H_{\mathrm L}=-\partial_\phi^2+e^{-\phi}$. In our
normalization its one-point case reads, for $-2u<\lambda<2v$,
\begin{equation}\label{eq:comparison-spectral}
 \Gamma(u+v)\,N_L^{(1)}(u,v;\lambda)
 =\frac{e^{L\lambda^2/4}}{\pi^2}\int_0^\infty e^{-Lp^2}\,
 \bigl|\Gamma(u+\tfrac\lambda2+ip)\bigr|^2
 \bigl|\Gamma(v-\tfrac\lambda2+ip)\bigr|^2\,p\sinh(2\pi p)\,\dd p .
\end{equation}
The two boundaries enter through the factors $|\Gamma(\cdot+ip)|^2$, and
the bulk through $e^{-Lp^2}$ and the Plancherel weight. In
\cite{BarraquandLeDoussal2023} they derived the two-layer description
directly from the Enaud--Derrida representation, and observed that it
follows from a Liouville path integral by integrating over its zero mode.

\smallskip\noindent\emph{(c) Markov processes and the Yakubovich kernel.}
Bryc, Kuznetsov, Wang and Weso\l owski~\cite{BrycKuznetsovWangWesolowski2023}
identified the law, for $L=1$, $u+v>0$ and $\min(u,v)>-1$, through a
Doob $h$-transform of a Brownian motion killed at an exponential rate.
Its transition kernel is the Yakubovich heat kernel, which in our
normalization is the kernel of $e^{t\partial_x^2}$ killed at rate
$e^{-x}$:
\begin{equation}\label{eq:comparison-Yakubovich}
 q_t(x,y)=\frac1{\pi^2}\int_0^\infty e^{-t\tau^2/4}
 K_{i\tau}(2e^{-x/2})K_{i\tau}(2e^{-y/2})\,\tau\sinh(\pi\tau)\,\dd\tau ,
\end{equation}
that is, the heat kernel of the Liouville Hamiltonian; see
\eqref{eq:FK-KL-kernel}. They proved a duality with the continuous dual
Hahn process, using the Kontorovich--Lebedev transform. Schematically,
\begin{equation}\label{eq:comparison-duality}
 \EE\Bigl[e^{-\sum_i s_i\,Y_{x_i}}\Bigr]
 \;\propto\;
 \EE\Bigl[e^{-\sum_i x_i\,\mathbb T_{s_i}}\Bigr],
\end{equation}
so that time points and Laplace variables are exchanged.
Bryc and Kuznetsov~\cite{BrycKuznetsov2022} proved that this Markov
description agrees with the Radon--Nikodym description of~(b), which gave
the first rigorous proof of~(b) in the fan region.

\smallskip\noindent\emph{(d) Two-layer Gibbs measures.} Barraquand, Corwin
and Yang~\cite{BarraquandCorwinYang2024} described the stationary measures
of geometric last passage percolation and of the log-gamma polymer on a
strip as marginals of two-layer Gibbs measures, continued them
analytically to all boundary parameters, and recovered the formula
of~(b) for all real $(u,v)$, modulo the expected convergence of the
polymer to open KPZ. In the continuum, the second layer has a free
starting point $c$, and integrating it out is an elementary Gamma
integral: for $A>0$,
\begin{equation}\label{eq:comparison-zero-mode}
 \int_\RR e^{-(u+v)c}\exp\{-e^{-c}A\}\,\dd c
 =\Gamma(u+v)\,A^{-(u+v)},\qquad u+v>0,
\end{equation}
which produces the weight $A_L^{-u-v}$ of \eqref{eq:intro-gap}. The
integral diverges for $u+v\le0$, which is why that range is reached by
analytic continuation. Barraquand~\cite{Barraquand2026} gave contour
integral formulas for the multipoint Laplace transforms of the discrete
two-layer measures. For open ASEP, a two-layer representation valid in
both the fan and the shock region is due to Bryc; Schmid and
Yang~\cite{SchmidYang2026ShortProof} used it, together with the known convergence of
open ASEP to open KPZ, to give a short probabilistic proof of the
two-layer formula for every $L$ and all real $(u,v)$.
Himwich~\cite{HimwichED2025} made the Enaud--Derrida route of~(b) rigorous
for every $L$ and all $u+v>0$.

\smallskip\noindent\emph{(e) The shock region by analytic continuation.}
Himwich and Wang~\cite{HimwichWang2026} continued the formula
\eqref{eq:comparison-CK} into part of the region $u+v<0$. There the
continuous dual Hahn measures become signed or complex, and moving the
integration contour across poles produces explicit residue terms.
Schematically,
\begin{equation}\label{eq:comparison-residues}
 \EE\Bigl[e^{-\sum_ic_i\Delta_iH}\Bigr]
 =\frac{\displaystyle\int_{\mathcal C}(\cdots)
   +\sum_{\text{poles crossed}}\operatorname{Res}(\cdots)}
       {\text{same with }c=0},
\end{equation}
for a range of parameters in the shock region.

\smallskip\noindent\emph{(f) Stochastic analysis.} Dunlap, Gu and
Rosati~\cite{DunlapGuRosati2025} proved directly, without passing through
any integrable model, that the two-layer law $\PP^{u,v}$ is invariant for
every real pair $(u,v)$ and every $L$:
\begin{equation}\label{eq:comparison-DGR}
 H(0,\cdot)-H(0,0)\sim\PP^{u,v}
 \ \Longrightarrow\
 H(t,\cdot)-H(t,0)\sim\PP^{u,v}\quad\text{for all }t\ge0,
\end{equation}
and Parekh~\cite{Parekh2022} proved ergodicity results that give
uniqueness of the invariant law.

\paragraph{Our formulas.} The invariance \eqref{eq:comparison-DGR} is one
way to identify the stationary law with the two-layer law.
Theorem~\ref{thm:asep-limit-all} gives a second way: the stationary laws of
open ASEP converge, for every $L$ and all real $(u,v)$, to the law of $B_1$
under \eqref{eq:intro-gap}, and together with the dynamical convergence
of~\cite{CorwinKnizel2021,HimwichED2025} this proves the invariance again
(Corollary~\ref{cor:second-stationarity}). Either way, the two-layer
description gives the stationary transform as a ratio of Brownian
expectations,
\begin{equation}\label{eq:comparison-brownian}
 \EE\Bigl[e^{\sum_i\lambda_i\Delta_iH^{u,v}}\Bigr]
 =\frac{N_L^{(d)}(u,v;\lambda)}{N_L^{(1)}(u,v;0)},
 \qquad u,v\in\RR,
\end{equation}
with $N_L^{(d)}$ as in \eqref{eq:intro-N}. What is new in
Theorems~\ref{thm:main-amplitude} and~\ref{thm:main-contour} is an exact
identification of this numerator, with all constants:
\begin{equation}\label{eq:comparison-identification}
 \underbrace{\mathcal A_L^{(d)}(u,v;\lambda)}_{\text{Liouville amplitude},\ u+v>0}
 \;=\;\Gamma(u+v)\,N_L^{(d)}(u,v;\lambda)
 \;=\;\underbrace{\mathcal J_{u,v}^{(d)}(\lambda;x)}_{\text{Barnes integral on }\mathscr B^{(d)}} .
\end{equation}
In the one-point case the Barnes integral is
\begin{equation}\label{eq:comparison-Barnes-one}
 \mathcal J_{u,v}^{(1)}(\lambda;L)
 =\frac1{8\pi i}\int_{\mathfrak C}e^{\frac L4(\lambda^2+w^2)}\,
 \frac{\Gamma\bigl(u+\frac{\lambda\pm w}2\bigr)
       \Gamma\bigl(v-\frac{\lambda\pm w}2\bigr)}{\Gamma(\pm w)}\,\dd w ,
\end{equation}
where $\mathfrak C$ is an upward contour that leaves the poles of
$\Gamma(u+\frac{\lambda\pm w}{2})$ and $\Gamma(v-\frac{\lambda\pm w}{2})$
coming from the left strings on its left, and those from the right
strings on its right. At finite size, the stationary occupation generating function of open
ASEP is a ratio of nested Askey--Wilson integrals
(Theorem~\ref{thm:main-qcontour}). After deterministic height centering,
this ratio converges in the scaling \eqref{eq:intro-scaling} to the Barnes
ratio (Theorem~\ref{thm:main-dictionary}):
\begin{equation}\label{eq:comparison-q-to-one}
\begin{aligned}
 e^{-\frac\eps2\sum_i\lambda_i m_i}
 \EE_{\mu_N}\!\Bigl[\prod_it_i^{2(\mathcal N_N(k_i)-\mathcal N_N(k_{i-1}))}\Bigr]
 &=e^{-\frac\eps2\sum_i\lambda_i m_i}
   \frac{\Jq[m](t)}{\Jq[N](1)}\\
 &\xrightarrow[\;q=e^{-\eps}\to1\;]{}
 \frac{\widehat{\mathcal J}^{(d)}_{u,v}(\lambda;x)}
      {\widehat{\mathcal J}^{(1)}_{u,v}(0;L)} .
\end{aligned}
\end{equation}

\paragraph{How the formulas compare.} The identities above make the
relations between the methods explicit.
\begin{enumerate}[label=(\arabic*)]
\item \emph{The spectral formula is a special case.} In the chamber
$-2u<\lambda<2v$ the contour in \eqref{eq:comparison-Barnes-one} can be
moved to the imaginary axis $w=2ip$. Since
$\Gamma(2ip)\Gamma(-2ip)=\pi/(2p\sinh(2\pi p))$, this turns
\eqref{eq:comparison-Barnes-one} exactly into the right side of
\eqref{eq:comparison-spectral}: the Barnes integral is the spectral
formula of~(b)--(c), with its constants. The same holds for all $d$
(Proposition~\ref{prop:chamber-evaluation}).
\item \emph{The zero mode is the Gamma factor.} The left identity in
\eqref{eq:comparison-identification} is the operator form of
\eqref{eq:comparison-zero-mode}: the Liouville amplitude integrates the
free starting point of the Liouville path, exactly as the two-layer Gibbs
measure integrates the starting point of its second layer, and this
produces $\Gamma(u+v)$. Both integrals diverge when $u+v\le0$. In
\eqref{eq:comparison-identification} the factor $\Gamma(u+v)$ is divided
out, and what remains, $N_L^{(d)}$, is entire in $(u,v,\lambda)$. No
analytic continuation of a divergent integral is needed.
\item \emph{Pole strings instead of residues.} When $u+\frac\lambda2$ or
$v-\frac\lambda2$ becomes negative, poles of the Gamma factors cross the
imaginary axis. In \eqref{eq:comparison-CK} and
\eqref{eq:comparison-spectral} this produces atoms of the dual Hahn
measures, and in \eqref{eq:comparison-residues} explicit residue terms.
In \eqref{eq:comparison-Barnes-one} the contour moves with the poles and
keeps each pole string on its own side, so the same integral holds on all
of $\mathscr B^{(1)}$, without residue terms.
If instead the integral is kept on the imaginary axis, the crossing poles
produce residues: Proposition~\ref{prop:residue-evaluation} writes the
normalization as the integral over $i\RR$ plus a finite sum of explicit
residue terms, and at $u+v\in-\Nzero$ this finite sum is the whole value, by a limit along the resonance hyperplane at nongeneric points.
\item \emph{The observable.} Formulas \eqref{eq:comparison-CK},
\eqref{eq:comparison-duality} and \eqref{eq:comparison-residues} are
Laplace transforms with the Laplace variables restricted so that the
integrals converge. Formula \eqref{eq:comparison-brownian}, with
\eqref{eq:comparison-identification}, gives the joint exponential moments
for all complex tilts $\lambda\in\CC^d$, including coincident tilts, as a
ratio of entire functions.
\item \emph{A finite-size counterpart.} The route of~(a) passes from the
Askey--Wilson process of open ASEP to the continuous dual Hahn process. In
\eqref{eq:comparison-q-to-one} it is replaced by a passage between two
contour formulas: the nested Askey--Wilson integral is exact at every $N$
on its stated admissible domain, including parameters with $A>1$ or
$C>1$. These inequalities do not by themselves rule out positive
Askey--Wilson laws, which may have atoms as well as a continuous part
\cite[Section~3.1]{BrycWesolowski2010}. The contour formulation also
covers admissible parameters beyond the positive-measure range. Apart from \eqref{eq:intro-negative-exclusions} and the escaping negative-root strings, its exclusions, pole
strings and constants match those of the Barnes integral in the scaling limit
(Theorem~\ref{thm:main-dictionary}).
\item \emph{Continuation before the limit.} In~(a) and~(e) the limit
$N\to\infty$ is taken first, and the formula is then continued in the
boundary parameters. In~\cite{HimwichWang2026} the convergence of open
ASEP in the shock region is proved separately, through the signed
Askey--Wilson measures of~\cite{WangWesolowskiYang2024} and stochastic
monotonicity, and in~\cite{SchmidYang2026ShortProof} it is proved through
the two-layer representation of~\cite{bryc2024stationary}. In
Theorem~\ref{thm:asep-limit-all} the continuation is carried out at finite
$N$, on a random-walk expectation obtained from the Enaud--Derrida
representation as in~\cite[Section~2]{BarraquandLeDoussal2023}. The sum
over the starting point of the walk, which diverges when $u+v\le0$, is the
finite-size zero mode. Its quotient by $\Gamma_q(u+v)$ is entire. With the
notation of Subsection~\ref{subsec:asep-walk}, the compact-uniform bound
is for $h_qM^{\Re z}|J_P(z)/\Gamma_q(z)|$, with $z=u+v$, uniformly in $N$
and the walk. Together with the remaining factors in \eqref{eq:walk-H},
this permits the limit to be identified everywhere from its values on an
open set.
\end{enumerate}
The two-layer descriptions in~(b), (d) and~(f) remain the probabilistic
picture of the stationary law. Our formulas characterize the same law
through its exponential moments, in a form that holds for all real
boundary parameters and has the structure of a JT boundary amplitude.


\paragraph{JT gravity, EOW branes, and the double-scaled SYK model}
The Schwarzian spectral calculus expresses boundary correlation functions
of JT gravity through Liouville wavefunctions, the density
$p\sinh(2\pi p)$, and Gamma-function vertices
$\Gamma(\Delta\pm ip\pm ip')/\Gamma(2\Delta)$ for a matter operator of
weight $\Delta$; see Mertens, Turiaci and
Verlinde~\cite{MertensTuriaciVerlinde2017}, Blommaert, Mertens and
Verschelde~\cite{BlommaertMertensVerschelde2018}, and the
review~\cite{MertensTuriaci2023}. In the double-scaled SYK model,
Berkooz, Isachenkov, Narovlansky and
Torrents~\cite{BerkoozIsachenkovNarovlanskyTorrents2019} solved the chord
combinatorics with a $q$-oscillator transfer matrix, and
Okuyama~\cite{Okuyama2023} constructed end-of-the-world (EOW) brane
states. Schematically, an amplitude between two EOW branes with
parameters $a,b$ and matter insertions of weights $\Delta_i$ has the form
\begin{equation}\label{eq:comparison-dssyk}
 \int\prod_{i=1}^d d\mu_q(\theta_i)\;
 \frac{1}{(ae^{\pm i\theta_1};q)_\infty}
 \prod_{i=1}^{d-1}\frac{(q^{2\Delta_i};q)_\infty}
 {(q^{\Delta_i}e^{\pm i\theta_i\pm i\theta_{i+1}};q)_\infty}\;
 \frac{1}{(be^{\pm i\theta_d};q)_\infty}\;
 \prod_{i=1}^dF_i(\theta_i),
\end{equation}
where $d\mu_q(\theta)\propto(q,e^{2i\theta},e^{-2i\theta};q)_\infty\,d\theta$
is the continuous $q$-Hermite weight, the factors $F_i$ depend on the
energy $E(\theta)\propto\cos\theta$, the brane parameter is
$a=q^{\mu+1/2}$, and the continuum limits of the brane and vertex
factors are $\Gamma(\mu+\tfrac12\pm ip)$ and
$\Gamma(\Delta\pm ip\pm ip')/\Gamma(2\Delta)$.

In Theorem~\ref{thm:main-qcontour} all of these ingredients appear in an
exact finite-size identity for a probability measure. With
$z_i=e^{i\theta_i}$, the integrand of \eqref{eq:intro-aw-J} reads
\begin{align}\label{eq:comparison-asep}
 \Jq[m](t)\ \propto\ &\int\prod_{i=1}^d d\mu_q(\theta_i)\;
 \frac{1}{(\tfrac C{t_1}e^{\pm i\theta_1},\tfrac D{t_1}e^{\pm i\theta_1};q)_\infty}
 \prod_{i=1}^{d-1}\frac{(t_i^2/t_{i+1}^2;q)_\infty}
 {(\tfrac{t_i}{t_{i+1}}e^{\pm i\theta_i\pm i\theta_{i+1}};q)_\infty}\;
 \notag\\ & \times \frac{1}{(At_de^{\pm i\theta_d},Bt_de^{\pm i\theta_d};q)_\infty}\;
 \prod_{i=1}^d\bigl(1+t_i^2+2t_i\cos\theta_i\bigr)^{m_i},
\end{align}
over the admissible contours of Definition~\ref{def:aw-contours}.
Comparing the two displays term by term, one can notice
\begin{itemize}
\item each boundary factor is a product of two EOW wavefunctions, one for
each boundary root, with parameters $C/t_1,D/t_1$ on the left and
$At_d,Bt_d$ on the right;
\item the vertex has exactly the form of the double-scaled SYK matter
vertex, with $q^{\Delta_i}=t_i/t_{i+1}$, that is, with weight
$\Delta_i=(\lambda_{i+1}-\lambda_i)/2$ in the scaling of
Theorem~\ref{thm:main-dictionary};
\item the spectral measure is the same $q$-Hermite weight;
\item the energy enters through a power $(1+t_i^2+2t_i\cos\theta_i)^{m_i}$,
the eigenvalue of the tilted transfer matrix raised to the length of the
$i$-th block, rather than through an exponential $e^{-\beta_iE(\theta_i)}$.
\end{itemize}
In the continuum the vertex becomes the Schwarzian vertex
$\Gamma(\Delta_i\pm ip\pm ip')/\Gamma(2\Delta_i)$ of \eqref{eq:intro-Xi},
with $w=2ip$, and the powers become the Gaussian factor
$e^{\tau_i(\lambda_i^2+w_i^2)/4}$. We stress that this is an identity of
integrands; we do not assert an identity between open ASEP and the
double-scaled SYK model as quantum systems
(Remark~\ref{rem:aw-structure}).

\paragraph{Earlier proposals of a JT/KPZ correspondence}
Watanabe~\cite{Watanabe2025} related the open-ASEP transfer description
to JT amplitudes and proposed a JT/KPZ correspondence. Gorsky, Kovalenko
and Nechaev~\cite{GorskyKovalenkoNechaev26} investigated the connections
among ASEP and TASEP, double-scaled SYK, and two-dimensional dilaton
gravity, focusing on the algebraic relation between the ASEP transfer
matrix and the double-scaled SYK Hamiltonian. Our results are
complementary. Theorem~\ref{thm:main-amplitude} gives an exact normalized
identity between stationary open KPZ observables and Liouville/JT
boundary amplitudes for all real boundary parameters.
Theorem~\ref{thm:main-transfer} proves the soft-edge limit of the lifted
transfer operator, and identifies the precise topology in which its
boundary vectors converge. Theorems~\ref{thm:main-qcontour}
and~\ref{thm:main-dictionary} give the finite-size counterpart of the
amplitude and its exact relation to the continuum formula.

\paragraph{Exponential functionals of Brownian motion} The exact length
law of Theorem~\ref{thm:main-length} rests on the Lamperti time change and
on the Hartman--Watson function, as in Yor~\cite{Yor1992} and Matsumoto
and Yor~\cite{MatsumotoYor2005}; the reference joint density of the
exponential area and the endpoint is~\cite[Theorem~4.1]{MatsumotoYor2005}.
The new point is the inclusion of the thermal weight
$e^{-2\pi^2B/(\sigma^2A^2)}$, whose coefficient depends on the area
itself. We handle it through an explicit killed Bessel kernel and a
simultaneous version of conditional Laplace transforms. The resulting
rate $2\pi^2\coth\pi$ differs from the rate $4\pi$ that a naive
saddle-point comparison would suggest (Remark~\ref{rem:length-symmetry}).

\paragraph{The probabilistic Schwarzian theory}
Bauerschmidt, Losev and Wildemann~\cite{BauerschmidtLosevWildemann2024}
gave a rigorous definition
of the Schwarzian field theory on the circle. They build an infinite
$\PSL(2,\RR)$-invariant measure from a Brownian bridge, a positive
exponential weight, and a uniform rotation, and obtain a finite measure by
factoring out Haar measure along projective orbits; they also compute its
total mass. Theorem~\ref{thm:main-circle} shows how to arrive at their
measure from the stationary KPZ gap, and why a direct identification of
the interval law with the circle theory fails. The interval laws of
Theorem~\ref{thm:main-length} are images of Brownian measures under the
interval reparametrization map, weighted by explicit densities; no
infinite-dimensional Lebesgue measure is used.

\paragraph{Results used in our proofs} The operator limit uses the
generalized Mosco convergence theorem of Kuwae and
Shioya~\cite{KuwaeShioya2003} on varying Hilbert spaces, and the sectorial
form theory of Kato~\cite{Kato1995}. The boundary asymptotics use the
asymptotics of $q$-shifted factorials~\cite{McIntosh1999} and the
continuous $q$-Hermite Poisson kernel~\cite{GasperRahman2004}. The
finite-size contour formula uses the Askey--Wilson recurrence and
orthogonality~\cite{UchiyamaSasamotoWadati2004} and the connection
coefficients of~\cite{BrycWesolowski2010}. The spectral evaluation of the
Barnes integral uses the Kontorovich--Lebedev transform and the Bessel
Mellin integrals in the normalization
of~\cite{BrycKuznetsovWangWesolowski2023}. The microscopic stationary
convergence is taken from~\cite{CorwinKnizel2021,Himwich2025,HimwichED2025},
and the identification of the limit from~\cite{DunlapGuRosati2025,Parekh2022}.
All these inputs are stated in Section~\ref{sec:preliminaries} or at the
place where they are used.

\subsection{Proof ideas}\label{subsec:proof-ideas}

\begin{figure}[ht]
\centering
\resizebox{\textwidth}{!}{%
\begin{tikzpicture}[x=1cm,y=1cm,
 box/.style={draw,rounded corners,align=center,text width=3.1cm,
              inner sep=3pt,font=\footnotesize,minimum height=1cm},
 main/.style={box,fill=black!7,very thick},
 arr/.style={-{Stealth[length=2mm]},thick}]
 \node[box] (brown) at (0,0) {Two-layer law, entire numerator\\Prop.~\ref{prop:entire}};
 \node[box] (zero) at (0,-1.8) {Zero-mode integration\\Prop.~\ref{prop:zero-mode}};
 \node[main] (amp) at (0,-3.6) {Liouville amplitudes\\Thm.~\ref{thm:main-amplitude}};
 \node[box] (push) at (0,-5.4) {Pushforward, cutting rule\\Thms.~\ref{thm:interval-pushforward}, \ref{thm:cutting}};
 \node[main] (circle) at (0,-7.2) {Interval vs.\ circle\\Thm.~\ref{thm:main-circle}};
 \node[box] (KL) at (3.6,0) {Kontorovich--Lebedev calculus\\Thm.~\ref{lem:KL}};
 \node[box] (chamber) at (3.6,-1.8) {Chamber evaluation, Bromwich contours\\Props.~\ref{prop:contour-holomorphy}, \ref{prop:chamber-evaluation}};
 \node[main] (barnes) at (3.6,-3.6) {Barnes formula\\Thm.~\ref{thm:main-contour}};
 \node[box] (bessel) at (3.6,-5.4) {Killed Bessel kernel\\Prop.~\ref{prop:area-endpoint}};
 \node[main] (length) at (3.6,-7.2) {Exact length law\\Thm.~\ref{thm:main-length}};
 \node[box] (ansatz) at (7.2,0) {Finite matrix ansatz, USW gauge\\Lemmas~\ref{S-lem:finite-ansatz}, \ref{lem:usw-ansatz}};
 \node[box] (proj) at (7.2,-1.8) {AW projections, Jordan contours\\Lemma~\ref{lem:aw-projection}, Prop.~\ref{prop:aw-well-defined}};
 \node[main] (qcont) at (7.2,-3.6) {Askey--Wilson formula\\Thm.~\ref{thm:main-qcontour}};
 \node[main] (dict) at (7.2,-5.4) {From $q$ to the continuum\\Thm.~\ref{thm:main-dictionary}};
 \node[box] (lift) at (10.8,0) {Lift and compression\\Thm.~\ref{thm:finite-transfer}};
 \node[box] (mosco) at (10.8,-1.8) {Mosco limit, negative edge, tilts\\Thms.~\ref{thm:bulk-powers}, \ref{thm:bulk-tilted}};
 \node[box] (bdry) at (10.8,-3.6) {Two boundary edges\\Thm.~\ref{thm:boundary-distributions}, Prop.~\ref{prop:boundary-spectral}};
 \node[main] (transfer) at (10.8,-5.4) {Transfer limit\\Thm.~\ref{thm:main-transfer}};
 \node[box] (asep) at (10.8,-7.2) {Stationary ASEP limit\\Thm.~\ref{thm:asep-limit}};
 \draw[arr] (brown)--(zero);
 \draw[arr] (zero)--(amp);
 \draw[arr] (zero)--(chamber);
 \draw[arr] (KL)--(chamber);
 \draw[arr] (chamber)--(barnes);
 \draw[arr] (brown.east)--++(0.25,0)|-(barnes.west);
 \draw[arr] (push)--(circle);
 \draw[arr] (push)--(bessel);
 \draw[arr] (bessel)--(length);
 \draw[arr] (ansatz)--(proj);
 \draw[arr] (proj)--(qcont);
 \draw[arr] (qcont)--(dict);
 \draw[arr] (barnes)--(dict);
 \draw[arr] (asep)--(dict);
 \draw[arr] (lift)--(mosco);
 \draw[arr] (mosco.east) to[bend left=40] (transfer.east);
 \draw[arr] (bdry)--(transfer);
 \draw[arr] (lift.east)--++(0.45,0)|-(asep.east);
\end{tikzpicture}}
\caption{Flow of the argument. Each box names a result, and each arrow
points from a result to a later result whose proof uses it. The first
column is the measure route to Theorem~\ref{thm:main-amplitude} (Part~I)
and the geometric results (Part~IV). The second and third columns are the
continuum and the finite-size contour formulas (Part~II). The last column
is the operator route (Part~III). Shaded boxes contain the main theorems.}
\label{fig:argument}
\end{figure}
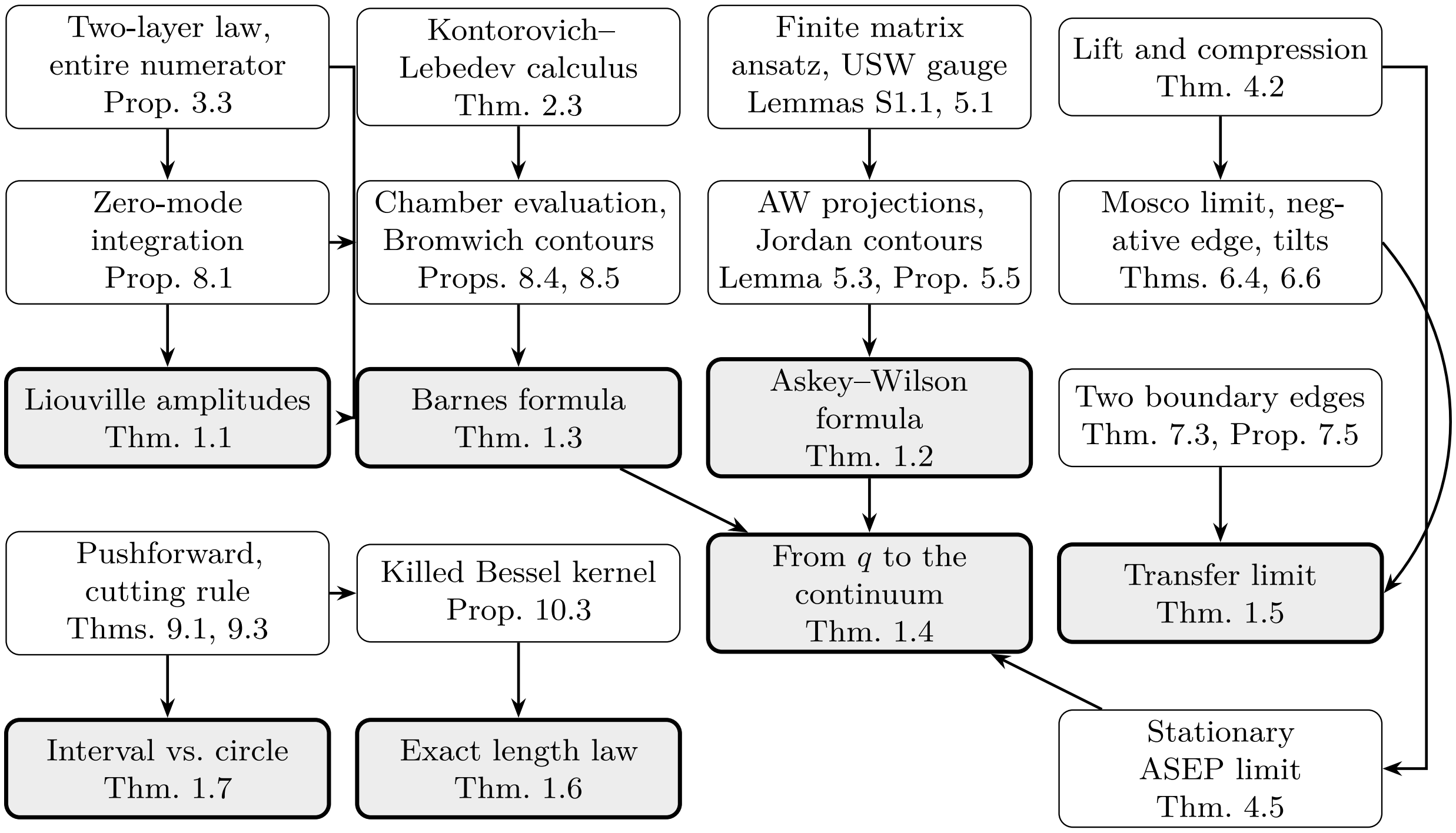

In this subsection we explain how the main theorems are proved. Part~I
concerns Theorem~\ref{thm:main-amplitude}, Part~II concerns the contour
formulas of Theorems~\ref{thm:main-qcontour}--\ref{thm:main-dictionary},
Part~III concerns the operator limit of Theorem~\ref{thm:main-transfer},
and Part~IV concerns the geometry of Theorems~\ref{thm:main-length}
and~\ref{thm:main-circle}. In each part we first state what we want to
prove and why the direct approach does not work. We then reduce the goal,
step by step, to simpler statements. After each step we say what remains
to be proved and why it is difficult, and then we explain how we prove
it. Figure~\ref{fig:argument} shows how the results of the paper fit
together.

\paragraph{Part I: stationary transforms as Liouville amplitudes
(Theorem~\ref{thm:main-amplitude})}

\emph{The goal.} We want to show that, for $u+v>0$, the amplitude
\eqref{eq:intro-amplitude} equals $\Gamma(u+v)N_L^{(d)}(u,v;\lambda)$, and
that the regularized amplitudes give the stationary transform for every
real $(u,v)$.

\emph{Why the direct approach does not work.} The natural approach is
spectral: expand $e^{-tH_{\mathrm L}}$ in the generalized eigenfunctions
$\psi_p$ of the Liouville operator and pair the spectral transforms of the
two boundary functions. There are three obstacles. The function
$e^{-u\phi}$ is not in $L^2(\RR)$, and its spectral transform
$\tfrac12\Gamma(u\pm ip)$ exists as an integral only for $u>0$. The free
coordinate $\xi$ is translation invariant, so the naive amplitude has an
infinite factor. Finally, propagation does not regularize the pairing:
as $\phi\to+\infty$ the Liouville potential $e^{-\phi}$ vanishes, so a
common translation of both endpoints toward $+\infty$ is not damped at
all.

\emph{Step 1: a Brownian formula.} By the Feynman--Kac formula, the
semigroup of $\mathcal H_\lambda$ is a Brownian motion with drift killed
at rate $e^{-\phi}$, multiplied by $e^{t\lambda^2/2}$. We pin the initial free coordinate at $0$, integrate
the terminal one, and integrate the initial Liouville coordinate
$\phi_0=a$ against $e^{-ua}$. This expresses the amplitude as the actual
integral \eqref{eq:amplitude-Brownian}.

\emph{Step 2: integrating the zero mode.} We write the Liouville path as
$\phi=a+X$, where $X$ starts from zero. The killing weight becomes
$\exp\{-e^{-a}A_L\}$ and the boundary weights become
$e^{-(u+v)a}e^{-vX(L)}$. Putting $r=e^{-a}$,
\[
 \int_\RR e^{-(u+v)a-e^{-a}A_L}\dd a
 =\int_0^\infty r^{u+v-1}e^{-rA_L}\dd r
 =\Gamma(u+v)A_L^{-u-v}.
\]
This is the source of the factor $\Gamma(u+v)$, and the reason why the
amplitude diverges when $u+v\le0$. The independent free coordinate gives
the Gaussian factor $\exp(\frac14\sum_i\tau_i\lambda_i^2)$, and the Gaussian
decomposition $B_1=Y+X/2$ of Lemma~\ref{lem:gaussian-decomposition} turns
the result into $\Gamma(u+v)N_L^{(d)}$
(Proposition~\ref{prop:zero-mode}).

\emph{What remains, and the challenge.} For $u+v\le0$ the positive
integral is infinite, but the stationary measure still exists. We need a
continuation that is canonical. In other words, it must not depend on a choice of
subtraction or of a finite part.

\emph{Step 3: an entire numerator.} The Brownian expectation $N_L^{(d)}$
is entire in all parameters. Indeed, on any compact parameter set its
integrand is bounded by $Ce^{C(S_1+S_2)}$, where $S_j$ is the maximum of
$|B_j|$, and these exponential moments are finite
(Proposition~\ref{prop:entire}). Hence $\mathcal A/\Gamma(u+v)$ has a
unique entire continuation, and it equals $N_L^{(d)}$. At real boundary
parameters $Z_L(u,v)>0$, so the ratio is defined, and the invariance
theorem of~\cite{DunlapGuRosati2025}
(Theorem~\ref{thm:known-stationarity}) identifies it with the stationary
transform for every real $(u,v)$.

\paragraph{Part II: contour formulas
(Theorems~\ref{thm:main-qcontour}, \ref{thm:main-contour}
and~\ref{thm:main-dictionary})}

\emph{The goal at finite size.} We want the identity
\eqref{eq:qcontour-identity} for every finite $N$, on the closed range of
boundary roots off the resonance set.

\emph{Why the known representations do not suffice.} In the
$q$-oscillator representation of Section~\ref{sec:asep}, the boundary
coefficients $W_n$ of Lemma~\ref{lem:boundary-exact} behave like $C^n$
when $C>1$, and this can make finite-word sums diverge, for example
when $B=D=0$ and $AC\ge1$. Their convergence also depends on the right
boundary vector. Theorem~\ref{thm:finite-transfer} guarantees absolute
convergence on the sufficient domain $0\le A,C<1$ and defines the
normalized ratio outside that domain by meromorphic continuation. The USW representation
expresses the partition function as an Askey--Wilson integral over the
unit circle, but that formula uses orthogonality on the unit circle, which
needs all four parameters inside the unit disk. In the multipoint function
the parameters $At_i,Bt_i$ change from block to block, and the parameters
$t_{i-1}z_{i-1}/t_i$ of the $i$-th block depend on the previous
integration variable.

\emph{Step 1: a finite form of the matrix ansatz.} We show that the
stationary generating function is given by a matrix product as soon as
finitely many scalar relations hold, among words of length at most $N$,
together with $\langle W|V\rangle=1$ (Lemma~\ref{S-lem:finite-ansatz}). The
proof uses only the cancellation in $w_N\mathcal L_N=0$ and the
Perron--Frobenius theorem. 

\emph{Step 2: a polynomial gauge.} We conjugate the USW matrices by an
explicit diagonal matrix. In the new gauge all entries are rational in
$(A,B,C,D,q)$, with denominators $1-ABCDq^k$ and $1-q$ only. The matrices
are tridiagonal, so a word of length at most $N$ between the boundary
vectors uses only the coordinates $0,\ldots,N$. Hence every relevant
finite block is continuous on the closed parameter range subject to
$ABCD\notin\Qq$. The scalar
relations hold at generic parameters by~\cite{UchiyamaSasamotoWadati2004},
and they pass to all permitted parameters by continuity
(Lemma~\ref{lem:usw-ansatz}). The same argument shows that the matrix
side stays finite at the resonances $AC\in\Qq$ provided
$ABCD\notin\Qq$ (Corollary~\ref{cor:usw-resonant}).

\emph{What remains.} We must evaluate
$\langle\mathbf W|\prod_i(\mathbf E+t_i^2\mathbf D)^{m_i}|\mathbf V\rangle$
as a nested integral.

\emph{Step 3: diagonalization block by block.} For each tilt $t$, the
row vector $\langle\mathsf p_t(x)|$ of normalized Askey--Wilson polynomials
with parameters $(At,Bt,C/t,D/t)$ is a left eigenvector of
$(1-q)(\mathbf E+t^2\mathbf D)$ with eigenvalue $\Lambda_t(x)$, and
$\langle\mathsf p_t(x)|\mathbf V\rangle=1$ \eqref{eq:aw-eigenvector}. To
pass from the tilt $t_i$ to the tilt $t_{i-1}$ we use the projection
identity \eqref{eq:aw-projection}: integrating $\langle\mathsf
p_{t_i}(y)|$ against an Askey--Wilson density $\varpi_{t_{i-1},t_i}(x,y)$
gives $\langle\mathsf p_{t_{i-1}}(x)|$. We integrate in the order
$z_d,z_{d-1},\ldots,z_1$. Each block contributes its eigenvalue to the
power $m_i$, and the last integration returns $\langle\mathbf W|$ by
\eqref{eq:aw-orthogonality-vector}. The product of the densities, after
cancellation of the factors attached to $A,B$ at the intermediate points,
is exactly the integrand of \eqref{eq:intro-aw-J}.

\emph{What remains, and the challenge.} The orthogonality and connection
identities are classical on the unit circle and for small parameters. We
need them on contours that depend on the previous variable, for all
parameters in the closed range. We also need to show that admissible
contours exist.

\emph{Step 4: identities on every separating contour.} We scale all four
parameters by a factor $\lambda$ in a connected open set $\Omega$ of
nonresonant values. On $\Omega$ the integral over any separating contour
does not depend on the contour, by the residue theorem in an annulus, and
it is holomorphic in $\lambda$. For small $\lambda$ the unit circle is
separating and the classical formulas apply, so the identity theorem gives
the normalized orthogonality \eqref{S-eq:aw-orthogonality} at $\lambda=1$.
The connection coefficients of~\cite{BrycWesolowski2010} are continued as
rational identities, and a triangular induction gives the projection
identities. Endpoint parameters and $q=0$ are reached by uniform
convergence on a fixed contour (Lemma~\ref{lem:aw-projection}).

\emph{Step 5: existence of nested contours.} A string $S_q(a)$ meets a
reciprocal string $S_q^\vee(b)$ if and only if $ab\in\Qq$. The exclusions
of Theorem~\ref{thm:main-qcontour} suffice at the first
level, and the avoidance of $\mathcal P_i$ by the $i$-th contour is exactly
what is needed at the next level. For compact families of parameters we
construct finitely many Jordan contours, each a level curve of the
distance to a polygonal tree that joins the inside points to a small
disk, and a finite Borel partition of the parameter set on whose cells one
contour works uniformly (Lemma~\ref{S-lem:aw-separator}). Applying this
level by level gives Borel admissible families with uniform separation
(Lemma~\ref{S-lem:aw-existence} and Proposition~\ref{prop:aw-well-defined}).

\emph{The goal in the continuum.} We want the Barnes identity
\eqref{eq:intro-J-N} on $\mathscr B^{(d)}$, and its regularization.

\emph{Step 6: evaluation in a chamber.} In the real chamber
$-2u<\lambda_1<\cdots<\lambda_d<2v$ all the relevant Mellin integrals
converge. We insert the Kontorovich--Lebedev expansion of the killed
Brownian kernel, integrate the space variables with the single- and
double-Bessel Mellin formulas, and integrate the zero mode last. Every
constant is tracked: two endpoint factors $1/2$, $d-1$ vertex factors
$1/4$, and $\pi^{-2d}$ from the kernels combine into $(8\pi i)^{-d}$
(Proposition~\ref{prop:chamber-evaluation}).

\emph{Step 7: nested Bromwich contours and continuation.} Outside the
chamber the vertical lines no longer separate the poles. We construct
upward contours with vertical tails which separate the left and right
pole strings, where the contour of $w_{i+1}$ depends on $w_i$. Integrating
in the last variable first shows that the right boundary strings propagate
backward to every level, while the apparent pinches between transition
poles are removed by the zeros of the reciprocal Gamma factors. A residue
comparison proves contour independence, and a Gaussian majorant
$\exp(-\frac18\sum_i\tau_i s_i^2+C\sum_i|s_i|)$ proves holomorphy
(Proposition~\ref{prop:contour-holomorphy} and
Supplement~\ref{S-sec:supp-contours}). The domain $\mathscr B^{(d)}$ is
connected, so the identity theorem extends \eqref{eq:intro-J-N} from the
chamber, and the entire numerator gives the regularization
(Theorem~\ref{thm:contour-complete}).

\emph{The goal of the dictionary, and how it is proved.} For
Theorem~\ref{thm:main-dictionary}, parts (i) and (ii) are exact
statements about exponents: for real $x$ one has $q^x\in\Qq$ if and only
if $x\in-\Nzero$, and $-q^x$ is never in $\Qq$. Part (iii) is a careful
bookkeeping of $q$-Gamma functions. We use
$1/(q^x;q)_\infty=\Gamma_q(x)(1-q)^{x-1}/(q;q)_\infty$ for the factors
attached to the positive roots and to the tilts, the asymptotics
$(-q^z;q)_\infty\sim2^{1/2-z}e^{\pi^2/(12\eps)}$ for the factors attached
to the negative roots, and the expansion
$\log\Lambda_t(z)=\log4+\eps\lambda/2+\eps^2(\lambda^2+w^2)/16+O(\eps^4)$.
All powers of $(q;q)_\infty$ cancel, the powers of $(1-q)$ combine into a
factor that does not depend on $\lambda$ or $w$, and the exponentially
large factors $e^{\pm\pi^2/(3\eps)}$ cancel. Part (iv) follows by
combining Theorems~\ref{thm:main-qcontour}, \ref{thm:asep-limit}
and~\ref{thm:main-contour}.

\emph{Convergence by continuation before the limit.} The limit of the
stationary transforms for all real $(u,v)$ (Theorem~\ref{thm:asep-limit-all})
cannot be taken inside a single formula, because every representation of
the matrix product ansatz that is adapted to weak asymmetry diverges in the
shock region $u+v<0$. We use the matrices of Enaud and Derrida and expand
their products over a simple random walk $(S_i,S_i')$ on $\ZZ^2$. For
$u+v>0$ the sum over the starting index of the walk gives
\[
 \sum_{\tau}\mathsf W X_{\tau_1}\cdots X_{\tau_N}\mathsf V\,\Phi(\tau)
 =4^N(1-q)^{-N-1}\EE\bigl[q^{-(u+v)\underline S+vS_N}J_P(u+v)\,\Phi\bigr],
\]
where $J_P(s)=\sum_{k\ge0}q^{sk}\prod_{i=0}^N(1-q^{S_i-\underline S+k})$.
The divergence for $u+v\le0$ is carried by the single series $J_P$, the
finite-size zero mode. After division by $\Gamma_q(s)$ it is entire, and a
$q$-summation by parts,
\[
 \frac{J_P(s)}{\Gamma_q(s)}=q^{rs+\binom r2}\frac{J_{P_r}(s+r)}{\Gamma_q(s+r)}
 +\frac1{1-q}\sum_{j<r}\frac{q^{js+\binom j2}P_j(1)}{\Gamma_q(s+j+1)},
\]
moves $s$ into the half-plane where the series converges. The resulting
bound for $h_qM^{\Re s}J_P(s)/\Gamma_q(s)$ is uniform in $N$ and in the
path. Hence the entire functions $\mathcal H_{N,d}$ of \eqref{eq:walk-H}
are locally bounded uniformly in $N$, and the exact identity
\[
 \EE_{\mu_N}\Big[e^{\sum_i\lambda_i\Delta_iH_N^{\rm step}}\Big]\,
 \mathcal H_{N,1}(u,v;0)=\mathcal H_{N,d}(u,v;\lambda)
\]
holds for all real $(u,v)$. On the real chamber the limit is computed on
unit circles by dominated convergence and equals the Barnes integral.
Montel's theorem and the identity theorem then give the limit everywhere.

\paragraph{Part III: the operator limit (Theorem~\ref{thm:main-transfer})}

\emph{The goal.} We want resolvent and power convergence of the rescaled
lifted transfer matrix to $H_{\JT}$, also after real tilts, and the
asymptotics of its boundary vectors.

\emph{Why standard results do not suffice.} The lattice spaces vary with
$\eps$, and piecewise-constant embeddings are not $H^1$ functions, so
continuum forms cannot be evaluated on them. The transfer matrix is
bipartite: its spectrum is $[-1,1]$ and is symmetric, so its powers are
not close to $e^{-tH_\eps}$ near the negative edge. The tilted operators
are not self-adjoint and involve unbounded multipliers. Finally, the
boundary vectors are not in $\ell^2$, and they contain an alternating
component whose relative size may diverge.

\emph{Step 1: an exact lift.} The occupation generating function replaces
$E+D$ by $E+tD$, which introduces a deterministic factor in the height
transform. We realize the constant terms of the oscillator representation
as moves in an additional free coordinate $\chi$. Every lifted step then
has height increment $\pm1$, conjugation by the height operator
reproduces the full observable, and compression against a homogeneous
functional gives back the matrix product
(Lemma~\ref{lem:compression} and Theorem~\ref{thm:finite-transfer}).

\emph{Step 2: forms and Mosco convergence.} The soft-edge relation
$q^n=\eps^2e^{-\phi_n}(1+O(\eps))$ produces the Liouville potential. We
write the exact nonnegative quadratic form of $H_\eps$ with discrete
gradients, prove its consistency on smooth functions, and prove the
lower bound by discrete summation by parts against smooth test functions,
so that no continuum derivative of a discontinuous function is needed.
The Kuwae--Shioya theorem~\cite{KuwaeShioya2003} then gives resolvent and
semigroup convergence (Theorem~\ref{thm:bulk-mosco}).

\emph{What remains, and the challenge.} The semigroup is not the power
$P_\eps^k$. The spectral function $(1-\tau_\eps r)^{\lfloor t/\tau_\eps\rfloor}$
approximates $e^{-tr}$ uniformly only away from the negative edge, where it
oscillates.

\emph{Step 3: the negative edge.} A test vector of bounded form energy
has little spectral mass at high energy, by a Chebyshev bound in the
energy (\eqref{eq:energy-chebyshev}). This controls the negative edge
without any uniform scalar approximation there
(Theorem~\ref{thm:bulk-powers}).

\emph{Step 4: real tilts.} Conjugation by an exponential of the height is
handled by Schur bounds on conjugated powers, which give exponential decay
away from a box, together with local convergence on the box. No spectral
projection of a nonself-adjoint operator is used
(Theorem~\ref{thm:bulk-tilted}).

\emph{Step 5: the two boundary edges.} An exact partial-fraction
expansion of the generating function of the boundary coefficients
separates the contributions of the positive and the negative root. The
first gives $e^{-u\phi}$, and the second is proportional to $(-1)^n$.
Repeated summation by parts gains a factor $\eps$ for each finite
difference, which kills the alternating edge on smooth test functions; a
deliberately alternating test sequence shows that a derivative-free bound
fails when $r<u$ (Theorem~\ref{thm:boundary-distributions}). The spectral
wavefunction is computed with the continuous $q$-Hermite Poisson kernel,
and $\Gamma_q\to\Gamma$ gives the EOW Gamma factors
(Proposition~\ref{prop:boundary-spectral}).

\paragraph{Part IV: interval geometry and the circle
(Theorems~\ref{thm:main-length} and~\ref{thm:main-circle})}

\emph{The goal.} We want the exact law of the reparametrization and of
its length, and the precise relation with the circle Schwarzian measure.

\emph{Why the formal approach does not suffice.} There is no Lebesgue
measure on reparametrizations, and the Schwarzian action evaluated on
Brownian paths is not defined. Conditioning on the length requires the
joint law of the area $A$, the endpoint $\eta(L)$, and the quadratic
functional $B$; moreover the coefficient of $B$ in the weight depends on
$A$ itself.

\emph{Step 1: an exact change of coordinates.} The map
$\eta\mapsto\varphi$ is a homeomorphism onto the space of increasing $C^1$
maps with $\varphi(0)=0$, $\varphi(L)=1$ and $\varphi'>0$, with inverse $\eta=\log\varphi'-\log\varphi'(0)$, and
$\varphi'(0)=A^{-1}$, $\varphi'(L)=e^{\eta(L)}A^{-1}$,
$\int\varphi'^2=B/A^2$. The densities therefore transform without any
Jacobian (Theorem~\ref{thm:interval-pushforward}). The state
$(\eta(t),A_t,B_t)$ closes under concatenation, which gives an exact
cutting rule as an $h$-transform (Theorem~\ref{thm:cutting}).

\emph{Step 2: a Bessel time change.} By Lamperti's time change, $e^\beta$
is a two-dimensional Bessel process run with the clock $\int_0^t e^{2\beta_s}\dd s$, whose inverse is the inverse-square clock. The
two exponential functionals become the clock and a quadratic functional of
the Bessel process. The latter is removed by a ground-state transform that
turns the killed generator into a radial Ornstein--Uhlenbeck generator.
The Hartman--Watson function then gives the joint density of area and
endpoint with the thermal weight
(Lemma~\ref{lem:Bessel-oscillator} and Proposition~\ref{prop:area-endpoint}).
The area-dependent coefficient is handled by a simultaneous version of
conditional Laplace transforms.

\emph{Step 3: the length law.} Integrating out the endpoint against
$e^{vx}$ and the area against $a^{-u-v}$ gives a Bessel $K$ integral and
the exact density \eqref{eq:length-density}. A Taylor expansion under an
integrable Mellin weight gives all corrections at small length
(Theorem~\ref{thm:length-exact} and Corollary~\ref{cor:length-all-orders}).
An independent calibration argument gives the same constant
$2\pi\coth\pi$ for the constrained variational problem
(Theorem~\ref{thm:variational}).

\emph{Step 4: the circle.} Three elementary computations show that the
interval law is not the circle law: the Schwarzian chain rule fixes the
sign of the thermal factor; the endpoint derivatives differ almost surely;
and projective maps rescale $\ell$
(Proposition~\ref{prop:circle-obstructions}). Conditioning the gap to
return to zero, with a continuous version of the conditional law, and
multiplying by $Z^{\mathrm{br}}_S A^S$ gives exactly a Brownian bridge. Adding the positive
Schwarzian weight and a uniform rotation, together with the factor $(2\pi\Sigma)^{-1/2}$ gives the enhanced measure
of~\cite{BauerschmidtLosevWildemann2024}, whose quotient is the circle
Schwarzian measure (Theorem~\ref{thm:circle-construction}).

\subsection{Organization and notation}\label{subsec:organization}

The remaining sections follow the four parts of
Subsection~\ref{subsec:proof-ideas}. Section~\ref{sec:preliminaries} fixes
notation and collects the results from earlier work that we use, and
Section~\ref{sec:brownian} proves the analytic properties of the two-layer
Brownian law. Part~I is completed in Section~\ref{sec:contour}, which also
contains the continuum half of Part~II. The finite-size half of Part~II
occupies Sections~\ref{sec:asep} and~\ref{sec:qcontour}, and the
comparison of the two contour formulas is in
Subsection~\ref{subsec:dictionary}. Part~III occupies
Sections~\ref{sec:asep}, \ref{sec:bulk} and~\ref{sec:boundary}. Part~IV
occupies Sections~\ref{sec:reparam}--\ref{sec:circle}.
Section~\ref{sec:consequences} assembles the results and records their
consequences for stationary cumulants and boundary responses. Each section
begins with its goal and a road map of its subsections.

The supplementary material contains the longer proofs.
Supplement~\ref{S-sec:supp-usw} proves the finite matrix ansatz and the
properties of the gauged USW representation.
Supplement~\ref{S-sec:supp-projection} proves the Askey--Wilson
orthogonality and projection identities on separating contours.
Supplement~\ref{S-sec:supp-jordan} constructs the nested Jordan contours and
proves that the finite-size integral is well defined.
Supplement~\ref{S-sec:supp-boundary} gives the boundary coefficient
estimates. Supplement~\ref{S-sec:supp-contours} constructs the nested
Bromwich contours of the Barnes integral.
Supplement~\ref{S-sec:supp-dictionary} proves the termwise $q\to1$ limit of
Theorem~\ref{thm:main-dictionary}. Supplement~\ref{S-sec:supp-length}
completes the Bessel and variational calculations. Supplements~\ref{S-sec:supp-cycles}--\ref{S-sec:supp-residues}
contain the contour proof of the stationary limit for all real boundary
parameters: Supplement~\ref{S-sec:supp-cycles} gives a second proof of the
finite-size formula with separating cycles,
Supplement~\ref{S-sec:supp-unitlimit} computes the limit on the real
chamber, Supplements~\ref{S-sec:supp-walk} and~\ref{S-sec:supp-walk-proof}
prove Theorem~\ref{thm:asep-limit-all}, and
Supplement~\ref{S-sec:supp-residues} proves the residue formulas of
Proposition~\ref{prop:residue-evaluation}.

We write $(z;q)_n=\prod_{j=0}^{n-1}(1-zq^j)$ and
$(z_1,\ldots,z_k;q)_n=\prod_a(z_a;q)_n$, with the analogous convention for
$n=\infty$. The notation $\Gamma(a\pm b)$ means $\Gamma(a+b)\Gamma(a-b)$,
and multiple $\pm$ signs in a product are independent. Constants $C,c$ may
change from line to line. All path laws are anchored at zero unless a
starting point is specified. Integrals between real boundary functions use
bilinear kernels, not sesquilinear analytic continuation in the boundary
parameters. The letter $r$ has two meanings: in the scaling
\eqref{eq:intro-scaling} it is the exponent of the root $D=-q^r$, and in
Section~\ref{sec:qcontour} and Supplements~\ref{S-sec:supp-usw}--\ref{S-sec:supp-jordan}
it is the number of blocks of a finite-size product, which elsewhere is
called $d$. The two uses never occur together.


\section{Notation and results from earlier work}\label{sec:preliminaries}
The goal of this section is to separate the known probability laws and
spectral identities from the estimates proved in this paper. In
Subsection~\ref{subsec:inputs-stationary} we record the matrix product
ansatz and the all-parameter stationarity of the two-layer law. In
Subsection~\ref{subsec:inputs-liouville} we fix the Liouville and JT
normalizations, including the Kontorovich--Lebedev transform and the
Bessel Mellin vertices; these fix every constant in the later spectral
formulas. In Subsection~\ref{subsec:inputs-schwarzian} we recall the
probabilistic circle Schwarzian measure. In
Subsection~\ref{subsec:inputs-mosco} we record the form-convergence
theorem used for the transfer operators. Each input is stated in theorem
form, with the convention in which it is used.

\paragraph{Notation}
All path spaces have their Borel sigma-fields. Brownian motion of
variance $\sigma^2$ has increments of variance $\sigma^2(t-s)$ and
generator $(\sigma^2/2)\partial_x^2$. Unless stated otherwise, paths
start from zero. Expectations under the joint law in
\eqref{eq:intro-gap} are written $\widetilde\EE^{u,v}$; expectations
under the law $\PP^{u,v}$ of its path $B_1$ are written $\EE^{u,v}$.
The symbol $\operatorname{Cov}_{\widetilde\PP^{u,v}}$ always refers to
the joint two-layer law. We write $\|f\|_2$ for the specified Hilbert
space norm and $\|f\|_\infty$ for the uniform norm of a path.

For $0<q<1$, let
\[
 (z;q)_n=\prod_{j=0}^{n-1}(1-zq^j),\quad
 (z_1,\ldots,z_k;q)_n=\prod_{a=1}^k(z_a;q)_n,\quad
 {n\brack j}_q=\frac{(q;q)_n}{(q;q)_j(q;q)_{n-j}}.
\]
The same notation with $n=\infty$ denotes the convergent infinite
product. The Gamma product $\Gamma(a\pm b)$ means
$\Gamma(a+b)\Gamma(a-b)$, and signs in a multiple product are
independent. Powers of positive real numbers use the real logarithm.
Complex boundary amplitudes are defined by bilinear kernels, without
conjugating the analytically varying boundary parameters.

\subsection{The matrix product ansatz and the stationary laws}
\label{subsec:inputs-stationary}
In this subsection we record two inputs. The first is the matrix product
ansatz, which characterizes the finite stationary law of open ASEP by an
algebra of two matrices. The second is the invariance of the two-layer
Brownian law for all real boundary parameters, which identifies the
continuum probability law whose observables we compare. Both are used as
inputs; the later sections prove the transfer and contour representations
and the analytic identities in our conventions.

The first theorem is the matrix-product characterization of the finite
stationary law.
\begin{theorem}[DEHP stationary formula; \cite{DEHP1993,UchiyamaSasamotoWadati2004}]
\label{thm:known-DEHP}
Consider open ASEP on $\{1,\ldots,N\}$ with right and left jump rates
$1,q$, left injection/removal rates $\alpha,\gamma$, and right
injection/removal rates $\delta,\beta$. Assume $\alpha,\beta>0$ and
$\gamma,\delta\ge0$. Let $D_{\rm DEHP},E$ and boundary functionals
satisfy
\begin{gather*}
 D_{\rm DEHP}E-qED_{\rm DEHP}=D_{\rm DEHP}+E,\\
 \langle W|(\alpha E-\gamma D_{\rm DEHP})=\langle W|,\qquad
 (\beta D_{\rm DEHP}-\delta E)|V\rangle=|V\rangle.
\end{gather*}
Whenever the finite-word pairings are defined and the denominator is
nonzero, the unique stationary probability of the particle configuration
$\tau=(\tau_1,\ldots,\tau_N)\in\{0,1\}^N$ is
\[
 \mu_N(\tau)=
 \frac{\langle W|\prod_{i=1}^N
          [\tau_iD_{\rm DEHP}+(1-\tau_i)E]|V\rangle}
      {\langle W|(D_{\rm DEHP}+E)^N|V\rangle}.
\]
\end{theorem}
This theorem is an algebraic identity for the physical stationary law.
It does not identify $D_{\rm DEHP}+E$ with the Markov time generator.
A self-contained proof of the form that we use, in which only finitely many
scalar relations between words of length at most $N$ are assumed, is given
in Lemma~\ref{S-lem:finite-ansatz}. It applies both to the $q$-oscillator
representation of Section~\ref{sec:asep} and to the gauged
Uchiyama--Sasamoto--Wadati representation of Section~\ref{sec:qcontour}.
Section~\ref{sec:asep} specifies a convergent oscillator representation
and, separately, the continuation of its normalized finite-word ratios.

The next theorem identifies the Brownian formula with the stationary
anchored height, including boundary parameters outside $u+v>0$.
\begin{theorem}[Known stationary open KPZ law]
\label{thm:known-stationarity}
For the Cole--Hopf convention \eqref{eq:intro-Robin} and every
$u,v\in\RR$, the law of $B_1$ under \eqref{eq:intro-gap} is invariant
for the anchored open KPZ height. In particular,
\[
 H^{u,v}\ \stackrel{\rm law}{=}\ B_1
 \quad\hbox{under }\widetilde\PP^{u,v}.
\]
\end{theorem}
\begin{proof}
The Brownian density is the anchored version of
\cite[(1.3), Theorem~1.1]{DunlapGuRosati2025}: condition the reference
height path and integrate its second independent Brownian path. The
resulting conditional density is their exponential-functional formula.
That theorem establishes invariance for all real boundary slopes.
The Cole--Hopf coefficients in \eqref{eq:intro-Robin} agree with
\cite[Section~3.2]{CorwinSurvey2022} and
\cite[(2.1b)]{DunlapGuRosati2025}. Invariance and anchoring concern
the spatial gradient and hence the height modulo constants. The explicit
positive normalization and its parameter dependence are also proved
directly in Proposition~\ref{prop:entire}.
\end{proof}
The Brownian and Liouville descriptions in the fan regime precede the
all-parameter analytic proof; see
\cite{CorwinKnizel2021,BarraquandLeDoussal2022,BrycKuznetsovWangWesolowski2023}.
Uniqueness and ergodicity of the anchored invariant law are addressed in
\cite{Parekh2022}. We use these facts only in regime~(ii) of
Theorem~\ref{thm:asep-limit}. Theorem~\ref{thm:asep-limit-all} and
Corollary~\ref{cor:second-stationarity} give a second proof of
Theorem~\ref{thm:known-stationarity}. It uses the dynamical convergence of
open ASEP to open KPZ, but neither the stochastic analysis
of~\cite{DunlapGuRosati2025} nor the uniqueness of the invariant law.

\subsection{Liouville quantum mechanics and the JT normalization}
\label{subsec:inputs-liouville}
In this subsection we specify the spectral kernel that appears both in
Brownian Feynman--Kac formulas and in the reduced JT boundary theory. This
fixes the energy, the density in the spectral variable, and the boundary
Gamma functions before they are used in Sections~\ref{sec:boundary}
and~\ref{sec:contour}.

In Euclidean JT gravity, a metric $g$ on a two-dimensional surface and a
scalar dilaton $\mathfrak d$ enter an action whose local part, in units
of curvature radius one, can be written
\begin{equation}\label{eq:JT-premise}
 I_{\JT}(g,\mathfrak d)
 =-\frac12\int_{\mathcal M}\mathfrak d(R_g+2)\dd\mathrm{vol}_g
   -\int_{\partial\mathcal M}\mathfrak d(k_g-1)\dd s.
\end{equation}
Here $R_g$ is scalar curvature, $k_g$ is the geodesic curvature of the
boundary, and $\dd s$ is its length element. Coupling constants and a
topological term are omitted because they do not enter our normalized
amplitudes. Varying the dilaton enforces $R_g=-2$. The boundary reduction
to the Schwarzian action, and the equivalent length-coordinate
quantization, are described in \cite{MertensTuriaci2023}; we use their
Liouville Hamiltonian in the coordinate convention of
\cite{Watanabe2025}. Equation~\eqref{eq:JT-premise} explains that
physical premise; it is not used as a definition of an infinite-dimensional
Lebesgue path integral.

In our convention $H_{\mathrm L}$ is the nonnegative self-adjoint
operator associated with
\[
 \mathcal E_{\mathrm L}(f)
 =\int_\RR\bigl(|f'|^2+e^{-\phi}|f|^2\bigr)\dd\phi,
 \qquad
 D(\mathcal E_{\mathrm L})=
 \{f\in H^1(\RR):e^{-\phi/2}f\in L^2(\RR)\}.
\]
Thus $e^{-tH_{\mathrm L}}$ is also the semigroup of variance-two
Brownian motion killed at rate $e^{-\phi}$. An EOW boundary parameter
$\mu$ specifies the function $e^{-(\mu+1/2)\phi}$ in this
representation \cite{Okuyama2023}. It is an endpoint insertion, not a
Robin condition at a finite point of the $\phi$-line.

The following standard spectral identities fix all constants we need.
\begin{theorem}[Kontorovich--Lebedev calculus]
\label{lem:KL}
Let $\psi_p(\phi)=K_{2ip}(2e^{-\phi/2})$, where $K_\nu$ is the
modified Bessel function of the second kind. The transform
\[
 (\mathcal Kf)(p)=\int_\RR f(\phi)\psi_p(\phi)\dd\phi,
 \qquad d\nu(p)=\frac4{\pi^2}p\sinh(2\pi p)\dd p
\]
is unitary from $L^2(\RR)$ onto $L^2((0,\infty),d\nu)$ and
sends $H_{\mathrm L}$ to multiplication by $p^2$. For $\Re a>0$
and real $p,p'\ge0$,
\begin{align}\label{eq:KL-vertices}
 \int_\RR e^{-a\phi}\psi_p(\phi)\dd\phi
 &=\tfrac12\Gamma(a+ip)\Gamma(a-ip),\notag\\
 \int_\RR e^{-a\phi}\psi_p(\phi)\psi_{p'}(\phi)\dd\phi
 &=\frac{\prod_{\epsilon,\epsilon'=\pm1}
          \Gamma(a+i\epsilon p+i\epsilon'p')}{4\Gamma(2a)}.
\end{align}
These identities are the classical Kontorovich--Lebedev and Bessel
Mellin formulas; the probabilistic kernel and its normalization are
recorded in \cite[(1.9)--(1.11), Theorem~3.1]{BrycKuznetsovWangWesolowski2023}.
\end{theorem}
\begin{proof}
We give the change of variables to fix the normalization, rather than
reprove the classical inversion theorem. Put $z=2e^{-\phi/2}$ and
$\tau=2p$. The inversion density $2\tau\sinh(\pi\tau)/\pi^2$ on
$L^2((0,\infty),\dd z/z)$, together with $|\dd\phi|=2\dd z/z$,
gives exactly $d\nu$ above. The Bessel equation gives
$H_{\mathrm L}\psi_p=p^2\psi_p$.

The two classical Mellin identities are
\begin{align}\label{eq:Bessel-Mellin}
 \int_0^\infty z^{s-1}K_\nu(z)\dd z
 &=2^{s-2}\Gamma((s+\nu)/2)\Gamma((s-\nu)/2),\notag\\
 \int_0^\infty z^{s-1}K_\mu(z)K_\nu(z)\dd z
 &=\frac{2^{s-3}}{\Gamma(s)}
       \prod_{\epsilon,\epsilon'=\pm1}
             \Gamma((s+\epsilon\mu+\epsilon'\nu)/2).
\end{align}
They follow by inserting the integral representation of $K$, integrating
in $z$, and, for the second identity, using a Beta integral for the two
remaining variables. The real-part conditions in the theorem justify
these integrations absolutely. Set $s=2a$ and include the factor
$2\cdot2^{-2a}$ from the coordinate change to obtain
\eqref{eq:KL-vertices}.
\end{proof}
For $a>0$, the first identity gives the EOW spectral factor with
$a=\mu+1/2$. For $a\le0$, its right-hand side can be continued
meromorphically, but this is not an assertion that the original endpoint
integral converges. The distinction will also be necessary for two-ended
amplitudes.

\subsection{The probabilistic circle Schwarzian measure}
\label{subsec:inputs-schwarzian}
In this subsection we define the circle object used in
Section~\ref{sec:circle}. The definition makes clear why a Brownian
bridge, a positive weight, and a quotient by a group are three separate
operations.

Write $\mathbb T=\RR/\ZZ$. A member of $\Diff^1_+(\mathbb T)$ is
represented by a $C^1$ function $\Phi$ with $\Phi(t+1)=\Phi(t)+1$
and $\Phi'>0$, modulo integer translations. The group
$\PSL(2,\RR)$ consists of determinant-one real $2\times2$ matrices
modulo their signs. It acts on the circle by fractional-linear changes
of $\tan(\pi t)$, and on $\Phi$ by post-composition. For a smooth
real function $f$ with $f'\ne0$, its Schwarzian derivative is
\[
 \{f,t\}=\frac{f'''(t)}{f'(t)}-
                \frac32\left(\frac{f''(t)}{f'(t)}\right)^2.
\]
The formal circle action uses $\{\tan(\pi\Phi),t\}$. The theorem
below, not the evaluation of this derivative on Brownian paths, defines
the measure.

\begin{theorem}[Bauerschmidt--Losev--Wildemann circle measure]
\label{thm:known-Schwarzian}
Let $\Sigma>0$ and let $\mathrm{BB}_{\Sigma,1}$ be the probability
law of a variance-$\Sigma$ Brownian bridge $\beta$ from zero to zero
on $[0,1]$. For $\theta\in[0,1)$ set
\[
 \Phi_{\beta,\theta}(t)=
 \theta+\frac{\int_0^t e^{\beta(s)}\dd s}
                {\int_0^1e^{\beta(s)}\dd s}\pmod1.
\]
The sigma-finite measure
\begin{equation}\label{eq:known-Schwarzian-measure}
 \widetilde{\mathcal M}_\Sigma
 =\frac1{\sqrt{2\pi\Sigma}}(\beta,\theta\mapsto\Phi_{\beta,\theta})_\#
 \left[e^{\frac{2\pi^2}{\Sigma}\int_0^1\Phi_{\beta,\theta}'(t)^2\dd t}
           d\mathrm{BB}_{\Sigma,1}(\beta)\dd\theta\right]
\end{equation}
is $\PSL(2,\RR)$-invariant. Factoring out Haar measure along the
projective orbits, in the normalization of
\cite[Theorem~1, Definition~18 and Section~4]{BauerschmidtLosevWildemann2024},
gives a finite measure $\mathcal M_\Sigma$ with
\begin{equation}\label{eq:known-Schwarzian-mass}
 \mathcal M_\Sigma\bigl(\Diff^1_+(\mathbb T)/\PSL(2,\RR)\bigr)
 =\left(\frac{2\pi}{\Sigma}\right)^{3/2}e^{2\pi^2/\Sigma}.
\end{equation}
\end{theorem}
The ordinary image measure under the orbit map would retain the infinite
Haar volume; it is not the finite measure in the theorem. Our clock
observable $\pi/\varphi'(0)$ is defined on an interval representative and
is not invariant under this group action.

\subsection{A form-convergence principle}\label{subsec:inputs-mosco}
In this subsection we record the convergence principle used to compare
the transfer matrices, which act on varying lattice spaces, with a
differential operator. The later proofs verify its two form hypotheses
explicitly.

\begin{theorem}[Generalized Mosco convergence; {\cite[Theorem~2.4]{KuwaeShioya2003}}]
\label{thm:known-Mosco}
Let $J_\eps:\mathcal H_\eps\to\mathcal H$ be isometries with
$J_\eps J_\eps^*\to I$ strongly. Let $\mathcal E_\eps,\mathcal E$
be densely defined closed nonnegative quadratic forms, with associated
self-adjoint operators $A_\eps,A$. Suppose
\begin{align*}
 J_\eps f_\eps\rightharpoonup f
 &\ \Longrightarrow\
 \mathcal E(f)\le\liminf_{\eps\to0}\mathcal E_\eps(f_\eps),\\
 f\in D(\mathcal E)
 &\ \Longrightarrow\ \exists f_\eps:
 J_\eps f_\eps\to f,\quad
 \limsup_{\eps\to0}\mathcal E_\eps(f_\eps)\le\mathcal E(f).
\end{align*}
Then, for $z>0$ and $f\in\mathcal H$,
\[
 J_\eps(A_\eps+z)^{-1}J_\eps^*f\to(A+z)^{-1}f,
 \qquad
 J_\eps e^{-tA_\eps}J_\eps^*f\to e^{-tA}f,
\]
with semigroup convergence uniform on compact time intervals.
\end{theorem}
The two hypotheses are called the weak lower-bound and strong recovery
conditions. The theorem applies to $e^{-tH_\eps}$; an additional spectral
argument is needed for the discrete powers $P_\eps^k$, whose spectrum
can include negative values. That argument is given in
Theorem~\ref{thm:bulk-powers}.


\section{The stationary Brownian law and its analytic properties}
\label{sec:brownian}
The goal of this section is to fix the continuum probability measure used
throughout the paper and to prove the integrability needed in every later
calculation. The main result is Proposition~\ref{prop:entire}: the
unnormalized multipoint transforms $N_L^{(d)}$ are entire functions of all
parameters, including the boundary parameters at which spectral formulas
have poles. This is what later allows analytic continuation without any
extra integrability hypothesis. We first separate the Gaussian and the
interacting coordinates (Lemma~\ref{lem:gaussian-decomposition}). We then
prove entireness, exponential moment bounds and path regularity
(Propositions~\ref{prop:entire} and~\ref{prop:continuum-bounds}), and
finally the reflection symmetry and the Gaussian boundary line
(Proposition~\ref{prop:reflection}). A last remark explains why the law is
not a local Gibbs rule with a fixed potential.

\begin{definition}[Two-layer stationary law]\label{def:twolayer}
Let $\PP_{\BM}$ be the law of independent standard Brownian motions
$B_1,B_2$ on $[0,L]$, with $B_1(0)=B_2(0)=0$. Define
\[
 X=B_1-B_2,\qquad Y=\frac{B_1+B_2}{2},\qquad
 \eta=-X,\qquad A_L=\int_0^L e^{-X(s)}\dd s.
\]
For real $u,v$, let $\widetilde\PP^{u,v}$ have the density
\eqref{eq:intro-gap}, and let $\PP^{u,v}$ be its first-coordinate
marginal. The normalization and the unnormalized multipoint transforms
are $Z_L(u,v)$ and $N_L^{(d)}(u,v;\lambda)$ from
\eqref{eq:intro-N}.
\end{definition}

\begin{lemma}[Gaussian decomposition]\label{lem:gaussian-decomposition}
Under $\PP_{\BM}$ the processes $X,Y$ are independent Brownian motions
with variance parameters $2$ and $1/2$, respectively. Under
$\widetilde\PP^{u,v}$, $Y$ retains this law and is independent of $X$;
the law of $X$ is weighted by $A_L^{-u-v}e^{-vX(L)}$.
In particular $H^{u,v}=Y+X/2$ in distribution.
\end{lemma}
\begin{proof}
All finite-dimensional vectors are centered Gaussian. For $s,t\in[0,L]$,
\[
 \EE[X(s)X(t)]=2(s\wedge t),\quad
 \EE[Y(s)Y(t)]=\tfrac12(s\wedge t),\quad
 \EE[X(s)Y(t)]=0.
\]
The mixed covariance vanishes, proving independence of the processes.
The change of measure depends only on $X$, so the product decomposition
survives the change of measure. The last assertion follows from
$B_1=Y+X/2$.
\end{proof}

\begin{proposition}[All-parameter integrability and analyticity]
\label{prop:entire}
For all real $u,v$, $0<Z_L(u,v)<\infty$ and
$\widetilde\PP^{u,v}$ is equivalent to $\PP_{\BM}$.
For every partition, $N_L^{(d)}$ is entire on $\CC^{d+2}$.
For fixed real $u,v$ the stationary multipoint transform is entire in
$\lambda\in\CC^d$ and equals $N_L^{(d)}(u,v;\lambda)/Z_L(u,v)$.
All these statements are locally uniform in the real boundary parameters.
\end{proposition}
\begin{proof}
Let $S_j=\sup_{0\le x\le L}|B_j(x)|$. The reflection principle implies
$\EE e^{c(S_1+S_2)}<\infty$ for every $c<\infty$. Pointwise,
\[
 Le^{-S_1-S_2}\le A_L\le Le^{S_1+S_2},\quad
 |X(L)|\le S_1+S_2,\quad
 \sum_{i=1}^d|\Delta_iB_1|\le2dS_1.
\]
Powers of $A_L$ use its real logarithm. On any compact subset
$K\subset\CC^{d+2}$, the absolute value of the integrand defining
$N_L^{(d)}$ is bounded by $C_K e^{C_K(S_1+S_2)}$.
For each path the integrand is entire in every parameter. The dominated
holomorphic-parameter theorem proves joint entireness. The same bound
with larger $C_K$ controls every parameter derivative, since each
additional derivative introduces only powers of $\log A_L$, $X(L)$,
or the increments of $B_1$.

At real parameters the density is finite and strictly positive on every
continuous path. Its expectation is therefore strictly positive as well
as finite. Equivalence follows, and division by the nonzero real
normalization proves the transform formula. Continuity and positivity
of $Z_L$ give a positive minimum on a compact real parameter set, which
proves the asserted uniformity.
\end{proof}

\begin{proposition}[Path regularity and exponential bounds]
\label{prop:continuum-bounds}
For every compact $K\subset\RR^2$, every $p\ge1$, and every $a<\infty$,
\begin{align}
 \sup_{(u,v)\in K}\EE^{u,v}\!\left[e^{a\|H\|_\infty}\right]&<\infty,
 \label{eq:continuum-exp}\\
 \sup_{(u,v)\in K}\EE^{u,v}[|H(y)-H(x)|^p]
 &\le C_{K,p,L}|y-x|^{p/2},\qquad 0\le x<y\le L.
 \label{eq:continuum-increments}
\end{align}
The law is supported on $C^\gamma([0,L])$ for every $\gamma<1/2$.
\end{proposition}
\begin{proof}
The square of the unnormalized density is bounded by
$C_K e^{C_K(S_1+S_2)}$ and has uniformly bounded expectation.
Cauchy--Schwarz, the lower bound on $Z_L$, and the Gaussian moment
formula for $B_1(y)-B_1(x)$ give \eqref{eq:continuum-increments}.
The same argument applied to $e^{aS_1}$ gives
\eqref{eq:continuum-exp}. Kolmogorov's criterion with arbitrarily large
$p$ gives the stated regularity, alternatively obtained directly by
absolute continuity with respect to Brownian paths.
\end{proof}

\begin{remark}[Identification with the open KPZ invariant measure]
\label{rem:identification}
By Theorem~\ref{thm:known-stationarity}, $\PP^{u,v}$ is the stationary law
of the anchored height profile for every $u,v\in\RR$; uniqueness of the
invariant anchored law is consistent with the ergodicity results
of~\cite{Parekh2022}. Proposition~\ref{prop:entire} verifies directly that
the density used here has a finite positive normalization on the entire
stated range.
\end{remark}

\begin{proposition}[Reflection and the Gaussian boundary line]
\label{prop:reflection}
One has $Z_L(u,v)=Z_L(v,u)$. If $H\sim\PP^{u,v}$, then
$x\mapsto H(L-x)-H(L)$ has law $\PP^{v,u}$.
On the line $u+v=0$, $\PP^{u,v}$ is the law of a standard Brownian
motion with drift $u$.
\end{proposition}
\begin{proof}
The transformation $B_j^\leftarrow(x)=B_j(L-x)-B_j(L)$ preserves the
product Brownian law. It sends $X$ to $X^\leftarrow$, where
$X^\leftarrow(L)=-X(L)$ and
$A_L(X^\leftarrow)=e^{X(L)}A_L(X)$. Consequently
\[
 A_L(X^\leftarrow)^{-u-v}e^{-vX^\leftarrow(L)}
 =A_L(X)^{-u-v}e^{-uX(L)}.
\]
This proves both reflection statements. If $v=-u$, the density factors
as $e^{uB_1(L)}e^{-uB_2(L)}$ up to normalization. The elementary
Cameron--Martin formula makes the two coordinates independent Brownian
motions with drifts $u$ and $-u$, respectively.
\end{proof}

\begin{remark}[A spatial Gibbs qualification]\label{rem:nonlocal-weight}
The integrated gap law is not obtained by simply putting a fixed local
potential $e^\eta$ on each subinterval. Its weight contains the global
quantity $A_L^{-u-v}$. A local exponential Gibbs rule arises after
introducing a positive Mellin variable when $u+v>0$. The precise
conditional and augmented rules are proved in
Section~\ref{sec:reparam}. This distinction prevents an incorrect
cutting rule from being inferred from the two-layer terminology.
\end{remark}


\section{The exact open-ASEP transfer formula and stationary scaling}
\label{sec:asep}
The goal of this section is to relate the stationary measure of open ASEP
to a single auxiliary transfer operator, without losing the deterministic
factor in the height generating function, and to record the stationary
scaling limit. The main results are Theorem~\ref{thm:finite-transfer},
which writes the stationary multipoint height transform as a ratio of
matrix elements of powers of the tilted lifted transfer matrix, and
Theorem~\ref{thm:asep-limit}, which states the convergence of these
ratios to the continuum transform in the parameter regimes covered by
existing stationary limit theorems. This is the first step of Part~III of
Subsection~\ref{subsec:proof-ideas}, and Theorem~\ref{thm:asep-limit} is
also an input of Theorem~\ref{thm:main-dictionary}.

In Subsection~\ref{subsec:asep-chain} we recall the Markov chain and its
matrix product. In Subsection~\ref{subsec:asep-lift} we introduce the
$q$-oscillator representation, add the free coordinate, and prove the
exact compression identity. In Subsection~\ref{subsec:asep-scaling} we
prove uniform height bounds and deduce the convergence of exponential
observables. In Subsection~\ref{subsec:asep-walk} we prove the
stationary limit for all real boundary parameters through a random-walk
expansion of the Enaud--Derrida matrix products
(Theorem~\ref{thm:asep-limit-all}). The $q$-oscillator matrix elements converge absolutely only
in a restricted domain of boundary roots. The second representation, used
in Section~\ref{sec:qcontour}, does not have this restriction.

\subsection{The physical Markov chain and its matrix product}
\label{subsec:asep-chain}
On $\{0,1\}^N$, particles jump right at rate $1$ and left at rate
$q\in(0,1)$, subject to exclusion. At the left endpoint the injection and
removal rates are $\alpha,\gamma$; at the right they are $\delta,\beta$.
For a function $f$ on configurations,
\begin{align}\label{eq:asep-generator}
 (\mathcal L_Nf)(\tau)
 &=\sum_{i=1}^{N-1}[\tau_i(1-\tau_{i+1})
       +q\tau_{i+1}(1-\tau_i)]
       [f(\tau^{i,i+1})-f(\tau)]\notag\\
 &\quad+[\alpha(1-\tau_1)+\gamma\tau_1][f(\tau^1)-f(\tau)]
       +[\delta(1-\tau_N)+\beta\tau_N][f(\tau^N)-f(\tau)].
\end{align}
We take $\alpha,\beta>0$, $\gamma,\delta\ge0$, so the chain is
irreducible and has a unique stationary law $\mu_N$. The anchored height is
$h_N(k)=\sum_{i=1}^k(2\tau_i-1)$.

The DEHP algebra is
\begin{equation}\label{eq:DEHP}
 DE-qED=D+E,\quad
 \langle W|(\alpha E-\gamma D)=\langle W|,\quad
 (\beta D-\delta E)|V\rangle=|V\rangle.
\end{equation}
Its stationary matrix-product formula is
\begin{equation}\label{eq:MPA}
 \mu_N(\tau)=\frac{\langle W|\prod_{i=1}^N
 [\tau_iD+(1-\tau_i)E]|V\rangle}
 {\langle W|(D+E)^N|V\rangle}.
\end{equation}
This is the algebraic stationary-measure theorem of
\cite{DEHP1993,UchiyamaSasamotoWadati2004}. It follows from cancellation
of the bulk and boundary terms in $\mu_N\mathcal L_N=0$; the
irreducibility of the finite chain identifies the normalized solution.

For clarity we work initially with real parameters
\begin{equation}\label{eq:asep-convergent-domain}
 0\le A,C<1,\qquad -1<B,D\le0,
\end{equation}
with boundary rates
\begin{equation}\label{eq:asep-root-rates}
 \alpha=\frac{1-q}{(1+C)(1+D)},\quad\gamma=-CD\alpha,
 \qquad
 \beta=\frac{1-q}{(1+A)(1+B)},\quad\delta=-AB\beta.
\end{equation}
Here the symbol $D$ in the parameter pair $(C,D)$ is a scalar root;
when ambiguity is possible we write $D_{\mathrm{DEHP}}$ for the matrix.
The boundary coefficients in Lemma~\ref{lem:boundary-exact} decay
geometrically, up to a polynomial factor, in this domain. All finite-word
oscillator matrix elements then converge absolutely. The domain is a
convenient convergence domain for this representation, not a definition of
the physical fan phase.

\subsection{The auxiliary space and compression}\label{subsec:asep-lift}
In this subsection we represent the DEHP algebra by a $q$-oscillator and
add a free coordinate that carries the constant parts of the matrices.
The point of the lift is that every lifted step changes the height by
exactly $\pm1$, so that a height tilt becomes a conjugation.

Let $c_\infty=(1-q)^{-1/2}$. On $\ell^2(\Nzero)$ put
\[
 a^\dagger|n\rangle=c_\infty\sqrt{1-q^{n+1}}|n+1\rangle,
 \qquad a|n\rangle=c_\infty\sqrt{1-q^n}|n-1\rangle,
 \qquad a|0\rangle=0.
\]
Then $aa^\dagger-q a^\dagger a=I$ and
\[
 \mathsf D:=\sqrt{1-q}\,D_{\mathrm{DEHP}}=c_\infty I+a,
 \qquad \mathsf E:=\sqrt{1-q}\,E=c_\infty I+a^\dagger.
\]
Direct multiplication gives
$\mathsf D\mathsf E-q\mathsf E\mathsf D
=\sqrt{1-q}(\mathsf D+\mathsf E)$. This common rescaling has no effect
on a normalized matrix product of length $N$.

On $\ell^2(\ZZ)$ let $b^\dagger|\chi\rangle=c_\infty|\chi+1\rangle$
and $b|\chi\rangle=c_\infty|\chi-1\rangle$. Define
\begin{align}\label{eq:lifted-transfer}
 T_q&=a\otimes I+a^\dagger\otimes I+I\otimes b+I\otimes b^\dagger,
 &\mathsf H|n,\chi\rangle&=(n+\chi)|n,\chi\rangle,\\
 T_{q,+}&=a\otimes I+I\otimes b,
 &T_{q,-}&=a^\dagger\otimes I+I\otimes b^\dagger.\notag
\end{align}
We use the left-to-right kernel convention: $\langle x|T|y\rangle$
assigns the step from $x$ to $y$. Thus a $T_{q,+}$ step increases
$n+\chi$ by one, and a $T_{q,-}$ step decreases it by one. The lifted
boundary data are
\begin{equation}\label{eq:lifted-boundaries}
 \langle\widehat W|=\langle W|\otimes\sum_{\chi\in\ZZ}\langle\chi|,
 \qquad |\widehat V\rangle=|V\rangle\otimes|0\rangle.
\end{equation}
The homogeneous functional is only used on finite-support vectors in the
free coordinate. In a product of $N$ steps ending at $\chi_N=0$, every
contributing path satisfies $|\chi_i|\le N-i$.

\begin{lemma}[Compression and height grading]\label{lem:compression}
For every word $\epsilon\in\{+,-\}^N$, in the domain
\eqref{eq:asep-convergent-domain},
\begin{equation}\label{eq:compression}
 \langle\widehat W|T_{q,\epsilon_1}\cdots T_{q,\epsilon_N}
 |\widehat V\rangle
 =\langle W|X_{\epsilon_1}\cdots X_{\epsilon_N}|V\rangle,
 \qquad X_+=\mathsf D,\quad X_-=\mathsf E.
\end{equation}
Moreover, if $T_q^{(s)}=e^{s\mathsf H}T_qe^{-s\mathsf H}$, then
\begin{equation}\label{eq:tilt-kernel}
 \langle x|T_q^{(s)}|y\rangle
 =e^{-s(h(y)-h(x))}\langle x|T_q|y\rangle,
 \qquad T_q^{(s)}=e^{-s}T_{q,+}+e^sT_{q,-}.
\end{equation}
\end{lemma}
\begin{proof}
The homogeneous functional satisfies
$\langle\mathbf1|b=\langle\mathbf1|b^\dagger
=c_\infty\langle\mathbf1|$. Applying this at successive sites gives
\eqref{eq:compression}, since $\langle\mathbf1|0\rangle=1$.
The free-coordinate sums are finite and the oscillator sums are
absolutely convergent, so each rearrangement is legitimate.
For a nonzero lowering matrix entry, the column index exceeds the row
index by one; hence $h(y)-h(x)=1$ for $T_{q,+}$. The raising case has
the opposite sign. Conjugation by the diagonal matrix $e^{s\mathsf H}$
now gives both formulas in \eqref{eq:tilt-kernel}.
\end{proof}

\begin{theorem}[Exact stationary multipoint formula]\label{thm:finite-transfer}
For $0=k_0<\cdots<k_d=N$ and $s_1,\ldots,s_d\in\CC$,
\begin{equation}\label{eq:finite-transfer}
 \EE_{\mu_N}\!\left[e^{-\sum_i s_i(h_N(k_i)-h_N(k_{i-1}))}\right]
 =\frac{\langle\widehat W|\prod_i(T_q^{(s_i)})^{k_i-k_{i-1}}
 |\widehat V\rangle}
 {\langle\widehat W|T_q^N|\widehat V\rangle}.
\end{equation}
The matrix elements converge absolutely under
\eqref{eq:asep-convergent-domain}. At other physical boundary rates the
right-hand side denotes the continuation of this normalized ratio, which
is uniquely determined by the finite stationary generating function.
\end{theorem}
\begin{proof}
We first check that the denominator in \eqref{eq:MPA} does not vanish;
absolute convergence of the words alone does not exclude cancellation.
On \eqref{eq:asep-convergent-domain}, the coefficients
\eqref{eq:boundary-coefficients} and the continuous $q$-Hermite Poisson
kernel \cite[Ch.~7]{GasperRahman2004}, in homogeneous form, give
\[
 \langle W|V\rangle=\sum_{n\ge0}\frac{\mathsf R_n(C,D;q)\,\mathsf R_n(A,B;q)}{(q;q)_n}
 =\frac{(ABCD;q)_\infty}{(AC,AD,BC,BD;q)_\infty}>0,
\]
the series converging absolutely. Each of the real products $ABCD,AC,AD,BC,BD$
has modulus less than one, so every factor is positive. Divide $\langle W|$
by this scalar and use the DEHP letters
$D_{\rm DEHP}=\mathsf D/\sqrt{1-q}$ and $E=\mathsf E/\sqrt{1-q}$.
Then the hypotheses of Lemma~\ref{S-lem:finite-ansatz} hold, and it gives a
nonzero denominator in \eqref{eq:MPA}. The common scale of the letters and
the scalar dividing $\langle W|$ cancel in every ratio of words of the same
length.
Summing \eqref{eq:MPA} over occupations gives
\[
 \EE_{\mu_N}\prod_{j=1}^N t_j^{\tau_j}
 =\frac{\langle W|\prod_j(\mathsf E+t_j\mathsf D)|V\rangle}
 {\langle W|(\mathsf D+\mathsf E)^N|V\rangle}.
\]
On the $i$-th block choose $t_j=e^{-2s_i}$. The height convention
contributes the deterministic factor $e^{s_i(k_i-k_{i-1})}$.
By Lemma~\ref{lem:compression}, the compressed tilted transfer matrix is
\[
 e^{-s_i}\mathsf D+e^{s_i}\mathsf E
 =e^{s_i}(\mathsf E+e^{-2s_i}\mathsf D).
\]
Thus its block power includes exactly that deterministic factor, proving
\eqref{eq:finite-transfer} on the convergence domain.

For fixed $N$, the Markov-chain tree formula expresses stationary
probabilities as ratios of finite polynomials in the rates, with a
strictly positive denominator at irreducible real rates. The generating
function is therefore real analytic there and meromorphic after
complexification. Equality on the nonempty convergence domain determines
the same meromorphic ratio everywhere it continues. Apparent poles of
that ratio at irreducible physical rates are removable. This argument
continues the ratio; it does not assign a convergent positive path sum
to divergent individual oscillator matrix elements.
\end{proof}

\begin{remark}[Two operators and two kinds of positivity]
\label{rem:two-operators}
$\mathcal L_N$ acts on $2^N$ physical configurations and evolves time.
$T_q$ acts on an infinite auxiliary space and propagates the spatial
matrix product. They are related by the stationary cancellation algebra,
not by an equality or a time rescaling. Furthermore, the oscillator
boundary coefficients can have either sign. The lifted expansion may be
a signed absolutely convergent expansion even though its occupation
marginal is the positive probability $\mu_N$.
\end{remark}

\subsection{Scaling, domination, and exponential observables}
\label{subsec:asep-scaling}
In this subsection we fix the weak-asymmetry scaling, prove that the
stationary heights have uniformly bounded exponential moments, and deduce
that the normalized transfer ratios converge to the continuum transform.
The bounds come from a monotone coupling with two product measures.

For the rest of this subsection take the root parametrization
\begin{equation}\label{eq:root-scaling}
 q_N=e^{-\eps_N},\quad \eps_N=2\sqrt{L/N},\quad
 (A,B,C,D)=(q_N^v,-q_N^s,q_N^u,-q_N^r),\quad r,s>0,
\end{equation}
and define $H_N$ by \eqref{eq:intro-scaling}, with linear interpolation.
For every finite $N$ the rates in \eqref{eq:asep-root-rates} are positive.

\begin{lemma}[Uniform stationary height bounds]\label{lem:asep-bounds}
For fixed $L,r,s>0$ and a compact set $K\subset\RR^2$, one has
\begin{align}\label{eq:asep-exp-bound}
 \sup_{N\ge1}\sup_{(u,v)\in K}
 \EE_{\mu_N}[e^{a\|H_N\|_\infty}]&<\infty\quad(a<\infty),\\
 \sup_{N\ge1}\sup_{(u,v)\in K}
 \EE_{\mu_N}|H_N(y)-H_N(x)|^p
 &\le C_{K,p,L}|y-x|^{p/2}\quad(p\ge2).
 \label{eq:asep-moment-bound}
\end{align}
Consequently these stationary laws are tight in $C([0,L])$.
\end{lemma}
\begin{proof}
Choose $M$ with $|u|,|v|\le M$ on $K$. At parameters $(M,-M)$ and
$(-M,M)$, with the same $r,s$, the stationary laws are product Bernoulli
laws with densities
\[
 \rho_+=\frac1{1+q_N^M},\qquad
 \rho_-=\frac1{1+q_N^{-M}}.
\]
Indeed, for $v=-u$, the left and right reservoir currents both equal
$(1-q)\rho(1-\rho)$ at $\rho=(1+q^u)^{-1}$; substitution into
\eqref{eq:asep-generator} makes the product-measure stationarity equation
telescope. Injection at the left increases and removal decreases with
$u$; injection at the right decreases and removal increases with $v$.
The basic attractive coupling therefore gives a stationary coupling
\[
 \tau^-\le\tau\le\tau^+\quad\hbox{coordinatewise},
\]
where $\tau^\pm$ have the indicated product marginals. One obtains a
stationary coupling by time averaging any ordered coupling on the finite
state space. No independence between the three coupled configurations is
required.

The centered product heights have independent bounded increments.
Their total Hoeffding variance proxy after multiplication by
$\eps_N/2$ is at most $L$, and their deterministic slopes are bounded,
since $|2\rho_\pm-1|\le M\eps_N/2$. The exponential martingale and
its maximal inequality give a bound
$\PP(\max_k|H_N^\pm(kL/N)|>z+C_{M,L})\le4e^{-z^2/(2L)}$.
The pointwise ordering of the prefix sums bounds $\|H_N\|_\infty$
by the maximum of the two product suprema and proves
\eqref{eq:asep-exp-bound}.

For a block of $m$ sites, its height increment is similarly bounded
between the corresponding product increments. Centered moments of a sum
of independent bounded variables are at most $C_pm^{p/2}$, while the
scaled mean is at most $C_{M,L}mL/N$. Thus mesh-point increments obey
\eqref{eq:asep-moment-bound}. For points in one mesh interval of length
$\delta_N=L/N=\eps_N^2/4$, linear interpolation gives the deterministic
bound $2|y-x|/\eps_N\le|y-x|^{1/2}$ whenever $|y-x|\le\delta_N$.
For a general pair of points, split the increment into at most two such
pieces and a mesh-point increment. This proves the same estimate with a
larger constant. Kolmogorov's criterion with $p>2$ completes the proof.
\end{proof}

\begin{theorem}[Stationary ASEP limit and the normalized transfer ratio]
\label{thm:asep-limit}
In either of the following established scaling regimes, $H_N$ converges
in law in $C([0,L])$ to $\PP^{u,v}$:
\begin{enumerate}
\item $L>0$, $u,v\in\RR$, and $r=s=1$;
\item $L=1$, $u+v>0$, and arbitrary fixed $r,s>0$.
\end{enumerate}
For these regimes, for every partition and every $\lambda\in\CC^d$,
\begin{equation}\label{eq:asep-limit-transform}
 \lim_{N\to\infty}
 \frac{\langle\widehat W|\prod_i
 (T_{q_N}^{(-\eps_N\lambda_i/2)})^{k_i-k_{i-1}}|\widehat V\rangle}
 {\langle\widehat W|T_{q_N}^N|\widehat V\rangle}
 =\frac{N_L^{(d)}(u,v;\lambda)}{Z_L(u,v)},
 \qquad k_i=\lfloor Nx_i/L\rfloor,
\end{equation}
with $k_d=N$. The convergence is locally uniform in $\lambda$.
\end{theorem}
\begin{proof}
For (i), the convergence in law is
Theorem~\ref{thm:asep-limit-all}(iii). It identifies every limit with
$\PP^{u,v}$ directly, without the invariance or the uniqueness of the
stationary law. Tightness is also supplied by Lemma~\ref{lem:asep-bounds}.
For (ii), this is
\cite[Theorem~1.1]{Himwich2025}, with its auxiliary exponents denoted here
by $r,s$. Neither part is a consequence of strong operator
convergence with unbounded boundary vectors.

Theorem~\ref{thm:finite-transfer} makes the ratio in
\eqref{eq:asep-limit-transform} the exponential height observable at
mesh points. Replacing these values by the linearly interpolated values
changes each height by at most $\eps_N/2$. Lemma~\ref{lem:asep-bounds}
implies uniform integrability of these observables on every compact
complex $\lambda$-set. Weak convergence and uniform integrability
therefore give the displayed limit. The same exponential bound gives a
locally bounded family of entire transforms; Cauchy's formula, or the
normal-family theorem, upgrades pointwise convergence to locally uniform
convergence.
\end{proof}

\begin{remark}[Precise domains and the factor of four]\label{rem:scaling-domains}
The exact finite formula and the operator limit below hold independently
of the restrictions in Theorem~\ref{thm:asep-limit}. The all-real
continuum formulas also have no fan restriction. We have stated the
microscopic stationary convergence for $r=s=1$, where
Theorem~\ref{thm:asep-limit-all} proves it for all real $(u,v)$, and in
the regime of~\cite{Himwich2025}. A bulk resolvent limit alone does not
prove convergence for a larger microscopic parameter family, and neither
does analytic continuation of a finite-$N$ ratio by itself;
Theorem~\ref{thm:asep-limit-all} combines the continuation with bounds
that are uniform in $N$.

Since $N\eps_N^2=4L$, a block of $4t/\eps_N^2$ sites produces time $t$
for $H_{\JT}$. The scaled physical height is
$\eps_N(n+\chi)/2$, whose nonconstant continuum part is
$(\phi+\xi)/2$. The centering $m_\eps$ adds only a common initial
height and cancels from increments. This proves the dictionary in
\eqref{eq:intro-H} and \eqref{eq:intro-scaling}; a nonconstant spatial
centering would change, rather than cancel from, the transform.
\end{remark}

\begin{remark}[Two representations of the same algebra]
\label{rem:two-representations}
The $q$-oscillator representation is convenient for operator limits,
because $T_q$ is a nearest-neighbour operator whose rescaling is a
discrete Schr\"odinger operator. Its boundary coefficients, however, are
given by Lemma~\ref{lem:boundary-exact} and grow geometrically when $A>1$
or $C>1$, so the matrix elements in Theorem~\ref{thm:finite-transfer}
converge absolutely in the domain \eqref{eq:asep-convergent-domain}.

The Uchiyama--Sasamoto--Wadati representation, in the gauge of
Subsection~\ref{subsec:usw}, has tridiagonal matrices and boundary vectors
$e_0^*$ and $e_0$, so every finite word is a finite sum of finite entries
on the closed range of roots subject to $ABCD\notin\Qq$. Individual
entries can have poles when $ABCD\in\Qq$; at such physical parameters the
normalized stationary ratio still has a removable continuation. Both
representations satisfy the finite scalar relations of
Lemma~\ref{S-lem:finite-ansatz}, so they give the same stationary generating
function wherever both are defined.
\end{remark}

\subsection{The Enaud--Derrida walk and the finite-size zero mode}
\label{subsec:asep-walk}
In this subsection we prove the stationary limit of regime~(i) of
Theorem~\ref{thm:asep-limit} for all real $(u,v)$, without using the
invariance or the uniqueness of the stationary law of open KPZ. The
challenge is the shock region $u+v<0$. There the matrix products of the
matrix product ansatz diverge in the representations that are adapted to
weak asymmetry, so the stationary transform has no direct representation
whose limit can be taken. We write the matrix products of Enaud and
Derrida~\cite{EnaudDerrida2004} as an expectation over a simple random
walk, as in~\cite[Section~2]{BarraquandLeDoussal2023}. The divergence is
then carried by a single series, the sum over the starting point of the
walk. This sum is a finite-size version of the zero mode of
Subsection~\ref{subsec:zero-mode}. Its quotient by $\Gamma_q(z)$ is entire
in $z=u+v$. With $h_q$, $M$ and $J_P$ defined below,
Lemma~\ref{S-w-lem:qparts} bounds
$h_qM^{\Re z}|J_P(z)/\Gamma_q(z)|$ on compact $z$-sets, uniformly in $N$
and the walk. These normalizations enter the entire function
$\mathcal H_{N,d}$ of \eqref{eq:walk-H}, which is locally bounded uniformly
in $N$.

Throughout this subsection $r=s=1$ in \eqref{eq:root-scaling}, so that
$(A,B,C,D)=(q^v,-q,q^u,-q)$ with $q=q_N$, and we put $n=N/L$ and
$h_q=-\log q=\eps_N$. Let $[j]_q=(1-q^j)/(1-q)$ and let $\mathsf D$,
$\mathsf E$ be the matrices indexed by $\NN$ whose nonzero entries are
\[
 \mathsf D_{j,j}=\mathsf D_{j,j+1}=[j]_q,\qquad
 \mathsf E_{j,j}=\mathsf E_{j,j-1}=[j]_q,
\]
and let $\mathsf W_j=q^{uj}$ and $\mathsf V_j=q^{vj}[j]_q$. For $u+v>0$ every
word $\mathsf WX_1\cdots X_k\mathsf V$ with $X_i\in\{\mathsf D,\mathsf E\}$
converges absolutely, and these matrices satisfy the relations of the
matrix product ansatz for the rates \eqref{eq:asep-root-rates}
(Lemma~\ref{S-w-lem:DEHP}).

Let $(S_i,S_i')_{0\le i\le N}$ be the simple random walk on $\ZZ^2$ started
at $0$, whose steps are uniform on $\{(\pm1,0),(0,\pm1)\}$, and write $\EE$
for its expectation. Put
\[
 \underline S=\min_iS_i,\qquad p_i=q^{S_i-\underline S},\qquad
 M=\sum_{i=0}^Np_i,\qquad P(\tau)=\prod_{i=0}^N(1-p_i\tau),
\]
and $J_P(s)=\sum_{k\ge0}q^{sk}P(q^k)$ for $\Re s>0$. Each step of the walk
determines an occupation variable by
$2\tau_i-1=(S_i-S_{i-1})+(S_i'-S_{i-1}')$, and expanding the matrix
products over sequences of indices identifies the index after $i$ steps
with $j_0+S_i$. Summing over the starting index $j_0$ gives, for $u+v>0$
and every function $\Phi$ of the configuration,
\begin{equation}\label{eq:walk-expansion}
 \sum_{\tau\in\{0,1\}^N}\mathsf WX_{\tau_1}\cdots X_{\tau_N}\mathsf V\,\Phi(\tau)
 =4^N(1-q)^{-N-1}\,\EE\Bigl[q^{-(u+v)\underline S+vS_N}J_P(u+v)\,
 \Phi(\tau(S,S'))\Bigr],
\end{equation}
with $X_1=\mathsf D$ and $X_0=\mathsf E$ (Proposition~\ref{S-w-prop:path}).
We write $H_N^{\rm w}(x)=\frac{\eps_N}2(S+S')_{\lfloor Nx/L\rfloor}$ for the
step height of the configuration of the walk; thus $H_N^{\rm w}$ equals
$H_N^{\rm step}$ for that configuration.

The series $J_P(s)$ diverges for $\Re s\le0$, and so do the matrix products.
Expanding $P$ shows that $J_P$ is a finite sum of the functions
$(1-q^{s+l})^{-1}$, so $J_P(s)/\Gamma_q(s)$ extends to an entire function
of $s$. For $s>0$ a Riemann-sum estimate gives
$h_qJ_P(s)\approx\Gamma(s)M^{-s}$. This is the finite-size form of the
zero-mode identity in the proof of Proposition~\ref{prop:zero-mode}, with
$n^{-1}\sum_iq^{S_i}$ in the role of $A_L$, and division by
$\Gamma_q(s)$ is the finite-size form of the passage from $\mathcal J$ to
$\widehat{\mathcal J}=\mathcal J/\Gamma(u+v)$. For $(u,v,\lambda)\in\CC^{d+2}$
we set
\begin{equation}\label{eq:walk-H}
 \mathcal H_{N,d}(u,v;\lambda)
 =h_q\,n^{u+v}\,\EE\Bigl[q^{-(u+v)\underline S+vS_N}\,
 \frac{J_P(u+v)}{\Gamma_q(u+v)}\,
 e^{\sum_i\lambda_i\Delta_iH_N^{\rm w}}\Bigr].
\end{equation}
The expectation is a finite sum, so $\mathcal H_{N,d}$ is an entire function.

\begin{theorem}[Stationary limit for all real boundary parameters]
\label{thm:asep-limit-all}
Let $L>0$, take \eqref{eq:root-scaling} with $r=s=1$, and fix a partition
$0=x_0<\cdots<x_d=L$ with $k_i=\lfloor Nx_i/L\rfloor$.
\begin{enumerate}
\item For every $N$ with $k_i>k_{i-1}$ for all $i$, all real $u,v$ and all
$\lambda\in\CC^d$,
\begin{equation}\label{eq:walk-identity}
 \EE_{\mu_N}\Bigl[e^{\sum_i\lambda_i\Delta_iH_N^{\rm step}}\Bigr]\,
 \mathcal H_{N,1}(u,v;0)=\mathcal H_{N,d}(u,v;\lambda).
\end{equation}
\item The functions $\mathcal H_{N,d}$ are bounded on compact subsets of
$\CC^{d+2}$ uniformly in $N$, and
\begin{equation}\label{eq:walk-entire}
 \lim_{N\to\infty}\mathcal H_{N,d}(u,v;\lambda)
 =\widehat{\mathcal J}^{(d)}_{u,v}(\lambda;x)=N_L^{(d)}(u,v;\lambda)
\end{equation}
uniformly on compact subsets of $\CC^{d+2}$.
\item Locally uniformly in $(u,v,\lambda)\in\RR^2\times\CC^d$,
\begin{equation}\label{eq:walk-limit}
 \lim_{N\to\infty}\EE_{\mu_N}\Bigl[e^{\sum_i\lambda_i\Delta_iH_N}\Bigr]
 =\frac{N_L^{(d)}(u,v;\lambda)}{Z_L(u,v)},
\end{equation}
and $H_N$, linearly interpolated, converges in law in $C([0,L])$ to the
law of $B_1$ under \eqref{eq:intro-gap}.
\end{enumerate}
\end{theorem}
\begin{proof}
With $n=N/L$, the scaling \eqref{eq:root-scaling} with $r=s=1$ is the
scaling of Theorem~\ref{S-w-th:kpz}, and $H_N^{\rm step}$ is the rescaled
height used there. Part~(i) is Lemma~\ref{S-w-lem:finite-n-identity}. For part~(ii),
the uniform bound and the convergence to an entire function are
Proposition~\ref{S-w-prop:entire}. Its proof uses
Lemma~\ref{S-w-lem:qparts} for the bound and, on the real chamber,
Proposition~\ref{S-w-prop:chamber}, which identifies the limit with the
Barnes integral of Theorem~\ref{thm:main-contour} over vertical lines; the
limit is therefore $\widehat{\mathcal J}=N_L^{(d)}$ by
Theorem~\ref{thm:contour-complete}. Part~(iii) follows from (i), (ii) and the
lower bound of Lemma~\ref{S-w-lem:positive} for
$\mathcal H_{N,1}(u,v;0)$ (Supplement~\ref{S-sec:supp-walk-proof}). The
deterministic estimate
\[
 \left|\sum_i\lambda_i\Delta_i(H_N-H_N^{\rm step})\right|
 \le\eps_N\sum_i|\lambda_i|,
\]
together with \eqref{eq:asep-exp-bound}, transfers this locally uniform
transform limit to the linearly interpolated $H_N$.
Exponential moments determine the finite-dimensional distributions, and
tightness follows from the domination of $\mu_N$ by the law of the walk
(Lemma~\ref{S-w-lem:domination}). By
Theorem~\ref{thm:contour-complete} the limit has the transform
\eqref{eq:walk-limit}, which is the transform of $B_1$ under
\eqref{eq:intro-gap}.
\end{proof}

The proof uses the unit-circle case of the finite-size contour formula,
which is the theorem of Bryc and Weso\l owski~\cite{BrycWesolowski2017},
and the Barnes evaluation of Section~\ref{sec:contour}. It does not use the
dynamics of open ASEP. The dynamics enters only through the following
result.

\begin{proposition}[Dynamical input; \cite{CorwinKnizel2021,HimwichED2025}]
\label{prop:dynamical-input}
Let $L>0$ and $u,v\in\RR$, and take \eqref{eq:root-scaling} with $r=s=1$.
Every subsequential weak limit in $C([0,L])$ of the laws of $H_N$ under
$\mu_N$ is invariant for the anchored open KPZ height with the Cole--Hopf
convention \eqref{eq:intro-Robin}.
\end{proposition}

For $L=1$ this is \cite[Theorem~1.2(1)]{CorwinKnizel2021}. For general $L$,
version~3 of \cite[Assumption~2.2, Proposition~2.13 and Theorem~2.14]{HimwichED2025}
uses an integer inverse-mesh index $n$, $\lfloor nL\rfloor$ sites and
$q=e^{-2/\sqrt n}$. Parts~\ref{S-w-it:asep-limit}--\ref{S-w-it:limit-law}
of Theorem~\ref{S-w-th:kpz} give the same unique static limit along all real
$n\to\infty$, hence both along integer $n$ and along $n=N/L$.
Applying the dynamical input to the integer subsequence, with the profile
comparison in Proposition~\ref{S-w-prop:CKHim}, proves invariance of this
common limit. No rationality assumption on $L$ is needed.
The cited dynamical results rest on the convergence of open ASEP to the
open KPZ equation~\cite{CorwinShen2018,Parekh2019}.

\begin{corollary}[A second proof of stationarity]
\label{cor:second-stationarity}
For every $L>0$ and all real $u,v$, the law of $B_1$ under
\eqref{eq:intro-gap} is invariant for the anchored open KPZ height.
\end{corollary}
\begin{proof}
By Theorem~\ref{thm:asep-limit-all}(iii) the laws of $H_N$ converge to the
law of $B_1$ under \eqref{eq:intro-gap}, and by
Proposition~\ref{prop:dynamical-input} this limit is invariant.
\end{proof}

Corollary~\ref{cor:second-stationarity} is
Theorem~\ref{thm:known-stationarity}. The proof given here uses neither the
stochastic analysis of~\cite{DunlapGuRosati2025} nor the uniqueness of the
invariant law; the stationary law is identified through its exponential
moments, which are the entire functions of
Theorem~\ref{thm:main-contour}.


\section{An Askey--Wilson contour formula for open ASEP}\label{sec:qcontour}
The goal of this section is to prove Theorem~\ref{thm:main-qcontour}, an
exact nested contour formula for the multipoint height generating function
of finite open ASEP. It is the finite-size half of Part~II of
Subsection~\ref{subsec:proof-ideas}, and the finite-size counterpart of
the Barnes formula of Section~\ref{sec:contour}. The $q$-oscillator
representation of Section~\ref{sec:asep} is well suited to operator
limits, but its matrix elements need not converge when $A>1$ or $C>1$
(Remark~\ref{rem:two-representations}). We therefore use a second
representation of the same algebra, due to Uchiyama, Sasamoto and
Wadati~\cite{UchiyamaSasamotoWadati2004}, in a gauge in which all entries
are rational. In this representation each tilted transfer matrix
$(1-q)(\mathbf E+t^2\mathbf D)$ is diagonalized by Askey--Wilson
polynomials, and a change of tilt is performed by an explicit integral
kernel.

The formula is obtained in three moves. We first show that the gauged USW
matrices satisfy the finite matrix ansatz on the whole closed parameter
range. We then diagonalize each block of the product by Askey--Wilson
polynomials and pass from one block to the next with a projection
identity, which holds on every contour that separates the right pole
strings. Finally we integrate the resulting nested integral in the order
$z_r,z_{r-1},\ldots,z_1$, after proving that admissible nested contours
exist.

The section is organized as follows. In Subsection~\ref{subsec:usw} we
define the gauged USW representation and state the finite matrix ansatz
for it (Lemma~\ref{lem:usw-ansatz}), together with its extension to the
resonant parameters (Corollary~\ref{cor:usw-resonant}). In
Subsection~\ref{subsec:aw-eigen} we introduce the Askey--Wilson
eigenvectors and densities and state the projection identities on
separating contours (Lemma~\ref{lem:aw-projection}). In
Subsection~\ref{subsec:aw-contours} we define the admissible contour
families, state that the integral is well defined and equals a matrix
element (Proposition~\ref{prop:aw-well-defined}), and prove
Theorem~\ref{thm:main-qcontour}. In Subsection~\ref{subsec:aw-structure}
we describe the structure of the integrand. The long proofs are given in
Supplements~\ref{S-sec:supp-usw}, \ref{S-sec:supp-projection}
and~\ref{S-sec:supp-jordan}. Throughout this section and those supplements,
$r$ denotes the number of blocks of the product, $r=d$ in
Theorem~\ref{thm:main-qcontour}.

We use the following notation. For $0\le q<1$ set
$\Qq=\{q^{-j}:j\in\Nzero\}$ if $0<q<1$ and $\mathcal Q_0=\{1\}$. For
$u\in\CC$ set $S_q(u)=\{uq^j:j\in\Nzero\}$ if $0<q<1$ and $S_0(u)=\{u\}$,
and $S_q^\vee(u)=\{v^{-1}:v\in S_q(u),\ v\ne0\}$. Thus reciprocal strings
are empty when the corresponding pole is zero. For $q=0$ we use
$(u;0)_\infty=1-u$ and $q^0=1$.

\subsection{The Uchiyama--Sasamoto--Wadati representation in a rational gauge}
\label{subsec:usw}
In this subsection we define the matrices $\mathbf D,\mathbf E$ and the
boundary vectors $\langle\mathbf W|,|\mathbf V\rangle$, and state that they
satisfy the finite matrix ansatz for the rates \eqref{eq:intro-roots}.
The essential property is that every entry is a rational function of
$(A,B,C,D,q)$ whose denominator involves only $1-ABCDq^k$ and $1-q$.

Put \(\mathfrak X=ABCD\), and define
\[
\mathsf a_0=\frac1{1-\mathfrak X},\qquad
\mathsf a_j=
\frac{1-\mathfrak X q^{j-1}}
{(1-\mathfrak X q^{2j-1})(1-\mathfrak X q^{2j})}\quad(j\ge1),
\]
\[
\mathsf b_j=
\frac{(1-q^{j+1})(1-ACq^j)(1-ADq^j)(1-BCq^j)(1-BDq^j)}
{(1-\mathfrak X q^{2j})(1-\mathfrak X q^{2j+1})}\quad(j\ge0).
\]
Here and in all finite expressions at \(q=0\), \(q^0=1\).
For the diagonal coefficients set
\[
\mathsf d_0=\frac{A+B-AB(C+D)}{1-\mathfrak X},\qquad
\mathsf e_0=\frac{C+D-CD(A+B)}{1-\mathfrak X},
\]
and, for \(j\ge1\), set
\[
\begin{split}
\mathsf d_j={q^{j-1}\over
(1-\mathfrak X q^{2j-2})(1-\mathfrak X q^{2j})}
\bigl[&(1+\mathfrak X q^{2j-1})\{q(A+B)+AB(C+D)\}\\
&-q^{j-1}(1+q)\{\mathfrak X(A+B)+qAB(C+D)\}\bigr],\\
\mathsf e_j={q^{j-1}\over
(1-\mathfrak X q^{2j-2})(1-\mathfrak X q^{2j})}
\bigl[&(1+\mathfrak X q^{2j-1})\{q(C+D)+CD(A+B)\}\\
&-q^{j-1}(1+q)\{\mathfrak X(C+D)+qCD(A+B)\}\bigr].
\end{split}
\]
Define tridiagonal matrices \(\mathbf d,\mathbf e\), indexed by
\(\mathbb N_0\), by
\[
\begin{array}{lll}
\mathbf d_{j,j}=\mathsf d_j,&
\mathbf d_{j+1,j}=-ABq^j\mathsf a_j,&
\mathbf d_{j,j+1}=\mathsf b_j,\\
\mathbf e_{j,j}=\mathsf e_j,&
\mathbf e_{j+1,j}=\mathsf a_j,&
\mathbf e_{j,j+1}=-CDq^j\mathsf b_j,
\end{array}
\qquad j\ge0,
\]
with all other entries zero. Put
\[
\mathbf D={\mathbf1+\mathbf d\over1-q},\qquad
\mathbf E={\mathbf1+\mathbf e\over1-q},\qquad
\langle\mathbf W|=e_0^*,\qquad |\mathbf V\rangle=e_0.
\]
Every displayed denominator is nonzero under the standing exclusion
\(\mathfrak X\notin\mathcal Q_q\). Consequently every finite matrix block is
continuous throughout the permitted closed parameter range, including
\(q=0\) and zero boundary parameters. Infinite matrices and row vectors
are used only coordinatewise: a product containing finitely many
tridiagonal factors has finitely many contributing paths in each
coordinate. In particular, a scalar word of length at most \(N\) between
\(e_0^*\) and \(e_0\) uses only coordinates \(0,\ldots,N\).

\noindent These matrices are a diagonal conjugate of the matrices
of~\cite[Sec.~4.2]{UchiyamaSasamotoWadati2004}; the conjugation, and the
fact that it does not change finite scalar products between the boundary
vectors, are proved in Supplement~\ref{S-sec:supp-usw}.

\begin{lemma}[Finite-volume USW matrix ansatz in the closed parameter range]
\label{lem:usw-ansatz}
Assume
\[
A,C\ge0,\qquad -1<B,D\le0,\qquad 0\le q<1,
\qquad A^2,C^2,AC,ABCD\notin\mathcal Q_q.
\]
Let
\[
\alpha=\frac{1-q}{(1+C)(1+D)},\qquad
\gamma=-\frac{(1-q)CD}{(1+C)(1+D)},
\]
\[
\beta=\frac{1-q}{(1+A)(1+B)},\qquad
\delta=-\frac{(1-q)AB}{(1+A)(1+B)}.
\]
Let \(\mathbf D,\mathbf E,\langle\mathbf W|,|\mathbf V\rangle\) be the explicitly
gauged normalized USW representation defined above. At endpoint parameters
its entries are the displayed rational values, equivalently their unique
finite-coordinate limits from the generic range. For every \(N\ge1\),
the open ASEP of \eqref{eq:asep-generator} with these rates has a unique
stationary probability measure \(\mu_N\), and
\[
Z_N:=\langle\mathbf W|(\mathbf E+\mathbf D)^N|\mathbf V\rangle\ne0.
\]
For every \(s_1,\ldots,s_N\in\mathbb C\),
\[
\sum_{\tau\in\{0,1\}^N}\mu_N(\tau)\prod_{j=1}^N s_j^{\tau_j}
=
\frac{\langle\mathbf W|(\mathbf E+s_1\mathbf D)\cdots
(\mathbf E+s_N\mathbf D)|\mathbf V\rangle}
{\langle\mathbf W|(\mathbf E+\mathbf D)^N|\mathbf V\rangle}.
\]
The product on the left is a polynomial, so a factor with exponent zero
is one also when \(s_j=0\).
\end{lemma}
The proof is given in Supplement~\ref{S-sec:supp-usw}. It verifies the
finite scalar relations of Lemma~\ref{S-lem:finite-ansatz} at generic
parameters, where they follow from~\cite{UchiyamaSasamotoWadati2004}, and
passes to all permitted parameters by continuity of the finite blocks.
That continuity uses only the exclusion $ABCD\notin\Qq$, which gives the
following extension.

\begin{corollary}[The matrix side at resonant parameters]
\label{cor:usw-resonant}
Let $A,C\ge0$, $-1<B,D\le0$ and $0\le q<1$, and assume only
$ABCD\notin\Qq$. Then the conclusions of Lemma~\ref{lem:usw-ansatz} hold.
In particular, if $AC\in\Qq$, the matrix element
$\langle\mathbf W|\prod_i(\mathbf E+t_i^2\mathbf D)^{m_i}|\mathbf V\rangle$ is
finite and the stationary generating function is the ratio of two such
matrix elements, whereas the strings $S_q(C/t_1)$ and $S_q^\vee(At_1)$
intersect, so that no admissible contour family exists, and the prefactor
$(AC;q)_\infty$ of \eqref{eq:intro-aw-J} vanishes.
\end{corollary}
\begin{proof}
In the proof of Lemma~\ref{lem:usw-ansatz} in Supplement~\ref{S-sec:supp-usw},
the exclusions $A^2,C^2,AC\notin\Qq$ are used only at the generic
approximating points. At the target point, the finite blocks of
$\mathbf D,\mathbf E$ are continuous as soon as $ABCD\notin\Qq$, since the
only denominators are $1-ABCDq^k$, $k\ge0$, and $1-q$. The approximation
argument therefore applies verbatim, and Lemma~\ref{S-lem:finite-ansatz}
gives the conclusions. If $AC=q^{-j}$, then $C/t_1=(At_1)^{-1}q^{-j}$
belongs to both $S_q(C/t_1)$ and $S_q^\vee(At_1)$, so no contour can contain
the first string and exclude the second; and $(AC;q)_\infty=0$ because its
factor $1-ACq^j$ vanishes.
\end{proof}

Corollary~\ref{cor:usw-resonant} is the finite-size form of the
regularization in Theorem~\ref{thm:main-contour}. In the continuum, the
contour integral $\mathcal J$ has a pole at $u+v\in-\Nzero$ which is
cancelled by dividing by $\Gamma(u+v)$, and the quotient is the entire
Brownian numerator. At finite size the contour integral pinches at
$AC\in\Qq$, the factor $(AC;q)_\infty$ in front of it vanishes, and the
product is the finite matrix element. Under the scaling of
Theorem~\ref{thm:main-dictionary}, $(AC;q)_\infty$ becomes, up to explicit
constants, $1/\Gamma(u+v)$.

\subsection{Askey--Wilson eigenvectors and densities}\label{subsec:aw-eigen}
In this subsection we introduce the two ingredients of the nested
integral: the left eigenvectors of the tilted transfer matrices, which are
built from Askey--Wilson polynomials, and the Askey--Wilson densities,
which change the tilt. We then state the identities that connect them.

We use the normalization
\[
\mathsf w_m\!\left(\frac{x+x^{-1}}2\,\middle|\,a,b,c,d;q\right)
=
a^{-m}(ab,ac,ad;q)_m\,
{}_4\phi_3\!\left(
\begin{matrix}
q^{-m},\,abcdq^{m-1},\,ax,\,a/x\\
ab,\,ac,\,ad
\end{matrix}
;q,q\right)
\]
where the displayed expression is nonsingular. Here and below the
terminating series is defined by
\[
 {}_4\phi_3\!\left(\begin{matrix}u_1,u_2,u_3,u_4\\v_1,v_2,v_3\end{matrix};q,q\right)
 =\sum_{k=0}^{m}
 \frac{(u_1,u_2,u_3,u_4;q)_k}{(q,v_1,v_2,v_3;q)_k}q^k
 \quad\text{when }u_1=q^{-m},\ 0<q<1.
\]
At endpoint and removable parameter values, $\mathsf w_m$ is defined by
the three-term recurrence \eqref{S-eq:aw-recurrence} of
Supplement~\ref{S-sec:supp-usw}. Its coefficients are continuous at every
point with $abcd\notin\Qq$, including $q=0$, and it agrees with the
hypergeometric expression wherever the latter is nonsingular.

For \(x,t\in\mathbb C^\times\) with
\(ABt^2\notin\mathcal Q_q\), put
\[
\mathsf p_m(x;t)=
t^m(ABt^2;q)_m^{-1}
\mathsf w_m\left(\frac{x+x^{-1}}2\,\middle|\,At,Bt,C/t,D/t;q\right),
\qquad m\ge0,
\]
and write
\(\langle \mathsf p_t(x)|=[\mathsf p_0(x;t),\mathsf p_1(x;t),\ldots]\).
Then
\begin{equation}
\label{eq:aw-eigenvector}
\langle \mathsf p_t(x)|(1-q)(\mathbf E+t^2\mathbf D)
=(1+tx)\left(1+\frac t x\right)\langle \mathsf p_t(x)|,
\end{equation}
and
\begin{equation}
\label{eq:aw-pV}
\langle \mathsf p_t(x)|\mathbf V\rangle=1.
\end{equation}
The verification of \eqref{eq:aw-eigenvector}, coordinate by coordinate
and including the gauge, is given in Supplement~\ref{S-sec:supp-usw}. It
uses the Askey--Wilson recurrence~\cite[Eqs.~(3.4)--(3.7)]{UchiyamaSasamotoWadati2004}.
The eigenvalue $(1+tx)(1+t/x)$ is the function $\Lambda_t(x)$ of
\eqref{eq:intro-aw-pieces}.

For \(0\le q<1\) and complex \(a,b,c,d\) satisfying
\(abcd\notin\mathcal Q_q\), define the meromorphic function of
\(x\in\mathbb C^\times\)
\begin{equation}
\label{eq:aw-density}
\varpi(x\mid a,b,c,d;q)
=
\frac{1}{4\pi\sqrt{-1}\,x}
\frac{(x^2,x^{-2};q)_\infty}
{(ax^{\pm1},bx^{\pm1},cx^{\pm1},dx^{\pm1};q)_\infty}
\frac{(q,ab,ac,ad,bc,bd,cd;q)_\infty}{(abcd;q)_\infty}.
\end{equation}
The formula specifies its finite value wherever the eight denominator
products depending on \(x\) are nonzero. At a removable singularity the
value is its unique holomorphic extension; no finite value is assigned at
a genuine pole. The exclusion \(abcd\notin\mathcal Q_q\) ensures that the
constant denominator is nonzero. For fixed parameters, the infinite
products converge locally uniformly on \(\mathbb C^\times\), because
on each compact subset their factors differ from one by a summable
geometric sequence when \(0<q<1\); for \(q=0\) they are finite factors.
Thus this formula defines the stated meromorphic function. All contour
integrals below evaluate the original quotient away from its denominator
zeros, as guaranteed by the prescribed string separations.

Set, for \(t\in\mathbb C^\times\),
\begin{multline}
\label{eq:aw-density-t}
\varpi_t(x)=\varpi(x\mid At,Bt,C/t,D/t;q)\\
=
\frac{1}{4\pi\sqrt{-1}\,x}
\frac{(x^2,x^{-2};q)_\infty}
{(Atx,At/x,Btx,Bt/x;q)_\infty
(Cx/t,C/(tx),Dx/t,D/(tx);q)_\infty}\\
\times\frac{(q,ABt^2,AC,AD,BC,BD,CD/t^2;q)_\infty}
{(ABCD;q)_\infty},
\end{multline}
and, for \(s,t\in\mathbb C^\times\) with
\(ABs^2\notin\mathcal Q_q\), define the meromorphic function on
\((\mathbb C^\times)^2\)
\begin{multline}
\label{eq:aw-density-st}
\varpi_{s,t}(x,y)
=
\varpi(y\mid At,Bt,sx/t,s/(tx);q)\\
=
\frac{1}{4\pi\sqrt{-1}\,y}
\frac{(y^2,y^{-2};q)_\infty}
{(Aty,At/y,Bty,Bt/y;q)_\infty
(sxy/t,sx/(ty),sy/(tx),s/(txy);q)_\infty}\\
\times\frac{(q,ABt^2,Asx,As/x,Bsx,Bs/x,s^2/t^2;q)_\infty}
{(ABs^2;q)_\infty}.
\end{multline}

\begin{lemma}[Askey--Wilson projection identities on any separating contour]
\label{lem:aw-projection}
Fix \(N\in\mathbb N_0\). Assume \(A,C\ge0\), \(-1<B,D\le0\), \(0\le q<1\), and
\(A^{2},C^{2},AC,ABCD\notin\mathcal Q_q\).
In part \emph{(a)} let \(t\in\mathbb C^\times\), and in part
\emph{(b)} let \(s,t\in\mathbb C^\times\). The following identities hold
coordinatewise in coordinates \(0,\ldots,N\), for every contour satisfying the
stated separation conditions.

\emph{(a)} If \(\Gamma\) is a positively oriented piecewise \(C^1\) Jordan
contour whose bounded interior contains \(0\) and contains
\[
S_q(At)\cup S_q(Bt)\cup S_q(C/t)\cup S_q(D/t),
\]
and whose exterior contains the corresponding reciprocal strings, then
\begin{equation}
\label{eq:aw-orthogonality-vector}
\int_\Gamma \varpi_t(x)\langle \mathsf p_t(x)|\,dx=\langle\mathbf W|.
\end{equation}

\emph{(b)} Let \(x\in\mathbb C^\times\), and assume \(ABs^2\notin\mathcal Q_q\).
If \(\Gamma_y\) is a positively oriented piecewise \(C^1\) Jordan contour whose
bounded interior contains \(0\) and contains
\[
S_q(At)\cup S_q(Bt)\cup S_q(sx/t)\cup S_q(s/(tx)),
\]
and whose exterior contains the corresponding reciprocal strings, then
\begin{equation}
\label{eq:aw-projection}
\int_{\Gamma_y} \varpi_{s,t}(x,y)\langle \mathsf p_t(y)|\,dy=\langle \mathsf p_s(x)|.
\end{equation}
\end{lemma}
The proof is given in Supplement~\ref{S-sec:supp-projection}.
Part~\emph{(a)} is the normalized Askey--Wilson orthogonality, stated for
the row vector. Part~\emph{(b)} says that the density $\varpi_{s,t}(x,\cdot)$
transports the eigenvector with tilt $t$ to the eigenvector with tilt $s$
at the point $x$. Both are classical on the unit circle when all
parameters have modulus less than one. The point of the lemma is that
they hold on \emph{every} contour satisfying the stated separation
conditions, for all parameters in the closed range.

\subsection{Admissible contour families and the proof of Theorem~\ref{thm:main-qcontour}}
\label{subsec:aw-contours}
In this subsection we define the nested contour families, state that the
integral \eqref{eq:intro-aw-J} is well defined and equals a matrix
element of the gauged USW representation, and deduce
Theorem~\ref{thm:main-qcontour}. A family is called \emph{regular} when,
in addition to the separation conditions, it is Borel measurable in the
earlier variables and uniformly separated from all the relevant strings;
these conditions make the iterated integral an absolutely convergent
Lebesgue integral.

\begin{definition}[Regular admissible contour families and the integral]
\label{def:aw-contours}
Assume
\[
A,C\ge0,\qquad -1<B,D\le0,\qquad 0\le q<1,
\qquad A^{2},C^{2},AC,ABCD\notin\mathcal{Q}_{q}.
\]
Let \(r\ge1\), let \(m_{1},\ldots,m_{r}\in\mathbb{N}_{0}\), and let
\(t_{1},\ldots,t_{r}\in\mathbb{C}^{\times}\) satisfy
\begin{align}
\label{eq:aw-t-condition}
\begin{split}
 t_{i}^{2}/t_{i+1}^{2}&\notin\mathcal{Q}_{q}\qquad\text{for }1\le i\le r-1,\\
 C^{2}/t_{1}^{2},\ D^{2}/t_{1}^{2},\ CD/t_{1}^{2}&\notin\mathcal{Q}_{q},\\
 A^{2}t_{i}^{2},\ B^{2}t_{i}^{2},\ ABt_{i}^{2}&\notin\mathcal{Q}_{q}
 \qquad\text{for }1\le i\le r.
\end{split}
\end{align}
For \(1\le i\le r-1\), define the path-avoidance set
\[
\mathcal P_i=
\begin{cases}
\left\{\pm\dfrac{t_{i+1}}{t_i}q^{-j/2}:j\in\mathbb N_0\right\}
\cup
\left\{\pm\dfrac{t_i}{t_{i+1}}q^{j/2}:j\in\mathbb N_0\right\},&0<q<1,\\[1.2em]
\left\{\pm\dfrac{t_{i+1}}{t_i},\ \pm\dfrac{t_i}{t_{i+1}}\right\},&q=0.
\end{cases}
\]
For notational convenience, set
\[
\mathcal P_i^*=
\begin{cases}
\mathcal P_i,&1\le i\le r-1,\\
\varnothing,&i=r.
\end{cases}
\]

A \emph{regular admissible contour family} is an iterated family
\[
\mathcal C=(\gamma_1,\ldots,\gamma_r),
\qquad
\gamma_i:[0,1]^i\to\mathbb C^\times,
\]
with the following regularity. For each fixed
\(\theta_{<i}=(\theta_1,\ldots,\theta_{i-1})\), the map
\(\theta_i\mapsto \gamma_i(\theta_{<i},\theta_i)\) parametrizes a positively
oriented piecewise \(C^1\) Jordan contour, denoted by
\(\Gamma_i(\theta_{<i})\). The maps \(\gamma_i\) are Borel measurable in
all variables. For each \(i\) there is a finite subdivision of \([0,1]\),
independent of \(\theta_{<i}\), on whose subintervals
\(\theta_i\mapsto\gamma_i(\theta_{<i},\theta_i)\) is \(C^1\); the derivatives
\(\partial_{\theta_i}\gamma_i\) are Borel measurable on the corresponding
subintervals and the contour lengths are uniformly bounded. The union of all
contour images is contained in a compact subset of \(\mathbb C^\times\).
Here and below reciprocal strings are omitted when the parameter being
reciprocated is zero.

All contours contain \(0\) in their interiors. The first contour
\(\Gamma_1\) contains
\[
S_q(At_1)\cup S_q(Bt_1)\cup S_q(C/t_1)\cup S_q(D/t_1)
\]
in its interior and leaves
\[
S_q^\vee(At_1)\cup S_q^\vee(Bt_1)\cup
S_q^\vee(C/t_1)\cup S_q^\vee(D/t_1)
\]
in its exterior. Moreover, \(\Gamma_1\) does not meet
\(\mathcal P_1^*\).

For \(1\le i\le r-1\), write
\(z_i=\gamma_i(\theta_1,\ldots,\theta_i)\). The contour
\(\Gamma_{i+1}(\theta_1,\ldots,\theta_i)\) contains
\[
S_q(At_{i+1})\cup S_q(Bt_{i+1})
\cup S_q(t_i z_i/t_{i+1})
\cup S_q(t_i/(t_{i+1}z_i))
\]
in its interior and leaves
\[
S_q^\vee(At_{i+1})\cup S_q^\vee(Bt_{i+1})
\cup S_q^\vee(t_i z_i/t_{i+1})
\cup S_q^\vee(t_i/(t_{i+1}z_i))
\]
in its exterior. The contour
\(\Gamma_{i+1}(\theta_1,\ldots,\theta_i)\) also avoids
\(\mathcal P_{i+1}^*\). The points in \(\mathcal P_i\) are not prescribed to be
inside or outside the \(z_i\)-contour; they are only forbidden to lie on it.

The preceding containment, exterior, and avoidance conditions are required
with a uniform boundary separation, as follows. Define
\begin{multline*}
\mathscr E_1=
S_q(At_1)\cup S_q(Bt_1)\cup S_q(C/t_1)\cup S_q(D/t_1)\\
\cup
S_q^\vee(At_1)\cup S_q^\vee(Bt_1)\cup
S_q^\vee(C/t_1)\cup S_q^\vee(D/t_1)
\cup \mathcal P_1^*,
\end{multline*}
and, for \(2\le k\le r\), with
\(z_{k-1}=\gamma_{k-1}(\theta_1,\ldots,\theta_{k-1})\), define
\[
\begin{aligned}
\mathscr E_k(\theta_{<k})={}&
S_q(At_k)\cup S_q(Bt_k)
\cup S_q(t_{k-1}z_{k-1}/t_k)
\cup S_q(t_{k-1}/(t_k z_{k-1}))\\
&\cup
S_q^\vee(At_k)\cup S_q^\vee(Bt_k)
\cup S_q^\vee(t_{k-1}z_{k-1}/t_k)
\cup S_q^\vee(t_{k-1}/(t_k z_{k-1}))
\cup \mathcal P_k^* .
\end{aligned}
\]
There exists \(\delta>0\) such that
\[
\operatorname{dist}\bigl(\Gamma_1,\mathscr E_1\bigr)\ge\delta
\]
and, for every \(2\le k\le r\) and every \(\theta_{<k}\in[0,1]^{k-1}\),
\[
\operatorname{dist}\bigl(\Gamma_k(\theta_{<k}),\mathscr E_k(\theta_{<k})\bigr)\ge\delta .
\]
Here \(\operatorname{dist}\) is the Euclidean distance between subsets of
\(\mathbb C\), and \(\Gamma_k(\theta_{<k})\) denotes the image of the
corresponding Jordan contour.

For a regular admissible contour family \(\mathcal C\), let
\[
K_{\mathcal C}
=
\left\{
\bigl(\gamma_i(\theta_1,\ldots,\theta_i)\bigr)_{i=1}^r:
(\theta_1,\ldots,\theta_r)\in[0,1]^r
\right\}.
\]
For any complex-valued function \(F\) defined on a neighbourhood of
\(K_{\mathcal C}\) such that the parameter integrand below is measurable and
absolutely integrable on the differentiability subintervals, define the iterated contour integral
\[
\int_{\mathcal C}^{\mathrm{it}}F(z_1,\ldots,z_r)\,dz_r\cdots dz_1
\]
by the Lebesgue integral
\[
\int_0^1\cdots\int_0^1
F(z_1,\ldots,z_r)
\prod_{i=1}^r
\partial_{\theta_i}\gamma_i(\theta_1,
\ldots,\theta_i)
\,d\theta_r\cdots d\theta_1,
\]
where \(z_i=\gamma_i(\theta_1,\ldots,\theta_i)\). The integral is taken as the
finite sum over the Cartesian products of the intervals of differentiability;
values of the derivatives on the subdivision hyperplanes are immaterial.

Set
\begin{multline}
\label{eq:aw-J-definition}
\mathcal J_{q,\mathcal C}[m_{1},\ldots,m_{r}](t_{1},\ldots,t_{r})
=\frac{(q;q)_{\infty}^{r}
(ABt_{r}^{2},AC,AD,BC,BD,CD/t_{1}^{2};q)_{\infty}}
{(4\pi\sqrt{-1})^{r}(ABCD;q)_{\infty}}\\
\times\prod_{i=1}^{r-1}(t_{i}^{2}/t_{i+1}^{2};q)_{\infty}
\int_{\mathcal C}^{\mathrm{it}}
\frac{\prod_{i=1}^{r}\left((1+t_{i}z_{i})\left(1+\frac{t_{i}}{z_{i}}\right)\right)^{m_{i}}}{\prod_{i=1}^{r}z_{i}}\\
\times
\frac{\prod_{i=1}^{r}(z_{i}^{2},z_{i}^{-2};q)_{\infty}}
{(Cz_{1}^{\pm1}/t_{1},Dz_{1}^{\pm1}/t_{1},At_{r}z_{r}^{\pm1},Bt_{r}z_{r}^{\pm1};q)_{\infty}}\\
\times
\prod_{i=1}^{r-1}
\frac{1}{(t_{i}z_{i}^{\pm1}z_{i+1}^{\pm1}/t_{i+1};q)_{\infty}}
\,dz_{r}\cdots dz_{1}.
\end{multline}
\end{definition}
In \eqref{eq:aw-J-definition} we use the shorthand of
\eqref{eq:intro-aw-pieces}, in which a symbol $z^{\pm1}$ inside a
$q$-shifted factorial stands for the product of the factors with $z$ and
with $z^{-1}$, the signs being independent when there are several. The
integrand in \eqref{eq:aw-J-definition} is the integrand of
\eqref{eq:intro-aw-J}, written out with the notation
\eqref{eq:intro-aw-pieces}: the prefactor $(q;q)_\infty^r$ and the factors
$(4\pi\sqrt{-1})^{-r}$ come from $\prod_i\varrho_q(z_i)$, the factors
$(t_i^2/t_{i+1}^2;q)_\infty$ from the vertices $\mathcal V$, and the factors
$(ABt_r^2;q)_\infty$ and $(CD/t_1^2;q)_\infty$ from the two boundary
wavefunctions $\Psi$.

\begin{proposition}[Well-definedness and contour independence of \(\mathcal J_q\)]
\label{prop:aw-well-defined}
Under the hypotheses of Definition~\ref{def:aw-contours}, regular admissible contour
families exist. For every regular admissible contour family \(\mathcal C\), the
quantity \(\mathcal J_{q,\mathcal C}[m_1,\ldots,m_r](t_1,
\ldots,t_r)\) is a well-defined complex number. Moreover, if \(n=m_1+
\cdots+m_r\), then
\begin{equation}
\label{eq:aw-scalar-product}
\mathcal J_{q,\mathcal C}[m_1,\ldots,m_r](t_1,\ldots,t_r)
=(1-q)^n
\langle\mathbf W|\prod_{i=1}^r(\mathbf E+t_i^2\mathbf D)^{m_i}|\mathbf V\rangle,
\end{equation}
where the product is ordered from \(i=1\) on the left to \(i=r\) on the right.
Consequently \(\mathcal J_{q,\mathcal C}\) is independent of \(\mathcal C\).
\end{proposition}
The proof is given in Supplement~\ref{S-sec:supp-jordan}, where admissible
families are also constructed (Lemmas~\ref{S-lem:aw-separator}
and~\ref{S-lem:aw-existence}). In view of
Proposition~\ref{prop:aw-well-defined}, we write
$\Jq[m_1,\ldots,m_r](t_1,\ldots,t_r)$ for the common value of
$\mathcal J_{q,\mathcal C}[m_1,\ldots,m_r](t_1,\ldots,t_r)$ over all regular
admissible contour families $\mathcal C$.

\begin{proof}[Proof of Theorem~\ref{thm:main-qcontour}]
Let $r=d$ and $n=N$. By Lemma~\ref{lem:usw-ansatz}, the chain has a unique
stationary law $\mu_N$, the denominator
$\langle\mathbf W|(\mathbf E+\mathbf D)^N|\mathbf V\rangle$ is nonzero, and
for all $s_1,\ldots,s_N\in\CC$
\[
 \sum_{\tau}\mu_N(\tau)\prod_{j=1}^Ns_j^{\tau_j}
 =\frac{\langle\mathbf W|(\mathbf E+s_1\mathbf D)\cdots(\mathbf E+s_N\mathbf D)|\mathbf V\rangle}
 {\langle\mathbf W|(\mathbf E+\mathbf D)^N|\mathbf V\rangle}.
\]
Choose $s_j=t_i^2$ for $k_{i-1}<j\le k_i$. Then
$\prod_js_j^{\tau_j}=\prod_it_i^{2(\mathcal N_N(k_i)-\mathcal N_N(k_{i-1}))}$,
and the numerator becomes
$\langle\mathbf W|\prod_i(\mathbf E+t_i^2\mathbf D)^{m_i}|\mathbf V\rangle$.
Since $t_1,\ldots,t_d$ satisfy \eqref{eq:intro-t-condition}, which is
\eqref{eq:aw-t-condition}, Proposition~\ref{prop:aw-well-defined} gives
\[
 \Jq[m](t)=(1-q)^N
 \langle\mathbf W|\prod_{i=1}^d(\mathbf E+t_i^2\mathbf D)^{m_i}|\mathbf V\rangle.
\]
For the denominator take $r=1$, $m_1=N$ and $t_1=1$. The conditions
\eqref{eq:aw-t-condition} hold: $A^2,C^2$ are excluded by hypothesis;
$B^2,D^2\notin\Qq$ because $-1<B,D\le0$; and $AB,CD\notin\Qq$ because
$AB,CD\le0$, while $\Qq\subset[1,\infty)$. Hence
$\Jq[N](1)=(1-q)^N\langle\mathbf W|(\mathbf E+\mathbf D)^N|\mathbf V\rangle$,
which is nonzero since $1-q\ne0$. Dividing the two identities proves
\eqref{eq:qcontour-identity}, and the remaining assertions of the theorem
are those of Proposition~\ref{prop:aw-well-defined}.
\end{proof}

\subsection{The structure of the integrand}\label{subsec:aw-structure}
In this subsection we explain the meaning of the factors in
\eqref{eq:intro-aw-J}, and how they reappear in the continuum.

\begin{remark}[Boundary wavefunctions, spectral density, and vertices]
\label{rem:aw-structure}
Write $z_i=e^{i\theta_i}$.
\begin{enumerate}[label=(\roman*)]
\item By \eqref{eq:boundary-wavefunction}, for $|C|,|D|<1$, $\Psi_{C,D}(e^{i\theta})
=\sum_n\mathsf R_n(C,D;q)H_n(\cos\theta\mid q)/(q;q)_n$ is the wavefunction
of the left DEHP boundary vector of Section~\ref{sec:boundary} in the
continuous $q$-Hermite basis. The left factor of \eqref{eq:intro-aw-J} is
the same wavefunction for the tilted roots $(C/t_1,D/t_1)$, and the right
factor is the analogous wavefunction $\Psi_{At_r,Bt_r}$ of the right
vector. For a pair of boundary roots $(a,b)$, the boundary wavefunction is
$\Psi_{a,b}(z)=(ab;q)_\infty/(az^{\pm1},bz^{\pm1};q)_\infty$, by meromorphic continuation outside the series domain. Under the scaling of Theorem~\ref{thm:main-dictionary} and with the normalization \eqref{eq:boundary-spectral-normalizer}, the factor
of the positive root gives the EOW Gamma factor
(Proposition~\ref{prop:boundary-spectral}), and the factor of the negative
root tends to an explicit constant.
\item The measure $\varrho_q(e^{i\theta})\dd z
=(q,e^{2i\theta},e^{-2i\theta};q)_\infty\dd\theta/(4\pi)$ is the continuous
$q$-Hermite weight, the spectral measure of the $q$-oscillator. Its
continuum limit, after removal of the scalar factors in Supplement~\ref{S-sec:supp-dictionary}, is the factor $1/\Gamma(\pm w)$ in \eqref{eq:intro-Xi},
that is, $(2/\pi)p\sinh(2\pi p)$ for $w=2ip$, proportional to the Plancherel density.
\item $\Lambda_t(e^{i\theta})=1+t^2+2t\cos\theta$ is the eigenvalue of
the tilted block $(1-q)(\mathbf E+t^2\mathbf D)$, and $m_i$ plays the role
of a Euclidean time. In the continuum, $\Lambda_t^m$ becomes the Gaussian
factor $e^{\tau_i(\lambda_i^2+w_i^2)/4}$ after the deterministic factor
$4^me^{\eps\lambda m/2}$ is removed.
\item With $t_i/t_{i+1}=q^{\Delta_i}$, the vertex is
\[
 \mathcal V(z_i,z_{i+1})=\frac{(q^{2\Delta_i};q)_\infty}
 {(q^{\Delta_i}e^{\pm i\theta_i\pm i\theta_{i+1}};q)_\infty},
\]
which has the form of the two-point vertex of a matter operator in the
double-scaled SYK model; see~\cite{BerkoozIsachenkovNarovlanskyTorrents2019}.
Under the scaling of
Theorem~\ref{thm:main-dictionary}, $\Delta_i=-\delta_i/2=(\lambda_{i+1}-\lambda_i)/2$,
and after removal of the scalar factors the vertex becomes the Schwarzian vertex
$\Gamma(\Delta_i\pm ip_i\pm ip_{i+1})/\Gamma(2\Delta_i)$, which is four times the
double-Bessel Mellin vertex of \eqref{eq:KL-vertices} with $a=\Delta_i$.
The convergent chamber $-2u<\lambda_1<\cdots<\lambda_d<2v$ of
Proposition~\ref{prop:chamber-evaluation} is the region of positive
weights $\Delta_i>0$ with $u+\lambda_1/2>0$ and $v-\lambda_d/2>0$.
\end{enumerate}
These are identities of formulas. They explain why the stationary
transform of open ASEP has the form of an amplitude with two EOW branes and
$d-1$ matter insertions, but they do not identify open ASEP with the
double-scaled SYK model as a quantum system.
\end{remark}


\section{The soft-edge limit of the transfer operator}\label{sec:bulk}
The goal of this section is to prove the bulk part of
Theorem~\ref{thm:main-transfer}: the rescaled lifted transfer matrix
converges to $H_{\JT}$, and so do its powers, also after a real
exponential height tilt. This is Steps~2--4 of Part~III of
Subsection~\ref{subsec:proof-ideas}. Boundary vectors are not used in
this section.

The proof has three moves. We write the exact nonnegative quadratic form
of the rescaled operator and prove its generalized Mosco convergence,
which gives convergence of resolvents and semigroups. We then pass from
semigroups to actual powers of the transfer matrix. Here the bipartite
structure matters: the spectrum of $P_\eps$ is $[-1,1]$, and near $-1$
the powers are not close to the semigroup, so a separate energy bound is
needed. Finally we treat real tilts, which are not self-adjoint, by
exponential kernel bounds and local conjugation.

In Subsection~\ref{subsec:bulk-forms} we define the embedding and prove
the exact form identity and its local consistency
(Lemmas~\ref{lem:bulk-form} and~\ref{lem:bulk-consistency}). In
Subsection~\ref{subsec:bulk-mosco} we prove Mosco convergence
(Theorem~\ref{thm:bulk-mosco}) and the convergence of powers
(Theorem~\ref{thm:bulk-powers}). In Subsection~\ref{subsec:bulk-tilts} we
prove the tilted statements (Theorem~\ref{thm:bulk-tilted} and
Corollary~\ref{cor:bulk-products}).

\subsection{Embedding and exact forms}\label{subsec:bulk-forms}
In this subsection we embed the lattice functions into $L^2(\RR^2)$ and
write the quadratic form of $H_\eps$ exactly. The embedding is chosen so
that the soft edge $n\approx m_\eps$ of the oscillator, where
$q^n\approx\eps^2$, is placed at $\phi=0$.

Fix $q=e^{-\eps}$ and write
\begin{equation}\label{eq:bulk-coordinates}
 m_\eps=\lfloor2\eps^{-1}\log\eps^{-1}\rfloor,\quad
 \phi_n=\eps(n-m_\eps),\quad \xi_\chi=\eps\chi,\quad
 a_\eps=\eps^{-2}e^{-\eps m_\eps}\in[1,e^\eps).
\end{equation}
Put $C_{n,\chi}=[\phi_n,\phi_n+\eps)\times
[\xi_\chi,\xi_\chi+\eps)$ and define the isometry and its adjoint by
\begin{equation}\label{eq:bulk-embedding}
 J_\eps F=\sum_{n,\chi}\eps^{-1}F_{n,\chi}\mathbf1_{C_{n,\chi}},
 \qquad (\Pi_\eps f)_{n,\chi}
 =(J_\eps^*f)_{n,\chi}=\eps^{-1}\int_{C_{n,\chi}}f.
\end{equation}
In particular $J_\eps\Pi_\eps f\to f$ strongly in $L^2(\RR^2)$.
The factor $\eps^{-1}$ is important: for smooth $f$,
$\Pi_\eps f$ is of size $\eps f$, not of size $f$.

Let $w_n=\sqrt{1-q^n}$, $w_0=0$, and set
\begin{equation}\label{eq:bulk-H}
 P_\eps=\frac{T_q}{4c_\infty},\qquad
 H_\eps=\frac4{\eps^2}(I-P_\eps),\qquad
 V_{\eps,n}=\frac{2-w_n-w_{n+1}}{\eps^2}.
\end{equation}
These operators are bounded for each fixed $\eps$ on
$\ell^2(\Nzero\times\ZZ)$.

\begin{lemma}[Spectral bounds and the quadratic form]\label{lem:bulk-form}
$P_\eps$ is a self-adjoint contraction, $H_\eps\ge0$, and
$\spec(P_\eps)=[-1,1]$. If
$\Gamma F_{n,\chi}=(-1)^{n+\chi}F_{n,\chi}$, then
$\Gamma P_\eps\Gamma=-P_\eps$.
For finitely supported $F$,
\begin{align}\label{eq:bulk-form}
 \mathcal E_\eps(F):=\langle F,H_\eps F\rangle
 &=\sum_{n,\chi}w_{n+1}
       \left|\frac{F_{n+1,\chi}-F_{n,\chi}}\eps\right|^2
  +\sum_{n,\chi}\left|\frac{F_{n,\chi+1}-F_{n,\chi}}\eps\right|^2\notag\\
 &\quad+\sum_{n,\chi}V_{\eps,n}|F_{n,\chi}|^2.
\end{align}
Furthermore,
\begin{equation}\label{eq:bulk-potential-bounds}
 \frac{(1+q)q^n}{2\eps^2}\le V_{\eps,n}
 \le\frac{(1+q)q^n}{\eps^2}\le\frac2{\eps^2}.
\end{equation}
\end{lemma}
\begin{proof}
Each weighted shift has norm at most one after division by $c_\infty$,
so $\|P_\eps\|\le1$. Its matrix is symmetric. Each move changes
$n+\chi$ by one, proving the parity identity. At $n\to\infty$ the
weights tend to one. Long, slowly varying boxes in $n$ and Fourier
wave packets in $\chi$ give the full interval $[-1,1]$ as approximate
spectral values; the norm bound excludes any others.

Expand the first squared difference in \eqref{eq:bulk-form} and shift
its $|F_{n+1,\chi}|^2$ term by one. Its diagonal coefficient is
$(w_n+w_{n+1})/\eps^2$; the potential supplies the missing
$(2-w_n-w_{n+1})/\eps^2$. The free-coordinate square supplies a
further $2/\eps^2$. The off-diagonal coefficients are exactly those of
$H_\eps$. Finally $z/2\le1-\sqrt{1-z}\le z$ for $z\in[0,1]$
applied to $q^n,q^{n+1}$ proves \eqref{eq:bulk-potential-bounds}.
\end{proof}

\begin{lemma}[Local consistency]\label{lem:bulk-consistency}
On every compact $\phi$-interval,
\begin{align}\label{eq:bulk-expansion}
 w_n&=1-\tfrac12a_\eps\eps^2e^{-\phi_n}+O_K(\eps^4),\notag\\
 w_{n+1}&=1-\tfrac12a_\eps\eps^2e^{-\phi_n}
                +\tfrac12a_\eps\eps^3e^{-\phi_n}+O_K(\eps^4),\\
 V_{\eps,n}&=e^{-\phi_n}+O_K(\eps).\notag
\end{align}
For $f\in C_c^\infty(\RR^2)$,
\begin{equation}\label{eq:bulk-core}
 J_\eps H_\eps\Pi_\eps f\longrightarrow H_{\JT}f,
 \qquad \mathcal E_\eps(\Pi_\eps f)\longrightarrow\mathcal E(f),
\end{equation}
where
\begin{equation}\label{eq:continuum-form}
 \mathcal E(f)=\int_{\RR^2}(|\partial_\phi f|^2+|\partial_\xi f|^2
                  +e^{-\phi}|f|^2),\quad
 D(\mathcal E)=\{f\in H^1(\RR^2):e^{-\phi/2}f\in L^2\}.
\end{equation}
\end{lemma}
\begin{proof}
The exact identity $q^n=a_\eps\eps^2e^{-\phi_n}$ and Taylor's
formula for $\sqrt{1-z}$ prove \eqref{eq:bulk-expansion}. Keeping
$a_\eps$ in the cubic expansion avoids a spurious coefficient caused by
the floor in $m_\eps$. On cells meeting a fixed neighborhood of
$\supp f$, first and second differences of cell averages approximate
averages of the corresponding derivatives. In particular,
\[
 J_\eps\frac{(\Pi_\eps f)_{n+1,\chi}-(\Pi_\eps f)_{n,\chi}}\eps
 \longrightarrow\partial_\phi f
\]
locally uniformly, and similarly in $\xi$ and at second order. The
matrix expression for $H_\eps$ and \eqref{eq:bulk-expansion} give the
first convergence in \eqref{eq:bulk-core}. Substitution in the exact
form gives the second, by Riemann sums. The support remains in a common
compact set, which is eventually disjoint from the lattice wall.
\end{proof}

The form \eqref{eq:continuum-form} is dense and closed: a Cauchy sequence
in its form norm converges in $H^1$ and in the weighted space
$L^2(\RR^2,e^{-\phi}\dd\phi\dd\xi)$, and the two limits agree almost everywhere. Truncation
and mollification show that $C_c^\infty$ is a form core. Its associated
operator is the Friedrichs realization of $H_{\JT}$.

\subsection{Mosco convergence and the negative edge}\label{subsec:bulk-mosco}
In this subsection we prove the two form hypotheses of
Theorem~\ref{thm:known-Mosco} and deduce convergence of resolvents and
semigroups. We then prove that the powers of $P_\eps$ have the same
limit. The challenge in the second step is the negative spectral edge.

\begin{theorem}[Form and resolvent convergence]\label{thm:bulk-mosco}
The forms $\mathcal E_\eps$ converge to $\mathcal E$ in generalized
Mosco sense along $J_\eps$. Hence, for $z>0$ and $f\in L^2(\RR^2)$,
\begin{equation}\label{eq:bulk-resolvent}
 J_\eps(H_\eps+z)^{-1}\Pi_\eps f\longrightarrow(H_{\JT}+z)^{-1}f.
\end{equation}
The analogous strong convergence holds for $e^{-tH_\eps}$, locally
uniformly in $t\ge0$.
\end{theorem}
\begin{proof}
Recovery on the form core is Lemma~\ref{lem:bulk-consistency}; a
diagonal approximation in the form norm gives recovery for every
$f\in D(\mathcal E)$.

For the lower bound, suppose $J_\eps F_\eps\rightharpoonup f$ in
$L^2$ and $\sup_\eps\mathcal E_\eps(F_\eps)<\infty$. On a fixed
compact box, $w_{n+1}\to1$ uniformly and is bounded below. Thus the
embedded discrete gradients
\[
 g^\phi_\eps=J_\eps\frac{F_{n+1,\chi}-F_{n,\chi}}\eps,
 \qquad g^\xi_\eps=J_\eps\frac{F_{n,\chi+1}-F_{n,\chi}}\eps
\]
are bounded in local $L^2$. Extract local weak limits. Discrete summation
by parts against a compactly supported smooth test function, followed
by convergence of its difference quotient, identifies these limits
with $\partial_\phi f$ and $\partial_\xi f$ in the distributional
sense. This argument does not differentiate the discontinuous
piecewise-constant embedding.

On that box, the three embedded functions
$\sqrt{w_{n+1}}g^\phi_\eps$, $g^\xi_\eps$ and
$\sqrt{V_{\eps,n}}J_\eps F_\eps$ converge weakly to
$\partial_\phi f$, $\partial_\xi f$ and $e^{-\phi/2}f$,
respectively. Weak lower semicontinuity in their direct-sum Hilbert
space bounds the sum of the three limiting squared norms by the
liminf of \eqref{eq:bulk-form}. Exhausting $\RR^2$ by boxes proves
$f\in D(\mathcal E)$ and
$\mathcal E(f)\le\liminf\mathcal E_\eps(F_\eps)$.
This proves Mosco convergence. The resolvent and semigroup assertions
follow from the varying-Hilbert-space equivalence theorem of
\cite{KuwaeShioya2003}.
\end{proof}

\begin{theorem}[Convergence of transfer powers]\label{thm:bulk-powers}
For every $f\in L^2(\RR^2)$ and $T<\infty$,
\begin{equation}\label{eq:bulk-powers}
 \sup_{0\le t\le T}
 \|J_\eps P_\eps^{\lfloor4t/\eps^2\rfloor}\Pi_\eps f
       -e^{-tH_{\JT}}f\|_2\longrightarrow0.
\end{equation}
\end{theorem}
\begin{proof}
First let $f\in C_c^\infty$ and $F_\eps=\Pi_\eps f$. Its form
energy is bounded by a constant $M$. If $E_\eps$ is the spectral
resolution of $H_\eps$, then
\begin{equation}\label{eq:energy-chebyshev}
 \|E_\eps([R,\infty))F_\eps\|^2
 \le R^{-1}\mathcal E_\eps(F_\eps)\le M/R.
\end{equation}
On $[0,R]$, with $\tau_\eps=\eps^2/4$,
$(1-\tau_\eps r)^{\lfloor t/\tau_\eps\rfloor}$ converges uniformly
to $e^{-tr}$ for $0\le t\le T$. On the entire spectrum
$[0,2/\tau_\eps]$ both functions have modulus at most one. Therefore
\[
 \sup_{t\le T}\|(P_\eps^{\lfloor t/\tau_\eps\rfloor}
                   -e^{-tH_\eps})F_\eps\|
 \le o_{\eps,R}(1)\|F_\eps\|+2\sqrt{M/R}.
\]
First let $\eps\downarrow0$, using Theorem~\ref{thm:bulk-mosco},
and then $R\to\infty$. Density of $C_c^\infty$ and the contraction
bounds prove the result for all $f\in L^2$.
At the negative transfer edge the scalar approximant can oscillate;
\eqref{eq:energy-chebyshev}, rather than a uniform approximation at
that edge, is what makes the argument work.
\end{proof}

\subsection{Real exponential tilts}\label{subsec:bulk-tilts}
In this subsection we conjugate the transfer matrix by an exponential of
the height. The conjugated operators are not self-adjoint, and the
multipliers are unbounded, so spectral arguments are not available. We
use instead exponential bounds on kernels and local convergence on boxes.

For $\kappa\in\RR$ define, by its bounded matrix coefficients,
\[
 P_\eps^\kappa=e^{\kappa\eps\mathsf H}P_\eps e^{-\kappa\eps\mathsf H}.
\]
The scalar $\eps m_\eps$ cancels in this conjugation. The continuum
operator is
\begin{equation}\label{eq:bulk-tilted-H}
 H^\kappa=e^{\kappa(\phi+\xi)}H_{\JT}e^{-\kappa(\phi+\xi)}
 =H_{\JT}+2\kappa(\partial_\phi+\partial_\xi)-2\kappa^2.
\end{equation}
It is defined by the closed sectorial form with domain $D(\mathcal E)$.
Indeed the first-order part satisfies, for every $\delta>0$,
\[
 |2\kappa\langle f,(\partial_\phi+\partial_\xi)f\rangle|
 \le\delta\mathcal E(f)+C_{\delta,\kappa}\|f\|_2^2.
\]
The sectorial form theorem \cite{Kato1995} gives an $m$-sectorial
operator after a scalar shift, and hence a strongly continuous analytic
semigroup. Its kernel, first on compactly supported functions, is
$e^{\kappa(z_1+z_2-z'_1-z'_2)}K_t(z,z')$, where $K_t$ is the kernel
of $e^{-tH_{\JT}}$. Heat-kernel domination extends this kernel operator
to $L^2$, and identifies it with $e^{-tH^\kappa}$.

\begin{lemma}[Uniform tilted bounds]\label{lem:bulk-tilted-bounds}
For $\nu=(\nu_1,\nu_2)\in\RR^2$ and $k\ge0$,
\begin{equation}\label{eq:bulk-Schur}
 \|e^{\nu\cdot z_\eps}P_\eps^k e^{-\nu\cdot z_\eps}\|_{2\to2}
 \le\left(\frac{\cosh(\eps\nu_1)+\cosh(\eps\nu_2)}2\right)^k,
 \qquad z_\eps=(\phi_n,\xi_\chi).
\end{equation}
The discrete forms of $4\eps^{-2}(I-P_\eps^\kappa)$ are uniformly
sectorial after a scalar shift, for $\kappa$ in compact sets.
\end{lemma}
\begin{proof}
Each matrix entry of $P_\eps$ is bounded by the corresponding entry
of the simple nearest-neighbor averaging operator on $\ZZ^2$; killing
at $n=0$ can only decrease a positive kernel. The row and column sums
of its conjugate are bounded by the factor in
\eqref{eq:bulk-Schur}. Schur's test and multiplication prove the
bound for every power.

For the form estimate, group an edge with its reverse. The symmetric
part of the perturbation contains $\cosh(\kappa\eps)-1$, and is
bounded by $C_\kappa\|F\|^2$ after multiplication by $4/\eps^2$.
The antisymmetric part is a sum of terms of the form
$w_{n+1}(\overline F_nF_{n+1}-\overline F_{n+1}F_n)$, with the
analogous free edges. Subtracting the equal diagonal product and
applying Cauchy--Schwarz with the edge weights in
\eqref{eq:bulk-form} bounds this sum by
$C\eps\mathcal E_\eps(F)^{1/2}\|F\|$.
Since $\sinh(\kappa\eps)=O_\kappa(\eps)$, Young's inequality gives
\[
 |\mathcal E_\eps^\kappa(F,F)-\mathcal E_\eps(F,F)|
 \le\delta\mathcal E_\eps(F)+C_{\delta,\kappa}\|F\|^2.
\]
This establishes the uniform sectorial estimate without requiring an
unweighted gradient bound near the lattice wall.
\end{proof}

\begin{theorem}[Tilted transfer-power convergence]\label{thm:bulk-tilted}
For every fixed $\kappa\in\RR$, $f\in L^2(\RR^2)$ and $T<\infty$,
\begin{equation}\label{eq:bulk-tilted-convergence}
 \sup_{0\le t\le T}
 \|J_\eps(P_\eps^\kappa)^{\lfloor4t/\eps^2\rfloor}\Pi_\eps f
            -e^{-tH^\kappa}f\|_2\longrightarrow0.
\end{equation}
In particular $\mathcal H_\lambda=H^{-\lambda/2}$ in
\eqref{eq:intro-amplitude}.
\end{theorem}
\begin{proof}
It suffices first to take compactly supported $f$. On any fixed output
box, the conjugating multipliers and their inverses are bounded and
converge uniformly to their continuum values. Theorem~\ref{thm:bulk-powers}
applied to $e^{-\kappa(\phi+\xi)}f$, together with convergence of the
cell-average multipliers, therefore gives convergence on that box.

We control its complement before removing the box. Fix $a>0$ and a
coordinate direction $\pm e_j$. Conjugate once more by
$e^{\pm a z_{\eps,j}}$. On $\{\pm z_{\eps,j}>R\}$ this gives,
by \eqref{eq:bulk-Schur},
\[
 \|\mathbf1_{\{\pm z_{\eps,j}>R\}}
 J_\eps(P_\eps^\kappa)^k\Pi_\eps f\|_2
 \le C e^{-a(R-R_0)}e^{C_{a,\kappa}T}\|f\|_2,
 \quad k\le4T/\eps^2,
\]
where $R_0$ bounds the support of $f$ and cell-edge errors are absorbed
in $C$. The same estimate follows for the continuum kernel from
$0\le K_t(z,z')\le(4\pi t)^{-1}e^{-|z-z'|^2/(4t)}$ and Schur's
test. Summing the four directional bounds, then sending $R\to\infty$,
proves global convergence, uniformly in $t\le T$.
Finally \eqref{eq:bulk-Schur} with $\nu=(\kappa,\kappa)$ gives a
uniform operator bound on this time interval; the continuum has the
same bound. Density extends the result to every $L^2$ input.
No spectral projection for the nonself-adjoint tilted operator is used.

For the resolvent, put $\tau=\eps^2/4$ and
$H_\eps^\kappa=\tau^{-1}(I-P_\eps^\kappa)$. For $z>2\kappa^2$ and
sufficiently small $\eps$,
\[
 (H_\eps^\kappa+z)^{-1}
 =\tau\sum_{j\ge0}(1+\tau z)^{-j-1}(P_\eps^\kappa)^j.
\]
Indeed, \eqref{eq:bulk-Schur} gives
$\|P_\eps^\kappa\|\le\cosh(\eps\kappa)\le e^{2\kappa^2\tau}$ and
$\tau^{-1}\log(1+\tau z)\to z$, so the tails in $j\tau$ are uniformly
exponentially small. Between $J_\eps$ and $\Pi_\eps$, the sums on bounded
time intervals converge strongly by \eqref{eq:bulk-tilted-convergence}.
The limit of the full sum is therefore
$\int_0^\infty e^{-zt}e^{-tH^\kappa}\dd t=(H^\kappa+z)^{-1}$.
\end{proof}

\begin{corollary}[Finite products and the bulk infinitesimal limit]
\label{cor:bulk-products}
Finite ordered products of the embedded tilted powers converge strongly
to the corresponding finite products of continuum semigroups. In
addition, the local consistency estimate gives, for every
$f\in C_c^\infty(\RR^2)$,
\[
 J_\eps\frac{T_q}{4c_\infty}\Pi_\eps f
 =J_\eps\Pi_\eps f-\frac{\eps^2}{4}H_{\JT}f+o_{L^2}(\eps^2).
\]
\end{corollary}
\begin{proof}
The identity on the core is \eqref{eq:bulk-core}. For products,
$\Pi_\eps J_\eps=I$ on the lattice space. Strong convergence and
uniform operator bounds allow a telescoping argument for each finite
product. This assertion concerns $L^2$ inputs; it makes no claim about
pairing two unbounded boundary distributions.
\end{proof}


\section{Boundary vectors, alternating modes, and EOW wavefunctions}
\label{sec:boundary}
The goal of this section is to determine the boundary data of the
transfer limit, including the topology in which the limit holds. This is
Step~5 of Part~III of Subsection~\ref{subsec:proof-ideas}. The boundary
recurrence has two roots, a positive root $q^u$ and a negative root
$-q^r$, and we keep both. The main results are
Theorem~\ref{thm:boundary-distributions}, which proves convergence of the
normalized boundary functionals on smooth test functions, a uniform bound
in a weighted Sobolev norm, and the sharp criterion for a derivative-free
bound, and Proposition~\ref{prop:boundary-spectral}, which computes the
spectral wavefunction and identifies the EOW brane parameter.

In Subsection~\ref{subsec:boundary-coefficients} we compute the boundary
coefficients exactly and split them into a smooth and an alternating
edge (Lemmas~\ref{lem:boundary-exact} and~\ref{lem:boundary-two-edge}).
In Subsection~\ref{subsec:boundary-distributions} we prove
Theorem~\ref{thm:boundary-distributions}. In
Subsection~\ref{subsec:boundary-spectral} we compute the spectral
wavefunction. The longer coefficient estimates are given in
Supplement~\ref{S-sec:supp-boundary}. The same wavefunction is the boundary
factor of the finite-size contour formula of Section~\ref{sec:qcontour}
(Remark~\ref{rem:aw-structure}).

\subsection{Exact coefficients and their two edges}
\label{subsec:boundary-coefficients}
In this subsection we solve the boundary recurrence exactly and expand its
solution by partial fractions. The positive root gives a slowly varying
edge and the negative root an edge that alternates in sign.

Let $\mathfrak d=\sqrt{1-q}\,a$ and
$\mathfrak e=\sqrt{1-q}\,a^\dagger$, so
$\mathfrak d\mathfrak e-q\mathfrak e\mathfrak d=1-q$.
The left boundary equation is
\begin{equation}\label{eq:boundary-relation}
 \langle W|[\mathfrak e+CD\mathfrak d-(C+D)I]=0,
 \qquad\langle W|0\rangle=1.
\end{equation}
The right equation is
$[\mathfrak d+AB\mathfrak e-(A+B)I]|V\rangle=0$ with
$\langle0|V\rangle=1$.

\begin{lemma}[Exact boundary coefficients]\label{lem:boundary-exact}
For $\mathsf R_n(x,y;q)=\sum_{j=0}^n\qbin{n}{j} x^jy^{n-j}$,
\begin{equation}\label{eq:boundary-coefficients}
 W_n=\frac{\mathsf R_n(C,D;q)}{\sqrt{(q;q)_n}},\qquad
 V_n=\frac{\mathsf R_n(A,B;q)}{\sqrt{(q;q)_n}}.
\end{equation}
These are the unique formal boundary vectors with the prescribed zeroth
coefficient. Their normalized generating function is
\begin{equation}\label{eq:boundary-gf}
 \sum_{n\ge0}\frac{\mathsf R_n(x,y;q)}{(q;q)_n}z^n
 =\frac1{(xz,yz;q)_\infty}
 \quad (|xz|,|yz|<1).
\end{equation}
\end{lemma}
\begin{proof}
Applying \eqref{eq:boundary-relation} to $|n\rangle$ gives
$\sqrt{1-q^{n+1}}W_{n+1}+CD\sqrt{1-q^n}W_{n-1}=(C+D)W_n$.
For $v_n=\sqrt{(q;q)_n}W_n$, this becomes
\[
 v_{n+1}=(C+D)v_n-CD(1-q^n)v_{n-1},\qquad v_0=1,
\]
with the negative-index term zero. This determines every coefficient.
The $q$-binomial theorem gives \eqref{eq:boundary-gf}; comparison of
coefficients in $F(qz)=(1-xz)(1-yz)F(z)$ gives the same recurrence
for $\mathsf R_n$. The right boundary is identical.
\end{proof}

For $x\in\RR$, $y>0$, set
\begin{equation}\label{eq:boundary-omega}
 \omega_\eps(x,y)=
 \frac{q^{xm_\eps}}{\sqrt{(q;q)_\infty}(-q^{y-x};q)_\infty},
 \qquad
 \zeta_\eps(x,y)=q^{(y-x)m_\eps}
 \frac{(-q^{y-x};q)_\infty}{(-q^{x-y};q)_\infty}.
\end{equation}
The $q$-factorial asymptotics give
\begin{equation}\label{eq:boundary-normalizer-asymptotics}
 \omega_\eps(x,y)=2^{y-x-1/2}(2\pi)^{-1/4}
 \eps^{2x+1/4}(1+O(\eps)),\quad
 \zeta_\eps(x,y)=2^{2(x-y)}\eps^{2(y-x)}(1+O(\eps)).
\end{equation}

\begin{lemma}[Two-edge expansion]\label{lem:boundary-two-edge}
For $W_n^{x,y}=\mathsf R_n(q^x,-q^y;q)/\sqrt{(q;q)_n}$ one has
\begin{equation}\label{eq:boundary-two-edge}
 \frac{W_n^{x,y}}{\omega_\eps(x,y)}
 =U_\eps^{x,y}(\phi_n)+(-1)^n\zeta_\eps(x,y)V_\eps^{x,y}(\phi_n).
\end{equation}
On each compact interval, $U_\eps^{x,y}\to e^{-x\phi}$ and
$V_\eps^{x,y}\to e^{-y\phi}$ with error $O(\eps)$ in every fixed
finite-difference order. For every $\kappa\in(0,1)$ these functions
and their fixed-order differences have uniformly at most exponential
growth on $\phi\ge-\kappa\log\eps^{-1}$. Globally,
\begin{equation}\label{eq:boundary-envelope}
 |W_n^{x,y}/\omega_\eps(x,y)|\le C\eps^{-K}e^{K(\phi_n)_+}
\end{equation}
for constants depending only on $x,y$.
\end{lemma}
\begin{proof}
An exact partial-fraction expansion of \eqref{eq:boundary-gf} at the
positive poles $q^{-x-j}$ and negative poles $-q^{-y-j}$ gives the two
terms in \eqref{eq:boundary-two-edge}. The ratio of the $j$-th residue
contribution to the leading one is bounded by
$[q^{n+1}/(1-q)]^j$. On a compact soft-edge window this is
$O(\eps)^j$, and on the stated moving window it is
$O(\eps^{1-\kappa})^j$. Finite differences introduce only polynomial
factors in $j$. The recurrence in Lemma~\ref{lem:boundary-exact}
gives a global bound $|W_n^{x,y}|\le C e^{C\eps n}$, which yields
\eqref{eq:boundary-envelope}. Supplement~\ref{S-sec:supp-boundary}
proves the partial fractions, their normal convergence, and each of
these uniform estimates explicitly.
\end{proof}

\subsection{Distributional convergence and the optimal zero-order criterion}
\label{subsec:boundary-distributions}
In this subsection we prove that the normalized boundary functionals
converge on the test space $\Sexp$, and we determine exactly which norms
control them uniformly. The challenge is the alternating edge: its
relative size $\zeta_\eps$ may diverge, but it is killed by finite
differences.

Define the Fr\'echet space
\begin{equation}\label{eq:boundary-test-space}
\begin{gathered}
 \Sexp=\{f\in C^\infty(\RR^2):p_{m,k}(f)<\infty
                         \text{ for all }m,k\in\Nzero\},\\
 p_{m,k}(f)=\sum_{|\alpha|\le k}
 \|e^{m(|\phi|+|\xi|)}\partial^\alpha f\|_2.
\end{gathered}
\end{equation}
All real exponential boundary functions define continuous functionals on
this space. With the homogeneous free-coordinate convention, put
\begin{align}\label{eq:boundary-functionals}
 L_\eps(F)&=\frac{\eps}{\omega_\eps(u,r)}\sum_{n,\chi}W_nF_{n,\chi},&
 R_\eps(F)&=\frac{\eps}{\omega_\eps(v,s)}\sum_{n,\chi}V_nF_{n,\chi},\notag\\
 \langle u|f\rangle&=\int_{\RR^2}e^{-u\phi}f(\phi,\xi)\dd\phi\dd\xi,&
 \langle f|v\rangle&=\int_{\RR^2}e^{-v\phi}f(\phi,\xi)\dd\phi\dd\xi.
\end{align}
For finite-support lattice vectors use
\begin{equation}\label{eq:boundary-Sobolev}
 \|F\|_{\rho,M,\eps}
 =\sum_{j=0}^M\|e^{\rho(|\phi|+|\xi|)}
                   J_\eps\nabla_{\eps,\phi}^jF\|_2,
 \qquad\nabla_{\eps,\phi}F_{n,\chi}
 =\frac{F_{n+1,\chi}-F_{n,\chi}}\eps.
\end{equation}
The vector is extended by zero beyond its finite support when taking
differences; differences crossing the support boundary are retained.

\begin{theorem}[Boundary convergence and uniform continuity]
\label{thm:boundary-distributions}
For all real $u,v$ and all $r,s>0$, the functionals
\eqref{eq:boundary-functionals} satisfy
\[
 L_\eps(\Pi_\eps f)\to\langle u|f\rangle,
 \qquad R_\eps(\Pi_\eps f)\to\langle f|v\rangle,
 \qquad f\in\Sexp.
\]
For integers $M_L>2(u-r)_+$ and $M_R>2(v-s)_+$, there exists
$\rho_*<\infty$ such that, whenever $\rho>\rho_*$,
\begin{equation}\label{eq:boundary-uniform}
 |L_\eps(F)|\le C\|F\|_{\rho,M_L,\eps},\qquad
 |R_\eps(F)|\le C\|F\|_{\rho,M_R,\eps}
\end{equation}
uniformly for sufficiently small $\eps$. The left estimate can hold
with $M_L=0$ and a nonzero limiting functional if and only if $r\ge u$;
the right criterion is $s\ge v$.
\end{theorem}
\begin{proof}
We give the left argument. Choose a smooth cutoff which is zero for
$\phi\le-\kappa\log\eps^{-1}$ and one for
$\phi\ge-\kappa\log\eps^{-1}+1$, with uniformly bounded derivatives.
The global envelope and weighted Cauchy--Schwarz bound the complementary
wall contribution by $C\eps^{\kappa\rho-K}$ times the zero-order
weighted norm, after increasing $K$ to absorb exponential growth.
Choose $\rho$ large enough to make this bounded.

On the cutoff part use \eqref{eq:boundary-two-edge}. The smooth edge
is uniformly bounded by weighted Cauchy--Schwarz. For the alternating
edge, extend the cutoff sequence by zero to $\ZZ$. Repeated summation
by parts gives the exact identity
\[
 \sum_{n\in\ZZ}(-1)^n g_n
 =2^{-M}\sum_{n\in\ZZ}(-1)^n(1-\mathsf S)^Mg_n,
 \qquad (\mathsf Sg)_n=g_{n+1}.
\]
The discrete Leibniz rule, Lemma~\ref{lem:boundary-two-edge}, and
$1-\mathsf S=-\eps\nabla_{\eps,\phi}$ give the upper bound
\[
 C\eps^M|\zeta_\eps(u,r)|\,\|F\|_{\rho,M,\eps}.
\]
Differences of the cutoff are supported in the same moving wall strip
and satisfy the preceding wall bound after increasing $\rho$.
Since $\eps^M\zeta_\eps=O(\eps^{M+2(r-u)})$, this proves
\eqref{eq:boundary-uniform}.

For $f\in C_c^\infty$, the smooth edge in
$L_\eps(\Pi_\eps f)$ is a Riemann sum for $\int e^{-u\phi}f$.
Every fixed number of alternating summations costs a factor $\eps$,
so the alternating edge vanishes by choosing $M>2(u-r)_+$.
Cell averaging is uniformly bounded from a continuous weighted Sobolev
seminorm to \eqref{eq:boundary-Sobolev}: this follows from Jensen's
inequality and writing a difference quotient as an average of a
derivative. Approximation by $C_c^\infty$ in
\eqref{eq:boundary-test-space} and \eqref{eq:boundary-uniform} prove
the limit for every $f\in\Sexp$.

If $r\ge u$, the alternating coefficient is bounded, and no summation
by parts is needed. Conversely, for $r<u$, take a smooth nonnegative
function $\psi$ supported in a fixed box and put
$F_{n,\chi}=c_\eps\eps(-1)^n\psi(\phi_n,\xi_\chi)$, normalizing
its weighted zero-order norm to one. The smooth edge pairs to $o(1)$,
whereas the alternating edge pairs to
$\zeta_\eps(u,r)(c+o(1))$ with $c>0$ after a suitable choice of
$\psi$. This diverges. A scalar normalization with the same nonzero
smooth limit is asymptotic to a nonzero constant multiple of the one
used here, so it cannot remove this divergence. The right argument is
identical.
\end{proof}

\begin{remark}[The free zero mode and a trace distribution]\label{rem:boundary-volume}
For a translation-invariant kernel on a finite free-coordinate torus,
$M^{-1}\langle\mathbf1|A|\mathbf1\rangle
=\langle\mathbf1|A|0\rangle$, since all column sums agree. Applied
coefficientwise to the oscillator part, this explains the per-unit-volume
notation. On the infinite line we define that notation by one free
coordinate pinned and the other integrated, not by an infinite integral
divided formally by infinity. A right boundary functional with the free
coordinate itself pinned converges to $e^{-v\phi}\dd\phi\otimes\delta_0$
with its corresponding normalization. It requires a trace norm and cannot
be bounded on weighted $L^2(\RR^2)$. The homogeneous individual
functionals in Theorem~\ref{thm:boundary-distributions} use a different,
explicitly stated zero-mode convention.
\end{remark}

\subsection{Spectral normalization and the brane parameter}
\label{subsec:boundary-spectral}
In this subsection we compute the boundary functional on the generalized
eigenfunctions of the oscillator, that is, in the continuous $q$-Hermite
basis, and take its limit at the positive spectral edge. This identifies
the EOW parameter.

\begin{proposition}[Boundary wavefunction and its continuum limit]
\label{prop:boundary-spectral}
In the continuous $q$-Hermite basis, for $|C|,|D|<1$,
\begin{equation}\label{eq:boundary-wavefunction}
 \Psi_{C,D}(e^{i\theta})
 =\sum_{n\ge0}\frac{\mathsf R_n(C,D;q)H_n(\cos\theta\mid q)}{(q;q)_n}
 =\frac{(CD;q)_\infty}
 {(Ce^{i\theta},Ce^{-i\theta},De^{i\theta},De^{-i\theta};q)_\infty}.
\end{equation}
For $(C,D)=(q^x,-q^y)$ define
\begin{equation}\label{eq:boundary-spectral-normalizer}
 \mathfrak n_\eps(x,y)
 =\frac{(q;q)_\infty^2(1-q)^{2-2x}(-q^y;q)_\infty^2}
 {(-q^{x+y};q)_\infty}.
\end{equation}
Then
\begin{equation}\label{eq:boundary-Gamma-limit}
 \mathfrak n_\eps(x,y)\Psi_{q^x,-q^y}(e^{i\eps p})
 \longrightarrow\Gamma(x+ip)\Gamma(x-ip).
\end{equation}
The convergence is locally uniform away from the poles, with
meromorphic interpretation when the defining series is not convergent.
For $x>0$, this is twice the Kontorovich--Lebedev transform of
$e^{-x\phi}\dd\phi$.
\end{proposition}
\begin{proof}
The continuous $q$-Hermite Poisson kernel \cite[Ch.~7]{GasperRahman2004}
gives \eqref{eq:boundary-wavefunction} by writing
$C=te^{i\theta_0}$, $D=te^{-i\theta_0}$ and continuing the polynomial
identity in $C,D$. The numerator $(CD;q)_\infty$ is fixed by $W_0=1$
and must not be omitted. Absolute convergence on compact subsets of
$|C|,|D|<1$ also follows from the polynomial coefficient bounds.

Since $q=e^{-\eps}$, the definition of the $q$-Gamma function gives
\[
 \mathfrak n_\eps(x,y)\Psi_{q^x,-q^y}(e^{i\eps p})
 =\Gamma_q(x+ip)\Gamma_q(x-ip)
 \frac{(-q^y;q)_\infty^2}
 {(-q^{y+ip},-q^{y-ip};q)_\infty}.
\]
The last ratio tends to one by the negative-$q$-factorial asymptotic
in Supplement~\ref{S-sec:supp-boundary}; $\Gamma_q\to\Gamma$ locally
uniformly off the poles. Finally, with $z=2e^{-\phi/2}$,
\begin{equation}\label{eq:boundary-Mellin}
 \int_\RR e^{-x\phi}K_{2ip}(2e^{-\phi/2})\dd\phi
 =\tfrac12\Gamma(x+ip)\Gamma(x-ip),\qquad x>0.
\end{equation}
This is the single-Bessel Mellin integral. Okuyama's EOW state has
parameter $a=q^{\mu+1/2}$ and limiting spectral factor
$\Gamma(\mu+\tfrac12\pm ip)$ \cite{Okuyama2023}. Comparing with
\eqref{eq:boundary-Gamma-limit} proves \eqref{eq:intro-EOW}.
\end{proof}

\begin{remark}[What the boundary theorem does and does not pair]
The estimates above prove convergence of single boundary distributions.
They do not license arbitrary pairings of two elements of $\Sexp'$.
Section~\ref{sec:contour} defines the required amplitudes by positive
Brownian integrals in their convergent domain and by a unique entire
regularization outside it. This avoids any unproved assumption that
positive-time smoothing makes every boundary pairing finite.
\end{remark}


\section{Liouville amplitudes and the nested contour formula}
\label{sec:contour}
The goal of this section is to prove Theorems~\ref{thm:main-amplitude},
\ref{thm:main-contour} and~\ref{thm:main-dictionary}. We identify the
Hamiltonian and the contour representations directly, with the same
propagation time and the same height normalization. This completes
Part~I and the continuum half of Part~II of
Subsection~\ref{subsec:proof-ideas}.

The argument has four moves. We first integrate the Liouville zero mode,
which proves Theorem~\ref{thm:main-amplitude} and also determines the
domain in which the boundary amplitude is a genuine integral. We then
evaluate the amplitude spectrally in a convergent chamber, where it
becomes a Barnes integral over vertical lines. The complete contour
construction outside the chamber is given in
Supplement~\ref{S-sec:supp-contours}; its holomorphy theorem and the entire
Brownian numerator give the continuation to all boundary parameters.
Finally we compare the Barnes integral with the finite-size formula of
Section~\ref{sec:qcontour}.

In Subsection~\ref{subsec:zero-mode} we prove the zero-mode identity
(Proposition~\ref{prop:zero-mode}) and Theorem~\ref{thm:main-amplitude}.
In Subsection~\ref{subsec:barnes-chamber} we define the Barnes integral,
state its well-definedness (Proposition~\ref{prop:contour-holomorphy}) and
evaluate it in the chamber (Proposition~\ref{prop:chamber-evaluation}).
In Subsection~\ref{subsec:barnes-continuation} we prove
Theorem~\ref{thm:main-contour}. In Subsection~\ref{subsec:dictionary} we
prove Theorem~\ref{thm:main-dictionary}. The spectral normalizations are
those of Theorem~\ref{lem:KL}.

\subsection{The zero mode and the meaning of a boundary amplitude}
\label{subsec:zero-mode}
In this subsection we write the amplitude as an actual integral and
integrate its noncompact zero mode. The challenge is that the zero mode
is not damped by propagation, so the boundary amplitude is finite only
for $u+v>0$.

Let $K_t$ be the Feynman--Kac kernel of $H_{\JT}$ on $\RR^2$.
We define the per-unit-volume amplitude in
\eqref{eq:intro-amplitude} by integrating the initial Liouville
coordinate $\phi_0=a$, pinning $\xi_0=0$, integrating the terminal
coordinates, and multiplying the endpoint factors $e^{-ua}$ and
$e^{-v\phi_L}$. The inserted tilt on the $i$-th interval is
$e^{\lambda_i(\mathsf h_i-\mathsf h_{i-1})}$.
Translation invariance in $\xi$ makes this the same free-coordinate
normalization as Remark~\ref{rem:boundary-volume}. Equivalently, for
real parameters for which the integral is finite,
\begin{equation}\label{eq:amplitude-Brownian}
 \mathcal A_L^{(d)}(u,v;\lambda)
 =e^{\frac14\sum_i\tau_i\lambda_i^2}
 \int_\RR e^{-(u+v)a}
 \EE_0\!\left[e^{-e^{-a}A_L-vX(L)
                   +\frac12\sum_i\lambda_i\Delta_iX}\right]\dd a,
\end{equation}
where $X$ is Brownian motion of variance $2$ started from zero.
This equation is a definition by an actual integral, not a distribution
paired formally with another distribution.

\begin{proposition}[Exact zero-mode integration]\label{prop:zero-mode}
For $\Re(u+v)>0$ and complex $\lambda$, the integral in
\eqref{eq:amplitude-Brownian} is absolutely convergent and
\begin{equation}\label{eq:amplitude-N}
 \mathcal A_L^{(d)}(u,v;\lambda)
 =\Gamma(u+v)N_L^{(d)}(u,v;\lambda).
\end{equation}
For real $u,v,\lambda$ with $u+v\le0$, the positive integral is
infinite.
\end{proposition}
\begin{proof}
The free Brownian coordinate in \eqref{eq:intro-H} has variance $2$;
its contribution to the height is one half of that coordinate. Its
independent increments therefore give
$\exp(\frac14\sum_i\tau_i\lambda_i^2)$.
Write the interacting coordinate as $\phi=a+X$. For each path put
$r=e^{-a}$. Then
\[
 \int_\RR e^{-(u+v)a-e^{-a}A_L}\dd a
 =\int_0^\infty r^{u+v-1}e^{-rA_L}\dd r
 =\Gamma(u+v)A_L^{-u-v}.
\]
Absolute convergence and Fubini follow by replacing parameters by their
real parts and applying Proposition~\ref{prop:entire}.
Lemma~\ref{lem:gaussian-decomposition} now gives
\eqref{eq:amplitude-N}. For real $u+v\le0$, the last positive
$r$-integral diverges at zero for every Brownian path; Tonelli's theorem
proves divergence of the amplitude.
\end{proof}

\begin{definition}[Regularized boundary amplitude]\label{def:regularized-amplitude}
The regularized amplitude is the unique entire continuation of
$\mathcal A_L^{(d)}/\Gamma(u+v)$ from $\Re(u+v)>0$.
By Proposition~\ref{prop:zero-mode} and Proposition~\ref{prop:entire}
it exists and equals $N_L^{(d)}$ everywhere. This definition fixes the
regularization; no finite part or subtraction can be chosen independently.
\end{definition}

This proves Theorem~\ref{thm:main-amplitude}. It also shows exactly why
positive-time smoothing cannot replace the zero-mode argument: the
Liouville potential vanishes as $a\to+\infty$, so propagation does not
regularize a nonintegrable common translation of both endpoints.

\begin{remark}[The zero mode at finite size]\label{rem:finite-zero-mode}
The zero mode has an exact finite-size counterpart. In the random-walk
expansion \eqref{eq:walk-expansion} of the Enaud--Derrida matrix products,
the starting index of the walk plays the role of $a$, and the sum over it is
$J_P(u+v)$. A Riemann-sum estimate gives $h_qJ_P(s)\approx\Gamma(s)M^{-s}$
for $s>0$, with $n^{-1}\sum_iq^{S_i}$ in the role of $A_L$. This is the
finite-size form of the identity
$\int_\RR e^{-(u+v)a-e^{-a}A_L}\dd a=\Gamma(u+v)A_L^{-u-v}$ in the proof of
Proposition~\ref{prop:zero-mode}. For $u+v\le0$ both the finite-size sum
and the continuum integral diverge. Division by $\Gamma_q(u+v)$, and by
$\Gamma(u+v)$ respectively, removes the divergence and gives entire
functions. After including the normalization and walk weights in
\eqref{eq:walk-H}, Theorem~\ref{thm:asep-limit-all}(ii) gives
\[
 \mathcal H_{N,d}\longrightarrow N_L^{(d)}
 =\mathcal A_{L,\mathrm{reg}}^{(d)}
\]
locally uniformly in $(u,v,\lambda)$. The regularization of
Definition~\ref{def:regularized-amplitude} is therefore already present at
finite size.
\end{remark}

\subsection{The Barnes integral and its convergent chamber}
\label{subsec:barnes-chamber}
In this subsection we define the Barnes integral and evaluate it in a
chamber of real parameters where all contours can be taken to be
vertical. The spectral calculus uses the Kontorovich--Lebedev transform
and the two Mellin vertices of Theorem~\ref{lem:KL}: the single-Bessel
vertex gives the two EOW factors and the double-Bessel vertex gives the
transition factors between consecutive tilts.

Let $\delta_i=\lambda_i-\lambda_{i+1}$, $1\le i<d$. Define
\begin{equation}\label{eq:contour-Xi}
\begin{aligned}
 \Xi_{u,v}^{(d)}(w;\lambda,x)
 &=e^{\frac14\sum_i \tau_i(\lambda_i^2+w_i^2)}
       \prod_{i=1}^d\frac1{\Gamma(w_i)\Gamma(-w_i)}\\
 &\quad\times\prod_{\epsilon=\pm1}
       \Gamma\!\left(u+\frac{\lambda_1+\epsilon w_1}{2}\right)
       \Gamma\!\left(v-\frac{\lambda_d+\epsilon w_d}{2}\right)\\
 &\quad\times\prod_{i=1}^{d-1}\prod_{\epsilon,\epsilon'=\pm1}
       \Gamma\!\left(\frac{-\delta_i+\epsilon w_i+\epsilon'w_{i+1}}2\right).
\end{aligned}
\end{equation}
Every reciprocal Gamma factor is the entire reciprocal Gamma function.
The regular nonresonant parameter domain is
\begin{equation}\label{eq:contour-domain}
 \mathscr B^{(d)}=\left\{(u,v,\lambda)\in\CC^{d+2}:
 \begin{array}{l}
 2u+\lambda_1\notin-\Nzero,\quad
 2v-\lambda_i\notin-\Nzero\ (1\le i\le d),\\
 \delta_i\notin\Nzero\ (1\le i<d),\quad u+v\notin-\Nzero
 \end{array}\right\}.
\end{equation}
The integral $\mathcal J$ is \eqref{eq:intro-J}, with the recursively
separating contours of Supplement~\ref{S-sec:supp-contours}. For $d=1$
all transition products are empty.

\begin{proposition}[Contour well-definedness]\label{prop:contour-holomorphy}
At every point of $\mathscr B^{(d)}$ an admissible family exists.
The resulting $\mathcal J$ is independent of that family and is
holomorphic on $\mathscr B^{(d)}$. If
\begin{equation}\label{eq:vertical-chamber}
 \Re(2u+\lambda_1)>0,\quad \Re(2v-\lambda_d)>0,
 \quad\Re\delta_i<0\ (i<d),
\end{equation}
all contours may be taken to be the upward imaginary axis.
\end{proposition}
\begin{proof}
The complete proof is given in Supplement~\ref{S-sec:supp-contours},
incorporating the contour integral analysis. Its ingredients are as follows.
At each step the pole strings are one-sided arithmetic progressions.
The exclusions in \eqref{eq:contour-domain} separate the strings and
prevent a collision at the next level. A uniform Borel separator
construction gives measurable contours with controlled real part,
clearance and parametrization. Their pulled-back integrand is bounded
by a polynomial times
$\exp(-\frac18\sum_i\tau_i s_i^2+C\sum_i|s_i|)$.
Descending integration in the last variable shows that its genuine
poles propagate from the right boundary; apparent transition pinches
are removed by the reciprocal-Gamma zeros. The one-variable residue
comparison then proves independence of all contour choices. Locally
fixed contours and the same Gaussian majorant prove holomorphy.
Under \eqref{eq:vertical-chamber}, every left pole has negative real
part and every right pole has positive real part, proving the last
assertion directly. The supplement supplies the precise side
assignments and the full arguments, rather than an unspecified contour
deformation.
\end{proof}

\begin{proposition}[Evaluation in the real vertical chamber]
\label{prop:chamber-evaluation}
For real parameters with
$-2u<\lambda_1<\cdots<\lambda_d<2v$,
\begin{equation}\label{eq:chamber-identity}
 \mathcal J_{u,v}^{(d)}(\lambda;x)
 =\Gamma(u+v)N_L^{(d)}(u,v;\lambda)
 =\mathcal A_L^{(d)}(u,v;\lambda).
\end{equation}
\end{proposition}
\begin{proof}
Let $a=u+v$, $b=v-\lambda_d/2$, $c=u+\lambda_1/2$.
Then $a,b,c,-\delta_i>0$. Integration of the independent Gaussian
coordinate gives
\begin{equation}\label{eq:reduced-N}
 N_L^{(d)}=e^{\frac14\sum_i\tau_i\lambda_i^2}
 \EE_0\!\left[A_L^{-a}
      e^{\frac12\sum_{i<d}\delta_iX(x_i)-bX(L)}\right].
\end{equation}
For $r>0$, the kernel of the Brownian generator $\partial_x^2$
killed at rate $re^{-x}$ is, by Theorem~\ref{lem:KL},
\begin{equation}\label{eq:FK-KL-kernel}
 q_t^{(r)}(x,y)=\frac1{\pi^2}\int_0^\infty
 e^{-t\tau^2/4}K_{i\tau}(2\sqrt r e^{-x/2})
 K_{i\tau}(2\sqrt r e^{-y/2})\tau\sinh(\pi\tau)\dd\tau.
\end{equation}
Mellin inversion of the negative power and the Markov property turn
$\Gamma(a)$ times the expectation in \eqref{eq:reduced-N} into
\[
 \int_0^\infty r^{a-1}\int_{\RR^d}
 \prod_{i=1}^d q_{\tau_i}^{(r)}(y_{i-1},y_i)
 \prod_{i<d}e^{\delta_i y_i/2}e^{-by_d}
 \dd y_1\cdots\dd y_d\dd r,\qquad y_0=0.
\]
Insert \eqref{eq:FK-KL-kernel}. The terminal integral is
\[
 \int_\RR e^{-by}K_{i\tau}(2\sqrt r e^{-y/2})\dd y
 =\tfrac12r^{-b}\Gamma(b+i\tau/2)\Gamma(b-i\tau/2).
\]
At an intermediate point, the product identity in
\eqref{eq:Bessel-Mellin} gives
\[
 \int_\RR e^{\delta y/2}
 K_{i\tau}(2\sqrt r e^{-y/2})K_{i\tau'}(2\sqrt r e^{-y/2})\dd y
 =\frac{r^{\delta/2}}{4\Gamma(-\delta)}
   \prod_{\epsilon,\epsilon'=\pm1}
       \Gamma\!\left(\frac{-\delta+i\epsilon\tau+i\epsilon'\tau'}2\right).
\]
After these integrations the power of $r$ is $c-1$, and
\[
 \int_0^\infty r^{c-1}K_{i\tau}(2\sqrt r)\dd r
 =\tfrac12\Gamma(c+i\tau/2)\Gamma(c-i\tau/2).
\]
Every interchange is justified absolutely: use
$|K_{i\tau}(z)|\le K_0(z)$, evaluate the same spatial Mellin
integrals with order zero, and bound the remaining spectral factors
by
\[
 \prod_i\int_0^\infty e^{-\tau_i\tau^2/4}\tau\sinh(\pi\tau)\dd\tau<\infty.
\]

There are two endpoint factors $1/2$ and $d-1$ intermediate factors
$1/4$. Combined with $\pi^{-2d}$ from the kernels, the constant on
$(0,\infty)^d$ is $(4\pi^2)^{-d}$.
Use $1/[\Gamma(i\tau)\Gamma(-i\tau)]
=\tau\sinh(\pi\tau)/\pi$ and evenness in every spectral variable.
Writing the $i$-th spectral variable as $\rho_i$ and setting $w_i=i\rho_i$ gives exactly $(8\pi i)^{-d}$ in
\eqref{eq:intro-J} and the integrand \eqref{eq:contour-Xi}.
This proves the first equality; Proposition~\ref{prop:zero-mode}
proves the second.
\end{proof}

\subsection{Continuation, resonances, and the direct comparison}
\label{subsec:barnes-continuation}
In this subsection we extend the chamber identity to the whole
nonresonant domain and then, after division by $\Gamma(u+v)$, to all
parameters. The tools are the identity theorem on the connected domain
$\mathscr B^{(d)}$ and the entireness of the Brownian numerator.

\begin{theorem}[Entire regularized contour formula]\label{thm:contour-complete}
On $\mathscr B^{(d)}$,
\begin{equation}\label{eq:contour-N}
 \mathcal J_{u,v}^{(d)}(\lambda;x)
 =\Gamma(u+v)N_L^{(d)}(u,v;\lambda).
\end{equation}
Thus $\widehat{\mathcal J}:=\mathcal J/\Gamma(u+v)$ has a unique
entire extension to $\CC^{d+2}$, and for every real $u,v$,
\begin{equation}\label{eq:contour-all-real}
 \EE^{u,v}e^{\sum_i\lambda_i\Delta_iH}
 =\frac{\widehat{\mathcal J}_{u,v}^{(d)}(\lambda;x)}
 {\widehat{\mathcal J}_{u,v}^{(1)}(0;L)}
 =\frac{N_L^{(d)}(u,v;\lambda)}{Z_L(u,v)}.
\end{equation}
Every complex $\lambda$ is allowed, including coincident or zero
$\lambda_i$. On $u+v>0$, the same value is the normalized,
unregularized Liouville amplitude in
\eqref{eq:intro-amplitude}.
\end{theorem}
\begin{proof}
Both sides of \eqref{eq:contour-N} are holomorphic on
$\mathscr B^{(d)}$, by Propositions~\ref{prop:entire} and
\ref{prop:contour-holomorphy}. The complement of this domain is a
locally finite union of complex affine hyperplanes, so the domain is
connected: a complex line joining two of its points meets only
finitely many excluded hyperplanes near the joining segment, and small
detours avoid those intersections. The real chamber of
Proposition~\ref{prop:chamber-evaluation} contains a real product box
inside a complex polydisc. Applying the one-variable identity theorem
successively to the coordinates shows equality on that polydisc, and
connectedness gives equality on the entire domain.

The right-hand side of \eqref{eq:contour-N}, divided by
$\Gamma(u+v)$, is the entire function $N_L^{(d)}$. This proves
existence and uniqueness of the asserted extension. At real boundary
parameters its one-point zero-tilt value is strictly positive, by
Proposition~\ref{prop:entire}. Division gives
\eqref{eq:contour-all-real}; the Hamiltonian identification follows
from \eqref{eq:amplitude-N}.
\end{proof}

\begin{corollary}[Explicit values at a zero-mode resonance]
\label{cor:contour-resonance}
If $u+v=-n$, $n\in\Nzero$, then
\begin{equation}\label{eq:contour-residue}
 N_L^{(d)}(u,v;\lambda)
 =2(-1)^nn!\Res_{z=0}
          \mathcal J_{u+z,v+z}^{(d)}(\lambda;x),
\end{equation}
where the meromorphic continuation from
\eqref{eq:contour-N} is used. Equivalently, at every parameter,
$\widehat{\mathcal J}$ is the approach-independent limit of
$\mathcal J/\Gamma(u+v)$ through nonresonant points.
\end{corollary}
\begin{proof}
Use $\Gamma(-n+2z)=(-1)^n/(2n!z)+O(1)$ and the entireness of
$N_L^{(d)}$. The residue can vanish for a complex observable. For real boundary
parameters, the one-point normalization is nonzero because $Z_L(u,v)>0$.
\end{proof}

Corollary~\ref{cor:contour-resonance} writes the value at a resonance as a
residue of the meromorphic continuation. At real parameters the entire
function can also be evaluated on the imaginary axis. When $u$ or $v$
becomes negative, poles of the Gamma factors cross the imaginary axis, and
they contribute explicit residue terms. For $(x)_n=x(x+1)\cdots(x+n-1)$ the
result for the normalization is as follows.

\begin{proposition}[Evaluation on the imaginary axis by residues]
\label{prop:residue-evaluation}
Let $u,v\in\RR$ with $u,v\notin-\Nzero$, put $s=u+v$, and assume that every
term on the right side below is finite. Then
\begin{equation}\label{eq:residue-denominator}
 Z_L(u,v)=\frac1{8\pi i\,\Gamma(s)}\int_{i\RR}e^{\frac L4w^2}\,
 \frac{\Gamma\bigl(u\pm\frac w2\bigr)\Gamma\bigl(v\pm\frac w2\bigr)}
      {\Gamma(\pm w)}\,\dd w
 +\sum_{(h,h')}\ \sum_{\substack{n\in\Nzero\\ \varrho=-h-2n>0}}
 \frac{e^{L\varrho^2/4}\,\Gamma\bigl(\frac{h'+\varrho}2\bigr)\,(s)_n}
      {n!\,\Gamma(\varrho)\,(1+\varrho)_n},
\end{equation}
where $(h,h')$ runs over the ordered pairs $(2u,2v)$ and $(2v,2u)$, counted
twice if $u=v$, and $1/\Gamma(s)$ is the value at $s$ of the entire function
$1/\Gamma$. At the remaining real points $Z_L(u,v)$ is the limit of the
right side along points where the hypotheses hold. If $s=-m$ with
$m\in\Nzero$, the integral vanishes, only the terms with $n\le m$ are
nonzero, and \eqref{eq:residue-denominator} is a finite expression for
$Z_L(u,v)=\EE_{\BM}[A_L^me^{-vX(L)}]$.
\end{proposition}
\begin{proof}
By Theorem~\ref{thm:contour-complete}, $Z_L(u,v)=N_L^{(1)}(u,v;0)$ is the
entire continuation of the Barnes integral \eqref{eq:intro-J} with $d=1$
and $\lambda=0$, divided by $\Gamma(u+v)$; on the chamber $u,v>0$ its
contour is the imaginary axis. The formula is
Proposition~\ref{S-w-prop:denominator}, which moves the parameters out of
the chamber and collects the residues of the poles that cross the
imaginary axis.
\end{proof}

The corresponding expansions of $N_L^{(d)}(u,v;\lambda)$ for $d\ge2$ and real
$\lambda_1<\cdots<\lambda_d$, which contain the residues of both boundary
families and of the transition factors, are
Propositions~\ref{S-w-prop:prefix} and~\ref{S-w-prop:bilateral}. At
$u+v\in-\Nzero$ they are finite sums without integrals, and at $u+v=0$ they
reduce to the Gaussian transform of Proposition~\ref{prop:reflection}.

\begin{remark}[Comparison with the continuous dual Hahn formula]
\label{rem:CDH-comparison}
The Brownian and continuous dual Hahn descriptions are identified by the
Markov-process duality in \cite{BrycKuznetsovWangWesolowski2023}; the
stationary transform in the fan region is the one constructed in
\cite{CorwinKnizel2021}. Proposition~\ref{prop:chamber-evaluation}
exhibits their common Gamma-product spectral integral in the present
normalization. In particular the Bessel vertex is
$\prod\Gamma/(4\Gamma(2a))$ and the Plancherel measure is
$4p\sinh(2\pi p)\dd p/\pi^2$. Keeping both constants is necessary
for the direct equality \eqref{eq:contour-N}. This comparison is an
identity of stationary observables, not an identification of a
probability on interval paths with a measure on a projective quotient.
\end{remark}

\subsection{From the Askey--Wilson formula to the Barnes integral}
\label{subsec:dictionary}
In this subsection we prove Theorem~\ref{thm:main-dictionary}. Parts (i)
and (ii) are statements about exponents and are proved here. Part (iii)
is a bookkeeping of $q$-Gamma functions, and its proof is given in
Supplement~\ref{S-sec:supp-dictionary}. Part (iv) is obtained by passing
through the probability law.

Throughout, $q=e^{-\eps}$ with $\eps>0$. For real $x$ one has
\begin{equation}\label{eq:dict-exponents}
 q^x\in\Qq\iff x\in-\Nzero,\qquad -q^x\notin\Qq,
\end{equation}
since $\Qq=\{e^{\eps j}:j\in\Nzero\}\subset(0,\infty)$.

\begin{proof}[Proof of Theorem~\ref{thm:main-dictionary}(i)]
With $(A,B,C,D)=(q^v,-q^s,q^u,-q^r)$, the standing conditions $A,C\ge0$ and
$-1<B,D\le0$ hold because $r,s>0$. By \eqref{eq:dict-exponents}, the
hypotheses $A^2,C^2,AC,ABCD\notin\Qq$ are equivalent to
$2v,2u,u+v,u+v+r+s\notin-\Nzero$. With $t_i=q^{-\lambda_i/2}$ and
$\lambda\in\RR^d$, the conditions \eqref{eq:intro-t-condition} read as
follows: $t_i^2/t_{i+1}^2=q^{-\delta_i}$, so the first condition is
$\delta_i\notin\Nzero$; $C^2/t_1^2=q^{2u+\lambda_1}$ and
$D^2/t_1^2=q^{2r+\lambda_1}$; $CD/t_1^2=-q^{u+r+\lambda_1}$ is never in
$\Qq$; $A^2t_i^2=q^{2v-\lambda_i}$ and $B^2t_i^2=q^{2s-\lambda_i}$; and
$ABt_i^2=-q^{v+s-\lambda_i}$ is never in $\Qq$. Collecting the conditions,
those involving only $u,v,\lambda$ are $2u+\lambda_1,2v-\lambda_i,u+v\notin-\Nzero$
and $\delta_i\notin\Nzero$, which define $\mathscr B^{(d)}$, together with
$2u,2v\notin-\Nzero$, which with $u+v\notin-\Nzero$ define
$(u,v,0)\in\mathscr B^{(1)}$. The remaining conditions are
\eqref{eq:intro-negative-exclusions}. None of them depends on $\eps$.
\end{proof}

\begin{proof}[Proof of Theorem~\ref{thm:main-dictionary}(ii)]
Let $x\in\RR$. Since $e^{\eps w/2}=q^{x+j}=e^{-\eps(x+j)}$ if and only if
$w\in-2x-2j+(4\pi i/\eps)\ZZ$, we have
\[
 \{w:e^{\eps w/2}\in S_q(q^x)\}=\mathsf S^-(-2x)+\tfrac{4\pi i}\eps\ZZ,
 \qquad
 \{w:e^{\eps w/2}\in S_q^\vee(q^x)\}=\mathsf S^+(2x)+\tfrac{4\pi i}\eps\ZZ,
\]
and, since $-1=e^{\eps(2\pi i/\eps)/2}$,
$\{w:e^{\eps w/2}\in S_q(-q^x)\}=\mathsf S^-(-2x)+\tfrac{2\pi i}\eps(2\ZZ+1)$.
Now, for $z_i=e^{\eps w_i/2}$,
\[
 C/t_1=q^{u+\lambda_1/2},\qquad At_i=q^{v-\lambda_i/2},\qquad
 \frac{t_iz_i}{t_{i+1}}=q^{(-\delta_i-w_i)/2},\qquad
 \frac{t_i}{t_{i+1}z_i}=q^{(-\delta_i+w_i)/2}.
\]
The displayed identities, applied
with $x=u+\lambda_1/2$, $x=v-\lambda_i/2$ and $x=(-\delta_i\mp w_i)/2$
(the last ones hold verbatim for complex $x$), give the asserted strings
$\mathsf S^-(-2u-\lambda_1)$, $\mathsf S^-(\lambda_i-2v)$ and
$\mathsf S^-(\delta_i\pm w_i)$, and their reciprocal counterparts
$\mathsf S^+(2u+\lambda_1)$, $\mathsf S^+(2v-\lambda_i)$ and
$\mathsf S^+(-\delta_i\mp w_i)$. These are the left and right strings
$\mathsf L_1,\mathsf Q^\pm_i,\mathsf L_{i+1},\mathsf R_{i+1}$ of
Definition~\ref{S-ct:def:open-kpz-pole-data}. The points of $\mathcal P_i$ are
$z_i=\pm q^{(\delta_i-j)/2}$ and $z_i=\pm q^{(-\delta_i+j)/2}$, whose
preimages are $\{-\delta_i+j,\delta_i-j\}+(2\pi i/\eps)\ZZ$. After the periods are dropped, these give the
transition part of the collision set $\mathsf P_i$ of the Barnes construction,
unless $\delta_i\in\Nzero$ or both $i=d-1$ and $2v-\lambda_d\in-\Nzero$.
In those cases the two moving strings with the same sign of $z$, or the
two terminal boundary strings, collide for every $z$, so $\mathsf P_i=\CC$.
Otherwise, at the final transition, the remaining collision strings are the separately
propagated right-boundary strings. The
strings attached to $B=-q^s$ and $D=-q^r$ have the form $S_q(-q^x)$ with
real $x$, and are carried to points on the lines
$\Im w\in(2\pi/\eps)(2\ZZ+1)$.

Finally, let $\Gamma$ be a Jordan contour that winds once around $0$, and
let $\widetilde\Gamma$ be its preimage under $w\mapsto e^{\eps w/2}$. Since
$\Gamma$ winds once around $0$, $\widetilde\Gamma$ is a simple curve
invariant under translation by $4\pi i/\eps$. The preimage of the
interior of $\Gamma$, with $0$ removed, contains a left half-plane, and the
preimage of the exterior contains a right half-plane. Hence placing a
string inside $\Gamma$ corresponds to placing its preimage on the left of
$\widetilde\Gamma$.
\end{proof}

\begin{proof}[Proof of Theorem~\ref{thm:main-dictionary}(iv)]
By part~(i), the hypotheses of Theorem~\ref{thm:main-qcontour} hold for
 every sufficiently large $N$, since $N\min_i\tau_i/L>1$ ensures strict cuts. Since $2(\mathcal N_N(k_i)-\mathcal N_N(k_{i-1}))
=h_N(k_i)-h_N(k_{i-1})+m_i$ and $t_i=e^{\eps_N\lambda_i/2}$,
\[
 \prod_{i=1}^dt_i^{2(\mathcal N_N(k_i)-\mathcal N_N(k_{i-1}))}
 =e^{\frac{\eps_N}2\sum_i\lambda_im_i}
 \exp\Bigl\{\sum_{i=1}^d\lambda_i\bigl(H_N^{\rm step}(x_i)-H_N^{\rm step}(x_{i-1})\bigr)\Bigr\},
\]
because $H_N^{\rm step}(x_i)=H_N(Lk_i/N)=\eps_Nh_N(k_i)/2$. Hence
Theorem~\ref{thm:main-qcontour} gives
\[
 e^{-\frac{\eps_N}{2}\sum_i\lambda_im_i}
 \frac{\mathcal J_{q_N}[m](t)}{\mathcal J_{q_N}[N](1)}
 =\EE_{\mu_N}\Bigl[\exp\Bigl\{\sum_{i=1}^d\lambda_i\bigl(H_N^{\rm step}(x_i)-H_N^{\rm step}(x_{i-1})\bigr)\Bigr\}\Bigr].
\]
In both regimes of Theorem~\ref{thm:asep-limit}, $H_N$ converges in law to
$\PP^{u,v}$. The bound $\|H_N-H_N^{\rm step}\|_\infty\le\eps_N/2$ gives
the same finite-dimensional limits for $H_N^{\rm step}$, and
Lemma~\ref{lem:asep-bounds} gives uniform integrability of these
exponential observables, as in the proof of Theorem~\ref{thm:asep-limit}.
The right side therefore converges to
$N_L^{(d)}(u,v;\lambda)/Z_L(u,v)$, which equals
$\widehat{\mathcal J}^{(d)}_{u,v}(\lambda;x)/\widehat{\mathcal J}^{(1)}_{u,v}(0;L)$
by Theorem~\ref{thm:contour-complete}.
\end{proof}

\begin{remark}[What part (iv) does and does not use]
\label{rem:dictionary-scope}
Part (iv) identifies the limit of the normalized finite-size contour
formula, but it does not prove convergence of the individual integrals
$\mathcal J_{q_N}[m](t)$ after the normalization of part~(iii). Such a
statement would follow from part~(iii) if the contours admitted lifts converging locally in piecewise
$C^1$ to admissible Barnes contours, with an integrable majorant for
the normalized pullbacks over a full vertical period $4\pi/\eps$; we do not prove such a majorant. Conversely, part~(iii)
shows that the constant $K_\eps$ and the factor $4^n$ cancel in the ratio,
which is consistent with part~(iv).
\end{remark}


\section{Interval reparametrizations and exact cutting rules}
\label{sec:reparam}
The goal of this section is to turn the stationary gap law into a
probability measure on increasing reparametrizations of the interval, and
to determine its conditional structure. This is Step~1 of Part~IV of
Subsection~\ref{subsec:proof-ideas}, and it proves the first assertion of
Theorem~\ref{thm:main-length}. The pushforward is an exact change of
measurable coordinates, so no infinite-dimensional Lebesgue Jacobian
appears (Theorem~\ref{thm:interval-pushforward}). We also prove a cutting
rule with the state variables that actually close under concatenation
(Theorem~\ref{thm:cutting}). This replaces a length-only gluing rule by an
explicit augmented Markov construction.

In Subsection~\ref{subsec:reparam-map} we define the map and compute the
densities. In Subsection~\ref{subsec:reparam-conditional} we compute the
conditional laws on subintervals and prove the cutting rule. In
Subsection~\ref{subsec:reparam-observables} we record a determining class
of observables and the integrability of bilocal observables.

\subsection{The map and its probability densities}\label{subsec:reparam-map}
In this subsection we show that the map from gaps to
reparametrizations is a homeomorphism, and that the endpoint and area
weights become explicit functions of the endpoint derivatives.

Let $P_{\sigma,L}$ be Brownian motion of variance $\sigma^2>0$ on
$C_0([0,L],\RR)$. Write
\begin{equation}\label{eq:reparam-objects}
 A_x=\int_0^xe^{\eta(s)}\dd s,\qquad A=A_L,\quad
 B=\int_0^Le^{2\eta(s)}\dd s,\qquad (\Theta\eta)(x)=A_x/A.
\end{equation}
Let $\mathcal D_L$ be the space of $C^1$ maps $\varphi:[0,L]\to[0,1]$
with $\varphi(0)=0$, $\varphi(L)=1$ and $\varphi'>0$, in the
$C^1$ topology. Define $\mathrm{MS}_{\sigma,L}=\Theta_\#P_{\sigma,L}$.
For $S=u+v$ put
\begin{equation}\label{eq:reparam-gap-laws}
 dQ^0_{u,v}=\frac{A^{-S}e^{v\eta(L)}}{Z^0_{u,v}}dP_{\sigma,L},
 \qquad
 dQ^-_{u,v}=\frac{A^{-S}e^{v\eta(L)-cB/A^2}}{Z^-_{u,v}}dP_{\sigma,L},
 \quad c=\frac{2\pi^2}{\sigma^2}.
\end{equation}
When $\sigma^2=2$, $Q^0_{u,v}$ is exactly the gap marginal of
Definition~\ref{def:twolayer}. Both normalizations are strictly positive
and finite for all real parameters: the Brownian maximum controls the
area and endpoint factors, and $0<e^{-cB/A^2}\le1$.

\begin{theorem}[Exact interval pushforward]\label{thm:interval-pushforward}
$\Theta:C_0([0,L],\RR)\to\mathcal D_L$ is a homeomorphism with inverse
\begin{equation}\label{eq:reparam-inverse}
 \eta(x)=\log\varphi'(x)-\log\varphi'(0).
\end{equation}
The measures $\nu^0_{u,v}=\Theta_\#Q^0_{u,v}$ and
$\nu^-_{u,v}=\Theta_\#Q^-_{u,v}$ have densities
\begin{align}\label{eq:reparam-densities}
 d\nu^0_{u,v}(\varphi)
 &=\frac{\varphi'(0)^u\varphi'(L)^v}{Z^0_{u,v}}
          d\mathrm{MS}_{\sigma,L}(\varphi),\notag\\
 d\nu^-_{u,v}(\varphi)
 &=\frac{\varphi'(0)^u\varphi'(L)^v}{Z^-_{u,v}}
 e^{-\frac{2\pi^2}{\sigma^2}\int_0^L\varphi'^2}
          d\mathrm{MS}_{\sigma,L}(\varphi).
\end{align}
In the spectral brane notation \eqref{eq:intro-EOW}, the endpoint factor
is $\varphi'(0)^{\mu_u+1/2}\varphi'(L)^{\mu_v+1/2}$.
\end{theorem}
\begin{proof}
A continuous gap gives a positive continuous derivative
$\varphi'=e^\eta/A$ and the required endpoint values. Conversely,
\eqref{eq:reparam-inverse} is continuous, vanishes at zero and has
exponential integral $1/\varphi'(0)$; applying $\Theta$ recovers
$\varphi$. Uniform convergence of gaps gives uniform convergence of
the derivatives and maps. Convergence in $C^1$ to a positive-derivative
map gives uniform convergence of the logarithms, proving continuity of
the inverse.

Pointwise,
\begin{equation}\label{eq:reparam-exact-identities}
 \varphi'(0)=A^{-1},\qquad\varphi'(L)=e^{\eta(L)}A^{-1},\qquad
 \int_0^L\varphi'^2=B/A^2.
\end{equation}
Consequently $A^{-u-v}e^{v\eta(L)}=\varphi'(0)^u\varphi'(L)^v$.
Pushing these identities forward proves \eqref{eq:reparam-densities},
including the normalization constants. The reference measure on
reparametrizations is the pushforward Brownian measure itself. There is
therefore no separate infinite-dimensional Jacobian to adjust.
\end{proof}

\subsection{Conditional laws and the local potential}
\label{subsec:reparam-conditional}
In this subsection we compute the law of the gap on a subinterval given
the gap outside it. For $S\ne0$ the global factor $A^{-u-v}$ is not a product of
local factors, so the conditional law is not a local Gibbs rule with a
fixed potential. A local exponential potential appears only after a
Mellin variable is added to the state.

\begin{proposition}[Actual subinterval resampling]\label{prop:resampling}
Fix $0<a<b<L$ and condition on the gap outside $(a,b)$.
Relative to the variance-$\sigma^2$ Brownian bridge between the resulting
endpoint values, the conditional density under $Q^0_{u,v}$ is
proportional to
\begin{equation}\label{eq:raw-resampling}
 (A_{\mathrm{out}}+A_{[a,b]})^{-S}.
\end{equation}
Under $Q^-_{u,v}$ it is proportional to
\begin{equation}\label{eq:suppressive-resampling}
 (A_{\mathrm{out}}+A_{[a,b]})^{-S}
 \exp\!\left\{-c\frac{B_{\mathrm{out}}+B_{[a,b]}}
 {(A_{\mathrm{out}}+A_{[a,b]})^2}\right\}.
\end{equation}
For $S>0$, the raw law has the positive augmentation
\begin{equation}\label{eq:Mellin-augmentation}
 \frac1{\Gamma(S)Z^0_{u,v}}
 r^{S-1}e^{-rA+v\eta(L)}\dd r\,dP_{\sigma,L}(\eta),\quad r>0.
\end{equation}
Given $r$ and the exterior path, its conditional bridge weight is
$e^{-r\int_a^be^{\eta}}$. Given the full gap, $r$ is Gamma with
shape $S$ and rate $A$. For $S<0$, no representation of $A^{-S}$
as a positive Laplace transform on $r\ge0$ is possible.
\end{proposition}
\begin{proof}
The reference conditional law is a Brownian bridge by independent
increments. The endpoint $\eta(L)$ is fixed by the exterior, so its
tilt cancels in the conditional normalization. Substitution of the
remaining global factors gives \eqref{eq:raw-resampling} and
\eqref{eq:suppressive-resampling}. All conditional normalizations
are positive and finite almost surely by the integrability of the
original density. Integrating $r$ in \eqref{eq:Mellin-augmentation}
uses the Gamma integral and returns the raw law. The two conditional
statements follow by inspection of this joint density. If $S<0$,
$A^{-S}$ is strictly increasing in $A>0$, whereas a positive Laplace
transform is nonincreasing. This proves the last assertion. At $S=0$
the raw factor is one, corresponding to a point mass at $r=0$.
\end{proof}

Thus neither the raw nor the suppressive law has the fixed bridge weight
$\exp(-\int e^\eta)$ after the global area variable has been integrated
out. The local potential belongs to the augmented law, where its
coefficient is part of the state.

\begin{theorem}[Augmented concatenation and cutting]\label{thm:cutting}
Let $\kappa_t$ be the reference law of
\[
 Z_t=(\eta(t),A_t,B_t),\qquad B_t=\int_0^te^{2\eta(s)}\dd s.
\]
On triples define
\begin{equation}\label{eq:star-product}
 (z,a,b)\star(z',a',b')
 =(z+z',\,a+e^za',\,b+e^{2z}b').
\end{equation}
This product is associative and $\kappa_{t+s}=\kappa_t\star\kappa_s$.
The state process has generator
\begin{equation}\label{eq:augmented-generator}
 \mathcal L_{\mathrm{aug}}
 =\tfrac{\sigma^2}{2}\partial_z^2+e^z\partial_a+e^{2z}\partial_b.
\end{equation}
Writing $G(z,a,b)=a^{-S}e^{vz-cb/a^2}$, the suppressive law is its
terminal tilt. Its transition probabilities are the time-dependent
$h$-transform
\begin{equation}\label{eq:augmented-h-transform}
 P^-_{s,t}(z_*,dz_*')
 =\frac{h_t(z_*')}{h_s(z_*)}P^{\mathrm{aug}}_{t-s}(z_*,dz_*'),
 \quad
 h_t(z_*)=\int G(z_*\star z')\,\kappa_{L-t}(dz').
\end{equation}
These quantities are finite and strictly positive on the reachable
state space for $t<L$, and the formula extends to the initial state
$(0,0,0)$ at time zero.
\end{theorem}
\begin{proof}
Split a Brownian path at time $t$. Its future increments are independent
Brownian motion, and their exponentials are multiplied by $e^{\eta(t)}$
or $e^{2\eta(t)}$ in the two integrals. This proves
\eqref{eq:star-product}, the convolution identity, and associativity;
It\^o's formula gives \eqref{eq:augmented-generator}.
For a state with $a>0$, the remaining total area is bounded below by
$a$. Positive powers of its future area and all endpoint exponential
tilt factors are bounded by exponentials of the future Brownian
maximum, with state-dependent finite constants. If $S\ge0$ the
negative power is instead bounded by $a^{-S}$. The suppressing factor
is at most one. These bounds prove finiteness of $h_t$, and positivity
is immediate. At the initial state use the full Brownian area bound
already proved after \eqref{eq:reparam-gap-laws}.

The reference Markov property gives $P^{\mathrm{aug}}_{t-s}h_t=h_s$.
Thus \eqref{eq:augmented-h-transform} is a probability kernel and its
successive products telescope. The resulting path density is
$G(Z_L)/\EE G(Z_L)$, exactly \eqref{eq:reparam-gap-laws}.
\end{proof}

For completeness the map-level gluing is also explicit. For two anchored
gap pieces, with first endpoint $z_1$ and areas $a_1,a_2$, put
$r=a_1/(a_1+e^{z_1}a_2)$. Their reparametrizations glue as
$r\varphi_1$ on the first interval and
$r+(1-r)\varphi_2$ on the second. The derivatives agree at the join
by \eqref{eq:reparam-exact-identities}. The resulting law is obtained
by weighting the product reference law by $G(Z_1\star Z_2)$.
The area alone does not close this displayed composition: the endpoint
$z_1$ enters the second area and the quadratic functional enters the
suppressive weight. No JT gluing kernel on a single unspecified length
variable is inferred from additivity of a formal action.

\subsection{Observables and measure determination}
\label{subsec:reparam-observables}
In this subsection we record a class of bounded observables that
determines laws on reparametrizations, and we check that the bilocal
observables of the Schwarzian theory are integrable under the interval
laws.

\begin{proposition}[Bounded determining observables and bilocals]
\label{prop:reparam-observables}
The bounded functions
\begin{equation}\label{eq:bounded-observables}
 \varphi\longmapsto
 \exp\!\left\{i\sum_{j=1}^m a_j
       [\log\varphi'(Lr_j)-\log\varphi'(0)]\right\},
 \quad r_j\in\mathbb Q\cap[0,1],\quad a_j\in\RR,
\end{equation}
determine Borel probability measures on $\mathcal D_L$.
For $0\le s<t\le L$ with $t-s<L$ and $\Delta>0$, the circle-form
bilocal evaluated on an interval representative equals
\begin{equation}\label{eq:bilocal-gap}
 \left(\frac{\pi\sqrt{\varphi'(s)\varphi'(t)}}
 {\sin(\pi(\varphi(t)-\varphi(s)))}\right)^{2\Delta}
 =\left(\frac{\pi e^{(\eta(s)+\eta(t))/2}}
 {A\sin(\pi A^{-1}\int_s^te^{\eta(r)}\dd r)}\right)^{2\Delta}.
\end{equation}
Every finite product of such fixed, nondegenerate bilocals is integrable
under both laws in \eqref{eq:reparam-densities}.
\end{proposition}
\begin{proof}
Through \eqref{eq:reparam-inverse}, \eqref{eq:bounded-observables}
is the characteristic function of finite collections of evaluations of
a continuous gap. Rational-time evaluations generate the Borel
sigma-field of $C_0([0,L])$, and characteristic functions determine
finite-dimensional distributions. The homeomorphism of
Theorem~\ref{thm:interval-pushforward} proves measure determination.
Substitution gives \eqref{eq:bilocal-gap}. Let $S_\eta=\|\eta\|_\infty$
and $m=\min(t-s,L-t+s)>0$. The two complementary area fractions
are at least $(m/L)e^{-2S_\eta}$. Since
$\sin(\pi r)\ge2\min(r,1-r)$ for $0\le r\le1$, the bilocal is
bounded by $[\pi e^{4S_\eta}/(2m)]^{2\Delta}$.
Brownian exponential-maximum bounds with the endpoint and area tilt
prove integrability of every finite product. The pair $(s,t)=(0,L)$
is excluded because its denominator is zero.
\end{proof}


\section{The exact length law and its asymptotics}\label{sec:length}
The goal of this section is to compute the full law of
$\ell=\pi\int_0^Le^\eta$ under the suppressive interval measure, and so to
complete the proof of Theorem~\ref{thm:main-length}. This is Steps~2
and~3 of Part~IV of Subsection~\ref{subsec:proof-ideas}. The main result
is Theorem~\ref{thm:length-exact}. No conditional Laplace principle and no
unspecified fluctuation determinant are needed.

The computation has three moves. A Bessel time change turns the two
exponential functionals into an inverse-square clock and a quadratic
functional of a two-dimensional Bessel process, and a killed Bessel
kernel gives the joint density of the area and the endpoint with the
thermal weight. Integrating the endpoint then gives the normalized length
density and its complete small-length prefactor. Finally, an independent
variational calculation gives a second determination of the exponential
rate.

In Subsection~\ref{subsec:length-HW} we recall the Hartman--Watson kernel
and prove the Bessel identity that we need. In
Subsection~\ref{subsec:length-joint} we compute the weighted joint law of
area and endpoint. In Subsection~\ref{subsec:length-density} we prove the
exact density and its expansion. In Subsection~\ref{subsec:length-var} we
solve the variational problem.

\subsection{The Hartman--Watson kernel}\label{subsec:length-HW}
In this subsection we fix the normalization of the Hartman--Watson
function, prove that all its Mellin moments are finite, and state the
killed Bessel kernel with a harmonic potential.

We use the Hartman--Watson function in the normalization of
\cite[Section~2 and Appendix~A]{MatsumotoYor2005}:
\begin{equation}\label{eq:HW-definition}
 \vartheta(r,t)=\frac{r e^{\pi^2/(2t)}}{\sqrt{2\pi^3t}}
 \int_0^\infty e^{-z^2/(2t)-r\cosh z}
       \sinh z\sin(\pi z/t)\dd z,\qquad r,t>0.
\end{equation}
It is nonnegative and has Laplace transform
\begin{equation}\label{eq:HW-Laplace}
 \int_0^\infty e^{-\nu^2t/2}\vartheta(r,t)\dd t=I_\nu(r),
 \qquad\nu\ge0.
\end{equation}
These are Brownian exponential-functional identities, not assumptions
about a JT correspondence.

\begin{lemma}[All Mellin moments]\label{lem:HW-moments}
For every fixed $t>0$, every $j\in\Nzero$, and every real $v$,
\begin{equation}\label{eq:HW-bounds}
 \vartheta(r,t)\le C_{j,t}r^{j+1}\quad(0<r\le1),\qquad
 \vartheta(r,t)\le C_tre^{-r}\quad(r\ge1),
\end{equation}
and
\begin{equation}\label{eq:HW-Mellin}
 0<M_v(t):=\int_0^\infty r^{2v-1}\vartheta(r,t)\dd r<\infty.
\end{equation}
\end{lemma}
\begin{proof}
For every positive integer $m$, Gaussian Fourier integration gives
\[
 \int_0^\infty e^{-z^2/(2t)}\sinh(mz)\sin(\pi z/t)\dd z=0;
\]
the factor obtained is $\sin(m\pi)$. Each
$\sinh z\cosh^h z$ is a finite linear combination of such
$\sinh(mz)$. In \eqref{eq:HW-definition} one may therefore subtract
any Taylor polynomial of $e^{-r\cosh z}$ without changing the
integral. The order-$j$ remainder is bounded by
$(r\cosh z)^j/j!$. The resulting Gaussian integral is finite,
proving the small-$r$ bound. The large-$r$ bound follows from
$\cosh z\ge1$. These estimates prove finiteness of every Mellin
moment. Finally the Brownian joint-density identity in
\cite[Theorem~4.1]{MatsumotoYor2005} implies
$\int_0^\infty e^{-r}\vartheta(r,t)\dd r/r=(2\pi t)^{-1/2}$.
Thus the nonnegative function is not zero almost everywhere, which
proves strict positivity.
\end{proof}

\begin{lemma}[Bessel harmonic-oscillator kernel]\label{lem:Bessel-oscillator}
Let $R$ be a two-dimensional Bessel process started from $r>0$ and put
$T_a=\int_0^aR_s^{-2}\dd s$, $S_a=\int_0^aR_s^2\dd s$.
For $a,\omega>0$,
\begin{align}\label{eq:Bessel-HW}
 &\EE_r[e^{-\omega^2S_a/2};\ T_a\in dt,R_a\in dy]\notag\\
 &\quad=\frac{\omega y}{\sinh(\omega a)}
 e^{-\frac\omega2\coth(\omega a)(r^2+y^2)}
 \vartheta\!\left(\frac{\omega r y}{\sinh(\omega a)},t\right)
 \dd t\dd y.
\end{align}
\end{lemma}
\begin{proof}
The Laplace transform in $t$, using \eqref{eq:HW-Laplace}, is
\[
 \frac{\omega y}{\sinh(\omega a)}
 e^{-\frac\omega2\coth(\omega a)(r^2+y^2)}
 I_\nu\!\left(\frac{\omega ry}{\sinh(\omega a)}\right)\dd y.
\]
This is the kernel of
$\frac12\partial_r^2+\frac1{2r}\partial_r
 -\nu^2/(2r^2)-\omega^2r^2/2$.
Indeed the ground-state multiplier
$g(r)=r^\nu e^{-\omega r^2/2}$ transforms this operator, after the
constant shift $\omega(\nu+1)$, to the radial
Ornstein--Uhlenbeck generator
$\frac12\partial_r^2+[(\nu+1/2)/r-\omega r]\partial_r$.
The ordinary Bessel transition density gives the displayed kernel by
time change. The complete calculation and localization justification
are included in Supplement~\ref{S-sec:supp-length}. Uniqueness of the
Laplace transform of finite positive measures proves
\eqref{eq:Bessel-HW}.
\end{proof}

\subsection{The weighted joint law}\label{subsec:length-joint}
In this subsection we compute the joint density of the exponential area
and the endpoint under the thermal weight. The difficulty is that the
coefficient of the weight depends on the area itself.

\begin{proposition}[Area--endpoint density]\label{prop:area-endpoint}
Let $\tau=\sigma^2L/4$. The finite measure
\[
 \EE_{\sigma,L}[e^{-2\pi^2B/(\sigma^2A^2)};\ A\in da,\eta(L)\in dx]
\]
has density
\begin{equation}\label{eq:area-endpoint-density}
 k_L(a,x)=\frac{\pi}{2a\sinh\pi}
 \exp\!\left\{-\frac{2\pi\coth\pi}{\sigma^2a}(1+e^x)\right\}
 \vartheta\!\left(\frac{4\pi e^{x/2}}{\sigma^2a\sinh\pi},\tau\right).
\end{equation}
\end{proposition}
\begin{proof}
For standard Brownian motion $\beta$ let
$U_t=\int_0^te^{2\beta_s}\dd s$ and
$V_t=\int_0^te^{4\beta_s}\dd s$. Lamperti's time change identifies
$e^{\beta_{T_a}}$ with a two-dimensional Bessel process started from
one, with $U_{T_a}=a$, $V_{T_a}=S_a$, and
$\dd T_a=R_a^{-2}\dd a$. Change variables pathwise from $t$ to
$a=U_t$ in an integral against a nonnegative test function, then use
Lemma~\ref{lem:Bessel-oscillator}. The substitution $y=e^b$ gives
\begin{align}\label{eq:standard-area-endpoint}
 &\EE[e^{-\omega^2V_t/2};U_t\in da,\beta_t\in db]\notag\\
 &\quad=\frac{\omega}{\sinh(\omega a)}
 e^{-\frac\omega2\coth(\omega a)(1+e^{2b})}
 \vartheta\!\left(\frac{\omega e^b}{\sinh(\omega a)},t\right)
 \dd a\dd b.
\end{align}
The inverse-clock factor $y^{-2}$, the Bessel density factor $y$, and
$dy=y\,db$ cancel. The identity initially holds for almost every $t$;
continuity against compactly supported test functions makes it valid at
every $t>0$.

Use Brownian scaling
$\eta(L)=2\beta_\tau$, $A=4U_\tau/\sigma^2$,
$B=4V_\tau/\sigma^2$. Given $U_\tau=a_0$, the required weight is
$e^{-\pi^2V_\tau/(2a_0^2)}$. Thus in
\eqref{eq:standard-area-endpoint} take $\omega=\pi/a_0$ and set
$a_0=\sigma^2a/4$, $b=x/2$. The Jacobian is $\sigma^2/8$, and
$\omega a_0=\pi$, proving \eqref{eq:area-endpoint-density}.
The area-dependent substitution is legitimate for a common conditional
version: establish \eqref{eq:standard-area-endpoint} for a countable
dense set of $\omega>0$ and use continuity of conditional Laplace
transforms to obtain a simultaneous version.
\end{proof}

\begin{remark}[The reference law]
Replacing the thermal strength $\pi$ by $\alpha>0$ replaces its
hyperbolic occurrences in \eqref{eq:area-endpoint-density} by
$\alpha$. At $\alpha\downarrow0$ the density becomes
\begin{equation}\label{eq:reference-area-endpoint}
 \frac1{2a}e^{-2(1+e^x)/(\sigma^2a)}
 \vartheta\!\left(\frac{4e^{x/2}}{\sigma^2a},\tau\right),
\end{equation}
the scaled Matsumoto--Yor Brownian joint density. This checks the
normalization independently of the boundary tilt.
\end{remark}

\subsection{The normalized density and its complete prefactor}
\label{subsec:length-density}
In this subsection we integrate out the endpoint and the area and obtain
the exact length density, including its normalization and all
corrections at small length.

Set
\begin{equation}\label{eq:length-constants}
 b_*=\frac{4\pi}{\sigma^2\sinh\pi},\qquad
 d_* =\frac{\sigma^2\sinh\pi\cosh\pi}{8\pi},\qquad
 c_*=2\pi\coth\pi,\quad\tau=\frac{\sigma^2L}{4},
\end{equation}
and define
\begin{align}\label{eq:length-transforms}
 \mathcal F_v(z;\tau)&=\int_0^\infty r^{2v-1}e^{-zr^2}
                              \vartheta(r,\tau)\dd r,\qquad z\ge0,\notag\\
 \mathcal I_{u,v}(\tau)&=\int_0^\infty r^{u+v-1}\vartheta(r,\tau)
                         K_{v-u}(\cosh\pi\,r)\dd r.
\end{align}
By Lemma~\ref{lem:HW-moments}, these integrals are finite for every
real $u,v$, and $\mathcal I_{u,v}>0$.

\begin{theorem}[Exact normalized length law]\label{thm:length-exact}
For every $u,v\in\RR$ and $L,\sigma^2>0$,
\begin{equation}\label{eq:length-normalization}
 Z^-_{u,v}=\frac{2\pi}{\sinh\pi}\,b_*^{-u-v}\mathcal I_{u,v}(\tau).
\end{equation}
The density of $\ell=\pi A$ under $Q^-_{u,v}$ is
\begin{equation}\label{eq:length-density}
 m^-_{u,v}(\ell)=
 \frac{(\pi b_*)^{u-v}}{2\mathcal I_{u,v}(\tau)}
 \ell^{v-u-1}e^{-2\pi^2\coth\pi/(\sigma^2\ell)}
 \mathcal F_v(d_*\ell/\pi;\tau),\qquad\ell>0.
\end{equation}
In particular the same density is the law of $\pi/\varphi'(0)$ under
$\nu^-_{u,v}$.
\end{theorem}
\begin{proof}
Multiply \eqref{eq:area-endpoint-density} by $e^{vx}$ and substitute
$r=b_*e^{x/2}/a$. Since $dx=2dr/r$ and
$e^{vx}=(ar/b_*)^{2v}$,
\begin{equation}\label{eq:length-endpoint-integral}
 \int_\RR e^{vx}k_L(a,x)\dd x
 =\frac{\pi}{\sinh\pi}\,b_*^{-2v}
 a^{2v-1}e^{-c_*/(\sigma^2a)}\mathcal F_v(d_*a;\tau).
\end{equation}
Multiplication by $a^{-u-v}$ gives the unnormalized area density.
Tonelli's theorem applies to all the remaining positive factors. The
identity
\[
 \int_0^\infty a^{\nu-1}e^{-\beta/a-\gamma a}\dd a
 =2(\beta/\gamma)^{\nu/2}K_\nu(2\sqrt{\beta\gamma})
 \quad(\beta,\gamma>0,\ \nu\in\RR)
\]
follows by putting $a=\sqrt{\beta/\gamma}\,e^t$ in the integral
representation of $K_\nu$. Apply it with
$\beta=c_*/\sigma^2$, $\gamma=d_*r^2$ and $\nu=v-u$.
The equalities $\beta/d_*=b_*^2$ and
$2\sqrt{\beta d_*}=\cosh\pi$ give
\eqref{eq:length-normalization}. Dividing by this constant and
changing $a=\ell/\pi$ gives \eqref{eq:length-density}, including
its Jacobian $1/\pi$. Finally
$A=1/\varphi'(0)$ by \eqref{eq:reparam-exact-identities}.
\end{proof}

\begin{corollary}[All orders at small length]\label{cor:length-all-orders}
For every fixed integer $J\ge0$,
\begin{align}\label{eq:length-all-orders}
 m^-_{u,v}(\ell)
 &=\frac{(\pi b_*)^{u-v}}{2\mathcal I_{u,v}(\tau)}
 \ell^{v-u-1}e^{-2\pi^2\coth\pi/(\sigma^2\ell)}\notag\\
 &\quad\times\left[\sum_{j=0}^J
 \frac{(-d_*\ell/\pi)^j}{j!}M_{v+j}(\tau)+O(\ell^{J+1})\right].
\end{align}
The leading coefficient in \eqref{eq:intro-length-asymptotic} is
$(\pi b_*)^{u-v}M_v(\tau)/(2\mathcal I_{u,v}(\tau))$, and
\begin{equation}\label{eq:length-rate}
 \lim_{\ell\downarrow0}\sigma^2\ell\log m^-_{u,v}(\ell)
 =-2\pi^2\coth\pi.
\end{equation}
\end{corollary}
\begin{proof}
For $z\ge0$ the Taylor remainder of $e^{-zr^2}$ after order $J$
is at most $z^{J+1}r^{2J+2}/(J+1)!$. Its integral against
$r^{2v-1}\vartheta(r,\tau)dr$ is finite by
Lemma~\ref{lem:HW-moments}. Thus
\[
 \mathcal F_v(z;\tau)=\sum_{j=0}^J\frac{(-z)^j}{j!}M_{v+j}(\tau)
                  +O(z^{J+1}).
\]
Substitute this in \eqref{eq:length-density}.
The leading coefficient is strictly positive, which also proves the
logarithmic limit.
\end{proof}

\begin{proposition}[Correct fixed-length disintegration]
\label{prop:length-disintegration}
Let $p_A$ be the reference density of $A$ and put
$h_v(a)=\EE_{\sigma,L}[e^{v\eta(L)-cB/a^2}\mid A=a]$.
For almost every $a>0$,
\begin{align}\label{eq:length-disintegration}
 Q^-_{u,v}(d\eta\mid A=a)
 &=\frac{e^{v\eta(L)-cB/a^2}}{h_v(a)}
                       P_{\sigma,L}(d\eta\mid A=a),\notag\\
 m^-_{u,v}(\ell)&=\frac1{\pi Z^-_{u,v}}
   (\ell/\pi)^{-u-v}p_A(\ell/\pi)h_v(\ell/\pi).
\end{align}
\end{proposition}
\begin{proof}
Apply conditional expectation to the density in
\eqref{eq:reparam-gap-laws}. The factor $A^{-u-v}$ is constant
under conditioning on $A$. The endpoint and quadratic-functional
weights remain inside the conditional expectation. Regular conditional
probabilities exist on the Polish path space, and positivity and
integrability proved above justify the normalizations.
\end{proof}

\subsection{The independent variational constant}\label{subsec:length-var}
In this subsection we compute the constrained variational constant by a
calibration argument. It gives the same rate as the exact density, by an
independent route.

\begin{theorem}[Constrained small-area variational limit]
\label{thm:variational}
For absolutely continuous paths with $\eta(0)=0$ and square-integrable
derivative, define
\begin{equation}\label{eq:variational-problem}
 J_{\sup}(a)=\inf_{\int_0^Le^\eta=a}
 \left\{\frac12\int_0^L\eta'^2+\frac{2\pi^2}{a^2}\int_0^Le^{2\eta}\right\}.
\end{equation}
Then
\begin{equation}\label{eq:variational-limit}
 \lim_{a\downarrow0}aJ_{\sup}(a)=2\pi\coth\pi.
\end{equation}
The unique half-line minimizing profile with initial value zero and
unit exponential area is
\begin{equation}\label{eq:variational-profile}
 e^{f_*(t)}=
 [1+2\pi\coth\pi\,t+\pi^2\csch^2\pi\,t^2]^{-1},\qquad t\ge0.
\end{equation}
\end{theorem}
\begin{proof}
Under $x=at$ the interval has length $T=L/a$ and the area constraint
is $\int_0^Te^f=1$. Put $\kappa_*=2\pi^2\csch^2\pi$.
The calibration
\[
 \tfrac12f'^2+2\pi^2e^{2f}+\kappa_*e^f
 \ge |f'|\sqrt{4\pi^2e^{2f}+2\kappa_*e^f}
\]
gives the lower bound
$\int_{1/T}^1\sqrt{4\pi^2+2\kappa_*/y}\dd y-\kappa_*$,
which tends to $2\pi\coth\pi$. For the upper bound use
$e^{f_\kappa(t)}=[1+\sqrt{4\pi^2+2\kappa}\,t+\kappa t^2/2]^{-1}$,
choosing $\kappa=\kappa_T$ to enforce the finite-interval area
constraint. Then $\kappa_T\to\kappa_*$ and its energy tends to
the same limit. Equality in the calibration forces the decreasing
first-order equation, whose solution is \eqref{eq:variational-profile}.
Supplement~\ref{S-sec:supp-length} supplies the exact integrals, the
existence of $\kappa_T$, and the full uniqueness argument.
\end{proof}

\begin{remark}[Symmetry and the asymmetric power]
\label{rem:length-symmetry}
Since $K_\nu=K_{-\nu}$, \eqref{eq:length-normalization} is symmetric
in $u,v$. This also follows by Brownian path reversal. The length
variable is not reversal invariant: $\eta^\leftarrow(x)=
\eta(L-x)-\eta(L)$ sends $A$ to $e^{-\eta(L)}A$.
Thus the asymmetric power $v-u-1$ in the density is consistent with a
symmetric partition function. A probability law with asymptotic
$C\ell^{u+v-1}e^{-4\pi/(\sigma^2\ell)}$, $C>0$, cannot equal
\eqref{eq:length-density}, because its logarithmic rate differs from
\eqref{eq:length-rate}. This compares two specified length laws; it
is not a claim about an unspecified gauge-invariant JT length.
\end{remark}


\section{The circle Schwarzian measure and an exact bridge construction}
\label{sec:circle}
The goal of this section is to determine exactly which circle statement
follows from the interval laws, and to prove Theorem~\ref{thm:main-circle}.
This is Step~4 of Part~IV of Subsection~\ref{subsec:proof-ideas}. We first
prove three obstructions to a direct identification: the sign of the
thermal factor, the support of the endpoint derivatives, and the
projective noninvariance of the length
(Proposition~\ref{prop:circle-obstructions}). We then construct the
standard Schwarzian circle measure from the gap conditioned to return to
zero, with every change of measure explicit
(Theorem~\ref{thm:circle-construction}). The construction removes the
endpoint tilt; for $S\ne0$ retaining it would not give a projectively invariant
measure (Proposition~\ref{prop:bridge-parameters}).

In Subsection~\ref{subsec:circle-obstructions} we prove the obstructions.
In Subsection~\ref{subsec:circle-bridge} we condition the gap to return to
zero and remove the remaining area tilt. In
Subsection~\ref{subsec:circle-construction} we add the Schwarzian weight
and the rotation, and identify the result with the measure of
Theorem~\ref{thm:known-Schwarzian}.

\subsection{Obstructions to the direct circle interpretation}
\label{subsec:circle-obstructions}
In this subsection we prove that the interval laws cannot be identified
with the circle Schwarzian measure directly. Each obstruction is an
elementary computation and does not depend on a normalization constant.

\begin{proposition}[Sign, support, and projective length]
\label{prop:circle-obstructions}
The following statements hold for all real $u,v$ and $L,\sigma^2>0$.
\begin{enumerate}
\item For a smooth circle reparametrization written through its
logarithmic derivative, the Schwarzian chain rule gives the enhancing
factor $\exp(+2\pi^2\sigma^{-2}\int_0^L\varphi'^2)$, not the
suppressing factor in \eqref{eq:reparam-densities}.
\item Under either $\nu^0_{u,v}$ or $\nu^-_{u,v}$,
$\varphi'(L)\ne\varphi'(0)$ almost surely. These representatives
therefore do not extend to $C^1$ circle diffeomorphisms by identifying
the endpoints.
\item $\ell(\varphi)=\pi/\varphi'(0)$ is not invariant under the
circle $\PSL(2,\RR)$ action. It is not a function on the projective
quotient without a choice of representatives.
\end{enumerate}
\end{proposition}
\begin{proof}
For (i), use the chain rule
$\{\tan(\pi\varphi),x\}=\{\varphi,x\}+2\pi^2\varphi'^2$.
For a smooth periodic logarithmic derivative
$\eta=\log\varphi'-\log\varphi'(0)$, integration of
$\{\varphi,x\}=\eta''-\frac12\eta'^2$ gives
\begin{equation}\label{eq:circle-action-sign}
 \frac1{\sigma^2}\int_0^L\{\tan(\pi\varphi),x\}\dd x
 =-\frac1{2\sigma^2}\int_0^L\eta'^2\dd x
       +\frac{2\pi^2}{\sigma^2}\int_0^L\varphi'^2\dd x.
\end{equation}
This calculation fixes a sign on smooth paths. The rigorous measure
with this sign is supplied by \cite{BauerschmidtLosevWildemann2024},
not by interpreting derivatives of Brownian paths classically.

Both gap laws in \eqref{eq:reparam-gap-laws} are equivalent to
Brownian motion. Their endpoint has no atom at zero. Since
$\varphi'(L)/\varphi'(0)=e^{\eta(L)}$, this proves (ii).
Post-composition by a smooth circle diffeomorphism multiplies both
endpoint derivatives by the same factor and does not repair the ratio.

For (iii), let $g_c$ be the degree-one lift of the circle projective
map $\tan(\pi g_c(t))=c\tan(\pi t)$, $c>0$, with
$g_c(0)=0$, $g_c(1)=1$. Then $g_c'(0)=g_c'(1)=c$, so
$\ell(g_c\circ\varphi)=\ell(\varphi)/c$ on one projective orbit.
\end{proof}

The first assertion is consistent with the probabilistic definition of
the Schwarzian field theory. Its unquotiented invariant measure has
infinite mass; a finite measure is obtained by division along projective
orbits. Divergence of the unquotiented mass is not a reason to reverse
the sign of the thermal factor. The other two assertions do not depend
on a normalization constant or a spectral convention.

\subsection{Conditioning to a bridge}\label{subsec:circle-bridge}
In this subsection we condition the raw gap law on its endpoint. We need
a version of the conditional law defined at every endpoint value, so that
conditioning on the null event $\{\eta(L)=0\}$ is canonical.

Let $\mathrm{BB}_{\sigma,L}$ be the \emph{probability} law of a
variance-$\sigma^2$ Brownian bridge from zero to zero on $[0,L]$.
For $S=u+v$ define
\begin{equation}\label{eq:bridge-tilt}
 Z^{\mathrm{br}}_S=\EE_{\mathrm{BB}_{\sigma,L}}A^{-S},\qquad
 dQ^{\mathrm{br}}_{u,v}=\frac{A^{-S}}{Z^{\mathrm{br}}_S}
                         d\mathrm{BB}_{\sigma,L}.
\end{equation}
The constant is strictly positive and finite for every real $S$ by
the Brownian-bridge maximum bound.

\begin{lemma}[Canonical endpoint conditioning and untilting]
\label{lem:bridge-conditioning}
The raw gap law $Q^0_{u,v}$ has a weakly continuous version of its
conditional law given $\eta(L)=z$, for all $z\in\RR$. At $z=0$
that version is \eqref{eq:bridge-tilt}. Moreover,
\begin{equation}\label{eq:bridge-untilt}
 Z^{\mathrm{br}}_S A^S\,dQ^{\mathrm{br}}_{u,v}
 =d\mathrm{BB}_{\sigma,L}.
\end{equation}
\end{lemma}
\begin{proof}
Write the reference conditional path as
$\eta_z(x)=b(x)+zx/L$, where $b\sim\mathrm{BB}_{\sigma,L}$.
Its conditional density under $Q^0_{u,v}$ is proportional to
$A(\eta_z)^{-S}$; the factor $e^{vz}$ cancels. On compact $z$-sets,
all these weights are bounded by an exponential of $\|b\|_\infty$
with finite expectation. Dominated convergence gives a positive
continuous normalization and weak continuity against every bounded
continuous path functional. The endpoint density is a strictly
positive Gaussian density multiplied by that normalization and
$e^{vz}/Z^0_{u,v}$, so this is a genuine everywhere-defined continuous
version of the conditional law. Its value at zero is
\eqref{eq:bridge-tilt}. Multiplication of that density by
$Z^{\mathrm{br}}_S A^S$ proves \eqref{eq:bridge-untilt} exactly.
\end{proof}

\subsection{Bridge, enhancement, rotation, and the projective quotient}
\label{subsec:circle-construction}
In this subsection we perform the remaining changes of measure and
identify the result with the enhanced measure
of~\cite{BauerschmidtLosevWildemann2024}.

For $\theta\in[0,1)$ let
\[
 \mathcal P_L(\eta,\theta)(t)
 =\theta+\frac{\int_0^{Lt}e^{\eta(x)}\dd x}{A}\pmod1,
 \qquad t\in\RR/\ZZ.
\]
On the support of $Q^{\mathrm{br}}_{u,v}$ this is a $C^1$ circle
diffeomorphism. Put $\Sigma=\sigma^2L$.

\begin{theorem}[An exact circle construction from the conditioned gap]
\label{thm:circle-construction}
For every real $u,v$, the following sigma-finite measure on
$\Diff^1(\RR/\ZZ)$ is the unquotiented Schwarzian measure in the
Brownian-bridge normalization of \cite{BauerschmidtLosevWildemann2024}:
\begin{equation}\label{eq:circle-construction}
 \widetilde{\mathcal M}_{\Sigma}
 =\frac{Z^{\mathrm{br}}_S}{\sqrt{2\pi\Sigma}}
 (\mathcal P_L)_\#\!\left[
 A^S\exp\!\left\{\frac{2\pi^2B}{\sigma^2A^2}\right\}
 dQ^{\mathrm{br}}_{u,v}(\eta)\dd\theta\right].
\end{equation}
It is $\PSL(2,\RR)$-invariant. Its quotient, defined by disintegration
along Haar measure on projective orbits, is finite and has mass
\begin{equation}\label{eq:circle-partition}
 Z_{\Sch}(\Sigma)=\left(\frac{2\pi}{\Sigma}\right)^{3/2}
                   e^{2\pi^2/\Sigma}.
\end{equation}
After normalization by \eqref{eq:circle-partition}, the quotient is
the standard Schwarzian probability measure. It is independent of
$u,v$. If $S=0$, the untilting factor in
\eqref{eq:circle-construction} is one.
\end{theorem}
\begin{proof}
Substitute \eqref{eq:bridge-untilt} in the right-hand side of
\eqref{eq:circle-construction}. The source measure becomes
\[
 \frac1{\sqrt{2\pi\Sigma}}
 \exp\!\left\{\frac{2\pi^2B}{\sigma^2A^2}\right\}
 d\mathrm{BB}_{\sigma,L}(\eta)\dd\theta.
\]
For $\beta(t)=\eta(Lt)$, Brownian-bridge scaling gives variance
$\Sigma$ on $[0,1]$. If
$\Phi=\mathcal P_L(\eta,\theta)$, then
\[
 \Phi'(t)=\frac{Le^{\eta(Lt)}}{A},\qquad
 \int_0^1\Phi'(t)^2\dd t=\frac{LB}{A^2}.
\]
The exponent is consequently
$2\pi^2\Sigma^{-1}\int_0^1\Phi'^2$.
Also $(2\pi\Sigma)^{-1/2}\mathrm{BB}_{\Sigma,1}$ is precisely the
unnormalized bridge of \cite[Definition~18]{BauerschmidtLosevWildemann2024}.
The map $\beta\mapsto\int_0^te^\beta/\int_0^1e^\beta$, with the
independent rotation, is their equation~(128)--(129). Thus the
constructed measure is exactly their enhanced measure, not merely a
formal expression with the same action. Their Theorem~1 and Section~4
give invariance, existence of the finite quotient, and
\eqref{eq:circle-partition}. All changes on the KPZ side have been
explicitly performed above, proving the theorem.
\end{proof}

\begin{remark}[A quotient is not the ordinary pushforward of an infinite measure]
The projective quotient in Theorem~\ref{thm:circle-construction} is the
quotient measure of \cite{BauerschmidtLosevWildemann2024}, obtained by
factoring out Haar measure along the orbits. It is not the ordinary
pushforward of $\widetilde{\mathcal M}_\Sigma$ by the orbit map.
Using an ordinary pushforward would retain the infinite orbit volume.
\end{remark}

\begin{proposition}[What becomes of the endpoint parameters]
\label{prop:bridge-parameters}
After endpoint conditioning, the raw two-parameter weight depends only
on $S=u+v$. If this weight is retained during circle enhancement and
rotation rather than removed, its density relative to
$\widetilde{\mathcal M}_\Sigma$ is proportional to
$\Phi'(0)^S$. For $S\ne0$ this is not a projectively invariant
density. Thus retaining the bare endpoint power does not give an
invariant Schwarzian measure by the quotient construction used here.
\end{proposition}
\begin{proof}
The first assertion is \eqref{eq:bridge-tilt}. Since
$A=L/\Phi'(0)$, its area factor is
$L^{-S}\Phi'(0)^S$, and $L^{-S}$ is deterministic.
Under post-composition $\Phi\mapsto g\circ\Phi$ the latter density
is multiplied by $g'(\Phi(0))^S$.
Take $g=g_2$ from the proof of
Proposition~\ref{prop:circle-obstructions}. Since $g_2'(0)=2$ and $g_2'$
is continuous, for $S\ne0$ the factor $g_2'(\Phi(0))^S$ differs from one
whenever $\Phi(0)$ lies in an open arc around $0$. Since $\Phi(0)=\theta$
is uniformly distributed under the rotation in
\eqref{eq:circle-construction}, this arc has positive measure. The
density is strictly positive and finite on each path, so it is not
invariant under $g_2$. For $S=0$ it is one and the conditioned law is already the
reference bridge. This proves the precise limitation of the construction;
no claim is made that more general covariant insertions cannot exist.
\end{proof}


\section{Consequences of the correspondence}\label{sec:consequences}
The purpose of this final section is to assemble the identities in the
normalizations in which they have been proved, and to record their
consequences for stationary observables and boundary geometry. In
particular, an operator identity, a regularized amplitude, a finite-size
contour formula, and a circle quotient are not used interchangeably.
Theorem~\ref{thm:assembly} collects the main results. In
Subsection~\ref{subsec:cumulants} we derive the stationary cumulants and
boundary responses, and in Subsection~\ref{subsec:geometric-distinction}
we comment on the difference between the spectral and the geometric
statements.

\begin{theorem}[The resulting correspondence]\label{thm:assembly}
The following statements hold in the notation of this paper.
\begin{enumerate}
\item The stationary open KPZ law exists for all real $u,v$ and its
multipoint transform is the ratio of the entire Brownian numerators
$N_L^{(d)}$. It is also the ratio of regularized Liouville amplitudes and
of regularized Barnes integrals. If $u+v>0$, the Liouville amplitudes in
this ratio are ordinary absolutely convergent boundary integrals.
\item At finite size, the stationary multipoint occupation generating
function of open ASEP is the ratio of nested Askey--Wilson contour
integrals \eqref{eq:intro-aw-J} on the closed range of boundary roots off
the resonance set and for tilts satisfying \eqref{eq:intro-t-condition}, and the matrix side of this formula extends to the
resonances $A^2,C^2,AC\in\Qq$ provided $ABCD\notin\Qq$. At all physical
rates the normalized stationary ratio has a removable continuation. The corresponding height generating function for $t_i\ne0$ is obtained by multiplying
this ratio by $\prod_i t_i^{-m_i}$. Under the scaling
\eqref{eq:intro-scaling} its exclusions, pole strings and integrand
 correspond, as in Theorem~\ref{thm:main-dictionary}, to those of
the Barnes integral with the additional finite-size exclusions \eqref{eq:intro-negative-exclusions}, and in the stationary microscopic regimes of
Theorem~\ref{thm:asep-limit} and under the conditions of Theorem~\ref{thm:main-dictionary}(i) its height-centered ratio converges to the Barnes
ratio.
\item The lifted open-ASEP transfer matrix has the strong bulk Liouville
limit and the boundary-distribution asymptotics of
Sections~\ref{sec:bulk}--\ref{sec:boundary}. In the stationary microscopic
regimes of Theorem~\ref{thm:asep-limit}, the exact normalized transfer
ratios converge to the same stationary transform. For $r=s=1$ this
convergence holds for every $L$ and all real $u,v$, and it identifies the
limit with the two-layer law without the invariance theorem
(Theorem~\ref{thm:asep-limit-all}). The spectral EOW
parameters are $\mu_u=u-1/2$ and $\mu_v=v-1/2$.
\item The stationary gap has the exact endpoint-weighted interval
reparametrization law \eqref{eq:reparam-densities}. Its suppressive
deformation has the exact length density \eqref{eq:length-density}, the
expansion \eqref{eq:length-all-orders}, and the augmented cutting rule
\eqref{eq:star-product}--\eqref{eq:augmented-h-transform}.
\item The direct identification of these interval representatives with
the standard thermal circle Schwarzian measure is false for the reasons
in Proposition~\ref{prop:circle-obstructions}. The bridge-conditioned and
explicitly untilted gap instead gives that circle measure by
\eqref{eq:circle-construction}; this construction removes, rather than
retains, the two endpoint labels.
\end{enumerate}
\end{theorem}
\begin{proof}
The first assertion combines Theorem~\ref{thm:known-stationarity},
Proposition~\ref{prop:zero-mode} and Theorem~\ref{thm:contour-complete}.
The second combines Theorem~\ref{thm:main-qcontour},
Corollary~\ref{cor:usw-resonant} and Theorem~\ref{thm:main-dictionary}.
The third combines Theorems~\ref{thm:finite-transfer},
\ref{thm:asep-limit}, \ref{thm:asep-limit-all}, \ref{thm:bulk-powers}, \ref{thm:bulk-tilted}
and~\ref{thm:boundary-distributions}, and
Proposition~\ref{prop:boundary-spectral}. The fourth is
Theorem~\ref{thm:interval-pushforward}, Theorem~\ref{thm:length-exact},
Corollary~\ref{cor:length-all-orders} and Theorem~\ref{thm:cutting}. The
last assertion is Proposition~\ref{prop:circle-obstructions},
Theorem~\ref{thm:circle-construction} and
Proposition~\ref{prop:bridge-parameters}.
\end{proof}

\subsection{Stationary cumulants and parameter regularity}
\label{subsec:cumulants}
At every real pair $u,v$, the denominator $Z_L(u,v)$ is positive and
remains nonzero in a sufficiently small complex neighborhood. Hence all
stationary moments and cumulants can be obtained by differentiating the
same contour or amplitude formula, including at resonant parameters:
\begin{equation}\label{eq:cumulants}
 \operatorname{cum}(\Delta_{i_1}H,\ldots,\Delta_{i_k}H)
 =\left.\partial_{\lambda_{i_1}}\cdots\partial_{\lambda_{i_k}}
      \log\frac{N_L^{(d)}(u,v;\lambda)}{Z_L(u,v)}\right|_{\lambda=0}.
\end{equation}
Differentiation is justified by Proposition~\ref{prop:entire}, not by
a formal interchange with a pinched contour. Boundary derivatives are
also explicit. For example, for a fixed bounded observable $F$ of the
height path, the covariances are taken under the joint two-layer law:
\begin{equation}\label{eq:boundary-responses}
 \partial_u\EE^{u,v}F
 =-\operatorname{Cov}_{\widetilde\PP^{u,v}}(F(B_1),\log A_L),\qquad
 \partial_v\EE^{u,v}F
 =-\operatorname{Cov}_{\widetilde\PP^{u,v}}(F(B_1),\log A_L+X(L)).
\end{equation}
The same identities extend to the exponentially controlled observables
used in this paper. They follow by differentiating the numerator and
denominator and using the Brownian maximum bounds. Thus a singularity
of an individual spectral Gamma function is not a singular response
of the finite-interval stationary law.

\subsection{The geometric distinction}\label{subsec:geometric-distinction}
The spectral match explains why the EOW Gamma factors and the stationary
KPZ transforms occur in the same Liouville calculation. It does not
force a match of path spaces. In particular the factor
$e^{-2\pi^2B/(\sigma^2A^2)}$ changes the gap law and changes its
fixed-length conditional distributions for almost every length. Indeed,
equality of the conditional laws at $A=a$ would make the endpoint densities
\eqref{eq:area-endpoint-density} and \eqref{eq:reference-area-endpoint}
proportional in $x$, since the factors $a^{-S}e^{vx}$ are common to both
and cancel in their ratio. Put $r=4e^{x/2}/(\sigma^2a)$ and
$\varsigma=\pi/\sinh\pi<1$. Since $\pi\coth\pi>1$, the exponential factor
in the ratio is at least one, and proportionality would give
$\vartheta(\varsigma r,\tau)\ge C_a\vartheta(r,\tau)$ for almost every
$r>0$ and some $C_a>0$. Integrating against $r^{2w-1}\dd r$ and using the
strictly positive finite Mellin moments of Lemma~\ref{lem:HW-moments}, we
would get $\varsigma^{-2w}\ge C_a$ for every real $w$, which is impossible as
$w\to-\infty$. Its exact length asymptotic
contains both the action coefficient $2\pi^2\coth\pi$ and the
endpoint-dependent power $v-u-1$. Neither quantity is an arbitrary
normalization of a functional integral.

The circle construction makes the necessary change of path space
explicit. The return condition enforces agreement of endpoint
derivatives. The untilting removes the remaining noninvariant endpoint
power. The positive Schwarzian enhancement and the projective quotient
then produce the standard finite circle theory. These operations give a
precise relation between the two constructions while excluding the
stronger, incorrect assertion that a change from interval coordinates
to circle coordinates automatically supplies a thermal factor in the
stationary KPZ probability measure.

\appendix
\renewcommand{\thesection}{S\arabic{section}}
\section*{Supplement to ``Correspondence between open KPZ  equation and JT gravity''}
\addcontentsline{toc}{section}{Supplement to ``Correspondence between open KPZ and JT gravity''}

\noindent This supplement contains the longer proofs of the main text. Its
sections follow the four parts of Subsection~\ref{subsec:proof-ideas} of
the main text. Supplements~\ref{S-sec:supp-usw}--\ref{S-sec:supp-jordan}
complete the finite-size contour formula of Section~\ref{sec:qcontour}:
Supplement~\ref{S-sec:supp-usw} proves the finite matrix ansatz and the
properties of the gauged Uchiyama--Sasamoto--Wadati (USW) representation,
Supplement~\ref{S-sec:supp-projection} proves the Askey--Wilson
orthogonality and projection identities on separating contours, and
Supplement~\ref{S-sec:supp-jordan} constructs the nested Jordan contours and
proves that the finite-size integral is well defined.
Supplement~\ref{S-sec:supp-boundary} gives the boundary coefficient
estimates of Section~\ref{sec:boundary}. Supplement~\ref{S-sec:supp-contours}
constructs the nested Bromwich contours of the continuum Barnes integral;
it is the continuum counterpart of Supplement~\ref{S-sec:supp-jordan}, and
Theorem~\ref{thm:main-dictionary}(ii) explains the correspondence between
the two constructions. Supplement~\ref{S-sec:supp-dictionary} proves the
termwise $q\to1$ limit of Theorem~\ref{thm:main-dictionary}(iii).
Supplement~\ref{S-sec:supp-length} completes the Bessel and variational
calculations of Section~\ref{sec:length}. Supplements~\ref{S-sec:supp-cycles}--\ref{S-sec:supp-residues}
contain the contour proof of the stationary limit for all real boundary
parameters, Theorem~\ref{thm:asep-limit-all}, and of the residue formulas
of Proposition~\ref{prop:residue-evaluation}: a second form of the
finite-size contour formula with separating cycles, the limit on the real
chamber, the Enaud--Derrida walk with its uniform bounds, and the residue
expansions. References to equations and
statements without the prefix S are to the main text.


\section{The finite matrix ansatz and the gauged USW representation}
\label{S-sec:supp-usw}
The goal of this supplement is to prove Lemma~\ref{lem:usw-ansatz} and the
eigenvector relation \eqref{eq:aw-eigenvector}, which are the algebraic
inputs of the finite-size contour formula. We first prove a form of the
matrix ansatz in which only finitely many scalar relations are assumed
(Lemma~\ref{S-lem:finite-ansatz}); it needs no convergence of infinite
sums and applies to any representation in which the finite words are
defined. We then show that the matrices of Subsection~\ref{subsec:usw} are
a diagonal conjugate of the USW matrices, specify the Askey--Wilson
polynomials at endpoint and removable parameter values through their
three-term recurrence, verify the eigenvector relation coordinate by
coordinate, and finally prove Lemma~\ref{lem:usw-ansatz} by continuity
from generic parameters.

In Subsection~\ref{S-subsec:supp-finite-ansatz} we prove the finite matrix
ansatz. In Subsection~\ref{S-subsec:supp-gauge} we prove the gauge relation.
In Subsection~\ref{S-subsec:supp-recurrence} we treat the Askey--Wilson
recurrence and in Subsection~\ref{S-subsec:supp-eigenvector} the eigenvector
relation. In Subsection~\ref{S-subsec:supp-usw-proof} we prove
Lemma~\ref{lem:usw-ansatz}.

\subsection{The finite matrix ansatz}\label{S-subsec:supp-finite-ansatz}
In this subsection we show that a matrix product with nonzero
normalization gives the stationary law as soon as finitely many scalar
relations hold. The open ASEP is the chain with generator
\eqref{eq:asep-generator}; below, a configuration is written $\eta$, and
$\eta^{1,\pm},\eta^{N,\pm}$ denote the configurations obtained by setting
the indicated boundary occupation to $1$ or $0$.

\begin{lemma}[Finite algebraic matrix ansatz]
\label{S-lem:finite-ansatz}
Fix \(N\ge1\), \(0\le q<1\), and nonnegative rates
\(\alpha,\gamma,\beta,\delta\). Assume that the open ASEP generator
\(\mathcal L_N\) of \eqref{eq:asep-generator} is irreducible,
and let \(\mu_N\) be its unique stationary probability measure.

Let \(\mathbf D,\mathbf E\) be matrices, and let
\(\langle\mathbf W|\), \(|\mathbf V\rangle\) be boundary vectors, such that every scalar
product
\[
\langle\mathbf W|X_1\cdots X_k|\mathbf V\rangle,
\qquad
0\le k\le N,\qquad X_j\in\{\mathbf D,\mathbf E\},
\]
is well-defined. Assume
\[
\langle\mathbf W|\mathbf V\rangle=1,
\]
and assume the following finite-volume scalar matrix-ansatz relations:
for all words \(U,R\) in the alphabet \(\{\mathbf D,\mathbf E\}\) with
\(|U|+|R|\le N-2\),
\[
\langle\mathbf W|U(\mathbf D\mathbf E-q\mathbf E\mathbf D-\mathbf D-\mathbf E)R|\mathbf V\rangle=0,
\]
for all words \(R\) with \(|R|\le N-1\),
\[
\langle\mathbf W|(\alpha\mathbf E-\gamma\mathbf D-\mathbf 1)R|\mathbf V\rangle=0,
\]
and for all words \(U\) with \(|U|\le N-1\),
\[
\langle\mathbf W|U(\beta\mathbf D-\delta\mathbf E-\mathbf 1)|\mathbf V\rangle=0.
\]
Here \(\mathbf 1\) denotes the identity operator, and \(|U|\) is the length of
the word \(U\).

For \(\tau=(\tau_1,\ldots,\tau_N)\in\{0,1\}^N\), put
\[
X_j(\tau)=
\begin{cases}
\mathbf D,&\tau_j=1,\\
\mathbf E,&\tau_j=0,
\end{cases}
\qquad
w_N(\tau)=\langle\mathbf W|X_1(\tau)\cdots X_N(\tau)|\mathbf V\rangle .
\]
Then
\[
Z_N:=\sum_{\tau\in\{0,1\}^N}w_N(\tau)
=\langle\mathbf W|(\mathbf E+\mathbf D)^N|\mathbf V\rangle
\]
is nonzero, and, for every \(s_1,\ldots,s_N\in\mathbb C\),
\[
\sum_{\tau\in\{0,1\}^N}\mu_N(\tau)\prod_{j=1}^N s_j^{\tau_j}
=
\frac{
\langle\mathbf W|(\mathbf E+s_1\mathbf D)\cdots
(\mathbf E+s_N\mathbf D)|\mathbf V\rangle
}{
\langle\mathbf W|(\mathbf E+\mathbf D)^N|\mathbf V\rangle
}.
\]
\end{lemma}

\begin{proof}
First we show that the vector \(w_N\) is a left null vector of
\(\mathcal L_N\). Fix \(\eta\in\{0,1\}^N\), and write
\(X_j=X_j(\eta)\). Also define the scalar
\[
\widehat X_j=
\begin{cases}
1,&\eta_j=1,\\
-1,&\eta_j=0.
\end{cases}
\]

For a bulk bond \(i,i+1\), the contribution to
\((w_N\mathcal L_N)(\eta)\) is zero if \((\eta_i,\eta_{i+1})\) is \(00\) or
\(11\). If \((\eta_i,\eta_{i+1})=(1,0)\), the contribution is
\[
q\langle\mathbf W|X_1\cdots X_{i-1}\mathbf E\mathbf D
X_{i+2}\cdots X_N|\mathbf V\rangle
-
\langle\mathbf W|X_1\cdots X_{i-1}\mathbf D\mathbf E
X_{i+2}\cdots X_N|\mathbf V\rangle ,
\]
which, by the bulk relation, equals
\[
\langle\mathbf W|X_1\cdots X_{i-1}
\bigl(X_i\widehat X_{i+1}-\widehat X_iX_{i+1}\bigr)
X_{i+2}\cdots X_N|\mathbf V\rangle .
\]
If \((\eta_i,\eta_{i+1})=(0,1)\), the same formula follows from
\[
\langle\mathbf W|X_1\cdots X_{i-1}\mathbf D\mathbf E
X_{i+2}\cdots X_N|\mathbf V\rangle
-
q\langle\mathbf W|X_1\cdots X_{i-1}\mathbf E\mathbf D
X_{i+2}\cdots X_N|\mathbf V\rangle .
\]
Thus, for every \(i\),
the \(i\)-th bulk contribution is
\[
\langle\mathbf W|X_1\cdots X_{i-1}
\bigl(X_i\widehat X_{i+1}-\widehat X_iX_{i+1}\bigr)
X_{i+2}\cdots X_N|\mathbf V\rangle .
\]
Summing over \(i=1,\ldots,N-1\), these terms telescope to
\[
\widehat X_N
\langle\mathbf W|X_1\cdots X_{N-1}|\mathbf V\rangle
-
\widehat X_1
\langle\mathbf W|X_2\cdots X_N|\mathbf V\rangle .
\]

The left boundary contribution is
\[
\begin{cases}
\alpha\langle\mathbf W|\mathbf E X_2\cdots X_N|\mathbf V\rangle
-\gamma\langle\mathbf W|\mathbf D X_2\cdots X_N|\mathbf V\rangle,
&\eta_1=1,\\[0.4em]
\gamma\langle\mathbf W|\mathbf D X_2\cdots X_N|\mathbf V\rangle
-\alpha\langle\mathbf W|\mathbf E X_2\cdots X_N|\mathbf V\rangle,
&\eta_1=0,
\end{cases}
\]
and the left boundary relation makes this equal to
\[
\widehat X_1\langle\mathbf W|X_2\cdots X_N|\mathbf V\rangle .
\]
Similarly, the right boundary contribution is
\[
-\widehat X_N
\langle\mathbf W|X_1\cdots X_{N-1}|\mathbf V\rangle .
\]
The bulk telescoping sum and the two boundary contributions therefore cancel
exactly, so
\[
w_N\mathcal L_N=0.
\]

Next we prove that \(w_N\) is not the zero vector. Suppose, to the contrary,
that
\[
\langle\mathbf W|X_1\cdots X_N|\mathbf V\rangle=0
\qquad
\text{for every }X_1,\ldots,X_N\in\{\mathbf D,\mathbf E\}.
\]
If all scalar products of words of length \(k+1\) vanish for some
\(0\le k\le N-1\), then for any word \(U\) of length \(k\), the right boundary
relation gives
\[
\langle\mathbf W|U|\mathbf V\rangle
=
\langle\mathbf W|U(\beta\mathbf D-\delta\mathbf E)|\mathbf V\rangle
=
\beta\langle\mathbf W|U\mathbf D|\mathbf V\rangle
-
\delta\langle\mathbf W|U\mathbf E|\mathbf V\rangle
=0.
\]
Descending from \(k=N-1\) to \(k=0\) gives \(\langle\mathbf W|\mathbf V\rangle=0\), contrary
to the assumption \(\langle\mathbf W|\mathbf V\rangle=1\). Hence \(w_N\ne0\).

Since \(\mathcal L_N\) is a finite irreducible Markov generator, choose
\(\varepsilon>0\) so small that
\(P=\mathbf 1+\varepsilon\mathcal L_N\) is a stochastic irreducible matrix.
The Perron--Frobenius theorem applied to \(P\) implies that the left
eigenspace of \(P\) with eigenvalue \(1\), equivalently the left kernel of
\(\mathcal L_N\), is one-dimensional and is spanned by the unique stationary
probability vector \(\mu_N\). Therefore \(w_N=c\mu_N\) for some
\(c\in\mathbb C\). Since \(w_N\ne0\), one has \(c\ne0\), and hence
\[
Z_N=\sum_{\tau}w_N(\tau)=c\sum_{\tau}\mu_N(\tau)=c\ne0.
\]
Finally,
\[
\sum_{\tau\in\{0,1\}^N} w_N(\tau)\prod_{j=1}^N s_j^{\tau_j}
=
\langle\mathbf W|(\mathbf E+s_1\mathbf D)\cdots
(\mathbf E+s_N\mathbf D)|\mathbf V\rangle
\]
by expanding the product. Dividing by \(Z_N=c\) gives the claimed formula.
\end{proof}

\subsection{The gauge}\label{S-subsec:supp-gauge}
In this subsection we verify that the matrices of
Subsection~\ref{subsec:usw} are a diagonal conjugate of the matrices
of~\cite{UchiyamaSasamotoWadati2004}, so that their finite scalar products
between the boundary vectors coincide.

These matrices are a diagonal conjugate of the USW representation
\cite[Sec.~4.2, Eqs.~(4.19)--(4.23)]{UchiyamaSasamotoWadati2004}, rather than
its original symmetric Jacobi gauge. To see this in the generic range,
write \(\widehat{\mathbf d},\widehat{\mathbf e}\) for the USW matrices
with \((a,b,c,d)=(C,A,D,B)\), and let \(\mathcal A_j\) be their
nonzero square-root coefficient in Eq.~(4.23). Set \(g_0=1\) and
\[
{g_{j+1}\over g_j}=
{(1-ABq^j)\mathsf a_j\over\mathcal A_j},\qquad
G=\operatorname{diag}(g_0,g_1,\ldots).
\]
All these ratios are nonzero: \(\mathsf a_j\ne0\) by the exclusion
on \(\mathfrak X\); \(1-ABq^j>0\); and the numerator factors of
\(\mathcal A_j^2\) are nonzero because \(AC,\mathfrak X\notin\mathcal Q_q\),
\(AB,AD,BC,CD\le0\), and \(0\le BD<1\). The same exclusions keep
its denominator nonzero. The canceled \(j=0\) formula is
\[
\mathcal A_0^2=
\frac{(1-q)(1-AC)(1-AD)(1-BC)(1-BD)(1-AB)(1-CD)}
{(1-\mathfrak X)^2(1-q\mathfrak X)}.
\]
Equations~(4.21)--(4.23) of that source now give, entry by entry,
\[
\mathbf d=G\widehat{\mathbf d}G^{-1},\qquad
\mathbf e=G\widehat{\mathbf e}G^{-1}.
\]
For example, the new lower entries are
\(-ABq^j\mathsf a_j,\mathsf a_j\), and the new upper entries are
\(\mathsf b_j,-CDq^j\mathsf b_j\), since
\[
\frac{\mathcal A_j^2}
{(1-CDq^j)(1-ABq^j)\mathsf a_j}=\mathsf b_j.
\]
The diagonal entries agree with Eqs.~(4.19)--(4.20), with their
removable \(j=0\) factors canceled. Thus the finite scalar products
between \(e_0^*,e_0\) coincide with those of the original USW matrices.
The explicitly rational formulas above specify the endpoint values without
choosing square-root branches.

\subsection{The Askey--Wilson recurrence at endpoint values}
\label{S-subsec:supp-recurrence}
In this subsection we define the Askey--Wilson polynomials at endpoint and
removable parameter values through their three-term recurrence, and show
that this definition agrees with the hypergeometric formula wherever the
latter is defined. This fixes every value used in
Section~\ref{sec:qcontour} without choosing a limiting path.

To specify all endpoint and removable values used in this paper explicitly,
put \(P=abcd\) and suppose \(P\notin\mathcal Q_q\). Define
\(\mathsf w_{-1}=0\), \(\mathsf w_0=1\), and recursively, with \(X=x+x^{-1}\),
\begin{equation}\label{S-eq:aw-recurrence}
 \mathsf w_{n+1}=\frac{(X-\mathsf B_n)\mathsf w_n-\widetilde{\mathsf C}_n \mathsf w_{n-1}}
 {\widetilde{\mathsf A}_n},\qquad n\ge0.
\end{equation}
The coefficients at \(n=0\) are
\[
 \widetilde{\mathsf A}_0=\frac1{1-P},\qquad
 \widetilde{\mathsf C}_0=0,\qquad
 \mathsf B_0=\frac{a+b+c+d-abc-abd-acd-bcd}{1-P}.
\]
For \(n\ge1\), set
\[
 \begin{aligned}
 \mathsf A_n&=
 \frac{(1-Pq^{n-1})(1-abq^n)(1-acq^n)(1-adq^n)}
 {(1-Pq^{2n-1})(1-Pq^{2n})},\\
 \mathsf C_n&=
 \frac{(1-q^n)(1-bcq^{n-1})(1-bdq^{n-1})(1-cdq^{n-1})}
 {(1-Pq^{2n-2})(1-Pq^{2n-1})},
 \end{aligned}
\]
\[
 \widetilde{\mathsf A}_n=
 \frac{1-Pq^{n-1}}{(1-Pq^{2n-1})(1-Pq^{2n})},\qquad
 \widetilde{\mathsf C}_n=
 \frac{(1-q^n)\prod_{u\in\{ab,ac,ad,bc,bd,cd\}}(1-uq^{n-1})}
 {(1-Pq^{2n-2})(1-Pq^{2n-1})},
\]
where the product uses the six listed pairs with multiplicity, and define
\[
 \mathsf B_n=a+\frac{1-\mathsf A_n}{a}-a\mathsf C_n.
\]
At \(a=0\), the middle quotient means its polynomially cancelled value:
after putting \(1-\mathsf A_n\) over its displayed denominator, its
numerator is divisible by \(a\), since it vanishes identically at \(a=0\).
This specifies the quotient uniquely without a limiting path choice.
The convention \(q^0=1\) is used also at \(q=0\).

These recurrences agree with the generic hypergeometric formula. We justify
this assertion on the whole parameter range used here, since the standing
hypothesis in \cite[(1.15)--(1.18)]{BrycWesolowski2010} is stronger than
\(P\notin\mathcal Q_q\). Fix \(0<q<1\) and an integer \(M\ge0\).
For \(0\le m\le M\), the coefficients of the terminating hypergeometric
expression, considered as a Laurent polynomial in \(x\), are rational
functions of \(a,b,c,d\) wherever that expression is nonsingular.
The recurrence above also gives rational coefficient functions through
degree \(M\), after cancelling the stated factor \(a\) in
\((1-\mathsf A_n)/a\). The two families agree on a product of small
nonzero complex discs on which all four parameters have modulus less than
one and all the finitely many denominators are nonzero, by
\cite[(1.16)--(1.18), (A.10)]{BrycWesolowski2010} and the hypergeometric
normalization in \cite[Eqs.~(3.3)--(3.7)]{UchiyamaSasamotoWadati2004}.
For each Laurent coefficient, multiply their difference by a common
polynomial denominator. The resulting polynomial vanishes on that
product of discs and therefore vanishes identically: apply the
one-variable polynomial identity principle successively to each of
\(a,b,c,d\). Consequently the two formulas agree at every parameter
point where both original rational expressions are nonsingular.
Since \(M\) was arbitrary, this proves their generic agreement for every
finite degree without restricting \(P\) to the range in the cited source.

The recurrence itself specifies all remaining values used in this paper.
Every denominator factor \(1-Pq^k\) in its cancelled coefficients has
\(k\ge0\), and every such factor is nonzero under
\(P\notin\mathcal Q_q\). The coefficient
\(\widetilde{\mathsf A}_0=(1-P)^{-1}\) is nonzero, and for \(n\ge1\)
its numerator \(1-Pq^{n-1}\) is nonzero as well. All powers of \(q\)
in these coefficients are nonnegative. After the cancellation at
\(a=0\), the coefficients are thus jointly continuous in \(a,b,c,d,q\)
at every allowed point, including \(q=0\). Starting with
\(\mathsf w_{-1}=0,\mathsf w_0=1\), induction constructs a unique Laurent polynomial
\(\mathsf w_m\) supported on \(x^{-m},\ldots,x^m\), and its coefficients are
continuous at every allowed point. Together with the generic agreement
just proved, this shows that every removable or endpoint value prescribed
by the recurrence agrees with every generic parameter limit to that point.

\subsection{The eigenvector relation}\label{S-subsec:supp-eigenvector}
In this subsection we verify \eqref{eq:aw-eigenvector} and
\eqref{eq:aw-pV}, coordinate by coordinate.

Here is a coordinatewise verification of the first identity, including
its gauge. Let
\(\omega_j=\mathsf w_j((x+x^{-1})/2\mid At,Bt,C/t,D/t;q)\).
The Askey--Wilson recurrence
\cite[Eqs.~(3.4)--(3.7)]{UchiyamaSasamotoWadati2004} is
\[
(x+x^{-1})\omega_j
=\mathsf a_j\omega_{j+1}+\mathsf B_j(t)\omega_j
+\widetilde{\mathsf C}_j(t)\omega_{j-1},
\]
where the last term is absent at \(j=0\). Substitution of the four
parameters in its coefficients gives
\[
t\mathsf B_j(t)=\mathsf e_j+t^2\mathsf d_j,
\qquad
\widetilde{\mathsf C}_j(t)=\mathsf b_{j-1}
(1-ABt^2q^{j-1})(1-CDt^{-2}q^{j-1})\quad(j\ge1).
\]
For the diagonal equality, write the coefficient in Eq.~(3.6) using
\[
s=t(A+B)+t^{-1}(C+D),\qquad
\mathfrak X s'=tAB(C+D)+t^{-1}CD(A+B).
\]
Its coefficients of \(t\) and \(t^{-1}\) are exactly the two
rational diagonal formulas above; the canceled \(j=0\) formula gives
\(\mathsf d_0,\mathsf e_0\). The expression for
\(\widetilde{\mathsf C}_j(t)\) follows by isolating the \(ABt^2\) and
\(CD/t^2\) factors in Eq.~(3.7). Multiplying the recurrence by
\(t^{j+1}/(ABt^2;q)_j\) therefore gives
\[
\begin{split}
t(x+x^{-1})\mathsf p_j={}&
\mathsf a_j(1-ABt^2q^j)\mathsf p_{j+1}
+(\mathsf e_j+t^2\mathsf d_j)\mathsf p_j\\
&+\mathsf b_{j-1}(t^2-CDq^{j-1})\mathsf p_{j-1},
\end{split}
\]
again omitting the last term at \(j=0\). This is precisely coordinate
\(j\) of \(\langle \mathsf p_t|(\mathbf e+t^2\mathbf d)
=t(x+x^{-1})\langle \mathsf p_t|\). Adding \(1+t^2\) proves
\eqref{eq:aw-eigenvector}. At removable polynomial
parameter values and \(q=0\), each fixed coordinate identity follows by
continuity from the formulas just proved; its rational denominators remain
nonzero. Finally \(\mathsf w_0=\mathsf p_0=1\) proves \eqref{eq:aw-pV}.

\subsection{Proof of Lemma~\ref{lem:usw-ansatz}}\label{S-subsec:supp-usw-proof}
In this subsection we prove Lemma~\ref{lem:usw-ansatz}. The challenge is
that the USW relations are available only at generic parameters, while
the lemma is stated on the closed range, including $q=0$ and vanishing
roots. The tools are the rational gauge, the finiteness of every relevant
block, and a Baire category argument that produces generic approximating
parameters.

\begin{proof}[Proof of Lemma~\ref{lem:usw-ansatz}]
The rate formulas give \(\alpha,\beta>0\) and
\(\gamma,\delta\ge0\): all four factors \(1+A,1+B,1+C,1+D\)
are positive and \(AB,CD\le0\). The chain is irreducible even when
\(q=0\) or \(\gamma\delta=0\). Indeed, move the rightmost particle
right through the empty sites to site \(N\) and remove it at rate
\(\beta>0\); iteration reaches the empty configuration. To reach a
prescribed configuration from the empty one, treat occupied target sites
in decreasing order. Inject at rate \(\alpha>0\) and move the new
particle right at rate one to the current target site. All sites before
that target are empty and the sites after it have already been treated,
so every required transition is available. A finite irreducible chain
has a unique stationary probability measure.

First let \(0<q<1\), \(A,C>0\), and \(-1<B,D<0\), retaining the
stated exclusions. The boundary change of variables in
\cite[Eqs.~(4.1)--(4.3)]{UchiyamaSasamotoWadati2004} is
\((a,b,c,d)=(C,A,D,B)\). In fact,
\[
C+D={1-q-\alpha+\gamma\over\alpha},\qquad
CD=-{\gamma\over\alpha},
\]
so \(C>0>D\) are exactly its two left-boundary roots; the same
calculation gives the right-boundary roots \(A>0>B\).
In its original gauge the USW matrices
\(\widehat{\mathbf d},\widehat{\mathbf e}\) satisfy
\cite[Eqs.~(4.7)--(4.9), (4.17)--(4.23)]{UchiyamaSasamotoWadati2004}
\[
\widehat{\mathbf d}\widehat{\mathbf e}
-q\widehat{\mathbf e}\widehat{\mathbf d}=(1-q)\mathbf1,
\]
\[
e_0^*\{\widehat{\mathbf e}-(C+D)\mathbf1
+CD\widehat{\mathbf d}\}=0,
\qquad
\{\widehat{\mathbf d}-(A+B)\mathbf1
+AB\widehat{\mathbf e}\}e_0=0.
\]
Their original boundary vectors are multiples \(h_0^{1/2}e_0^*\) and
\(h_0^{1/2}e_0\), where
\[
h_0=\frac{(ABCD;q)_\infty}
{(q,AC,CD,CB,AD,AB,DB;q)_\infty}.
\]
This scalar is finite and nonzero: \(ABCD,AC\notin\mathcal Q_q\),
\(CD,CB,AD,AB<0\), and \(0<DB<1\). Thus division by its nonzero
square root justifies the displayed homogeneous equations for the
normalized vectors.

The diagonal conjugation \(G\) constructed above fixes both normalized
boundary vectors, since \(g_0=1\). Conjugating the three equations
therefore gives
\[
\mathbf d\mathbf e-q\mathbf e\mathbf d=(1-q)\mathbf1,
\qquad
\langle\mathbf W|\{\mathbf e-(C+D)\mathbf1+CD\mathbf d\}=0,
\]
\[
\{\mathbf d-(A+B)\mathbf1+AB\mathbf e\}|\mathbf V\rangle=0.
\]
Conjugation is interpreted coordinatewise; every product here has finitely
many summands in each entry. The affine change to \(\mathbf D,\mathbf E\)
gives
\[
\begin{split}
\mathbf D\mathbf E-q\mathbf E\mathbf D
&=\frac{(1-q)\mathbf1+(1-q)(\mathbf d+\mathbf e)
+\mathbf d\mathbf e-q\mathbf e\mathbf d}{(1-q)^2}\\
&=\frac{2\mathbf1+\mathbf d+\mathbf e}{1-q}
=\mathbf D+\mathbf E.
\end{split}
\]
Using \(\gamma=-\alpha CD\), \(\delta=-\beta AB\) and the two
boundary equations yields
\[
\begin{split}
\langle\mathbf W|(\alpha\mathbf E-\gamma\mathbf D)
&={\alpha\over1-q}
\langle\mathbf W|\{(1+CD)\mathbf1+\mathbf e+CD\mathbf d\}\\
&={\alpha(1+C)(1+D)\over1-q}\langle\mathbf W|=\langle\mathbf W|,
\end{split}
\]
\[
\begin{split}
(\beta\mathbf D-\delta\mathbf E)|\mathbf V\rangle
&={\beta\over1-q}\{(1+AB)\mathbf1+\mathbf d+AB\mathbf e\}|\mathbf V\rangle\\
&={\beta(1+A)(1+B)\over1-q}|\mathbf V\rangle=|\mathbf V\rangle.
\end{split}
\]

Fix \(N\). All scalar words of total length at most \(N\) between the
boundary vectors use coordinates \(0,\ldots,N\). Every entry in this
block is a rational function given above with a nonzero denominator at
the target parameter point. For \(q>0\), each denominator factor of
the form \(1-ABCDq^k\) has \(k\ge0\), so its vanishing would contradict
\(ABCD\notin\mathcal Q_q\). At \(q=0\) each such factor is one or
\(1-ABCD\), again nonzero. The other denominator is \(1-q\), also
nonzero. Hence all these finite scalar words and the rates are continuous
at every permitted endpoint.

For completeness, generic permitted parameter points approach each such
endpoint. Choose \(q_\ell\in(0,1)\) tending to the target \(q\).
For fixed \(q_\ell\), each forbidden equality among
\[
A_\ell^2=q_\ell^{-j},\quad C_\ell^2=q_\ell^{-j},\quad
A_\ell C_\ell=q_\ell^{-j},\quad
A_\ell B_\ell C_\ell D_\ell=q_\ell^{-j}\qquad(j\ge0)
\]
is a proper polynomial hypersurface. Such a hypersurface has empty
interior in the generic open set
\(A_\ell,C_\ell>0,-1<B_\ell,D_\ell<0\). The Baire theorem makes
the complement of their countable union dense there. This open set has
the target in its closure, so the four parameters can be chosen in that
complement and within \(1/\ell\) of the target.

The generic scalar relations consequently pass to the limit and give
\[
\langle\mathbf W|U(\mathbf D\mathbf E-q\mathbf E\mathbf D
-\mathbf D-\mathbf E)R|\mathbf V\rangle=0
\quad(|U|+|R|\le N-2),
\]
\[
\langle\mathbf W|(\alpha\mathbf E-\gamma\mathbf D-\mathbf1)R|\mathbf V\rangle=0
\quad(|R|\le N-1),
\]
\[
\langle\mathbf W|U(\beta\mathbf D-\delta\mathbf E-\mathbf1)|\mathbf V\rangle=0
\quad(|U|\le N-1).
\]
The first family is empty when \(N=1\). Together with
\(\langle\mathbf W|\mathbf V\rangle=1\), these are the finite scalar hypotheses of
Lemma~\ref{S-lem:finite-ansatz}. That lemma proves \(Z_N\ne0\) and the stated
polynomial generating function for this \(N\), and \(N\ge1\) was
arbitrary.
\end{proof}


\section{Askey--Wilson orthogonality and projection identities}
\label{S-sec:supp-projection}
The goal of this supplement is to prove Lemma~\ref{lem:aw-projection}:
the normalized orthogonality of the Askey--Wilson eigenvectors and the
projection identity, on every contour that satisfies the separation
conditions. This is Step~4 of Part~II of Subsection~\ref{subsec:proof-ideas}.
The classical formulas hold on the unit circle when all four parameters
have modulus less than one. We extend them in three moves. We first prove
the orthogonality on every separating contour by scaling the parameters
by a factor $\lambda$ in a connected domain and applying the identity
theorem. We then deduce the projection identity from the connection
coefficients of~\cite{BrycWesolowski2010}, continued as rational
identities, and a triangular induction, at generic parameters. Finally we
remove the generic restrictions, and treat $q=0$, by uniform convergence
on a fixed contour.

\begin{proof}[Proof of Lemma~\ref{lem:aw-projection}]
We first prove the normalized contour orthogonality formula used below.
Let \(0<q<1\), let \(a,b,c,d\in\mathbb C^\times\), put \(P=abcd\), and
assume that the pairwise products of \(a,b,c,d\), including squares, and
also \(P\), do not belong to \(\mathcal Q_q\). Write
\[
 \Delta(z;a,b,c,d)=
 \frac{(z^2,z^{-2};q)_\infty}
 {(az^{\pm1},bz^{\pm1},cz^{\pm1},dz^{\pm1};q)_\infty},\qquad
 \mathcal B=\frac{(q,ab,ac,ad,bc,bd,cd;q)_\infty}{(P;q)_\infty},
\]
where, as in \eqref{eq:intro-aw-pieces}, $(az^{\pm1};q)_\infty=(az,a/z;q)_\infty$.
The exact normalization and unit-circle orthogonality are
\cite[Eqs.~(3.9)--(3.14)]{UchiyamaSasamotoWadati2004}. We give an explicit
continuation argument to justify their use on every separating piecewise
\(C^1\) Jordan contour, with no additional restrictions on the parameters.

Set \(u_1=a,u_2=b,u_3=c,u_4=d\), and define the open subset
\[
 \Omega=\left\{\lambda\in\mathbb C^\times:
 \lambda^2u_i u_j\notin\mathcal Q_q\ (1\le i,j\le4),\quad
 \lambda^4P\notin\mathcal Q_q\right\}.
\]
The excluded points form a locally finite subset of \(\mathbb C^\times\),
bounded away from \(0\): each equation is of the form
\(\lambda^2u_i u_j=q^{-k}\) or \(\lambda^4P=q^{-k}\), and its solutions
tend to infinity as \(k\to\infty\). Consequently \(\Omega\) is connected.
Indeed, a polygonal path in \(\mathbb C^\times\) between any two of its
points has a compact neighbourhood disjoint from \(0\); this neighbourhood
meets only finitely many excluded points, and small disjoint detours around
those points give a path in \(\Omega\). The generic assumptions imply
\(1\in\Omega\).

For each \(\lambda\in\Omega\), the inside strings
\(S_q(\lambda u_i)\) are disjoint from all the reciprocal strings:
a collision would imply \(\lambda^2u_i u_j=q^{-k}\) for some \(k\ge0\).
Lemma~\ref{S-lem:aw-separator}, applied to a singleton parameter space and an empty
avoidance set, therefore supplies a separating piecewise \(C^1\) Jordan
contour. For \(m,k\in\mathbb N_0\), define
\begin{multline*}
 J_{m,k}(\lambda)=\int_\Gamma
 \varpi(z\mid\lambda a,\lambda b,\lambda c,\lambda d;q)
 \mathsf w_m\!\left(\frac{z+z^{-1}}2\,\middle|\,
 \lambda a,\lambda b,\lambda c,\lambda d;q\right)\\
 \times \mathsf w_k\!\left(\frac{z+z^{-1}}2\,\middle|\,
 \lambda a,\lambda b,\lambda c,\lambda d;q\right)\,dz,
\end{multline*}
where \(\Gamma\) is any such contour. This definition is independent of
\(\Gamma\). To verify it, place two choices in an annulus
\(\rho<|z|<R\), with the closed disc of radius \(\rho\) inside both.
Only finitely many poles lie in this annulus; every possible nonzero pole
belongs to an inside or a reciprocal string. The difference of the contours
has index zero about \(0\) and about each pole, since both contours give
index \(1\) to inside-string points and index \(0\) to reciprocal-string
points. The residue theorem on the annulus gives equality of the two
integrals, including when pole multiplicities exceed one.

The function \(J_{m,k}\) is holomorphic on \(\Omega\). Fix
\(\lambda_0\in\Omega\) and one separating contour. Choose a small disc
about \(0\) inside the contour and a large disc containing its interior.
Uniformly for \(\lambda\) sufficiently close to \(\lambda_0\ne0\), all
sufficiently far tails of the four inside strings lie in the small disc
and all reciprocal tails lie outside the large disc. The remaining finitely
many points retain their strictly inside or outside positions by continuity.
Thus the fixed contour remains separating near \(\lambda_0\).
On this contour the denominator products are nonzero and locally bounded
away from zero. The infinite products converge locally uniformly in
\((\lambda,z)\). In the terminating expression for each \(\mathsf w_j\), the
factors \((\lambda^2ab,\lambda^2ac,\lambda^2ad;q)_j\) do not vanish
on \(\Omega\), and \(\lambda a\ne0\); hence its Laurent coefficients
are holomorphic there. The integrand is therefore holomorphic in
\(\lambda\) and locally uniformly bounded on the fixed finite-length
contour. Integration, or the Cauchy integral formula followed by Fubini on
compact parameter circles, proves holomorphicity of \(J_{m,k}\).

For all nonzero \(\lambda\) sufficiently close to \(0\), the unit circle
is separating, and the four scaled parameters
\(\lambda a,\lambda b,\lambda c,\lambda d\) have modulus less than one.
Equations~(3.9)--(3.13) of \cite{UchiyamaSasamotoWadati2004}, using exactly
\(\varpi=\mathcal B\Delta/(4\pi\sqrt{-1}\,z)\) with the scaled parameters,
then give the normalized squared norm in Eq.~(3.11) of that source.
That expression is holomorphic on \(\Omega\): for positive degree its
only denominator factors involving \(P\) have nonnegative powers of \(q\),
and the degree-zero value is \(1\). The identity theorem on the connected
domain \(\Omega\), evaluated at \(\lambda=1\), proves
\begin{multline}
\label{S-eq:aw-orthogonality}
\int_\Gamma \varpi(z\mid a,b,c,d;q)
 \mathsf w_m\left(\frac{z+z^{-1}}2\,\middle|\,a,b,c,d;q\right)
 \mathsf w_k\left(\frac{z+z^{-1}}2\,\middle|\,a,b,c,d;q\right)\,dz\\
=
\delta_{mk}
\frac{(1-q^{m-1}P)(q,ab,ac,ad,bc,bd,cd;q)_m}
{(1-q^{2m-1}P)(P;q)_m},
\end{multline}
where the factor for \(m=0\) is interpreted by its removable value \(1\).
In particular, the integral of \(\varpi\) is \(1\), and every positive-degree
Askey--Wilson polynomial integrates to \(0\).

For completeness, this also verifies the monic formulation and norm
normalizations. Put
\[
 L_m=(Pq^{m-1};q)_m,\qquad
 \mathsf p_m^{\rm AW}(z;a,b,c,d;q)
 =L_m^{-1}\mathsf w_m\!\left(\frac{z+z^{-1}}2\,\middle|\,a,b,c,d;q\right).
\]
Here \(L_0=1\). The coefficient of \((z+z^{-1})^m\) in \(\mathsf w_m\) is
\(L_m\): the recurrence \eqref{S-eq:aw-recurrence} gives the
leading coefficient as
\((\prod_{j=0}^{m-1}\widetilde{\mathsf A}_j)^{-1}\), whose displayed
factors telescope to \(L_m\). Thus \(\mathsf p_m^{\rm AW}\) is monic in
\(z+z^{-1}\). Under the unnormalized bilinear integral with measure
\[
 \Delta(z;a,b,c,d)\,\frac{dz}{2\pi\sqrt{-1}\,z},
\]
its squared norm is
\[
 N^{\rm AW}_0=2/\mathcal B,
\]
and, for \(m\ge1\),
\[
 N^{\rm AW}_m=
 2\,\frac{(Pq^{2m-1},Pq^{2m};q)_\infty}
 {(q^{m+1},Pq^{m-1},q^mab,q^mac,q^mad,q^mbc,q^mbd,q^mcd;q)_\infty}.
\]
Indeed, \eqref{S-eq:aw-orthogonality} gives
\(N_m^{\rm AW}=2\mathcal B^{-1}L_m^{-2}\) times its normalized
right-hand squared norm; substituting \(L_m\), and using
\((\alpha;q)_\infty/(\alpha q^j;q)_\infty=(\alpha;q)_j\) where the
denominator is nonzero, gives precisely this expression. Conversely
\(\int_\Gamma \varpi\,\mathsf w_mw_k\,dz
=\delta_{mk}(\mathcal B/2)L_m^2N_m^{\rm AW}\), as required.

We shall also use the following consequence of separation. If a contour
contains \(S_q(u_1),\ldots,S_q(u_4)\) in its interior and contains
\(S_q^\vee(u_1),\ldots,S_q^\vee(u_4)\) in its exterior, then
\[
u_i u_j\notin\mathcal Q_q
\qquad(1\le i,j\le4).
\]
For \(0<q<1\), if \(u_i u_j=q^{-r}\) with \(r\in\mathbb N_0\), then
\(u_i=u_j^{-1}q^{-r}\), so the point \(u_i\in S_q(u_i)\) also lies in
\(S_q^\vee(u_j)\), contradicting the inside/outside separation. For \(q=0\),
the only element of \(\mathcal Q_0\) is \(1\), and \(u_i u_j=1\) gives
\(u_i=u_j^{-1}\), again contradicting separation. If one of \(u_i,u_j\) is
zero, then \(u_i u_j=0\notin\mathcal Q_q\).

We will use the connection formula of
\cite[Theorem~A.2, (A.8), (A.10)]{BrycWesolowski2010} as a finite rational
identity, including parameter values beyond the spectral restrictions used
in the probabilistic setting of that source. To justify this explicitly,
fix \(0<q<1\) and the degree bound \(N\), and first regard
\(a,b,c,d,\widetilde c,\widetilde d\) as independent complex parameters.
The coefficients of each Laurent polynomial on either side of that
connection formula, in every degree at most \(N\), are rational functions
of these six parameters. This follows directly from the terminating
hypergeometric expressions for the polynomials and for the connection
coefficients; only finitely many denominators occur. There is a nonempty
complex open set of sufficiently small nonzero parameters, avoiding these
finite denominator zeros, on which the restrictions of the cited source
hold. On that set its connection formula is valid. Multiply each Laurent
coefficient of the difference by a common polynomial denominator. The
result is a polynomial in the six parameters which vanishes on that open
set, and hence is the zero polynomial. Consequently the connection
formula is valid at every parameter tuple where its displayed finite
expressions are nonsingular. No positivity, real-time ordering, or
probabilistic interpretation is used in this continuation. Values at
removable singularities will be obtained by the separate continuity
argument below, rather than by evaluating a singular connection formula.

We next prove the two identities in the generic case
\[
0<q<1,\qquad A,C>0,\qquad -1<B,D<0,
\]
and with all finite denominator factors occurring in the coordinates
\(0,\ldots,N\), in the connection coefficients below, and in the evaluation at
\((y,t)=(x,s)\), nonzero.

For part \emph{(a)}, apply \eqref{S-eq:aw-orthogonality} with
\[
a=At,\qquad b=Bt,\qquad c=C/t,\qquad d=D/t .
\]
The separation condition gives all pairwise nonresonance conditions for these
four parameters, and \(abcd=ABCD\notin\mathcal Q_q\) by hypothesis. Taking
\(k=0\) in \eqref{S-eq:aw-orthogonality}, and multiplying by the scalar
\(t^m(ABt^2;q)_m^{-1}\) in the definition of \(\mathsf p_m(x;t)\), gives
\[
\int_\Gamma \varpi_t(x)\mathsf p_0(x;t)\,dx=1,
\qquad
\int_\Gamma \varpi_t(x)\mathsf p_m(x;t)\,dx=0\quad(1\le m\le N).
\]
Since \(\langle\mathbf W|=[1,0,0,\ldots]\), this proves
\eqref{eq:aw-orthogonality-vector} in coordinates \(0,\ldots,N\) in the
generic case.

For part \emph{(b)}, set
\[
a=At,\qquad b=Bt,\qquad c=C/t,\qquad d=D/t,\qquad
\widetilde c=sx/t,\qquad \widetilde d=s/(tx).
\]
The contour condition for \(\Gamma_y\) gives all pairwise nonresonance
conditions for \(a,b,\widetilde c,\widetilde d\), and the additional hypothesis
gives
\[
ab\widetilde c\widetilde d=ABs^2\notin\mathcal Q_q .
\]
For a Laurent variable \(z\), write
\[
\bar{\mathsf w}_n(z;a,b,c,d)
=
(ab;q)_n^{-1}
\mathsf w_n\left(\frac{z+z^{-1}}2\,\middle|\,a,b,c,d;q\right)
\]
whenever the displayed finite denominator is nonzero. For \(0\le m\le N\), put
\[
Q_m(y;x,t,s)
=
t^m(ABt^2;q)_m^{-1}
\mathsf w_m\left(\frac{y+y^{-1}}2\,\middle|\,At,Bt,sx/t,s/(tx);q\right).
\]
Equivalently,
\[
Q_m(y;x,t,s)=t^m\bar{\mathsf w}_m(y;a,b,\widetilde c,\widetilde d),
\qquad
\mathsf p_\ell(y;t)=t^\ell\bar{\mathsf w}_\ell(y;a,b,c,d).
\]
Since \(a=At\ne0\) in the generic case, the connection-coefficient formula
\cite[Theorem~A.2 and (A.10)]{BrycWesolowski2010} gives, for \(0\le m\le N\),
\[
Q_m(y;x,t,s)=\sum_{\ell=0}^m b_{m,\ell}(x,s)\mathsf p_\ell(y;t),
\]
where \(b_{m,\ell}(x,s)=t^{m-\ell}\bar c_{\ell,m}\). Substituting the present
parameters into \cite[Theorem~A.2]{BrycWesolowski2010} gives
\begin{multline}
b_{m,\ell}(x,s)
=
A^{\ell-m}(-1)^\ell q^{\ell(\ell+1)/2}
\frac{(q^{-m},q^{m-1}ABs^2;q)_\ell(Asx,As/x;q)_m}
{(q,q^{\ell-1}ABCD,Asx,As/x;q)_\ell}
\\
\times
{}_{4}\phi_{3}\!\left(
\begin{matrix}
q^{\ell-m},\,ABs^2q^{m+\ell-1},\,ACq^\ell,\,ADq^\ell\\
ABCDq^{2\ell},\,Asxq^\ell,\,Asq^\ell/x
\end{matrix}
;q,q\right).
\end{multline}
This expression is independent of \(t\). For \(\ell=m\), the first upper
parameter of the terminating \({}_{4}\phi_3\)-series is \(1\), so only the
zeroth term contributes, and the factors \((Asx,As/x;q)_m\) cancel. Hence
\[
b_{m,m}(x,s)
=
(-1)^m q^{m(m+1)/2}
\frac{(q^{-m},q^{m-1}ABs^2;q)_m}
{(q,q^{m-1}ABCD;q)_m}.
\]
Using
\[
(q^{-m};q)_m=(-1)^m q^{-m(m+1)/2}(q;q)_m,
\]
we obtain
\[
b_{m,m}(x,s)
=
\frac{(q^{m-1}ABs^2;q)_m}
{(q^{m-1}ABCD;q)_m}.
\]
This number is nonzero because \(ABs^2\notin\mathcal Q_q\) and
\(ABCD\notin\mathcal Q_q\).

Next we prove that
\[
Q_m(x;x,s,s)=0\qquad(1\le m\le N).
\]
Put \(a_0=As\) and \(b_0=Bs\). From the definition of \(\mathsf w_m\), with
parameters \(a_0,b_0,x,x^{-1}\), the factors \((a_0x;q)_k\) and
\((a_0/x;q)_k\) in the terminating \({}_{4}\phi_3\)-series cancel with the
same denominator factors in the generic case. Thus
\[
\mathsf w_m\left(\frac{x+x^{-1}}2\,\middle|\,a_0,b_0,x,x^{-1};q\right)
=
a_0^{-m}(a_0b_0,a_0x,a_0/x;q)_m
{}_{2}\phi_{1}\!\left(
\begin{matrix}
q^{-m},\,a_0b_0q^{m-1}\\
a_0b_0
\end{matrix};q,q\right).
\]
We use the terminating \(q\)-Chu--Vandermonde summation
\[
{}_{2}\phi_{1}\!\left(
\begin{matrix}
q^{-m},\,\alpha\\
\gamma
\end{matrix};q,q\right)
=
\alpha^m\frac{(\gamma/\alpha;q)_m}{(\gamma;q)_m},
\]
which is the second \(q\)-Chu--Vandermonde sum
\cite[(17.6.3)]{DLMF-qChu}. It is a terminating identity and is used
only where its finite denominator factors are nonzero.
Here \(\alpha=a_0b_0q^{m-1}\) and \(\gamma=a_0b_0\), and the denominator
\((\gamma;q)_m\) is nonzero in the generic case because
\(ABs^2=a_0b_0\notin\mathcal Q_q\). The numerator contains
\[
(q^{1-m};q)_m=\prod_{j=0}^{m-1}(1-q^{1-m+j})=0,
\]
since the factor with \(j=m-1\) is \(1-q^0\). Hence
\(Q_m(x;x,s,s)=0\) for \(1\le m\le N\).

Since the coefficients \(b_{m,\ell}(x,s)\) are independent of \(t\), evaluating
the connection expansion at \((y,t)=(x,s)\) and subtracting gives, for
\(1\le m\le N\),
\begin{equation}
\label{S-eq:aw-Q-expansion}
Q_m(y;x,t,s)
=
\sum_{\ell=1}^{m}b_{m,\ell}(x,s)
\bigl(\mathsf p_\ell(y;t)-\mathsf p_\ell(x;s)\bigr).
\end{equation}
Let
\[
I_\ell=\int_{\Gamma_y}\varpi_{s,t}(x,y)\mathsf p_\ell(y;t)\,dy
\qquad(0\le \ell\le N).
\]
The case \(\ell=0\) follows from \eqref{S-eq:aw-orthogonality} with
parameters \(At,Bt,sx/t,s/(tx)\):
\[
I_0=\int_{\Gamma_y}\varpi_{s,t}(x,y)\,dy=1=\mathsf p_0(x;s).
\]
For \(1\le m\le N\), orthogonality with \(k=0\) gives
\[
0=\int_{\Gamma_y}\varpi_{s,t}(x,y)Q_m(y;x,t,s)\,dy .
\]
Using \eqref{S-eq:aw-Q-expansion}, this becomes
\[
0=\sum_{\ell=1}^{m}b_{m,\ell}(x,s)\bigl(I_\ell-\mathsf p_\ell(x;s)\bigr).
\]
Inductively assume that \(I_\ell=\mathsf p_\ell(x;s)\) for \(1\le\ell<m\). Since
\(b_{m,m}(x,s)\ne0\), the last display gives
\[
I_m=\mathsf p_m(x;s).
\]
Together with \(I_0=1\), induction proves
\eqref{eq:aw-projection} in coordinates \(0,\ldots,N\) in the
generic case. When \(N=0\), this induction is empty and the already proved
identity \(I_0=1\) is the required statement.

We now remove the generic restrictions for fixed \(0<q<1\). Fix the limiting
parameters and a contour satisfying the stated inside/outside separation
conditions. Let \(u_1,\ldots,u_4\) denote the four parameters whose strings are
required to be inside the contour: in part \emph{(a)},
\[
u_1=At,\quad u_2=Bt,\quad u_3=C/t,\quad u_4=D/t,
\]
and in part \emph{(b)},
\[
u_1=At,\quad u_2=Bt,\quad u_3=sx/t,\quad u_4=s/(tx).
\]
The same contour remains separating for all sufficiently small perturbations of
the corresponding parameter tuple. To see this, choose \(r>0\) so that the
closed disc \(\{|z|\le r\}\) is contained in the interior of the contour, and
choose \(R>0\) so that the contour and its interior are contained in
\(\{|z|<R\}\). For each nonzero limiting \(u_i\), choose \(J_i\) so large that
\[
|u_i|q^{J_i}<r/2,\qquad |u_i|^{-1}q^{-J_i}>2R.
\]
Then the tails \(\{u_iq^j:j\ge J_i\}\) remain inside \(\{|z|<r\}\), and the
reciprocal tails \(\{u_i^{-1}q^{-j}:j\ge J_i\}\) remain in
\(\{|z|>R\}\), under sufficiently small perturbations of \(u_i\). The finitely
many points with \(j<J_i\) are strictly inside or strictly outside the contour
at the limiting parameters, so their positions are stable under small
perturbations. If a limiting \(u_i\) is zero, then for all sufficiently small
perturbations \(u_i'\), the string \(\{u_i'q^j:j\ge0\}\) lies inside
\(\{|z|<r\}\), and, when \(u_i'\ne0\), its reciprocal string lies in
\(\{|z|>R\}\). Hence the original contour satisfies the same separation
conditions throughout a sufficiently small neighbourhood \(U\) of the limiting
parameter tuple.

Shrink \(U\), if necessary, so that \(t\) remains nonzero, and in part
\emph{(b)} \(s\) and \(x\) remain nonzero, and so that the explicit product
conditions stated in the lemma remain valid throughout \(U\):
\[
A^2,\ C^2,\ AC,\ ABCD\notin\mathcal Q_q,
\]
and, in part \emph{(b)},
\[
ABs^2\notin\mathcal Q_q.
\]
This is possible because, for fixed \(0<q<1\), the set
\(\mathcal Q_q=\{q^{-j}:j\in\mathbb N_0\}\) has no finite accumulation point.
The pairwise nonresonance conditions needed for the orthogonality applications,
including the nonvanishing of the finite factors \((ABt^2;q)_m\) for
\(0\le m\le N\), are supplied by the stable separation conditions.

For coordinates \(0,\ldots,N\), only finitely many finite \(q\)-Pochhammer
denominators, finitely many denominator factors in the terminating
hypergeometric series, and finitely many denominator factors in the connection
coefficients occur. Include also the finitely many powers of \(A\) which occur
in the connection-coefficient formula in part \emph{(b)}. After omitting
factors that are identically absent or identically equal to \(1\), the zero set
of each remaining factor is the zero set of a holomorphic function on \(U\)
which is not identically zero.

Let \(\Sigma\) be the sign-compatible slice of \(U\) on which
\[
A,C>0,\qquad -1<B,D<0,
\]
with the variables \(t\), and in part \emph{(b)} \(s,x\), allowed to vary in
their complex neighbourhoods in \(U\). The complement in \(\Sigma\) of the
finite union of the above zero sets is dense in \(\Sigma\). Indeed, if one of
the nonzero holomorphic factors vanished on a relatively open subset of
\(\Sigma\), then, with the real variables \(A,B,C,D\) fixed in a nonempty open
box in their real intervals, holomorphicity in the complex variables
\(t\), and in part \emph{(b)} \(s,x\), would force vanishing on the corresponding
complex polydisc. The resulting holomorphic coefficient functions in the
remaining variables would then vanish on nonempty real intervals in
\(A,B,C,D\); applying the one-variable identity theorem successively in
\(A,B,C,D\) would force the factor to vanish identically on \(U\), contrary to
the preceding paragraph. Since these zero sets are relatively closed with empty relative
interior, their finite union has dense complement in \(\Sigma\), and
since every endpoint case \(A=0\), \(C=0\), \(B=0\), or \(D=0\) is a limit of
points with \(A,C>0\) and \(-1<B,D<0\), we can choose a sequence of parameter
tuples in \(U\cap\Sigma\), avoiding all these finite denominator zeros, and
converging to the limiting tuple.

For every tuple in this generic sequence, the identities have already been
proved on the fixed contour. It remains to pass to the limit. For fixed
\(q\), the function \((z;q)_\infty\) is entire in \(z\), and the infinite
product converges uniformly on compact \(z\)-sets. The limiting separation
condition gives a positive lower bound on the fixed contour for every
denominator product \((\alpha z,\alpha/z;q)_\infty\) appearing in the contour
variable. By compactness and continuity, the same denominator products are
bounded away from zero on the contour for all tuples sufficiently close to the
limiting tuple. The constant normalizing denominators \((ABCD;q)_\infty\), and
in part \emph{(b)} \((ABs^2;q)_\infty\), are also bounded away from zero after
the above shrinking of \(U\). The numerator products and the normalizing
numerator products are continuous in the parameters.

For each fixed \(m\le N\), the verified recurrence
\eqref{S-eq:aw-recurrence} gives a finite Laurent expansion
\[
\mathsf w_m\left(\frac{z+z^{-1}}2\,\middle|\,a,b,c,d;q\right)
=
\sum_{r=-m}^{m} c_{m,r}(a,b,c,d,q)z^r,
\]
where the coefficient functions \(c_{m,r}\) are continuous by the
coefficient induction following \eqref{S-eq:aw-recurrence}. Since the fixed
contour is compact and contained in \(\mathbb C^\times\), the finitely many
powers \(z^r\), \(-N\le r\le N\), are uniformly bounded on the contour. Hence
the coordinates \(\mathsf p_m\), \(m\le N\), converge uniformly on the fixed contour,
and in part \emph{(b)} the right-hand side coordinates \(\mathsf p_m(x;s)\) converge as
well. Therefore the integrands in coordinates \(0,\ldots,N\) converge
uniformly on the fixed contour. Since the contour has finite length, the
contour integrals converge to the limiting contour integrals. The right-hand
sides, \(\langle\mathbf W|\) in part \emph{(a)} and \(\langle \mathsf p_s(x)|\) in part
\emph{(b)}, converge coordinatewise. Hence the identities hold for all stated
parameters with \(0<q<1\).

It remains to treat \(q=0\). Fix the limiting parameters and a contour
satisfying the \(q=0\) inside/outside separation conditions. For \(q=0\),
\(S_0(u)=\{u\}\), and \(S_0^\vee(u)=\{u^{-1}\}\) if \(u\ne0\), while
\(S_0^\vee(0)=\varnothing\). Choose \(r>0\) so that \(\{|z|\le r\}\) is
contained in the contour interior, and choose \(R>0\) so that the contour and
its interior are contained in \(\{|z|<R\}\). For every nonzero parameter \(u\)
among the four relevant string parameters, the point \(u\) is strictly inside
and \(u^{-1}\) is strictly outside the contour. For all sufficiently small
positive \(q\), the points \(uq^j\) with \(j\ge1\) lie in \(\{|z|<r\}\), and
the reciprocal points \(u^{-1}q^{-j}\) with \(j\ge1\) lie in
\(\{|z|>R\}\). The \(j=0\) points are the \(q=0\) points. If \(u=0\), the
inside string is \(\{0\}\) for every \(q\), and no reciprocal string is present.
Thus the fixed contour satisfies the required separation conditions for all
sufficiently small \(q>0\).

For the finitely many explicit product hypotheses in the lemma, let \(P_0\) be
one of
\[
A^2,\quad C^2,\quad AC,\quad ABCD,
\]
and, in part \emph{(b)}, also \(ABs^2\). At \(q=0\), the assumption says
\(P_0\ne1\). If \(P_0\notin(1,\infty)\), then \(P_0\ne q^{-j}\) for all
sufficiently small \(q>0\) and all \(j\in\mathbb N_0\). If \(P_0>1\), then
\(P_0=q^{-j}\) with \(j\ge1\) implies \(q=P_0^{-1/j}\ge P_0^{-1}\), so choosing
\(q<P_0^{-1}\) prevents this; the case \(j=0\) would give \(P_0=1\), which is
excluded. Hence all required explicit non-\(\mathcal Q_q\) conditions hold for
all sufficiently small \(q>0\).

The same \(q=0\) separation gives the finite denominator conditions needed for
the coordinates. In part \emph{(a)}, the separation of the strings
\(S_0(At)\) and \(S_0(Bt)\) from their reciprocal strings gives
\(ABt^2\ne1\). In part \emph{(b)}, the same separation gives \(ABt^2\ne1\),
and the stated assumption gives \(ABs^2\ne1\). Therefore, for each fixed
\(m\le N\),
\[
(ABt^2;q)_m\longrightarrow
\begin{cases}
1,&m=0,\\
1-ABt^2,&m\ge1,
\end{cases}
\]
and, in part \emph{(b)},
\[
(ABs^2;q)_m\longrightarrow
\begin{cases}
1,&m=0,\\
1-ABs^2,&m\ge1,
\end{cases}
\]
with nonzero limits.

Apply the already proved \(0<q<1\) result for these small positive \(q\)'s,
with the same contour and the fixed parameters. We now let \(q\downarrow0\).
For every compact set \(K\subset\mathbb C\),
\[
(z;q)_\infty=(1-z)\prod_{j=1}^\infty(1-zq^j)
\]
converges uniformly to \(1-z\) on \(K\): if \(|z|\le M\) on \(K\), then for
\(q\) so small that \(Mq/(1-q)<1/2\), the infinite product over \(j\ge1\)
converges uniformly, and the absolute value of its logarithm is bounded by a
constant times \(Mq/(1-q)\), which tends to \(0\). Applying this to the compact
sets obtained from the fixed contour by the maps \(z\mapsto \alpha z\) and
\(z\mapsto \alpha/z\), the \(q=0\) separation conditions ensure that no limiting
denominator factor \(1-\alpha z\) or \(1-\alpha/z\) vanishes on the fixed
contour. Hence the denominator products depending on the contour variable are
bounded away from zero for all sufficiently small positive \(q\). Applying the
same convergence with \(K=\{ABCD\}\), and in part \emph{(b)} with
\(K=\{ABs^2\}\), gives
\[
(ABCD;q)_\infty\to1-ABCD\ne0,
\qquad
(ABs^2;q)_\infty\to1-ABs^2\ne0
\]
in part \emph{(b)}, so the constant normalizing denominators are also bounded
away from zero.

For each fixed \(m\le N\), the continued Askey--Wilson polynomial has the
finite Laurent expansion
\[
\mathsf w_m\left(\frac{z+z^{-1}}2\,\middle|\,a,b,c,d;q\right)
=
\sum_{r=-m}^{m} c_{m,r}(a,b,c,d,q)z^r,
\]
with coefficient functions continuous at \(q=0\) by the coefficient
induction following \eqref{S-eq:aw-recurrence}.
Since only finitely many \(m\)'s occur and the fixed contours are compact
subsets of \(\mathbb C^\times\), these finite Laurent polynomials converge
uniformly on the contours. Together with the nonzero finite normalizing
denominator limits proved above, this gives uniform convergence of the
coordinates \(\mathsf p_m\), \(m\le N\), on the contours and coordinatewise convergence
of the right-hand sides. The explicit formulae for \(\varpi_t\) and \(\varpi_{s,t}\), the
uniform convergence of the infinite products, and the denominator bounds just
proved give uniform convergence of the complete integrands in coordinates
\(0,\ldots,N\). Since the contour has finite length, passing to the limit in
the contour integrals proves \eqref{eq:aw-orthogonality-vector} and
\eqref{eq:aw-projection} for \(q=0\).
\end{proof}


\section{Nested Jordan contours and the finite-size integral}
\label{S-sec:supp-jordan}
The goal of this supplement is to construct regular admissible contour
families (Definition~\ref{def:aw-contours}) and to prove
Proposition~\ref{prop:aw-well-defined}. This is Step~5 of Part~II of
Subsection~\ref{subsec:proof-ideas}. The difficulty is that the contour of
$z_{i+1}$ must separate strings that depend on the previous variable
$z_i$, so that infinitely many configurations of strings occur, and the
resulting contours must depend measurably on $z_i$ with a uniform
separation. We first construct, for a compact family of string
configurations, finitely many contours that work on the cells of a finite
Borel partition (Lemma~\ref{S-lem:aw-separator}). Each contour is a level
curve of the distance to a polygonal tree which joins the inside points to
a small disk around $0$. Applying this level by level gives admissible
families (Lemma~\ref{S-lem:aw-existence}). Finally we prove that the
integral is well defined and evaluate it by descending integration, using
the eigenvector relation and the projection identities.

In Subsection~\ref{S-subsec:supp-separator} we prove
Lemma~\ref{S-lem:aw-separator}. In Subsection~\ref{S-subsec:supp-existence}
we prove Lemma~\ref{S-lem:aw-existence}. In
Subsection~\ref{S-subsec:supp-well-defined} we prove
Proposition~\ref{prop:aw-well-defined}.

\subsection{Separating contours in compact families}
\label{S-subsec:supp-separator}
In this subsection we construct finitely many Jordan contours which
separate a compact family of string configurations uniformly.

\begin{lemma}[Separating contours in compact families]
\label{S-lem:aw-separator}
Fix \(0\le q<1\). Let \(N\in\mathbb N\), let \(K\) be a compact metric
space, let \(u_1,\ldots,u_N:K\to\mathbb C\) be continuous, and assume that,
for every \(\kappa\in K\) and every \(1\le a,b\le N\),
\[
S_q(u_a(\kappa))\cap S_q^\vee(u_b(\kappa))=\varnothing.
\]
Let \(P\subset\mathbb C^\times\) be closed and discrete in
\(\mathbb C^\times\), with no accumulation point in the Riemann sphere except
possibly \(0\) and \(\infty\). Then there are finitely many Borel sets
\(K_1,\ldots,K_M\) partitioning \(K\) and positively oriented piecewise
\(C^1\) Jordan contours \(\Gamma^{(1)},\ldots,\Gamma^{(M)}\), each containing
\(0\) in its interior, such that, for all \(\kappa\in K_\ell\),
\(\Gamma^{(\ell)}\) contains
\(\bigcup_{a=1}^N S_q(u_a(\kappa))\) in its interior, leaves
\(\bigcup_{a=1}^N S_q^\vee(u_a(\kappa))\) in its exterior, and avoids \(P\).
Moreover, for every nonempty \(K_\ell\) there is \(\delta_\ell>0\) such that,
for every \(\kappa\in K_\ell\),
\[
\operatorname{dist}\!\left(
\Gamma^{(\ell)},
\bigcup_{a=1}^N S_q(u_a(\kappa))
\cup
\bigcup_{a=1}^N S_q^\vee(u_a(\kappa))
\right)\ge \delta_\ell,
\qquad
\operatorname{dist}(\Gamma^{(\ell)},P)\ge \delta_\ell,
\]
where the distance to the empty set is interpreted as \(+\infty\).
\end{lemma}

\begin{proof}
For \(m\ge1\), put
\[
A_m=\{z\in\mathbb C:m^{-1}\le |z|\le m\}.
\]
The set \(A_m\) is compact and contained in \(\mathbb C^\times\). Since
\(P\) is closed and discrete in \(\mathbb C^\times\), the subspace
\(P\cap A_m\) is closed and discrete in the compact metric space \(A_m\).
Every infinite subset of a compact metric space has an accumulation point, so
\(P\cap A_m\) is finite. Since every point of \(P\subset\mathbb C^\times\)
belongs to some \(A_m\), we have
\[
P=\bigcup_{m\ge1}(P\cap A_m),
\]
and hence \(P\) is countable.

If \(K=\varnothing\), choose \(r>0\) with
\(r\notin\{|p|:p\in P\}\), which is possible because \(\{|p|:p\in P\}\) is
countable. Put \(M=1\), \(K_1=\varnothing\), and let
\(\Gamma^{(1)}=\partial D(0,r)\) with positive orientation. The assertions on
\(K_1\) are vacuous and \(\Gamma^{(1)}\cap P=\varnothing\). Henceforth assume
\(K\ne\varnothing\).

Fix \(\kappa_0\in K\). Define
\[
I_0=\{0\}\cup\bigcup_{a=1}^N S_q(u_a(\kappa_0)),
\qquad
O_0=\bigcup_{a=1}^N S_q^\vee(u_a(\kappa_0)).
\]
The set \(I_0\) is compact. If \(0<q<1\), each nonzero string
\(\{u q^j:j\in\mathbb N_0\}\) has only the finite accumulation point \(0\),
which is included in \(I_0\), while the zero string is \(\{0\}\). If \(q=0\),
each string \(S_0(u)\) is a singleton. The set \(O_0\) is closed in
\(\mathbb C\). Indeed, if \(0<q<1\) and \(u\ne0\), then
\[
S_q^\vee(u)=\{u^{-1}q^{-j}:j\in\mathbb N_0\},
\]
which has no finite accumulation point; if \(u=0\), then
\(S_q^\vee(u)=\varnothing\). If \(q=0\), each reciprocal string is either
empty or a singleton. Thus \(O_0\) is a finite union of closed subsets of
\(\mathbb C\). Also \(0\notin O_0\). The hypothesis
\[
S_q(u_a(\kappa_0))\cap S_q^\vee(u_b(\kappa_0))=\varnothing,
\qquad 1\le a,b\le N,
\]
therefore gives \(I_0\cap O_0=\varnothing\).

Since \(O_0\) is closed and \(0\notin O_0\), choose \(\tau>0\) such that
\[
\overline{D(0,\tau)}\cap O_0=\varnothing,
\]
taking for instance \(\tau=1\) if \(O_0=\varnothing\). The set
\[
\{|z|:z\in I_0,\ z\ne0\}
\]
is a finite union of geometric progressions, with possible accumulation only
at \(0\), and is therefore countable with no accumulation point in
\((0,\infty)\). Choose \(0<\rho<\tau\) such that
\[
I_0\cap\partial D(0,\rho)=\varnothing .
\]
Then
\[
\overline{D(0,\rho)}\cap O_0=\varnothing,
\qquad
E:=I_0\setminus D(0,\rho)
\]
is finite. Choose \(R>\rho\) such that \(E\subset D(0,R)\), and put
\[
F:=O_0\cap \overline{D(0,R)}.
\]
The set \(F\) is finite, because each reciprocal string has only finitely many
points in a bounded set.

We construct a compact connected set \(T\) satisfying
\[
I_0\subset T,\qquad T\cap O_0=\varnothing .
\]
If \(E=\varnothing\), set \(T=\overline{D(0,\rho)}\). Then the displayed
properties hold. Suppose \(E\ne\varnothing\). Since \(F\) is finite and
\(\overline{D(0,\rho)}\cap F=\varnothing\), choose
\(x_0\in\partial D(0,\rho)\) such that the radial segment
\[
\left\{r\,\frac{x_0}{|x_0|}:\rho\le r\le R\right\}
\]
does not meet \(F\). This excludes only finitely many directions. Choose
\(y\) on this radial segment with \(\rho<|y|<R\). Then the relative interior of
\([x_0,y]\) lies in
\[
\Omega=D(0,R)\setminus(\overline{D(0,\rho)}\cup F).
\]

The set \(\Omega\) is polygonally connected. To prove this, take two points of
\(\Omega\). The annulus
\(D(0,R)\setminus\overline{D(0,\rho)}\) is polygonally connected. Choose a
polygonal path in this annulus between the two points. If the path meets
points of the finite set \(F\), then, around each point of \(F\) met by the
path, choose a closed disk contained in the annulus; choose these disks
pairwise disjoint and small enough that their intersections with the polygonal
path are finite unions of line subsegments. In each such disk, replace each
subsegment passing through the center by two line segments through a point of
the punctured disk. The modified polygonal path lies in \(\Omega\).

For each \(e\in E\), the point \(e\) belongs to \(\Omega\), because
\(e\in I_0\), \(I_0\cap O_0=\varnothing\), and \(E\subset D(0,R)\setminus
\overline{D(0,\rho)}\). Choose a polygonal path in \(\Omega\) from \(y\) to
\(e\). Let \(G\) be the union of \([x_0,y]\) and these finitely many polygonal
paths. It is a finite union of compact line segments, it is connected, it
contains \(E\cup\{x_0\}\), and
\[
G\subset \Omega\cup E\cup\{x_0\}.
\]
Subdivide the finitely many line segments at their endpoints, at all isolated
intersection points, and at the endpoints of all overlapping subsegments. The
result is a finite embedded planar graph whose image is \(G\). Among connected
subgraphs containing \(E\cup\{x_0\}\), choose one minimal under deletion of
edges, and denote its image by \(T_0\). If this subgraph contained a cycle,
deleting any edge of that cycle would leave a connected subgraph still
containing \(E\cup\{x_0\}\), contradicting minimality. Hence \(T_0\) is a
finite embedded polygonal tree. Moreover
\[
T_0\subset \Omega\cup E\cup\{x_0\},\qquad
E\cup\{x_0\}\subset T_0,\qquad
T_0\cap\overline{D(0,\rho)}=\{x_0\}.
\]
Set
\[
T=\overline{D(0,\rho)}\cup T_0 .
\]
Then \(T\) is compact and connected, \(I_0\subset T\), and
\(T\cap O_0=\varnothing\).

Define
\[
d_T=
\begin{cases}
\operatorname{dist}(T,O_0),& O_0\ne\varnothing,\\
1,& O_0=\varnothing .
\end{cases}
\]
Since \(T\) is compact, \(O_0\) is closed, and \(T\cap O_0=\varnothing\), we
have \(d_T>0\).

We next prove the regular-neighbourhood assertion needed to choose the contour.

\emph{Claim.} There exists \(\eta_1>0\), chosen so that
\[
\eta_1<\min\{d_T/3,\rho/2\},
\]
such that, for every \(0<s<\eta_1\), the set
\[
U_s=\{z\in\mathbb C:\operatorname{dist}(z,T)<s\}
\]
is a bounded Jordan domain and \(\partial U_s\) is a positively oriented
piecewise \(C^1\) Jordan contour. Also
\[
\partial U_s=\{z\in\mathbb C:\operatorname{dist}(z,T)=s\}.
\]

We prove the claim. If \(E=\varnothing\), then
\(T=\overline{D(0,\rho)}\). Choose any
\(\eta_1<\min\{d_T/3,\rho/2\}\). For \(0<s<\eta_1\),
\[
U_s=D(0,\rho+s),
\]
so \(\partial U_s=\partial D(0,\rho+s)=\{z:\operatorname{dist}(z,T)=s\}\),
oriented counterclockwise. This proves the claim in this case.

Assume \(E\ne\varnothing\). Subdivide \(T_0\), if necessary, so that its edges
are closed line segments, two distinct edges meet only at a common endpoint,
and no vertex lies in the relative interior of an edge. By the construction of
\(T_0\), the root \(x_0\) is a leaf of this tree and its unique incident edge
leaves \(\partial D(0,\rho)\) in the radial outward direction.

Let \(\mathcal V\) and \(\mathcal E\) be the finite sets of vertices and edges
of \(T_0\). Choose disks \(B_v=D(v,\varepsilon_v)\) with pairwise disjoint closures,
\(v\in\mathcal V\), with the following properties. For \(v\ne x_0\), the
closed disk \(\overline B_v\) is disjoint from \(\overline{D(0,\rho)}\) and
meets exactly the edges incident to \(v\), each in a straight radial subsegment
from \(v\). The disk \(B_{x_0}\) meets \(\overline{D(0,\rho)}\) in one
connected circular cap and meets only the unique edge incident to \(x_0\). For
each edge, remove the parts lying in the vertex disks. The remaining middle
pieces are finitely many pairwise disjoint compact line segments; each is
disjoint from \(\overline{D(0,\rho)}\) and from all nonincident vertex disks.

For a non-root vertex \(v\) of degree at least two, consider two
consecutive incident half-edges in counterclockwise order. After translating
\(v\) to \(0\) and rotating, the intervening sector is
\[
W_\alpha=\{re^{i\theta}:r>0,\ 0<\theta<\alpha\},
\qquad 0<\alpha<2\pi.
\]
The half-edges lie on the two boundary rays of this sector. The distance
from \(re^{i\beta}\) to the ray \([0,\infty)\) is \(r h(\beta)\), where,
for \(0\le\beta\le2\pi\),
\[
h(\beta)=
\begin{cases}
 |\sin\beta|,&\cos\beta\ge0,\\
 1,&\cos\beta<0.
\end{cases}
\]
Indeed, minimizing \(|re^{i\beta}-a|^2=r^2+a^2-2ar\cos\beta\) over
\(a\ge0\) gives \(a=r\cos\beta\) when \(\cos\beta\ge0\), and \(a=0\)
otherwise. Thus, sufficiently near \(v\), the distance to the local star is
\[
r g_\alpha(\theta),\qquad
 g_\alpha(\theta)=\min\{1,h(\theta),h(\alpha-\theta)\}.
\]
Only the two bounding rays are needed in this minimum: every other incident
ray is outside the open angular sector, so its least angular distance from a
point of the sector is at least the least angular distance to one of the
bounding rays. The distance to a ray is nondecreasing in that least angular
distance up to \(\pi/2\), and is equal to \(r\) thereafter.

The function \(g_\alpha\) is continuous and strictly positive on
\((0,\alpha)\). Although the full ray-distance formula has a second
sine branch when \(\beta>3\pi/2\), this branch is never a minimizing term
here. If \(\theta>3\pi/2\), then
\[
0<\alpha-\theta<2\pi-\theta<\pi/2,
\qquad
 h(\alpha-\theta)<h(\theta).
\]
The case \(\alpha-\theta>3\pi/2\) follows by interchanging the bounding
rays. Consequently the level set in this sector has the radial
parametrization
\[
 r=\frac{s}{g_\alpha(\theta)},\qquad 0<\theta<\alpha,
\]
and is assembled from the equations
\[
 r=s,\qquad r=\frac{s}{\sin\theta}\quad(0<\theta\le\pi/2),
 \qquad
 r=\frac{s}{\sin(\alpha-\theta)}
       \quad(0<\alpha-\theta\le\pi/2),
\]
using each equation precisely where its term realizes the minimum. These
are circular arcs and straight offset segments. The radial parametrization
is injective because each point has a unique angle in the sector. Near each
bounding ray it is its straight offset side. Away from these two sides,
its finitely many transition points have distance at most \(c_\alpha s\)
from the vertex for a finite constant \(c_\alpha\): all transition angles
are strictly between \(0\) and \(\alpha\), where \(g_\alpha>0\).
It follows that, for sufficiently small \(s\), the part connecting the two
edge tubes is one simple piecewise \(C^1\) arc in the chosen vertex disk.
The local calculation applies to the actual finite edge segments after
shrinking the vertex disks if necessary: projections onto an incident ray
of a point sufficiently near the vertex lie within the corresponding edge,
and all nonincident parts of the tree have positive distance from a smaller
closed vertex disk.

At a non-root leaf, the local model is one half-line; the level set
consists of the two lines parallel to the half-line at distance \(s\), joined at
the leaf by the semicircle of radius \(s\). At the root \(x_0\), because the
unique incident edge is radial, the local model is the union of
\(\overline{D(0,\rho)}\) and an outward radial half-line. In coordinates in
which this half-line is horizontal, the level set consists of the two lines at
distance \(s\) from the half-line, joined to the circle
\(\partial D(0,\rho+s)\) at their two intersection points with that circle; the
corresponding arc of \(\partial D(0,\rho+s)\) forms the boundary of the
thickened disk away from the protruding edge.

There are finitely many vertices, finitely many sectors, finitely many middle
edge pieces, and one disk piece. Choose
\[
\eta_1<\min\{d_T/3,\rho/2\}
\]
small enough that, for every \(0<s<\eta_1\), all the local connector arcs just
described lie inside their corresponding vertex disks, and the closed
\(s\)-neighbourhoods of nonincident middle edge pieces, nonincident vertex
disks, and \(\overline{D(0,\rho)}\) are pairwise disjoint. This is possible
because the finitely many relevant compact sets are separated by positive
distances, and the distances from acute-sector miter points to the corresponding
vertices are bounded by constants, depending only on the finitely many sector
angles, times \(s\).

Fix \(0<s<\eta_1\). On each middle edge piece, the level set
\(\operatorname{dist}(z,T)=s\) consists of the two line segments parallel to
that edge at distance \(s\). Inside the vertex disks, the preceding local
descriptions give exactly the connector arcs between adjacent offset sides.
Away from the root vertex disk and from the edge tubes, the part of the level
set generated by \(\overline{D(0,\rho)}\) is the corresponding arc of
\(\partial D(0,\rho+s)\). No other level-set pieces occur, because every
nearest point of \(T\) lies either in \(\overline{D(0,\rho)}\), in the relative
interior of an edge, or at a vertex.

These finitely many side pieces, connector arcs, and the disk arc form one
simple closed curve. To verify this, contract \(\overline{D(0,\rho)}\) to the
root \(x_0\). The resulting finite plane graph is a tree. Traverse the sides
of its edges by keeping the tree on the left and, at each vertex, passing to the
next side in counterclockwise cyclic order; the turn at the contracted root
corresponds, before contraction, to the arc of \(\partial D(0,\rho+s)\). If
the tree has one edge, this traversal uses its two sides and closes. If the
tree has more than one edge, remove a leaf edge and its leaf vertex. By
induction on the number of edges, the smaller tree has one closed boundary walk
using every side once. Reattaching the leaf edge replaces one turn at its
parent vertex by the consecutive block consisting of one side of the leaf edge,
the turn around the leaf, and the other side of the leaf edge. This introduces
no repeated side and no earlier return to the starting side. Hence the
boundary walk of the original tree uses every side exactly once and closes only
at the starting side. By the choice of \(\eta_1\), nonconsecutive geometric
pieces are disjoint and consecutive pieces meet only at their endpoints. The
corresponding level curve is therefore a Jordan curve, and it is piecewise
\(C^1\).

The function \(z\mapsto\operatorname{dist}(z,T)\) is continuous, so
\[
\partial U_s\subseteq \{z:\operatorname{dist}(z,T)=s\}.
\]
Conversely, every point of the level curve just constructed is a boundary point
of \(U_s\): the explicit local descriptions above show that points arbitrarily
near it on the side facing \(T\) have distance \(<s\), while points arbitrarily
near it on the opposite side have distance \(>s\). Thus
\[
\partial U_s=\{z:\operatorname{dist}(z,T)=s\}.
\]
The set \(U_s\) is bounded because \(T\) is bounded. It is connected because,
for any point \(z\in U_s\), a nearest point \(t\in T\) satisfies
\([z,t]\subset U_s\), and \(T\) is connected. By the Jordan curve theorem, the
Jordan curve \(\partial U_s\) has one bounded and one unbounded complementary
component. The local side description shows that \(U_s\) is the bounded
component. Orient \(\partial U_s\) positively, with \(U_s\) on the left. This
proves the claim.

Choose
\[
s\in(0,\eta_1)
\]
such that
\[
s\notin \{\operatorname{dist}(p,T):p\in P,\ \operatorname{dist}(p,T)>0\}.
\]
This is possible because \(P\) is countable. Let
\[
\Gamma=\partial U_s
\]
with positive orientation. Since \(0\in U_s\) and \(I_0\subset T\subset U_s\),
the contour \(\Gamma\) contains \(I_0\) in its interior. Since
\(s<\eta_1<d_T/3\),
\[
\overline U_s\subset \{z:\operatorname{dist}(z,T)\le s\}
\subset \{z:\operatorname{dist}(z,T)<d_T/3\},
\]
and therefore \(\overline U_s\cap O_0=\varnothing\). Thus \(\Gamma\) leaves
\(O_0\) in its exterior.

The contour \(\Gamma\) avoids \(P\). If \(p\in P\cap\Gamma\), then, by the
claim, \(\operatorname{dist}(p,T)=s>0\), contradicting the choice of \(s\).
Moreover,
\[
\operatorname{dist}(\Gamma,P)>0
\]
with the convention that this distance is \(+\infty\) when \(P=\varnothing\).
Indeed, if \(P\ne\varnothing\), then \(D(0,\rho)\subset T\) implies
\(D(0,\rho+s)\subset U_s\), so \(\Gamma\subset\mathbb C^\times\). Since
\(\Gamma\) is compact, choose \(m\ge1\) such that \(\Gamma\subset A_m\). The
set \(P\cap A_{2m}\) is finite. Points of \(P\setminus A_{2m}\) have distance
at least \(1/(2m)\) from \(\Gamma\) if their modulus is \(<1/(2m)\), and at
least \(m\) from \(\Gamma\) if their modulus is \(>2m\). Since
\(\Gamma\cap P=\varnothing\), the distance from \(\Gamma\) to the finite set
\(P\cap A_{2m}\) is positive, and the displayed positivity follows.

Since \(I_0\) is compact, \(O_0\) is closed, and both are disjoint from
\(\Gamma\), define
\[
\Delta_0=
\min\Bigl\{
\operatorname{dist}(\Gamma,I_0),\
\operatorname{dist}(\Gamma,O_0),\
\operatorname{dist}(\Gamma,P)
\Bigr\}>0,
\]
where the distance to the empty set is \(+\infty\).

It remains to show that this same contour works throughout a neighbourhood of
\(\kappa_0\). Let \(\mathcal D=U_s\), the bounded component of
\(\mathbb C\setminus\Gamma\). Put
\[
r_-=\min_{z\in\Gamma}|z|>0,\qquad
r_+=\max_{z\in\Gamma}|z|.
\]
Because \(0\in\mathcal D\) and \(D(0,r_-)\cap\Gamma=\varnothing\), the
connected set \(D(0,r_-)\) lies in the same component of
\(\mathbb C\setminus\Gamma\) as \(0\). Hence
\[
D(0,r_-)\subset \mathcal D.
\]
Also \(\Gamma\subset\overline{D(0,r_+)}\), and
\(\mathbb C\setminus\overline{D(0,r_+)}\) is connected, contains infinity, and
does not meet \(\Gamma\). Hence it lies in the unbounded component of
\(\mathbb C\setminus\Gamma\). Therefore
\[
\mathcal D\subset D(0,r_+),
\qquad
\mathbb C\setminus\overline{D(0,2r_+)}
\subset
\mathbb C\setminus\overline{\mathcal D}.
\]

If \(0<q<1\), then by continuity of \(u_1,\ldots,u_N\), choose an open
neighbourhood \(V_0\) of \(\kappa_0\) in \(K\) and a constant \(B\ge1\) such
that
\[
|u_a(\kappa)|\le B,\qquad \kappa\in V_0,\quad 1\le a\le N.
\]
Choose \(J\in\mathbb N_0\) so large that, for all \(j>J\),
\[
Bq^j<r_-/2,\qquad q^{-j}/B>2r_+ .
\]
Then, for every \(\kappa\in V_0\), every \(a\), and every \(j>J\),
\[
u_a(\kappa)q^j\in D(0,r_-/2)\subset\mathcal D.
\]
If \(u_a(\kappa)\ne0\), then
\[
|u_a(\kappa)^{-1}q^{-j}|
\ge q^{-j}/B>2r_+,
\]
so the reciprocal tail lies in
\[
\mathbb C\setminus\overline{D(0,2r_+)}
\subset \mathbb C\setminus\overline{\mathcal D}.
\]
If \(q=0\), set \(V_0=K\), which is open in the relative topology of \(K\), and
set \(J=0\). There are no tail indices \(j>J\), and the only point of
\(S_0(u_a(\kappa))\) is \(u_a(\kappa)\), while the only reciprocal point, when
present, is \(u_a(\kappa)^{-1}\).

Now control the finite list \(0\le j\le J\). Let
\[
Z=\{a:u_a(\kappa_0)=0\},
\qquad
Z^c=\{1,\ldots,N\}\setminus Z .
\]
For \(a\in Z\), shrink the current neighbourhood \(V_0\) of \(\kappa_0\) so
that
\[
|u_a(\kappa)|<\min\{r_-/2,\,(2r_+)^{-1}\}
\]
for every \(\kappa\) in the shrunken neighbourhood. Intersecting the finitely
many such neighbourhoods, this condition holds for all \(a\in Z\). Then, for
every \(a\in Z\) and every \(0\le j\le J\), the points
\(u_a(\kappa)q^j\) lie in \(D(0,r_-/2)\subset\mathcal D\). Whenever
\(u_a(\kappa)\ne0\), the reciprocal points \(u_a(\kappa)^{-1}q^{-j}\) have
modulus at least
\[
|u_a(\kappa)|^{-1}>2r_+,
\]
and therefore lie in \(\mathbb C\setminus\overline{\mathcal D}\). In the case
\(q=0\), this sentence is read only for \(j=0\), with \(q^0=q^{-0}=1\).

For \(a\in Z^c\), shrink the neighbourhood further so that
\(u_a(\kappa)\ne0\) throughout the neighbourhood. For each \(a\in Z^c\) and
each \(0\le j\le J\), the maps
\[
\kappa\mapsto u_a(\kappa)q^j,\qquad
\kappa\mapsto u_a(\kappa)^{-1}q^{-j}
\]
are continuous at \(\kappa_0\), with the convention \(q^0=q^{-0}=1\) when
\(q=0\). At \(\kappa_0\), the first point belongs to \(I_0\subset\mathcal D\),
and the second point belongs to
\(O_0\subset\mathbb C\setminus\overline{\mathcal D}\). Both points are at
distance at least \(\Delta_0\) from \(\Gamma\). Since
\(\Gamma=\partial\mathcal D\), the open ball of radius \(\Delta_0/2\) around an
inside point is contained in \(\mathcal D\), and the open ball of radius
\(\Delta_0/2\) around an exterior point is contained in
\(\mathbb C\setminus\overline{\mathcal D}\). Shrinking the neighbourhood once
more, all finitely many points in this paragraph remain within
\(\Delta_0/2\) of their values at \(\kappa_0\); hence they remain on the same
side of \(\Gamma\) as at \(\kappa_0\) and remain at distance at least
\(\Delta_0/2\) from \(\Gamma\).

Let \(V(\kappa_0)\) be the resulting open neighbourhood. Define
\[
\delta(\kappa_0)=
\min\{\Delta_0/2,\ r_-/2,\ r_+\}>0.
\]
For every \(\kappa\in V(\kappa_0)\), all points of
\[
\bigcup_{a=1}^N S_q(u_a(\kappa))
\]
lie in \(\mathcal D\), all points of
\[
\bigcup_{a=1}^N S_q^\vee(u_a(\kappa))
\]
lie in \(\mathbb C\setminus\overline{\mathcal D}\), and
\[
\operatorname{dist}\!\left(
\Gamma,
\bigcup_{a=1}^N S_q(u_a(\kappa))
\cup
\bigcup_{a=1}^N S_q^\vee(u_a(\kappa))
\right)\ge \delta(\kappa_0).
\]
Also
\[
\operatorname{dist}(\Gamma,P)\ge\Delta_0\ge\delta(\kappa_0).
\]

The open neighbourhoods \(V(\kappa_0)\), \(\kappa_0\in K\), cover the compact
space \(K\). Choose a finite subcover
\[
V(\kappa_1),\ldots,V(\kappa_M),
\]
with corresponding contours \(\Gamma_1,\ldots,\Gamma_M\) and constants
\(\delta(\kappa_1),\ldots,\delta(\kappa_M)\). Define Borel subsets of \(K\) by
\[
K_1=V(\kappa_1),
\qquad
K_\ell=V(\kappa_\ell)\setminus\bigcup_{m<\ell}V(\kappa_m),
\qquad 2\le \ell\le M.
\]
Discard empty sets and relabel the remaining cells. If a relabeled cell came
from \(V(\kappa_j)\), assign to it the contour
\[
\Gamma^{(\ell)}=\Gamma_j
\]
and the constant
\[
\delta_\ell=\delta(\kappa_j).
\]
The sets \(K_\ell\) are Borel and form a finite partition of \(K\). Since each
\(K_\ell\) is contained in the neighbourhood from which its contour and
constant were obtained, all stated containment, exterior, avoidance, and
uniform separation properties hold on \(K_\ell\).
\end{proof}

\subsection{Existence of regular admissible families}
\label{S-subsec:supp-existence}
In this subsection we build admissible families level by level. The key
point is that the exclusions of Definition~\ref{def:aw-contours} at the
first level, and the avoidance of $\mathcal P_i$ at the later levels, are
exactly the conditions under which the next family of strings can be
separated.

\begin{lemma}[Existence of regular admissible families]
\label{S-lem:aw-existence}
Under the hypotheses of Definition~\ref{def:aw-contours}, at least one regular
admissible contour family exists.
\end{lemma}

\begin{proof}
We first record two elementary consequences of the definitions. For
\(u,v\in\mathbb C\),
\begin{equation}
\label{S-eq:aw-string-product}
S_q(u)\cap S_q^\vee(v)=\varnothing
\quad\Longleftrightarrow\quad
uv\notin\mathcal Q_q .
\end{equation}
Indeed, if \(v=0\), then \(S_q^\vee(v)=\varnothing\), while
\(uv=0\notin\mathcal Q_q\). Suppose first that \(0<q<1\) and
\(v\ne0\). A point belongs to \(S_q(u)\cap S_q^\vee(v)\) if and only if
there are \(j,k\in\mathbb N_0\) such that
\[
u q^j=v^{-1}q^{-k},
\]
which is equivalent to
\[
uv=q^{-(j+k)}\in\mathcal Q_q.
\]
Conversely, if \(uv=q^{-n}\) for some \(n\in\mathbb N_0\), then
\[
u=v^{-1}q^{-n}\in S_q^\vee(v)
\]
and also \(u\in S_q(u)\), so the two strings meet. If \(q=0\) and
\(v\ne0\), then \(S_0(u)=\{u\}\) and \(S_0^\vee(v)=\{v^{-1}\}\), so the
two strings meet if and only if \(u=v^{-1}\), equivalently
\(uv=1\in\mathcal Q_0\). This proves
\eqref{S-eq:aw-string-product} in all cases.

We shall also use that every set \(\mathcal P_i^*\) satisfies the
hypothesis on \(P\) in Lemma~\ref{S-lem:aw-separator}. If \(i=r\), then
\(\mathcal P_i^*=\varnothing\). If \(i\le r-1\) and \(q=0\), then
\(\mathcal P_i^*\) is finite and is contained in \(\mathbb C^\times\).
If \(i\le r-1\) and \(0<q<1\), then \(\mathcal P_i^*\) is the union of
the four geometric progressions
\[
\left\{\pm\frac{t_{i+1}}{t_i}q^{-j/2}:j\in\mathbb N_0\right\},
\qquad
\left\{\pm\frac{t_i}{t_{i+1}}q^{j/2}:j\in\mathbb N_0\right\}.
\]
Since \(t_i,t_{i+1}\ne0\), all their points lie in \(\mathbb C^\times\).
The first two progressions have no finite accumulation point and tend to
\(\infty\), while the last two have no accumulation point in
\(\mathbb C^\times\) and tend to \(0\). Hence \(\mathcal P_i^*\) is
closed and discrete in \(\mathbb C^\times\), and its only possible
accumulation points in the Riemann sphere are \(0\) and \(\infty\).

We now construct the family. For the first contour set
\[
u_1=At_1,\qquad u_2=Bt_1,\qquad u_3=C/t_1,\qquad u_4=D/t_1 .
\]
The products
\[
u_1^2=A^2t_1^2,\quad
u_2^2=B^2t_1^2,\quad
u_1u_2=ABt_1^2,
\]
and
\[
u_3^2=C^2/t_1^2,\quad
u_4^2=D^2/t_1^2,\quad
u_3u_4=CD/t_1^2,\quad
u_1u_3=AC
\]
are excluded by Definition~\ref{def:aw-contours}. The remaining mixed products are
\[
u_1u_4=AD,\qquad u_2u_3=BC,\qquad u_2u_4=BD .
\]
Because \(A,C\ge0\) and \(-1<B,D\le0\), we have \(AD\le0\),
\(BC\le0\), and \(0\le BD<1\). Since
\(\mathcal Q_q\subset[1,\infty)\) for \(0\le q<1\), none of these three
products belongs to \(\mathcal Q_q\). By
\eqref{S-eq:aw-string-product}, the hypotheses of
Lemma~\ref{S-lem:aw-separator} hold for the compact one-point parameter space
\(K=\{\ast\}\), the four constant functions \(u_1,\ldots,u_4\), and
\(P=\mathcal P_1^*\). Lemma~\ref{S-lem:aw-separator} gives a nonempty cell of the
one-point space, a positively oriented piecewise \(C^1\) Jordan contour
\(\Gamma_1\), and a number \(\delta_1>0\) such that \(\Gamma_1\)
contains
\[
S_q(At_1)\cup S_q(Bt_1)\cup S_q(C/t_1)\cup S_q(D/t_1)
\]
in its interior, leaves
\[
S_q^\vee(At_1)\cup S_q^\vee(Bt_1)\cup
S_q^\vee(C/t_1)\cup S_q^\vee(D/t_1)
\]
in its exterior, avoids \(\mathcal P_1^*\), and has distance at least
\(\delta_1\) from the union of these strings and \(\mathcal P_1^*\).

Choose a positively oriented piecewise \(C^1\) parametrization
\[
\gamma_1:[0,1]\to\mathbb C^\times
\]
of \(\Gamma_1\), with a finite subdivision of \([0,1]\) on which it is
\(C^1\). The image of \(\gamma_1\) is compact and contained in
\(\mathbb C^\times\), and its length is finite.

Assume now that \(1\le i\le r-1\) and that
\(\gamma_1,\ldots,\gamma_i\) have been constructed so that the
requirements of Definition~\ref{def:aw-contours} hold up to level \(i\), and so
that, for each \(1\le j\le i\), only finitely many contour images
\(\Gamma_j(\theta_{<j})\) occur. This induction hypothesis holds for
\(i=1\). Define
\[
Z_i=
\{\gamma_i(\theta_1,\ldots,\theta_i):
(\theta_1,\ldots,\theta_i)\in[0,1]^i\}.
\]
Since only finitely many level-\(i\) contour images occur, \(Z_i\) is a
finite union of compact contour images. Hence \(Z_i\) is compact and is
contained in \(\mathbb C^\times\).

Let
\[
K_i=
\left\{
\left(At_{i+1},\ Bt_{i+1},\ \frac{t_i z}{t_{i+1}},\
      \frac{t_i}{t_{i+1}z}\right): z\in Z_i
\right\}
\subset\mathbb C^4 .
\]
The map
\[
z\mapsto
\left(At_{i+1},\ Bt_{i+1},\ \frac{t_i z}{t_{i+1}},\
      \frac{t_i}{t_{i+1}z}\right)
\]
is continuous on \(\mathbb C^\times\), so \(K_i\) is compact. We regard
\(K_i\) as a compact metric space and let \(u_1,u_2,u_3,u_4\) be the four
coordinate functions on \(K_i\).

Fix \(\kappa\in K_i\). Choose \(z\in Z_i\) such that
\[
\kappa=
\left(At_{i+1},\ Bt_{i+1},\ c,\ d\right),
\qquad
c=\frac{t_i z}{t_{i+1}},
\qquad
d=\frac{t_i}{t_{i+1}z}.
\]
Because \(z\in Z_i\), there exists
\(\theta_{\le i}\in[0,1]^i\) such that
\(z=\gamma_i(\theta_{\le i})\). Thus \(z\) lies on the already
constructed contour \(\Gamma_i(\theta_{<i})\).

We verify that \(u_a(\kappa)u_b(\kappa)\notin\mathcal Q_q\) for every
\(1\le a,b\le4\). The products
\[
(At_{i+1})^2,\qquad (Bt_{i+1})^2,\qquad
ABt_{i+1}^2,\qquad cd=\frac{t_i^2}{t_{i+1}^2}
\]
are excluded by \eqref{eq:aw-t-condition}. Next, \(c^2\notin
\mathcal Q_q\). If \(0<q<1\) and \(c^2=q^{-j}\) for some
\(j\in\mathbb N_0\), then
\[
z=\pm\frac{t_{i+1}}{t_i}q^{-j/2}\in\mathcal P_i.
\]
If \(q=0\) and \(c^2\in\mathcal Q_0\), then \(c^2=1\), hence
\[
z=\pm\frac{t_{i+1}}{t_i}\in\mathcal P_i.
\]
Both alternatives contradict the fact that the contour
\(\Gamma_i(\theta_{<i})\) avoids \(\mathcal P_i\), since \(i\le r-1\)
and \(z\) lies on that contour. Therefore \(c^2\notin\mathcal Q_q\).
The same argument for \(d\) gives \(d^2\notin\mathcal Q_q\): if
\(0<q<1\) and \(d^2=q^{-j}\), then
\[
z=\pm\frac{t_i}{t_{i+1}}q^{j/2}\in\mathcal P_i,
\]
while if \(q=0\) and \(d^2=1\), then
\[
z=\pm\frac{t_i}{t_{i+1}}\in\mathcal P_i.
\]

It remains to check products involving \(At_{i+1}\) or \(Bt_{i+1}\) with
\(c\) or \(d\). Let \(X\in\{A,B\}\). If
\[
(Xt_{i+1})c=Xt_i z\in\mathcal Q_q,
\]
then \(Xt_i\ne0\). For \(0<q<1\), there is
\(j\in\mathbb N_0\) such that
\[
Xt_i z=q^{-j},
\qquad\text{hence}\qquad
z=(Xt_i)^{-1}q^{-j}\in S_q^\vee(Xt_i).
\]
For \(q=0\), the same implication reads
\[
Xt_i z=1,
\qquad\text{hence}\qquad
z=(Xt_i)^{-1}\in S_0^\vee(Xt_i).
\]
In both cases \(z\) would belong to a reciprocal string that the contour
\(\Gamma_i(\theta_{<i})\) leaves in its exterior, contradicting
\(z\in\Gamma_i(\theta_{<i})\).

If
\[
(Xt_{i+1})d=\frac{Xt_i}{z}\in\mathcal Q_q,
\]
then \(Xt_i\ne0\). For \(0<q<1\), there is
\(j\in\mathbb N_0\) such that
\[
\frac{Xt_i}{z}=q^{-j},
\qquad\text{hence}\qquad
z=Xt_i q^{j}\in S_q(Xt_i).
\]
For \(q=0\), this implication reads
\[
\frac{Xt_i}{z}=1,
\qquad\text{hence}\qquad
z=Xt_i\in S_0(Xt_i).
\]
In both cases \(z\) would belong to a string that the contour
\(\Gamma_i(\theta_{<i})\) contains in its interior, again contradicting
\(z\in\Gamma_i(\theta_{<i})\). Therefore every product
\(u_a(\kappa)u_b(\kappa)\) is outside \(\mathcal Q_q\). By
\eqref{S-eq:aw-string-product}, the string-separation
hypothesis of Lemma~\ref{S-lem:aw-separator} holds for all \(\kappa\in K_i\).

Apply Lemma~\ref{S-lem:aw-separator} to the compact metric space \(K_i\), to the four
coordinate functions \(u_1,\ldots,u_4\), and to
\(P=\mathcal P_{i+1}^*\). Discarding empty cells, we obtain a finite
Borel partition
\[
K_i=\bigsqcup_{\ell=1}^{M_i} K_{i,\ell},
\]
positively oriented piecewise \(C^1\) Jordan contours
\[
\Gamma_{i+1}^{(1)},\ldots,\Gamma_{i+1}^{(M_i)},
\]
and positive numbers
\[
\delta_{i+1,1},\ldots,\delta_{i+1,M_i}
\]
such that, for every \(\kappa\in K_{i,\ell}\), the contour
\(\Gamma_{i+1}^{(\ell)}\) contains the corresponding four
\(S_q\)-strings in its interior, leaves the corresponding four
reciprocal strings in its exterior, avoids \(\mathcal P_{i+1}^*\), and
has distance at least \(\delta_{i+1,\ell}\) from the union of those
strings and \(\mathcal P_{i+1}^*\).

For each \(\ell\), choose a positively oriented piecewise \(C^1\)
parametrization
\[
\eta_{i+1}^{(\ell)}:[0,1]\to\mathbb C^\times
\]
of \(\Gamma_{i+1}^{(\ell)}\). Refining the finitely many subdivisions,
choose one finite subdivision of \([0,1]\) on whose subintervals every
\(\eta_{i+1}^{(\ell)}\) is \(C^1\).

Define the Borel map
\[
\Phi_i:[0,1]^i\to K_i
\]
by
\[
\Phi_i(\theta_{\le i})=
\left(
At_{i+1},\ Bt_{i+1},\
\frac{t_i\gamma_i(\theta_{\le i})}{t_{i+1}},\
\frac{t_i}{t_{i+1}\gamma_i(\theta_{\le i})}
\right).
\]
This map is Borel because \(\gamma_i\) is Borel, its values lie in
\(\mathbb C^\times\), and the functions \(z\mapsto z\) and
\(z\mapsto z^{-1}\) are continuous on \(\mathbb C^\times\). Put
\[
B_{i,\ell}=\Phi_i^{-1}(K_{i,\ell}),
\qquad 1\le \ell\le M_i .
\]
The sets \(B_{i,\ell}\) are Borel and form a finite partition of
\([0,1]^i\). Define
\[
\gamma_{i+1}(\theta_{\le i},\theta_{i+1})
=
\eta_{i+1}^{(\ell)}(\theta_{i+1})
\quad\text{when }\theta_{\le i}\in B_{i,\ell}.
\]
Equivalently,
\[
\gamma_{i+1}(\theta_{\le i},\theta_{i+1})
=
\sum_{\ell=1}^{M_i}
\mathbf 1_{B_{i,\ell}}(\theta_{\le i})
\,\eta_{i+1}^{(\ell)}(\theta_{i+1}),
\]
so \(\gamma_{i+1}\) is Borel. On each subinterval of the common
subdivision,
\[
\partial_{\theta_{i+1}}\gamma_{i+1}(\theta_{\le i},\theta_{i+1})
=
\sum_{\ell=1}^{M_i}
\mathbf 1_{B_{i,\ell}}(\theta_{\le i})
\,\bigl(\eta_{i+1}^{(\ell)}\bigr)'(\theta_{i+1}),
\]
and this derivative is Borel on that subinterval. For each fixed
\(\theta_{\le i}\), the map
\(\theta_{i+1}\mapsto\gamma_{i+1}(\theta_{\le i},\theta_{i+1})\)
parametrizes the corresponding positively oriented piecewise \(C^1\)
Jordan contour. Its length is bounded above by the maximum of the
finitely many lengths of the contours
\(\Gamma_{i+1}^{(\ell)}\).

The level-\((i+1)\) admissibility conditions follow from the cell
containing \(\Phi_i(\theta_{\le i})\). The level-\((i+1)\) separation
margin is bounded below by
\[
\delta_{i+1}:=\min_{1\le \ell\le M_i}\delta_{i+1,\ell}>0 .
\]
Only the finitely many contour images
\(\Gamma_{i+1}^{(1)},\ldots,\Gamma_{i+1}^{(M_i)}\) occur at level
\(i+1\). Thus the induction hypotheses are preserved.

After the induction has been completed, each level \(j\) uses only
finitely many compact contour images, all contained in \(\mathbb C^\times\).
Their total union is therefore a finite union of compact subsets of
\(\mathbb C^\times\), hence is contained in a compact subset of
\(\mathbb C^\times\). The contour lengths are uniformly bounded by the
maximum of the finitely many contour lengths used in the construction.
Finally, the single separation constant required in Definition~\ref{def:aw-contours}
is obtained by taking the positive minimum of the finitely many positive
margins:
\[
\delta=
\min\Bigl(
\delta_1,\,
\{\delta_{j,\ell}:2\le j\le r,\ 1\le \ell\le M_{j-1}\}
\Bigr),
\]
with the second set omitted when \(r=1\). This \(\delta\) works
simultaneously for all levels and all previous parameter values. Hence
\((\gamma_1,\ldots,\gamma_r)\) is a regular admissible contour family.
\end{proof}

\subsection{Proof of Proposition~\ref{prop:aw-well-defined}}
\label{S-subsec:supp-well-defined}
In this subsection we prove that the nested integral is absolutely
convergent and equals a matrix element of the gauged USW representation.
The tools are a uniform lower bound on the denominators along the
contours, the finite support of the relevant vectors, the eigenvector
relation \eqref{eq:aw-eigenvector}, and Lemma~\ref{lem:aw-projection},
applied in the order $z_r,z_{r-1},\ldots,z_1$.

\begin{proof}[Proof of Proposition~\ref{prop:aw-well-defined}]
Admissible families exist by Lemma~\ref{S-lem:aw-existence}.

Fix a regular admissible contour family
\(\mathcal C=(\gamma_1,\ldots,\gamma_r)\). Let \(K_0\subset\mathbb C^\times\)
be a compact set containing the union of all contour images. Choose constants
\(0<\rho<R<\infty\) such that
\[
\rho\le |z|\le R
\]
for every point \(z\) on every contour in the family. Let \(\delta>0\) be the
uniform boundary-separation constant from Definition~\ref{def:aw-contours}.

We first record the denominator estimate used below. Consider a denominator
factor \((U;q)_\infty\) in \eqref{eq:aw-J-definition}, and view it as a
function of the contour variable to which the corresponding pole string is
assigned. If the coefficient of that variable is zero, then \(U=0\) identically
and \((U;q)_\infty=1\). Otherwise \(U\) has one of the two forms
\[
U(z)=\alpha z,\qquad U(z)=\frac{\alpha}{z},
\]
where \(z\) is the current contour variable and the coefficient \(\alpha\) is
either fixed or depends on previous contour variables. In all nonzero cases
appearing in \eqref{eq:aw-J-definition}, \(\alpha\) is bounded away from
zero uniformly on the previously chosen contours. Indeed, the interaction
coefficients are among
\[
\frac{t_i z_i}{t_{i+1}},\quad
\frac{t_i}{t_{i+1}z_i},
\]
and hence have moduli at least
\[
\frac{|t_i|\rho}{|t_{i+1}|},\qquad
\frac{|t_i|}{|t_{i+1}|R},
\]
respectively; the endpoint coefficients are fixed and are omitted only in the
case when they are zero.

Assume first that \(0<q<1\). If \(U(z)=\alpha z\), then
\(U(z)=q^{-j}\) is equivalent to
\[
z=\alpha^{-1}q^{-j}.
\]
The admissibility conditions place this zero point in one of the pole strings
listed in \(\mathscr E_1\) or \(\mathscr E_k(\theta_{<k})\), and therefore every contour point
satisfies
\[
|z-\alpha^{-1}q^{-j}|\ge \delta .
\]
Thus
\[
|U(z)-q^{-j}|
=
|\alpha|\,|z-\alpha^{-1}q^{-j}|
\ge
\alpha_0\delta ,
\]
where \(\alpha_0>0\) is a uniform lower bound for \(|\alpha|\) in the given
nonzero case. If \(U(z)=\alpha/z\), then \(U(z)=q^{-j}\) is equivalent to
\[
z=\alpha q^j,
\]
again a pole-string point separated from the contour by at least \(\delta\).
Since \(|z|\le R\) and \(q^{-j}\ge1\),
\[
|U(z)-q^{-j}|
=
\left|\frac{\alpha}{z}-q^{-j}\right|
=
\frac{q^{-j}}{|z|}\,|z-\alpha q^j|
\ge
\frac{\delta}{R}.
\]
For \(q=0\), the only zero of \((U;0)_\infty=1-U\) is \(U=1\). The same
computations with \(q^{-j}=1\) give
\[
|\alpha z-1|\ge \alpha_0\delta
\]
in the case \(U(z)=\alpha z\), and
\[
\left|\frac{\alpha}{z}-1\right|
=
\frac{|z-\alpha|}{|z|}
\ge
\frac{\delta}{R}
\]
in the case \(U(z)=\alpha/z\).

Hence, for each denominator argument \(U\) in
\eqref{eq:aw-J-definition}, the set of values of \(U\) on the contour
parameter domain has positive distance from \(\mathcal Q_q\). These value sets
are bounded because all contour variables lie in the fixed annulus
\(\rho\le |z|\le R\). Therefore the closure of each value set is a compact
subset of \(\mathbb C\setminus\mathcal Q_q\).

For \(0<q<1\), the product
\[
u\mapsto (u;q)_\infty=\prod_{j=0}^\infty(1-uq^j)
\]
converges uniformly on compact subsets of \(\mathbb C\), since on \(|u|\le M\)
the series \(\sum_{j\ge0}|u|q^j\) is bounded by \(M/(1-q)\). Thus
\((u;q)_\infty\) is continuous. For \(q=0\),
\((u;0)_\infty=1-u\), so the same continuity conclusion is immediate. Since
each denominator argument ranges in a compact subset of
\(\mathbb C\setminus\mathcal Q_q\), every contour-dependent denominator
\(q\)-Pochhammer factor in \eqref{eq:aw-J-definition} is bounded away from
zero on the contour parameter domain. The constant denominator
\((ABCD;q)_\infty\) is nonzero because
\(ABCD\notin\mathcal Q_q\) by Definition~\ref{def:aw-contours}. Since only finitely many
denominator factors occur and each is continuous and nonzero on
\(K_{\mathcal C}\), the integrand in \eqref{eq:aw-J-definition} is defined
on a neighbourhood of \(K_{\mathcal C}\).

The numerator \(q\)-Pochhammer factors are bounded because their arguments
range over bounded subsets of \(\mathbb C\) and \(u\mapsto (u;q)_\infty\) is
continuous on compact subsets. The factors \(z_i^{-1}\) and
\[
\left((1+t_i z_i)\left(1+\frac{t_i}{z_i}\right)\right)^{m_i}
\]
are bounded because \(z_i\in K_0\subset\mathbb C^\times\). Hence the
non-derivative part of the integrand in \eqref{eq:aw-J-definition} is a
bounded Borel function of the contour parameters.

Let \(\Lambda_i\) be a uniform upper bound for the lengths of the \(i\)-th
contours. On each product of differentiability subintervals, repeated
integration in the order \(\theta_r,\theta_{r-1},\ldots,\theta_1\) gives
\[
\int
\prod_{i=1}^r
\left|\partial_{\theta_i}\gamma_i(\theta_1,\ldots,\theta_i)\right|
\,d\theta_r\cdots d\theta_1
\le
\prod_{i=1}^r \Lambda_i .
\]
Indeed, for fixed previous variables, the integral of
\(|\partial_{\theta_i}\gamma_i|\) over the \(i\)-th contour parameter is at most
the length of the corresponding contour, and this length is at most
\(\Lambda_i\). The finite subdivision convention in Definition~\ref{def:aw-contours}
makes the full integral the finite sum over these products of subintervals.
Therefore the parameter integral in \eqref{eq:aw-J-definition} is
absolutely convergent, and
\(\mathcal J_{q,\mathcal C}[m_1,\ldots,m_r](t_1,\ldots,t_r)\) is a well-defined complex
number.

Now set
\[
a_i(z)=\left((1+t_i z)\left(1+\frac{t_i}{z}\right)\right)^{m_i},
\qquad
L_i=(1-q)(\mathbf E+t_i^2\mathbf D),
\qquad
M_i=L_i^{m_i}.
\]
Consider
\[
I_{\mathcal C}=
\int_{\mathcal C}^{\mathrm{it}}
\prod_{i=1}^r a_i(z_i)
 \varpi_{t_1}(z_1)
 \prod_{i=1}^{r-1}\varpi_{t_i,t_{i+1}}(z_i,z_{i+1})
\,dz_r\cdots dz_1 .
\]
The same denominator estimate applies to this integral. For \(\varpi_{t_1}\), the
contour-dependent denominator zeros are the strings
\[
S_q(At_1),\ S_q(Bt_1),\ S_q(C/t_1),\ S_q(D/t_1)
\]
and their reciprocal strings. For
\(\varpi_{t_i,t_{i+1}}(z_i,z_{i+1})\), viewed as a function of \(z_{i+1}\) with
\(z_i\) fixed on the preceding contour, the denominator zeros are
\[
S_q(At_{i+1}),\quad S_q(Bt_{i+1}),\quad
S_q(t_i z_i/t_{i+1}),\quad S_q(t_i/(t_{i+1}z_i)),
\]
and their reciprocal strings. These are exactly the strings separated from the
corresponding contours by Definition~\ref{def:aw-contours}. The constant denominators
\[
(ABCD;q)_\infty,\qquad (ABt_i^2;q)_\infty,\quad 1\le i<r,
\]
are nonzero by Definition~\ref{def:aw-contours}. Thus the non-derivative part of the
integrand defining \(I_{\mathcal C}\) is bounded and Borel, and the same length
estimate gives absolute convergence. Consequently Fubini's theorem applies to
the successive integrations below.

Since \(\mathbf D\) and \(\mathbf E\) are tridiagonal and \(|\mathbf V\rangle=e_0\), if
a column vector is supported in coordinates \(0,\ldots,K\), then \(M_i\) sends
it to a vector supported in coordinates \(0,\ldots,K+m_i\). Hence every vector
\[
M_iM_{i+1}\cdots M_r|\mathbf V\rangle
\]
is supported in coordinates \(0,\ldots,m_i+\cdots+m_r\), which is contained in
\(0,\ldots,n\).

We shall use the finite-coordinate eigenvector identity only in coordinates
\(0,\ldots,n\). Let \(v\) be supported in coordinates \(0,\ldots,K\), and
assume \(K+m_i\le n\). By \eqref{eq:aw-eigenvector},
\[
\langle \mathsf p_{t_i}(z)|L_i
=
(1+t_i z)\left(1+\frac{t_i}{z}\right)\langle \mathsf p_{t_i}(z)|
\]
in coordinates \(0,\ldots,n\). For \(0\le j\le m_i\), the vector \(L_i^jv\)
is supported in coordinates \(0,\ldots,K+j\), and for \(0\le j<m_i\) this
support is contained in \(0,\ldots,n\). Pairing the displayed row identity with
\(L_i^jv\) and iterating gives, also when \(m_i=0\),
\[
\langle \mathsf p_{t_i}(z)|M_i v\rangle
=
\left((1+t_i z)\left(1+\frac{t_i}{z}\right)\right)^{m_i}
\langle \mathsf p_{t_i}(z)|v\rangle
=
a_i(z)\langle \mathsf p_{t_i}(z)|v\rangle .
\]
This identity is used only with vectors satisfying the stated support condition.

For \(i=r,r-1,\ldots,2\), fix the previous contour variables and put
\[
v_{i+1}=M_{i+1}\cdots M_r|\mathbf V\rangle,
\]
with \(v_{r+1}=|\mathbf V\rangle\). Then \(M_i v_{i+1}\) is supported in coordinates
\(0,\ldots,m_i+\cdots+m_r\subseteq\{0,\ldots,n\}\). Using the preceding identity
and then Lemma~\ref{lem:aw-projection}\emph{(b)} with \(N=n\), \(s=t_{i-1}\), \(t=t_i\), and
\(x=z_{i-1}\), we obtain
\[
\begin{aligned}
&\int_{\Gamma_i(\theta_{<i})}
\varpi_{t_{i-1},t_i}(z_{i-1},z_i)
a_i(z_i)\langle \mathsf p_{t_i}(z_i)|v_{i+1}\rangle\,dz_i \\
&\qquad =
\int_{\Gamma_i(\theta_{<i})}
\varpi_{t_{i-1},t_i}(z_{i-1},z_i)
\langle \mathsf p_{t_i}(z_i)|M_i v_{i+1}\rangle\,dz_i \\
&\qquad =
\langle \mathsf p_{t_{i-1}}(z_{i-1})|M_i v_{i+1}\rangle .
\end{aligned}
\]
The hypotheses of Lemma~\ref{lem:aw-projection}\emph{(b)} are satisfied: the contour
\(\Gamma_i(\theta_{<i})\) contains \(0\), contains
\[
S_q(At_i)\cup S_q(Bt_i)\cup
S_q(t_{i-1}z_{i-1}/t_i)\cup
S_q(t_{i-1}/(t_i z_{i-1})),
\]
excludes the corresponding reciprocal strings, and
\(ABt_{i-1}^2\notin\mathcal Q_q\) by \eqref{eq:aw-t-condition}. The row-vector
identity from Lemma~\ref{lem:aw-projection}\emph{(b)} is needed only in coordinates
\(0,\ldots,n\), because \(M_i v_{i+1}\) is supported in that range.

Starting with
\[
\langle \mathsf p_{t_r}(z_r)|\mathbf V\rangle=1,
\]
which is \eqref{eq:aw-pV}, the preceding identity evaluates the integrations
in the order \(z_r,z_{r-1},\ldots,z_2\). Absolute convergence of
\(I_{\mathcal C}\) permits these successive integrations by Fubini's theorem.
This leaves
\[
\int_{\Gamma_1}
\varpi_{t_1}(z_1)a_1(z_1)
\langle \mathsf p_{t_1}(z_1)|M_2\cdots M_r|\mathbf V\rangle\,dz_1,
\]
where \(M_2\cdots M_r\) is interpreted as the identity if \(r=1\). Applying the
finite-coordinate eigenvector identity once more and then
Lemma~\ref{lem:aw-projection}\emph{(a)} with \(N=n\) gives
\[
\begin{aligned}
I_{\mathcal C}
&=
\int_{\Gamma_1}
\varpi_{t_1}(z_1)
\langle \mathsf p_{t_1}(z_1)|M_1M_2\cdots M_r|\mathbf V\rangle\,dz_1 \\
&=
\langle\mathbf W|M_1M_2\cdots M_r|\mathbf V\rangle .
\end{aligned}
\]
Here Lemma~\ref{lem:aw-projection}\emph{(a)} applies because \(\Gamma_1\) contains \(0\),
contains
\[
S_q(At_1)\cup S_q(Bt_1)\cup S_q(C/t_1)\cup S_q(D/t_1),
\]
and excludes the corresponding reciprocal strings. The final pairing is
legitimate, because the vector obtained by applying \(M_1M_2\cdots M_r\) to
\(|\mathbf V\rangle\) is supported in
coordinates \(0,\ldots,n\). All scalar integrands involved are Borel: they are
finite linear combinations of Borel contour maps composed with continuous
finite-coordinate functions.

It remains to identify \(I_{\mathcal C}\) with the integral in
Definition~\ref{def:aw-contours}. Multiplying \eqref{eq:aw-density-t} and
\eqref{eq:aw-density-st}, and cancelling only factors that are nonzero on the
fixed contours, gives
\begin{multline}
\label{S-eq:aw-density-product}
\varpi_{t_1}(z_1)\prod_{i=1}^{r-1}\varpi_{t_i,t_{i+1}}(z_i,z_{i+1})\\
=
\frac{(q;q)_{\infty}^{r}\prod_{i=1}^{r-1}(t_i^2/t_{i+1}^2;q)_\infty
(ABt_r^2,AC,AD,BC,BD,CD/t_1^2;q)_\infty}
{(4\pi\sqrt{-1})^{r}(ABCD;q)_\infty}
\frac{1}{\prod_{i=1}^r z_i}\\
\times
\frac{\prod_{i=1}^{r}(z_i^2,z_i^{-2};q)_\infty}
{(Cz_1/t_1,C/(t_1z_1),Dz_1/t_1,D/(t_1z_1),
At_rz_r,At_r/z_r,Bt_rz_r,Bt_r/z_r;q)_\infty}\\
\times
\frac{1}
{\prod_{i=1}^{r-1}
(t_i z_i z_{i+1}/t_{i+1},
 t_i z_i/(t_{i+1}z_{i+1}),
 t_i z_{i+1}/(t_{i+1}z_i),
 t_i/(t_{i+1}z_i z_{i+1});q)_\infty}.
\end{multline}
Indeed, the numerator factors
\[
(At_i z_i,At_i/z_i,Bt_i z_i,Bt_i/z_i;q)_\infty,
\qquad 1\le i\le r-1,
\]
coming from \(\varpi_{t_i,t_{i+1}}\), cancel exactly the corresponding \(A,B\)
denominator factors attached to \(z_i\) in the preceding density factor. These
denominator factors are nonzero on the contour by the separation conditions.
The constant factors \((ABt_i^2;q)_\infty\) cancel successively for
\(1\le i\le r-1\); these constants are nonzero by
\eqref{eq:aw-t-condition}. The factors
\((t_i^2/t_{i+1}^2;q)_\infty\) remain. No contour is changed in this
calculation, and every factor is evaluated on the already fixed contours.

Multiply \eqref{S-eq:aw-density-product} by
\(\prod_{i=1}^r a_i(z_i)\) and integrate over \(\mathcal C\). By
\eqref{eq:aw-J-definition}, the result is exactly the contour integral
\(\mathcal J_{q,\mathcal C}[m_1,\ldots,m_r](t_1,\ldots,t_r)\). Therefore
\[
\mathcal J_{q,\mathcal C}[m_1,\ldots,m_r](t_1,\ldots,t_r)
=
\langle\mathbf W|M_1M_2\cdots M_r|\mathbf V\rangle .
\]
Since
\[
M_i=(1-q)^{m_i}(\mathbf E+t_i^2\mathbf D)^{m_i},
\]
we have
\[
M_1M_2\cdots M_r
=
(1-q)^n
\prod_{i=1}^r(\mathbf E+t_i^2\mathbf D)^{m_i},
\]
with the product ordered from \(i=1\) on the left to \(i=r\) on the right. This
proves \eqref{eq:aw-scalar-product}. The right-hand side of
\eqref{eq:aw-scalar-product} does not involve \(\mathcal C\), so any two
regular admissible contour families give the same value.
\end{proof}


\section{Boundary coefficient estimates}\label{S-sec:supp-boundary}
The goal of this supplement is to supply the coefficient estimates used in
Section~\ref{sec:boundary}, with particular attention to uniformity as
$q\uparrow1$ and to the negative root. The main estimates are a global
exponential envelope for the boundary coefficients
(Lemma~\ref{S-sb:lem:I2-boundary-global-envelope}) and the uniform two-edge
decomposition (Lemma~\ref{S-sb:lem:I2-two-edge}), which separates the
contribution of the positive root from the alternating contribution of
the negative root. Both rest on an exact partial-fraction expansion of the
generating function. In Subsection~\ref{S-subsec:supp-boundary-factorial}
we prove these coefficient estimates, and in
Subsection~\ref{S-subsec:supp-boundary-cell} we prove the two discrete
analytic facts used to pass from coefficients to distributions.
Throughout, $q_\varepsilon=q=e^{-\varepsilon}$,
$\phi_{\varepsilon,n}=\phi_n$, and $m_\varepsilon$ is
\eqref{eq:bulk-coordinates}. The constants $\omega_\varepsilon(x,y)$ and
$\zeta_\varepsilon(x,y)$ are those of \eqref{eq:boundary-omega}. The symbol
$\nabla_{\varepsilon,\phi}$ has the meaning in \eqref{eq:boundary-Sobolev}.

\subsection{Factorial asymptotics, a global bound, and exact residues}
\label{S-subsec:supp-boundary-factorial}
In this subsection we record the asymptotics of the $q$-shifted
factorials that normalize the boundary vectors, prove a crude global
bound on the coefficients, and then prove the precise two-edge
decomposition on compact and moving windows.

\begin{lemma}[$q$-Pochhammer asymptotics]
\label{S-sb:lem:I2-qPoch-boundary}
As $\varepsilon\downarrow0$, for fixed $z\in\CC$ in a compact set,
\begin{align}\label{S-sb:eq:I2-qPoch-asymptotics}
 (q_\varepsilon;q_\varepsilon)_\infty
 &=\sqrt{\frac{2\pi}{\varepsilon}}
 \exp\!\left\{-\frac{\pi^2}{6\varepsilon}\right\}
 (1+O(\varepsilon)),\\
 (-q_\varepsilon^z;q_\varepsilon)_\infty
 &=2^{\frac12-z}
 \exp\!\left\{\frac{\pi^2}{12\varepsilon}\right\}
 (1+O(\varepsilon)).
\end{align}
Consequently
\begin{align}\label{S-sb:eq:I2-omega-zeta-asymptotics}
 \omega_\varepsilon(x,y)
 &=2^{y-x-\frac12}(2\pi)^{-1/4}
 \varepsilon^{2x+1/4}(1+O(\varepsilon)),\\
 \zeta_\varepsilon(x,y)
 &=2^{2(x-y)}\varepsilon^{2(y-x)}(1+O(\varepsilon)).
\end{align}
\end{lemma}

\begin{proof}
The first line is the classical Dedekind--eta asymptotic; the stated
locally uniform form follows, for example, from the asymptotic expansion of
$q$-shifted factorials in \cite{McIntosh1999}. For the second,
first take $\Re z>0$ and use
\[
 (-q^z;q)_\infty
 =\frac{(q^{2z};q^2)_\infty}{(q^z;q)_\infty}
 =\frac{(q^2;q^2)_\infty}{(q;q)_\infty}
 (1+q)^{1-z}\frac{\Gamma_q(z)}{\Gamma_{q^2}(z)}.
\]
The convergence $\Gamma_q(z)\to\Gamma(z)$ is locally uniform away from the
poles, and the poles cancel in the displayed ratio. The result therefore
extends to compact subsets of $\CC$ by the shift relation
$(-q^{z-1};q)_\infty=(1+q^{z-1})(-q^z;q)_\infty$ and analytic continuation.
For the stated error, put $g(t)=\log(1+e^{-t})$ near the positive real axis.
Uniformly for $z$ in a compact set $K$,
\[
 g(\varepsilon(j+z))=g(\varepsilon j)+\varepsilon z g'(\varepsilon j)
       +O_K(\varepsilon^2e^{-\varepsilon j}).
\]
Summing and subtracting the case $z=1$ gives
$(1-z)\log2+O_K(\varepsilon)$ for the logarithm of the product ratio,
since $\varepsilon\sum_{j\ge0}g'(\varepsilon j)=-\log2+O(\varepsilon)$.
At $z=1$ the value follows from the first line, applied with the bases $q$ and $q^2$, since $(-q;q)_\infty=(q^2;q^2)_\infty/(q;q)_\infty$.
The two conclusions in \eqref{S-sb:eq:I2-omega-zeta-asymptotics} follow from
$\varepsilon m_\varepsilon=2\log\varepsilon^{-1}+O(\varepsilon)$.
\end{proof}

\begin{lemma}[Global exponential envelope]
\label{S-sb:lem:I2-boundary-global-envelope}
Fix $x\in\RR$ and $y>0$, and put
\[
 \mathsf W_{\varepsilon,n}^{x,y}
 :=\frac{\mathsf R_n(q_\varepsilon^x,-q_\varepsilon^y;q_\varepsilon)}
 {\sqrt{(q_\varepsilon;q_\varepsilon)_n}}.
\]
There exist constants $C,K<\infty$, depending only on $x,y$, such that for
all sufficiently small $\varepsilon$ and every $n\ge0$,
\begin{equation}\label{S-sb:eq:I2-global-envelope}
 \left|\frac{\mathsf W_{\varepsilon,n}^{x,y}}
 {\omega_\varepsilon(x,y)}\right|
 \le C\varepsilon^{-K}\exp\{K(\phi_{\varepsilon,n})_+\}.
\end{equation}
The same estimate holds with $(x,y)=(u,r)$ and $(v,s)$ for the left and
right boundary coefficients.
\end{lemma}

\begin{proof}
The recurrence in the proof of
Lemma~\ref{lem:boundary-exact}, with
$C_\varepsilon=q_\varepsilon^x$ and
$D_\varepsilon=-q_\varepsilon^y$, reads
\begin{align*}
 \mathsf W_{\varepsilon,n+1}^{x,y}
 \sqrt{1-q_\varepsilon^{n+1}}
 &=(q_\varepsilon^x-q_\varepsilon^y)
 \mathsf W_{\varepsilon,n}^{x,y}
 +q_\varepsilon^{x+y}\sqrt{1-q_\varepsilon^n}
 \mathsf W_{\varepsilon,n-1}^{x,y}.
\end{align*}
For fixed $x,y$ there is $C_0<\infty$ such that, uniformly in small
$\varepsilon$,
\[
 |q_\varepsilon^x-q_\varepsilon^y|\le C_0\varepsilon,
 \qquad q_\varepsilon^{x+y}\le e^{C_0\varepsilon},
 \qquad
 1-q_\varepsilon^{n+1}\ge c_0\min\{\varepsilon(n+1),1\}.
\]
Consequently, with
$M_n:=\max\{|\mathsf W_{\varepsilon,n}^{x,y}|,
|\mathsf W_{\varepsilon,n-1}^{x,y}|\}$,
\[
 M_{n+1}\le
 \left(1+C_1\varepsilon+
 C_1\frac{\varepsilon}{\sqrt{\min\{\varepsilon(n+1),1\}}}
 \right)M_n.
\]
Since
\[
 \sum_{j=0}^{n-1}
 \frac{\varepsilon}{\sqrt{\min\{\varepsilon(j+1),1\}}}
 \le C_2(1+\varepsilon n),
\]
iteration and $\log(1+t)\le t$ yield
\[
 |\mathsf W_{\varepsilon,n}^{x,y}|
 \le C_3e^{C_3\varepsilon n}.
\]
By Lemma~\ref{S-sb:lem:I2-qPoch-boundary},
$|\omega_\varepsilon(x,y)|^{-1}\le C_4\varepsilon^{-K_0}$ for some
$K_0<\infty$. Finally,
$\varepsilon n=\phi_{\varepsilon,n}+\varepsilon m_\varepsilon$ and
$\varepsilon m_\varepsilon=2\log\varepsilon^{-1}+O(\varepsilon)$, so
\[
 e^{C_3\varepsilon n}
 \le C_5\varepsilon^{-2C_3}e^{C_3(\phi_{\varepsilon,n})_+}.
\]
Absorbing the powers of $\varepsilon$ proves
\eqref{S-sb:eq:I2-global-envelope}.
\end{proof}

\begin{lemma}[Uniform two-edge decomposition]
\label{S-sb:lem:I2-two-edge}
For every compact $K\Subset\RR$ and every $k\ge0$, there are lattice
functions $U_{\varepsilon}^{x,y},V_{\varepsilon}^{x,y}$ such that, whenever
$\phi_{\varepsilon,n}\in K$,
\begin{equation}\label{S-sb:eq:I2-two-edge-decomposition}
 \frac{\mathsf R_n(q_\varepsilon^x,-q_\varepsilon^y;q_\varepsilon)}
 {\sqrt{(q_\varepsilon;q_\varepsilon)_n}\,
 \omega_\varepsilon(x,y)}
 =U_{\varepsilon}^{x,y}(\phi_{\varepsilon,n})
 +(-1)^n\zeta_\varepsilon(x,y)
 V_{\varepsilon}^{x,y}(\phi_{\varepsilon,n}),
\end{equation}
and
\begin{align}\label{S-sb:eq:I2-two-edge-Ck}
 \sup_{\phi_{\varepsilon,n}\in K}
 \left|\nabla_{\varepsilon,\phi}^k
 \bigl(U_{\varepsilon}^{x,y}-e^{-x\phi}\bigr)
 (\phi_{\varepsilon,n})\right|&\le C_{K,k}\varepsilon,\\
 \sup_{\phi_{\varepsilon,n}\in K}
 \left|\nabla_{\varepsilon,\phi}^k
 \bigl(V_{\varepsilon}^{x,y}-e^{-y\phi}\bigr)
 (\phi_{\varepsilon,n})\right|&\le C_{K,k}\varepsilon.
\end{align}
Here $\nabla_{\varepsilon,\phi}g(\phi)
 :=\varepsilon^{-1}(g(\phi+\varepsilon)-g(\phi))$.
\end{lemma}

\begin{proof}
We include the coefficient estimate because it is the point at which the
negative Askey--Wilson root enters. For $x_0>0$, $y_0<0$, the generating
function has the normally convergent Mittag--Leffler expansion
\begin{equation}\label{S-sb:eq:I2-Mittag-Leffler}
 \frac1{(x_0z;q)_\infty(y_0z;q)_\infty}
 =\sum_{j\ge0}\frac{\mathsf A_j(x_0,y_0;q)}{1-x_0q^jz}
 +\sum_{j\ge0}\frac{\mathsf A_j(y_0,x_0;q)}{1-y_0q^jz},
\end{equation}
where
\begin{equation}\label{S-sb:eq:I2-Aj}
 \mathsf A_j(x_0,y_0;q)
 :=\frac{(-1)^jq^{j(j+1)/2}}
 {(q;q)_j(q;q)_\infty(y_0x_0^{-1}q^{-j};q)_\infty}.
\end{equation}
To justify \eqref{S-sb:eq:I2-Mittag-Leffler}, first replace both infinite
products by products of length $N$. The resulting proper rational function
has the exact partial-fraction decomposition at the $2N$ simple poles
$x_0^{-1}q^{-j}$ and $y_0^{-1}q^{-j}$, $0\le j<N$. The coefficient of
$(1-x_0q^jz)^{-1}$ is
\[
 \mathsf A_{j,N}(x_0,y_0;q)
 =\frac{(-1)^jq^{j(j+1)/2}}
 {(q;q)_j(q;q)_{N-j-1}(y_0x_0^{-1}q^{-j};q)_N},
\]
and the coefficient at the other pole is obtained by interchanging $x_0$
and $y_0$. For fixed $j$, these coefficients converge to
\eqref{S-sb:eq:I2-Aj}. Because $y_0/x_0<0$, their first $j$ factors satisfy
\[
 \prod_{\ell=1}^j(1+|y_0/x_0|q^{-\ell})
 \ge |y_0/x_0|^j q^{-j(j+1)/2}.
\]
The remaining factors are at least one, and both finite
$(q;q)$-products are bounded below by $(q;q)_\infty$. Consequently
\[
 |\mathsf A_{j,N}(x_0,y_0;q)|
 \le (q;q)_\infty^{-2}|x_0/y_0|^j q^{j(j+1)},
\]
uniformly for $N>j$. This is a summable majorant at every fixed $q<1$. Hence the finite partial-fraction
sums converge normally on every compact set avoiding the poles. Passing to
the limit proves \eqref{S-sb:eq:I2-Mittag-Leffler}; this is also the standard
Mittag--Leffler expansion for a reciprocal product of two $q$-shifted
factorials; see also \cite[Ch.~1]{GasperRahman2004}. Extracting the coefficient of $z^n$, justified by normal
convergence on a circle about the origin, gives
\begin{equation}\label{S-sb:eq:I2-coefficient-ML}
 \frac{\mathsf R_n(x_0,y_0;q)}{(q;q)_n}
 =\sum_{j\ge0}\mathsf A_j(x_0,y_0;q)(x_0q^j)^n
 +\sum_{j\ge0}\mathsf A_j(y_0,x_0;q)(y_0q^j)^n.
\end{equation}

Take $x_0=q_\varepsilon^x$ and $y_0=-q_\varepsilon^y$. The $j=0$ terms in
\eqref{S-sb:eq:I2-coefficient-ML} give the two terms on the right-hand side of
\eqref{S-sb:eq:I2-two-edge-decomposition}. For $j\ge1$, writing
$y_0/x_0=-q_\varepsilon^{y-x}$ gives
\begin{align*}
 \left|\frac{\mathsf A_j(x_0,y_0;q_\varepsilon)}
 {\mathsf A_0(x_0,y_0;q_\varepsilon)}q_\varepsilon^{jn}\right|
 &\le
 \frac{q_\varepsilon^{j(j+1)/2}q_\varepsilon^{jn}}
 {(q_\varepsilon;q_\varepsilon)_j}\\
 &\le\left(\frac{q_\varepsilon^{n+1}}
 {1-q_\varepsilon}\right)^j.
\end{align*}
We used
$(q;q)_j\ge(1-q)^jq^{j(j-1)/2}$ and
$\prod_{\ell=1}^j(1+q^{y-x-\ell})\ge1$. The same estimate holds with
$x_0,y_0$ exchanged. On $\phi_{\varepsilon,n}\in K$,
$q_\varepsilon^{n+1}/(1-q_\varepsilon)=O_K(\varepsilon)$ by
\eqref{eq:bulk-coordinates}. Summing the geometric majorant proves the case $k=0$.
Finite differences introduce at most polynomial powers of $j$ in the
majorant, which remain summable and give the same $O_K(\varepsilon)$ bound
for every fixed $k$. Finally,
$(q_\varepsilon;q_\varepsilon)_n/(q_\varepsilon;q_\varepsilon)_\infty
 =(q_\varepsilon^{n+1};q_\varepsilon)_\infty^{-1}=1+O_K(\varepsilon)$.
This proves \eqref{S-sb:eq:I2-two-edge-Ck}.
\end{proof}

More explicitly, on the region where the following series is small,
\[
 U_\varepsilon^{x,y}(\phi_n)
 =e^{-x\phi_n}\left(\frac{(q;q)_n}{(q;q)_\infty}\right)^{1/2}
 \sum_{j=0}^\infty
 \frac{(-1)^jq^{j(j+1)/2+jn}}
 {(q;q)_j\prod_{\ell=1}^j(1+q^{y-x-\ell})},
\]
and $V_\varepsilon^{x,y}$ is the same expression with $x,y$ interchanged.
This formula also proves the exact decomposition off compact sets.
For the moving window $\phi_n\ge-\kappa\log\varepsilon^{-1}$,
$0<\kappa<1$, the ratio $q^{n+1}/(1-q)$ is bounded by
$C\varepsilon^{1-\kappa}$. Every fixed finite difference of either
series is bounded by a geometric series with an additional polynomial
factor in $j$. For the factorial tail, use
\[
 \log\left(\frac{(q;q)_n}{(q;q)_\infty}\right)^{1/2}
 =\frac12\sum_{h=1}^\infty\frac{q^{h(n+1)}}{h(1-q^h)}.
\]
The same geometric estimate bounds each fixed finite difference of this
series on the moving window. Thus $U,V$ and their differences there
are bounded by $C_ke^{C_k|\phi|}$, uniformly in small $\varepsilon$.
This is the uniform moving-window estimate used in
Theorem~\ref{thm:boundary-distributions}.

\subsection{Weighted cell averages and cancellation estimates}
\label{S-subsec:supp-boundary-cell}
The goal of this subsection is to verify the two discrete analytic facts
used to pass from coefficient asymptotics to boundary distributions.

\begin{lemma}[Weighted cell averages]\label{S-lem:supp-cell-average}
For $\rho\ge0$ and $M\in\Nzero$, there is $C_{\rho,M}$ independent
of $0<\varepsilon\le1$ such that
\[
 \|\Pi_\varepsilon f\|_{\rho,M,\varepsilon}
 \le C_{\rho,M}\sum_{j=0}^M
 \|e^{\rho(|\phi|+|\xi|)}\partial_\phi^jf\|_2,
 \qquad f\in\Sexp.
\]
\end{lemma}
\begin{proof}
Cell averaging obeys Jensen's inequality. The exponential weight at two
points of one cell differs by at most $e^{2\rho\varepsilon}$.
Also, on every allowed lattice cell,
\[
 \nabla_{\varepsilon,\phi}^j\Pi_\varepsilon f
 =\Pi_\varepsilon\int_{[0,1]^j}
 \partial_\phi^j f\bigl(\,\cdot+
       \varepsilon(t_1+\cdots+t_j)e_1\bigr)\dd t_1\cdots\dd t_j.
\]
Apply Jensen once more and change variables in each translated integral.
The weight changes by at most $e^{\rho j\varepsilon}$. Summing over
$j\le M$ proves the inequality.
\end{proof}

\begin{lemma}[Alternating cancellation]\label{S-lem:supp-alternating}
For $g\in C_c^\infty(\RR^2)$ and $M\in\Nzero$,
\[
 \left|\sum_{n,\chi}(-1)^n\int_{C_{n,\chi}}g\right|
 \le C_M\varepsilon^M\|\partial_\phi^Mg\|_{L^1},
\]
provided its support is separated from the lattice wall by more than
$M\varepsilon$. The same bound holds for lattice functions with
uniform weighted $M$-th finite-difference control, in the corresponding
counting norm.
\end{lemma}
\begin{proof}
Extend the cell integrals by zero to all $n\in\ZZ$. For a finite
sequence $h$, shifting the index gives
$\sum_n(-1)^n h_{n+1}=-\sum_n(-1)^n h_n$.
Iterating yields
\[
 \sum_n(-1)^nh_n=2^{-M}\sum_n(-1)^n(1-\mathsf S)^Mh_n.
\]
Each difference of cell integrals is an integral of a difference of $g$.
The fundamental theorem of calculus bounds its $L^1$ norm by
$\varepsilon\|\partial_\phi g\|_1$; iterate $M$ times. The wall
separation ensures that zero extension introduces no extra boundary
term. For the moving-cutoff sequences in the main proof, the cutoff is
identically zero near that wall and the same identity applies.
\end{proof}

\begin{remark}[Why the discarded norm is genuinely weaker]
The sharpness test in Theorem~\ref{thm:boundary-distributions} has
$J_\varepsilon F_\varepsilon$ oscillating at frequency of order
$\varepsilon^{-1}$. Its weighted $L^2$ norm stays bounded, but its
$j$-th finite difference is of order $\varepsilon^{-j}$. Thus the
Sobolev bound does not contradict divergence of the zero-order dual
norm. This is the exact obstruction which prevents replacing smooth
test convergence by a uniform weighted-$L^2$ statement.
\end{remark}


\section{The full nested-contour construction}\label{S-sec:supp-contours}
The goal of this supplement is to give the full contour construction and
the proof of Proposition~\ref{prop:contour-holomorphy}, rather than to
refer to an unproved continuation statement. It is the continuum
counterpart of Supplement~\ref{S-sec:supp-jordan}: there, nested Jordan
contours around $0$ separate geometric strings $S_q(a)$ from their
reciprocals; here, nested contours with vertical tails separate the left
arithmetic strings $\mathsf S^-(a)$ from the right strings $\mathsf
S^+(b)$. Under $z=e^{\eps w/2}$ the first problem is carried onto the
second (Theorem~\ref{thm:main-dictionary}(ii)). Two new features appear in
the continuum. Since the contour of $w_d$ must place the right boundary
strings $\mathsf S^-(\lambda_d-2v)$ and $\mathsf S^+(2v-\lambda_d)$ on their sides, these strings
propagate backward to every earlier level, and we record them as the sets
$\mathsf Q_i^\pm$; at finite size the corresponding strings $S_q(At_i)$
are part of every level from the start. Moreover, pinches between
transition poles are removed by the zeros of the reciprocal Gamma factors,
which must be tracked through the recursion.

In Subsection~\ref{S-subsec:supp-contours-defs} we define the integrand, the
pole data and the admissible families, and prove existence, contour
independence and holomorphy (Lemma~\ref{S-ct:lem1}). Its proof uses the
uniform separator of Lemma~\ref{S-ct:lem2} and the residue comparison of
Lemma~\ref{S-ct:lem3}, which are proved at the end. In this supplement
$\theta_i=x_i$ and $\Delta_i=\tau_i$ in the notation of
Section~\ref{sec:contour}. In particular its $\Xi$ and $\mathcal J$ are
exactly \eqref{eq:contour-Xi} and \eqref{eq:intro-J}.

\subsection{Definitions, well-definedness, and holomorphy}
\label{S-subsec:supp-contours-defs}

We begin by defining the integrand and the pole data that determine which
side of each contour a pole must occupy. The successive definitions culminate
in a contour-dependent integral; Lemma~\ref{S-ct:lem1} then shows that this value is
actually intrinsic and holomorphic on the nonresonant domain.


\begin{definition}[Basic notation and the Barnes integrand]
\label{S-ct:def:open-kpz-barnes-integrand}
Fix \(d\in\mathbb Z_{\ge 1}\), \(L>0\), and a partition
\[
0=\theta_0<\theta_1<\cdots<\theta_d=L,
\qquad
\Delta_i:=\theta_i-\theta_{i-1}>0
\quad (1\le i\le d).
\]
Write
\[
\theta:=(\theta_0,\theta_1,\ldots,\theta_d),
\qquad
\mathbb N_0:=\mathbb Z_{\ge 0}.
\]
We use the standard empty-tuple and empty-product conventions. Thus, when
\(d=1\), the tuple \((\theta_1,\ldots,\theta_{d-1})\) and every product over
\(1\le i\le d-1\) are empty, while \(\mathbb C^0\), \(\mathbb R^0\), and
\([-T,T]^0\) are one-point spaces.

For
\[
p=(u,v,\lambda_1,\ldots,\lambda_d)\in\mathbb C^{d+2},
\qquad
\lambda=(\lambda_1,\ldots,\lambda_d),
\]
set
\[
\delta_i:=\lambda_i-\lambda_{i+1},
\qquad 1\le i<d.
\]
Every factor \(1/\Gamma(\,\cdot\,)\) below is understood as the entire
reciprocal Gamma function. For \(w=(w_1,\ldots,w_d)\in\mathbb C^d\), define
the meromorphic function
\begin{equation}
\label{S-ct:open-kpz-entire-Xi-definition}
\begin{aligned}
\Xi_{u,v}^{(d)}(w;\lambda,\theta)
&:=
\exp\!\left\{\frac14\sum_{i=1}^d
\Delta_i(\lambda_i^2+w_i^2)\right\}
\prod_{i=1}^d
\frac{1}{\Gamma(w_i)\Gamma(-w_i)}
\\
&\quad\times
\Gamma\!\left(u+\frac{\lambda_1-w_1}{2}\right)
\Gamma\!\left(u+\frac{\lambda_1+w_1}{2}\right)
\\
&\quad\times
\Gamma\!\left(v-\frac{\lambda_d+w_d}{2}\right)
\Gamma\!\left(v-\frac{\lambda_d-w_d}{2}\right)
\\
&\quad\times
\prod_{i=1}^{d-1}
\prod_{\sigma,\tau\in\{-1,1\}}
\Gamma\!\left(
\frac{-\delta_i+\sigma w_i+\tau w_{i+1}}{2}
\right).
\end{aligned}
\end{equation}
\end{definition}

The formula above determines the meromorphic integrand but not yet the
contours. To encode the admissible deformations, we now list both the
immediate pole strings and the strings propagated backward from later
variables.

\begin{definition}[Pole strings, propagated strings, and collision sets]
\label{S-ct:def:open-kpz-pole-data}
Fix \(p\) as in Definition~\ref{S-ct:def:open-kpz-barnes-integrand}. For
\(a\in\mathbb C\), introduce the one-sided arithmetic progressions
\[
\mathsf S^-(a):=\{a-2n:n\in\mathbb N_0\},
\qquad
\mathsf S^+(a):=\{a+2n:n\in\mathbb N_0\}.
\]

For \(1\le i\le d\) and \(z\in\mathbb C\), define the left and right
candidate pole strings for \(w_i\) by
\begin{equation}
\label{S-ct:open-kpz-left-right-pole-strings}
\begin{aligned}
\mathsf L_i(p;z)
&:=
\begin{cases}
\mathsf S^-(-2u-\lambda_1),
& i=1,\\[0.2em]
\mathsf S^-(\delta_{i-1}+z)
\cup
\mathsf S^-(\delta_{i-1}-z),
& 2\le i\le d,
\end{cases}
\\[-0.1em]
&\quad\cup
\begin{cases}
\mathsf S^-(\lambda_d-2v),
& i=d,\\
\varnothing,
& i<d,
\end{cases}
\\[0.6em]
\mathsf R_i(p;z)
&:=
\begin{cases}
\mathsf S^+(2u+\lambda_1),
& i=1,\\[0.2em]
\mathsf S^+(-\delta_{i-1}+z)
\cup
\mathsf S^+(-\delta_{i-1}-z),
& 2\le i\le d,
\end{cases}
\\[-0.1em]
&\quad\cup
\begin{cases}
\mathsf S^+(2v-\lambda_d),
& i=d,\\
\varnothing,
& i<d.
\end{cases}
\end{aligned}
\end{equation}
When \(i=1\), the argument \(z\) is ignored.

For \(1\le i<d\), define the one-step collision set
\begin{equation}
\label{S-ct:open-kpz-future-collision-set}
\mathsf P_i(p)
:=
\left\{
z\in\mathbb C:
\mathsf L_{i+1}(p;z)
\cap
\mathsf R_{i+1}(p;z)
\ne\varnothing
\right\},
\qquad
\mathsf P_d(p):=\varnothing.
\end{equation}

The right-boundary pole strings propagated back to the \(i\)-th variable
are
\begin{equation}
\label{S-ct:open-kpz-propagated-boundary-pole-strings}
\mathsf Q_i^-(p)
:=
\mathsf S^-(\lambda_i-2v),
\qquad
\mathsf Q_i^+(p)
:=
\mathsf S^+(2v-\lambda_i),
\qquad 1\le i\le d.
\end{equation}

Define the effective negative- and positive-side pole sets by
\begin{equation}
\label{S-ct:open-kpz-effective-side-strings}
\begin{aligned}
\mathsf A_i^-(p;z)
&:=
\mathsf L_i(p;z)
\cup
\bigl(
\mathsf Q_i^-(p)\setminus\mathsf R_i(p;z)
\bigr),
\\
\mathsf A_i^+(p;z)
&:=
\mathsf R_i(p;z)
\cup
\bigl(
\mathsf Q_i^+(p)
\setminus
\bigl(
\mathsf L_i(p;z)\cup\mathsf Q_i^-(p)
\bigr)
\bigr).
\end{aligned}
\end{equation}
Finally define
\[
E_i(p)=\mathsf P_i(p)\cup\mathsf Q_i^-(p)\cup\mathsf Q_i^+(p),
\qquad 1\le i\le d.
\]

\end{definition}

\begin{remark}
The sets \(\mathsf L_i(p;z)\) and \(\mathsf R_i(p;z)\) contain the
candidate poles that must be placed, respectively, on the negative and
positive sides of the \(w_i\)-contour. When \(i\ge2\), the argument \(z\)
represents the previously chosen value of \(w_{i-1}\). For \(i=d\), the
additional strings arise from the right-boundary Gamma factors involving
\(v\).

The set \(\mathsf P_i(p)\) consists of those values \(z\) for which the
left and right pole strings of the next variable \(w_{i+1}\) intersect.
Thus, choosing \(w_i=z\in\mathsf P_i(p)\) would create a pole collision at
the next step. The convention \(\mathsf P_d(p)=\varnothing\) reflects the
fact that there is no variable after \(w_d\).

The sets \(\mathsf Q_i^\pm(p)\) record the two right-boundary pole strings
after they have been propagated back to \(w_i\). The effective sets
\(\mathsf A_i^\pm(p;z)\) combine these propagated strings with the
immediate pole strings. The set differences resolve coincidences as
follows: \(\mathsf R_i\) takes precedence over \(\mathsf Q_i^-\), whereas
\(\mathsf L_i\cup\mathsf Q_i^-\) takes precedence over
\(\mathsf Q_i^+\). No such resolution is imposed between
\(\mathsf L_i\) and \(\mathsf R_i\). Consequently, a point in
\(\mathsf L_i(p;z)\cap\mathsf R_i(p;z)\) belongs to both effective side
sets and obstructs the existence of a separating contour.
\end{remark}

The pole data specify the desired side assignments. The next definition
fixes the class of one-dimensional contours that realizes those assignments
and has sufficiently controlled tails for residue comparison.

\begin{definition}[Parametrized Bromwich separator]
\label{S-ct:def:parametrized-bromwich-separator}
A \emph{parametrized Bromwich separator} is a continuous injective map
\[
\gamma:\mathbb R\longrightarrow\mathbb C
\]
that is piecewise \(C^1\) on every compact interval and is oriented by
increasing parameter. We require that there exist \(T>0\) and
\(x_-,x_+\in\mathbb R\) such that
\[
\gamma(s)=x_- +\mathrm i s \quad(s\le -T),
\qquad
\gamma(s)=x_+ +\mathrm i s \quad(s\ge T).
\]
Writing \(\Gamma:=\gamma(\mathbb R)\), we further require that
\(\mathbb C\setminus\Gamma\) have exactly two connected components. We
denote them by \(D_\Gamma^-\) and \(D_\Gamma^+\), where \(D_\Gamma^-\)
contains all sufficiently negative real numbers and \(D_\Gamma^+\)
contains all sufficiently positive real numbers.
\end{definition}

A later contour must respond to the values already generated on earlier
contours. We therefore package the separators into a recursive family and
include the measurability, uniform-separation, and integrability conditions
needed for iterated integration.

\begin{definition}[Open--KPZ Barnes-admissible contour family]
\label{S-ct:def1}
\label{S-ct:def:open-kpz-barnes-admissible-family}
Fix \(p\in\mathbb C^{d+2}\). An \emph{open--KPZ Barnes-admissible contour
family for \(p\)} is a collection
\[
\mathfrak C=(\gamma_i,g_i)_{i=1}^d
\]
of Borel maps
\[
\gamma_i:\mathbb C^{i-1}\times\mathbb R\longrightarrow\mathbb C,
\qquad
g_i:\mathbb C^{i-1}\times\mathbb R\longrightarrow\mathbb C,
\qquad 1\le i\le d,
\]
satisfying the conditions below.

For \(s=(s_1,\ldots,s_d)\in\mathbb R^d\), write
\[
s_{\le i}:=(s_1,\ldots,s_i),
\qquad
s_{<i}:=(s_1,\ldots,s_{i-1}).
\]
Define the contour points recursively by
\begin{equation}
\label{S-ct:open-kpz-recursive-contour-points}
w_{<1}(s_{<1}):=()\in\mathbb C^0,
\qquad
w_i(s_{\le i})
:=
\gamma_i\bigl(w_{<i}(s_{<i});s_i\bigr),
\end{equation}
where
\[
w_{<i}(s_{<i})
:=
\bigl(w_1(s_{\le1}),\ldots,w_{i-1}(s_{\le i-1})\bigr)
\in\mathbb C^{i-1}.
\]

For every \(1\le i\le d\) and every
\(s_{<i}\in\mathbb R^{i-1}\), the slice
\[
r\longmapsto
\gamma_i\bigl(w_{<i}(s_{<i});r\bigr)
\]
must be a parametrized Bromwich separator defined in Definition \ref{S-ct:def:parametrized-bromwich-separator}. Denote its image and the two
components of its complement by
\begin{equation}
\label{S-ct:open-kpz-contour-slices}
\Gamma_i(s_{<i})
:=
\gamma_i\bigl(w_{<i}(s_{<i});\mathbb R\bigr),
\qquad
D_i^\pm(s_{<i})
:=
D_{\Gamma_i(s_{<i})}^\pm.
\end{equation}
At every differentiability point of this slice, require
\begin{equation}
\label{S-ct:open-kpz-contour-derivative}
g_i\bigl(w_{<i}(s_{<i});r\bigr)
=
\frac{d}{dr}
\gamma_i\bigl(w_{<i}(s_{<i});r\bigr).
\end{equation}
At nondifferentiability points, \(g_i\) may be assigned arbitrary complex
values, subject to Borel measurability.

For notational convenience, set
\[
z_1(s_{<1}):=0,
\qquad
z_i(s_{<i}):=w_{i-1}(s_{\le i-1})
\quad(2\le i\le d).
\]
For \(i=1\), the \(z\)-argument in
\(\mathsf L_1(p;z)\), \(\mathsf R_1(p;z)\), and
\(\mathsf A_1^\pm(p;z)\) is ignored. For every \(1\le i\le d\) and every
\(s_{<i}\in\mathbb R^{i-1}\), require
\begin{equation}
\label{S-ct:open-kpz-side-and-collision-conditions}
\begin{aligned}
\mathsf A_i^-\bigl(p;z_i(s_{<i})\bigr)
&\subset D_i^-(s_{<i}),\\
\mathsf A_i^+\bigl(p;z_i(s_{<i})\bigr)
&\subset D_i^+(s_{<i}),\\
\Gamma_i(s_{<i})\cap\mathsf P_i(p)
&=\varnothing.
\end{aligned}
\end{equation}
In words, the \(i\)-th contour must separate all effective negative-side
poles from all effective positive-side poles, and it must avoid values that
would cause a pole collision at the next recursive step.

The separation in \eqref{S-ct:open-kpz-side-and-collision-conditions} is required
to be locally uniform in the preceding parameters: for every \(T>0\) and
\(1\le i\le d\),
\begin{equation}
\label{S-ct:open-kpz-locally-uniform-separation}
\inf_{\substack{
s_{<i}\in[-T,T]^{i-1}\\
q\in
\mathsf A_i^-(p;z_i(s_{<i}))
\cup
\mathsf A_i^+(p;z_i(s_{<i}))
\cup
\mathsf P_i(p)}}
\operatorname{dist}\bigl(q,\Gamma_i(s_{<i})\bigr)>0,
\end{equation}
with the convention that the infimum over an empty set is \(+\infty\).

In addition, no recursively generated point may be a pole of any
non-reciprocal Gamma factor in
\eqref{S-ct:open-kpz-entire-Xi-definition}. Explicitly, for every
\(s\in\mathbb R^d\), with \(w_i=w_i(s_{\le i})\), require
\[
u+\frac{\lambda_1+w_1}{2}\notin-\mathbb N_0,
\qquad
u+\frac{\lambda_1-w_1}{2}\notin-\mathbb N_0,
\]
\[
v-\frac{\lambda_d+w_d}{2}\notin-\mathbb N_0,
\qquad
v-\frac{\lambda_d-w_d}{2}\notin-\mathbb N_0,
\]
and, for \(1\le i<d\) and \(\sigma,\tau\in\{-1,1\}\),
\[
\frac{-\delta_i+\sigma w_i+\tau w_{i+1}}{2}
\notin-\mathbb N_0.
\]

Define the pulled-back integrand on \(\mathbb R^d\) by
\begin{equation}
\label{S-ct:open-kpz-pulled-back-integrand}
F_{\mathfrak C}(s;p)
:=
\Xi_{u,v}^{(d)}
\bigl(w_1(s_{\le1}),\ldots,w_d(s_{\le d});\lambda,\theta\bigr)
\prod_{i=1}^d
g_i\bigl(w_{<i}(s_{<i});s_i\bigr).
\end{equation}
Finally, require
\[
F_{\mathfrak C}(\,\cdot\,;p)
\in L^1(\mathbb R^d,ds_1\cdots ds_d).
\]
For an admissible family, define
\begin{equation}
\label{S-ct:open-kpz-iterated-contour-integral}
\int_{\mathfrak C}^{\mathrm{it}}
\Xi_{u,v}^{(d)}(w;\lambda,\theta)\,dw_d\cdots dw_1
:=
\int_{\mathbb R^d}F_{\mathfrak C}(s;p)\,ds_1\cdots ds_d.
\end{equation}
The superscript \(\mathrm{it}\) emphasizes the recursive construction. In
particular, the contour for \(w_i\) may depend on the previously generated
points \(w_1,\ldots,w_{i-1}\).
\end{definition}

Once an admissible family has been chosen, the nested integral is
well-defined. At this stage we retain the family in the notation; the next
lemma will prove that the apparent dependence disappears.

\begin{definition}[Contour-dependent regular value]
\label{S-ct:def:open-kpz-contour-dependent-regular-value}
Let \(\mathfrak C\) be an open--KPZ Barnes-admissible contour family for
\(p=(u,v,\lambda_1,\ldots,\lambda_d)\). Define
\begin{equation}
\label{S-ct:open-kpz-entire-transform-regular-point}
\begin{aligned}
\mathcal J_{\mathfrak C;u,v}^{(d)}
(\lambda_1,\ldots,\lambda_d;
 \theta_1,\ldots,\theta_{d-1})
&:=
(8\pi\mathrm i)^{-d}
\prod_{i=1}^{d-1}\Gamma(-\delta_i)^{-1}
\\
&\quad\times
\int_{\mathfrak C}^{\mathrm{it}}
\Xi_{u,v}^{(d)}(w;\lambda,\theta)\,dw_d\cdots dw_1.
\end{aligned}
\end{equation}

\end{definition}
\begin{remark}
    This value is called contour-dependent because it is defined relative to the
chosen admissible family \(\mathfrak C\).
\end{remark}

The possible contour pinches occur on a locally finite collection of affine
hyperplanes. Excluding those resonances gives the natural parameter domain
for existence, contour independence, and holomorphy.

\begin{definition}\label{S-ct:def2}
Let \(\mathbb N_0=\mathbb Z_{\ge0}\).
For $d\in\mathbb{Z}_{\geq1}$, define an open subset $\mathscr B^{(d)}\subset\mathbb C^{d+2}$ by
    \[
\mathscr B^{(d)}
=
\left\{
p=(u,v,\lambda_1,\ldots,\lambda_d)\in\mathbb C^{d+2}:
\begin{array}{l}
2u+\lambda_1\notin-\mathbb N_0,\\
2v-\lambda_i\notin-\mathbb N_0\quad(1\le i\le d),\\
\lambda_i-\lambda_{i+1}\notin\mathbb N_0\quad(1\le i<d),\\
u+v\notin-\mathbb N_0
\end{array}
\right\}.
\]
\end{definition}

We can now state the basic analytic result for the nested integral.

\begin{lemma}\label{S-ct:lem1}
Assume the notation of Definition~\ref{S-ct:def:open-kpz-barnes-integrand}, and
let \(\mathscr B^{(d)}\subset\mathbb C^{d+2}\) be as in
Definition~\ref{S-ct:def2}. For every
\[
p=(u,v,\lambda_1,\ldots,\lambda_d)\in\mathscr B^{(d)},
\]
there exists an open--KPZ Barnes-admissible contour family for \(p\).
Moreover, the value in
\eqref{S-ct:open-kpz-entire-transform-regular-point} is independent of the
choice of admissible family \(\mathfrak C\). Hence we may define
\[
\mathcal J_{u,v}^{(d)}
(\lambda_1,\ldots,\lambda_d;\theta_1,\ldots,\theta_{d-1})
:=
\mathcal J_{\mathfrak C;u,v}^{(d)}
(\lambda_1,\ldots,\lambda_d;\theta_1,\ldots,\theta_{d-1}),
\]
where \(\mathfrak C\) is any open--KPZ Barnes-admissible contour family
for \(p\). The resulting map
\[
p\longmapsto
\mathcal J_{u,v}^{(d)}
(\lambda_1,\ldots,\lambda_d;\theta_1,\ldots,\theta_{d-1})
\]
is holomorphic on \(\mathscr B^{(d)}\).
\end{lemma}

\begin{proof}
We use the notation of Definition~\ref{S-ct:def:open-kpz-pole-data} and the following elementary identities. For every \(1\le i\le d\)
and every \(z\in\mathbb C\),
\[
\mathsf A_i^-(p;z)\cap\mathsf A_i^+(p;z)
=
\mathsf L_i(p;z)\cap\mathsf R_i(p;z),
\]
and
\[
\mathsf A_i^-(p;z)\cup\mathsf A_i^+(p;z)
=
\mathsf L_i(p;z)\cup\mathsf R_i(p;z)
\cup\mathsf Q_i^-(p)\cup\mathsf Q_i^+(p).
\] The proof has
five steps.

\medskip
\noindent\textbf{Step 1: Identify and separate the pole strings.}
We first record the pole geometry needed to construct the contours. The set
\(\mathscr B^{(d)}\) is open, since its complement is a finite union of inverse
images of closed discrete sets under affine maps.

For \(1\le i<d\), equating the transition strings in
\(\mathsf L_{i+1}(p;z)\) and \(\mathsf R_{i+1}(p;z)\) gives
\[
\mathsf P_i(p)
=
\{\delta_i-k:k\in\mathbb N_0\}
\cup
\{-\delta_i+k:k\in\mathbb N_0\}
\cup
\begin{cases}
\mathsf Q_i^-(p)\cup\mathsf Q_i^+(p),&i=d-1,\\
\varnothing,&i<d-1.
\end{cases}
\]
Indeed, the remaining collision equation would require
\(\delta_i\in\mathbb N_0\), which is excluded on \(\mathscr B^{(d)}\).
The terminal boundary--boundary collision is likewise excluded by
\(2v-\lambda_d\notin-\mathbb N_0\). Thus the sets
\(\mathsf P_i(p)\) and \(\mathsf Q_i^\pm(p)\) are finite unions of
one-sided arithmetic progressions with non-zero real
step.

We shall use the following uniform separation consequence. If \(i\ge2\),
\(M<\infty\), and \(\rho>0\), then
\begin{equation}
\label{S-ct:eq:uniform-effective-separation}
\inf_{\substack{
|\Re z|\le M\\
\operatorname{dist}(z,E_{i-1}(p))\ge\rho}}
\operatorname{dist}\bigl(
\mathsf A_i^-(p;z),\mathsf A_i^+(p;z)
\bigr)>0.
\end{equation}
To see this, compare one negative and one positive labelled string before the tie-breaking
deletions. The
difference of two labelled points has the form
\[
\mu z+c-2k,
\qquad
\mu\in\{0,\pm1,\pm2\},
\]
where \(c\) ranges over a finite set depending only on \(p\), and \(k\) ranges in
one of \(\mathbb Z,\mathbb N_0,-\mathbb N_0\) according to the pair. If \(\mu=0\), a zero would give one
of the relations excluded by \(p\in\mathscr B^{(d)}\). If \(\mu\ne0\), a
zero belongs to \(E_{i-1}(p)\). Taking the minimum over the finitely many
pairs proves \eqref{S-ct:eq:uniform-effective-separation}. The same argument gives
\[
\operatorname{dist}\bigl(
\mathsf A_1^-(p),\mathsf A_1^+(p)
\bigr)>0.
\]

\medskip
\noindent\textbf{Step 2: Construct the contours recursively.}
We now use Lemma~\ref{S-ct:lem2} to construct an admissible family. At the first
level, apply it to
\[
S^-=\mathsf A_1^-(p),\qquad
S^+=\mathsf A_1^+(p),\qquad
H=\mathsf P_1(p).
\]
This gives a Bromwich separator \(\gamma_1\), a Borel derivative
representative \(g_1\), and constants \(M_1,\rho_1>0\) such that every
\(w_1=\gamma_1(s_1)\) satisfies
\[
|\Re w_1|\le M_1,\qquad
|\Im w_1-s_1|\le M_1,\qquad
\operatorname{dist}(w_1,E_1(p))\ge\rho_1.
\]

Suppose levels \(1,\ldots,i-1\) have been constructed and put
\[
Z_i:=
\left\{
z\in\mathbb C:
|\Re z|\le M_{i-1},\
\operatorname{dist}(z,E_{i-1}(p))\ge\rho_{i-1}
\right\}.
\]
By \eqref{S-ct:eq:uniform-effective-separation}, the sets
\(\mathsf A_i^-(p;z)\) and \(\mathsf A_i^+(p;z)\) are uniformly separated
for \(z\in Z_i\). Their labelled heads depend affinely on \(z\), and their
tie-breaking indicators are Borel. Apply Lemma~\ref{S-ct:lem2} with parameter
space \(Z_i\), with
\[
S^-(z)=\mathsf A_i^-(p;z),\qquad
S^+(z)=\mathsf A_i^+(p;z),\qquad
H=\mathsf P_i(p).
\]
The lemma therefore produces Borel maps
\[
\widehat\gamma_i:Z_i\times\mathbb R\to\mathbb C,
\qquad
\widehat g_i:Z_i\times\mathbb R\to\mathbb C
\]
and constants \(M_i,\rho_i>0\), uniform in \(z\in Z_i\).

Extend these maps Borelly outside \(Z_i\) and set
\[
\gamma_i(z_1,\ldots,z_{i-1};r)
:=\widehat\gamma_i(z_{i-1};r),
\qquad
g_i(z_1,\ldots,z_{i-1};r)
:=\widehat g_i(z_{i-1};r).
\]
Every generated \(w_{i-1}\) belongs to \(Z_i\), so the resulting \(w_i\)
satisfies
\begin{equation}
\label{S-ct:eq:generated-contour-bounds}
|\Re w_i|\le M_i,\qquad
|\Im w_i-s_i|\le M_i,\qquad
\operatorname{dist}(w_i,E_i(p))\ge\rho_i.
\end{equation}
This completes the recursive construction and gives all the required side,
collision-avoidance, and uniform-separation conditions.

\medskip
\noindent\textbf{Step 3: Verify pole avoidance and integrability.}
The poles of the non-reciprocal Gamma factors are exactly the points in the
corresponding strings \(\mathsf L_i\) and \(\mathsf R_i\). Since
\[
\mathsf L_i(p;z)\cup\mathsf R_i(p;z)
\subset
\mathsf A_i^-(p;z)\cup\mathsf A_i^+(p;z),
\]
none of these Gamma factors has a pole on the generated contours.

Standard vertical-strip estimates for the Gamma function, together with
\eqref{S-ct:eq:generated-contour-bounds}, give
\[
|F_{\mathfrak C}(s;p)|
\le
C(1+\|s\|)^N
\exp\left\{
-\frac18\sum_{i=1}^d\Delta_i s_i^2
+A\sum_{i=1}^d|s_i|
\right\}.
\]
Here we also used the boundedness of the derivative representatives and
\[
\Re(w_i^2)\le-\frac12s_i^2+C_i.
\]
Since every \(\Delta_i>0\), the displayed bound is integrable on
\(\mathbb R^d\). Hence the constructed family is open--KPZ
Barnes-admissible.

\medskip
\noindent\textbf{Step 4: Prove contour independence.}

For an admissible contour family \(\mathfrak C\), define the unnormalized
iterated integral
\[
I_{\mathfrak C}(p)
:=
\int_{\mathfrak C}^{\mathrm{it}}
\Xi_{u,v}^{(d)}(w;\lambda,\theta)\,
dw_d\cdots dw_1.
\]

We integrate out the variables \(w_d,\ldots,w_2\) by a descending recursion.
Set
\[
\mathcal E_i(w)
:=
\exp\left\{\frac14\Delta_i(\lambda_i^2+w^2)\right\}
\frac{1}{\Gamma(w)\Gamma(-w)}
\]
and
\[
K_i(w,z)
:=
\prod_{\sigma,\tau\in\{-1,1\}}
\Gamma\left(
\frac{-\delta_i+\sigma w+\tau z}{2}
\right).
\]
Define
\[
G_d(w)
:=
\mathcal E_d(w)
\Gamma\left(v-\frac{\lambda_d+w}{2}\right)
\Gamma\left(v-\frac{\lambda_d-w}{2}\right).
\]
Descending in \(i\), we construct \(G_i\) with the following properties:
\begin{enumerate}
\item its poles are contained in
\(\mathsf Q_i^-(p)\cup\mathsf Q_i^+(p)\);
\item it vanishes at every
\(m\in\mathbb Z\setminus
(\mathsf Q_i^-(p)\cup\mathsf Q_i^+(p))\),
of order at least one if \(m\ne0\) and at least two if \(m=0\);
\item it has Gaussian decay on every vertical strip:
\[
|G_i(x+\sqrt{-1}y)|
\le C(1+|y|)^M e^{-\eta y^2}
\]
for all sufficiently large \(|y|\).
\end{enumerate}

The initial function \(G_d\) has these properties. Its only poles are the
two boundary strings \(\mathsf Q_d^-(p)\) and \(\mathsf Q_d^+(p)\). The
factor \(1/(\Gamma(w)\Gamma(-w))\) vanishes at every integer, with a double
zero at \(0\), unless a boundary pole cancels the asserted zero. Finally,
the factor \(e^{\Delta_dw^2/4}\), together with the standard vertical-strip
Gamma estimates, gives the required Gaussian decay.

Suppose \(G_{i+1}\) has these properties. For \(w\notin E_i(p)\), apply
Lemma~\ref{S-ct:lem2} with \(Z=\{w\}\),
\[
S^-(w)=\mathsf A_{i+1}^-(p;w),\qquad
S^+(w)=\mathsf A_{i+1}^+(p;w),\qquad
H=\varnothing,
\]
and let \(\Gamma\) be any resulting separator placing
\(\mathsf A_{i+1}^-(p;w)\) and
\(\mathsf A_{i+1}^+(p;w)\) on their prescribed sides, and define
\[
H_i(w):=\int_\Gamma K_i(w,z)G_{i+1}(z)\,dz,
\qquad
G_i(w):=\mathcal E_i(w)H_i(w).
\]
The integral converges absolutely by Gaussian decay. Lemma~\ref{S-ct:lem3}
shows that it is independent of the chosen separator, and a locally fixed
contour shows that \(H_i\) is holomorphic on
\(\mathbb C\setminus E_i(p)\).

It remains only to understand the isolated points of \(E_i(p)\). At a point
of \(\mathsf Q_i^-(p)\cup\mathsf Q_i^+(p)\), fix a contour outside small
discs around the finitely many colliding labelled poles and compare the
nearby contours by residues. Only finitely many labels participate, and
their residues are meromorphic functions of \(w\); hence \(H_i\) has at
worst a finite-order pole there. At a point
\[
w_0\in
\mathsf P_i(p)\setminus
\bigl(\mathsf Q_i^-(p)\cup\mathsf Q_i^+(p)\bigr),
\]
each pinch consists of two transition poles. The corresponding transition
equations force their common value \(z_0\) to be an integer. A third
transition pole cannot meet them, because that would imply
\(\delta_i\in\mathbb N_0\), contrary to \(p\in\mathscr B^{(d)}\). Moreover,
if \(z_0\) belonged to
\(\mathsf Q_{i+1}^-(p)\cup\mathsf Q_{i+1}^+(p)\), then the same collision
equations would put \(w_0\) in
\(\mathsf Q_i^-(p)\cup\mathsf Q_i^+(p)\), which was excluded. By induction,
\(G_{i+1}\) vanishes at \(z_0\). In local coordinates
\(h=w-w_0\) and \(\zeta=z-z_0\), the singular part therefore has the form
\[
\frac{\zeta^m\Phi(w,\zeta)}
     {(\zeta-h)(\zeta+h)},
\qquad m\ge1,
\]
with \(\Phi\) holomorphic. The corresponding residues are holomorphic in
\(h\), so the singularity at \(w_0\) is removable. This proves the first
two properties of \(G_i\).

For completeness, the decay estimate is also uniform in this induction.
Fix a strip \(|\operatorname{Re}w|\le B\). The points of \(E_i(p)\) in
that strip lie on finitely many horizontal levels, so there is \(R_B\) such
that
\[
\operatorname{dist}(w,E_i(p))\ge1
\quad\text{whenever}\quad
|\operatorname{Re}w|\le B,\ |\operatorname{Im}w|\ge R_B.
\]
On this parameter set Lemma~\ref{S-ct:lem2} supplies separators with uniform
bounds and clearance. The inductive Gaussian estimate for \(G_{i+1}\)
and the vertical-strip Gamma estimates then give
\(|H_i(w)|\le C(1+|\operatorname{Im}w|)^M
e^{A|\operatorname{Im}w|}\). Multiplication by
\(\mathcal E_i(w)\) contributes
\(e^{-\Delta_i(\operatorname{Im}w)^2/4}\), up to polynomial and exponential
factors. After enlarging the constants, this proves the asserted Gaussian
decay of \(G_i\).

Now let \(\mathfrak C\) be any admissible family and put
\[
B_u(w):=
\Gamma\left(u+\frac{\lambda_1-w}{2}\right)
\Gamma\left(u+\frac{\lambda_1+w}{2}\right).
\]
We justify the descending integrations before using them. Starting from
\(F_{\mathfrak C}\in L^1(\mathbb R^d)\), Fubini's theorem gives absolutely
integrable sections for almost every preceding prefix. Descending from
\(w_d\), the absolute value of each partially integrated function is bounded
by the corresponding integral of the absolute value at the next level; thus
each stage remains integrable. On every such section, contour independence
identifies the partial integral with the function \(H_i\) defined above.
The exceptional values assigned to a derivative representative at corners
occur on a Borel set whose one-dimensional sections are null, and hence form
a product-null set by Fubini. Therefore repeated use of Fubini's theorem and
the definition of \(H_i\) gives
\[
I_{\mathfrak C}(p)
=
\int_{\Gamma_1}B_u(w)G_1(w)\,dw.
\]
The integrand has Gaussian decay and all its poles lie in
\(\mathsf A_1^-(p)\cup\mathsf A_1^+(p)\). Any two admissible first contours
give the same side assignment to these poles, so Lemma~\ref{S-ct:lem3} yields
\[
I_{\mathfrak C}(p)=I_{\mathfrak C'}(p).
\]
Thus both the unnormalized integral and
\(\mathcal J_{\mathfrak C;u,v}^{(d)}\) are independent of the admissible
family.

\medskip
\noindent\textbf{Step 5: Prove holomorphy in \(p\).}
Fix \(p^0\in\mathscr B^{(d)}\) and choose the admissible family
\(\mathfrak C^0\) constructed above. Its contours have a uniform positive
distance from all relevant pole and collision strings. Since the heads of
these strings depend affinely on \(p\), the effective side assignments are
stable under a sufficiently small change of parameters. Indeed, an
assignment can change only through one of
\[
\mathsf L_i\cap\mathsf R_i,\qquad
\mathsf Q_i^-\cap\mathsf R_i,\qquad
\mathsf Q_i^+\cap\mathsf L_i,\qquad
\mathsf Q_i^-\cap\mathsf Q_i^+.
\]
The defining exclusions for \(\mathscr B^{(d)}\), together with the
positive distance from the collision sets \(E_i(p^0)\), prevent these events
for all recursively generated points. The affine dependence of the string
heads, the uniform margins on compact parameter intervals, and the fixed
directions of the arithmetic tails then give a neighbourhood
\(U\Subset\mathscr B^{(d)}\) of \(p^0\) on which the same family
\(\mathfrak C^0\) remains admissible, with uniform positive separation.

For \(p\in U\), write the integral over this fixed family as
\[
I(p)=\int_{\mathbb R^d}F_{\mathfrak C^0}(s;p)\,ds.
\]
For every fixed \(s\), the integrand is holomorphic in \(p\), and the
vertical-strip estimates give the uniform majorant
\[
|F_{\mathfrak C^0}(s;p)|
\le
C(1+\|s\|)^N
\exp\left\{
-\frac18\sum_{i=1}^d\Delta_i s_i^2
+A\sum_{i=1}^d|s_i|
\right\},
\qquad p\in U.
\]
The majorant is integrable, so the holomorphic parameter-integral theorem
shows that \(I\) is holomorphic on \(U\). Since \(p^0\) was arbitrary,
\(I\) is holomorphic on \(\mathscr B^{(d)}\).

Finally,
\[
\mathcal J_{u,v}^{(d)}
=
(8\pi\sqrt{-1})^{-d}
\prod_{i=1}^{d-1}\Gamma(-\delta_i)^{-1}I(p).
\]
Each reciprocal Gamma factor is entire in \(p\). Therefore
\(p\mapsto\mathcal J_{u,v}^{(d)}\) is holomorphic on
\(\mathscr B^{(d)}\).
\end{proof}

Lemma~\ref{S-ct:lem1} establishes the analytic object used in the rest of the
paper. The next two lemmas supply the geometric separator construction and
the residue comparison invoked in its proof; they are stated separately so
that the measurability and uniformity requirements remain explicit.

\medskip
\noindent\textbf{Labelled-family convention.}
For a labelled family
\[
T=\{(\ell,z_\ell):\ell\in L_T\}
\]
in \(\mathbb C\), write
\[
\underline T:=\{z_\ell:\ell\in L_T\}
\]
for its underlying geometric set. Inclusions, local finiteness, and distances
involving labelled families refer to their underlying geometric sets, whereas
\[
|T|:=|L_T|
\]
counts labels, including labels with the same geometric location. We use the
conventions
\[
\operatorname{dist}(A,B)=+\infty
\quad\text{if \(A=\varnothing\) or \(B=\varnothing\)},\qquad
\sup\varnothing=0,\qquad
\inf\varnothing=+\infty.
\]

\begin{lemma}[Uniform separator for one-sided arithmetic strings]
\label{S-ct:lem2}
Let \(Z\) be a standard Borel space, and let \(I_-\) and \(I_+\) be finite
index sets. Suppose that
\[
a_\alpha,b_\beta:Z\to\mathbb C,
\qquad
\chi^-_{\alpha,n},\chi^+_{\beta,n}:Z\to\{0,1\}
\]
are Borel maps, where
\(\alpha\in I_-\), \(\beta\in I_+\), and \(n\in\mathbb N_0\). For
\(\zeta\in Z\), define the labelled families
\[
S^-(\zeta)
:=
\left\{
\bigl((\alpha,n),a_\alpha(\zeta)-2n\bigr):
\alpha\in I_-,\ n\in\mathbb N_0,\
\chi^-_{\alpha,n}(\zeta)=1
\right\},
\]
\[
S^+(\zeta)
:=
\left\{
\bigl((\beta,n),b_\beta(\zeta)+2n\bigr):
\beta\in I_+,\ n\in\mathbb N_0,\
\chi^+_{\beta,n}(\zeta)=1
\right\}.
\]
Assume that, for some \(M<\infty\),
\[
\sup_{\substack{\zeta\in Z\\ \alpha\in I_-}}
|\operatorname{Re}a_\alpha(\zeta)|
\le M,
\qquad
\sup_{\substack{\zeta\in Z\\ \beta\in I_+}}
|\operatorname{Re}b_\beta(\zeta)|
\le M,
\]
and
\[
\inf_{\zeta\in Z}
\operatorname{dist}\bigl(
\underline{S^-(\zeta)},\underline{S^+(\zeta)}
\bigr)\in(0,\infty].
\]

Let
\[
H=
\bigcup_{\ell=1}^J
\{h_\ell+\tau_\ell n:n\in\mathbb N_0\},
\qquad
\tau_\ell\in\{\pm1,\pm2\},
\]
for some \(J\in\mathbb N_0\). Then there exist Borel maps
\[
\widehat\gamma,\widehat g:
Z\times\mathbb R\longrightarrow\mathbb C
\]
and constants \(C,c>0\) such that, for every \(\zeta\in Z\), the map
\[
r\longmapsto\widehat\gamma(\zeta;r)
\]
is a parametrized Bromwich separator. Writing
\[
\widehat\Gamma(\zeta)
:=
\widehat\gamma(\zeta;\mathbb R),
\]
we have
\[
\underline{S^-(\zeta)}
\subset D^-_{\widehat\Gamma(\zeta)},
\qquad
\underline{S^+(\zeta)}
\subset D^+_{\widehat\Gamma(\zeta)},
\]
and
\[
\operatorname{dist}\left(
\widehat\Gamma(\zeta),
\underline{S^-(\zeta)}
\cup
\underline{S^+(\zeta)}
\cup H
\right)\ge c.
\]
Moreover,
\[
|\operatorname{Re}\widehat\gamma(\zeta;r)|
+
|\operatorname{Im}\widehat\gamma(\zeta;r)-r|
+
|\widehat g(\zeta;r)|
\le C,
\]
and
\[
\widehat g(\zeta;r)
=
\frac{d}{dr}\widehat\gamma(\zeta;r)
\]
at every differentiability point of
\(r\mapsto\widehat\gamma(\zeta;r)\).
\end{lemma}

 \begin{proof}
If \(Z=\varnothing\), the conclusion is immediate. Assume \(Z\ne\varnothing\)
and set
\[
\sigma:=
\min\left\{
1,\,
\inf_{\zeta\in Z}
\operatorname{dist}\bigl(S^-(\zeta),S^+(\zeta)\bigr)
\right\}>0.
\]
We divide the proof into three steps.

\medskip
\medskip
\noindent\textbf{Step 1: Keep only the points near the middle of the plane.}
Recall from the hypotheses that \(M<\infty\) is chosen so that
\[
|\operatorname{Re}a_\alpha(\zeta)|\le M,
\qquad
|\operatorname{Re}b_\beta(\zeta)|\le M
\]
for every \(\zeta\in Z\), \(\alpha\in I_-\), and \(\beta\in I_+\).
Thus the heads of all the arithmetic strings lie in the fixed strip
\[
\{z\in\mathbb C:|\operatorname{Re}z|\le M\}.
\]

Set
\[
E_H:=\{\lvert\operatorname{Re}h\rvert:h\in H\}\subset[0,\infty).
\]
This set is locally finite. Indeed, if \(T<\infty\) and
\(h=h_\ell+\tau_\ell n\) satisfies
\(\lvert\operatorname{Re}h\rvert\le T\), then
\[
n\le T+\lvert\operatorname{Re}h_\ell\rvert,
\]
because \(\lvert\tau_\ell\rvert\ge1\). Only finitely many indices can
therefore contribute to \(E_H\cap[0,T]\).

Choose \(B>M+10\) with \(B\notin E_H\); if \(H=\varnothing\), any such
\(B\) will do. Local finiteness now permits us to choose
\(\delta\in(0,1]\) such that
\[
H\cap
\{z:B-2\delta\le|\operatorname{Re}z|\le B+2\delta\}
=\varnothing.
\]

For \(\zeta\in Z\), retain only those points of the left strings that have
not yet moved past the line \(\operatorname{Re}z=-B\):
\[
L(\zeta)
:=
\left\{
\bigl((\alpha,n),a_\alpha(\zeta)-2n\bigr)\in S^-(\zeta):
\operatorname{Re}\bigl(a_\alpha(\zeta)-2n\bigr)\ge-B
\right\}.
\]
Similarly, retain only those points of the right strings that have not yet
moved past \(\operatorname{Re}z=B\):
\[
R(\zeta)
:=
\left\{
\bigl((\beta,n),b_\beta(\zeta)+2n\bigr)\in S^+(\zeta):
\operatorname{Re}\bigl(b_\beta(\zeta)+2n\bigr)\le B
\right\}.
\]
Finally, retain the points of \(H\) lying between these two lines:
\[
P:=H\cap\{z:|\operatorname{Re}z|\le B\}.
\]
By the choice of \(\delta\), every point of \(P\) in fact satisfies
\(|\operatorname{Re}z|<B-2\delta\).

These active sets are uniformly finite. Indeed, if
\[
a_\alpha(\zeta)-2n\in\underline{L(\zeta)},
\]
then
\[
-B
\le\operatorname{Re}a_\alpha(\zeta)-2n
\le M-2n,
\]
so
\[
n\le\frac{M+B}{2}.
\]
The same argument shows that every label contributing to \(R(\zeta)\)
satisfies the same bound. Because \(I_-\) and \(I_+\) are finite, there is
\(N<\infty\), independent of \(\zeta\), such that
\[
|L(\zeta)|+|R(\zeta)|+|P|\le N.
\]

The points omitted from \(L(\zeta)\) already lie strictly to the left of
\(\operatorname{Re}z=-B\), and those omitted from \(R(\zeta)\) already lie
strictly to the right of \(\operatorname{Re}z=B\). Therefore, once we
construct a separator inside the strip \(-B<\operatorname{Re}z<B\), all
omitted points will automatically lie on the correct side.

\medskip
\noindent\textbf{Step 2: Construct a uniform separator for the active points.}
We use the following finite geometric fact.

\smallskip
\noindent\emph{Finite separator claim.}
Given \(N,A,B,\sigma,\delta\), with \(B>A+10\), there exist
\(c_0,\kappa>0\) and \(C_0<\infty\) such that every finite labelled
configuration \(L,R\) and finite set \(P\) satisfying
\[
|L|+|R|+|P|\le N,
\qquad
\operatorname{dist}(L,R)\ge\sigma,
\]
\[
\underline L\subset\{-B\le\operatorname{Re}z\le A\},
\qquad
\underline R\subset\{-A\le\operatorname{Re}z\le B\},
\]
\[
P\subset\{|\operatorname{Re}z|\le B-\delta\}
\]
admits a parametrized Bromwich separator \(\gamma\), with image \(\Gamma\),
such that
\[
\underline L\subset D^-_\Gamma,
\qquad
\underline R\subset D^+_\Gamma,
\]
\[
-B+\kappa\le\operatorname{Re}z\le B-\kappa
\quad(z\in\Gamma),
\]
\[
\operatorname{dist}\bigl(
\Gamma,\underline L\cup\underline R\cup P
\bigr)\ge c_0,
\]
and
\[
|\operatorname{Re}\gamma(r)|
+
|\operatorname{Im}\gamma(r)-r|
+
|\gamma'(r)|
\le C_0
\]
at every differentiability point. For Borel families of finite
configurations, the separator and a bounded derivative representative can be
chosen Borel measurably.

To prove the claim, choose
\[
0<\varepsilon\ll
\frac{\min\{\sigma,\delta,B-A,1\}}{N+1}
\]
so small that, in particular,
\(4N\varepsilon<\sigma\) and
\(4N^2\varepsilon<\delta/10\). Surround the points of
\(\underline L\cup\underline R\cup P\) by closed
\(\varepsilon\)-discs, and let \(C_1,\ldots,C_m\) be the connected
components of their union. For a compact connected set \(C\), write
\(\operatorname{fill}(C)\) for \(C\) together with all bounded components
of \(\mathbb C\setminus C\). The fills of two disjoint planar continua are
either disjoint or one contains the other. After discarding repetitions and
every fill properly contained in another, we obtain maximal full compact
sets \(K_1,\ldots,K_q\) that are pairwise disjoint and contain all the
discs.

A component made from at most \(N\) intersecting \(\varepsilon\)-discs has
diameter at most \(2N\varepsilon\), and filling does not enlarge its convex
hull. Hence every \(K_j\) has diameter at most \(2N\varepsilon\). In
particular, no \(K_j\) can contain both a point of \(\underline L\) and a
point of \(\underline R\), since those two sets are at distance at least
\(\sigma\).

Declare the maximal clusters meeting \(\underline R\) to be right clusters
and all remaining clusters to be left clusters. Their total horizontal
projection length is at most \(2N^2\varepsilon<\delta/10\). Consequently,
the interval
\((B-3\delta/4,B-\delta/4)\) contains a point \(X\) such that the vertical
line \(\operatorname{Re}z=X\) misses every cluster. Starting with the
half-plane to the right of this line, join each point of \(\underline R\)
lying to the left of this line by a segment to a common root on the line. Choose the root
off the finitely many lines through pairs of distinct active points.
The segments then meet only at the root and their interiors miss all
active points. Attach a small polygonal disc at the root, then disjoint
narrow bands along the segments with small polygonal discs at their ends.
Each attachment replaces a boundary interval by a simple polygonal arc.
All changes can be made within one unit of the height range of the points.
The boundary is thus a proper simple
piecewise linear curve with vertical tails, separating
\(\underline L\) from \(\underline R\).

The choices can be made with a uniform positive clearance from all active points
and within a fixed vertical strip. To see the uniformity explicitly,
partition the active points into horizontal groups by placing a break at
every consecutive imaginary-height gap larger than a fixed number
$H>4B+4$. There are at most $N$ groups and each group, after vertical
translation, has height at most $(N-1)H$. The allowed finite configurations
in this bounded rectangle have compact closure, with the left--right
separation still at least $\sigma$. For each limiting configuration the
polygonal construction has positive clearance; a small perturbation of
its points preserves a slightly smaller clearance. A finite subcover
therefore gives a common positive clearance and a common length bound.
One may prescribe the same vertical entrance and exit line for every
group. Join the resulting separators along that line in the empty
horizontal gaps. The added pieces are vertical and do not affect the
bound on nonvertical length. Since there are at most $N$ groups, the
total nonvertical length is uniformly bounded.
Arclength parametrization, followed by a bounded adjustment on the upper
tail, gives the stated parametrization bounds.

For the Borel choice, enumerate all rational piecewise linear Bromwich
separators satisfying slightly weaker uniform bounds. For each candidate,
the conditions that it has the prescribed side assignments and clearance
are Borel conditions on the padded finite configuration. A sufficiently
close rational approximation of the separator constructed above remains
admissible. Thus the candidates cover all allowed configurations, and
choosing the first admissible candidate gives a Borel separator and a Borel
derivative representative. This proves the finite separator claim.

Apply the claim with \(A=M\) to
\[
L=L(\zeta),\qquad R=R(\zeta),\qquad P=P.
\]
We obtain Borel maps
\[
\widehat\gamma,\widehat g:
Z\times\mathbb R\longrightarrow\mathbb C
\]
and constants \(C_0,c_0,\kappa>0\), independent of \(\zeta\), such that
\[
\underline{L(\zeta)}
\subset D^-_{\widehat\Gamma(\zeta)},
\qquad
\underline{R(\zeta)}
\subset D^+_{\widehat\Gamma(\zeta)},
\]
\[
-B+\kappa
\le\operatorname{Re}z
\le B-\kappa
\quad
(z\in\widehat\Gamma(\zeta)),
\]
and
\[
\operatorname{dist}\left(
\widehat\Gamma(\zeta),
\underline{L(\zeta)}
\cup
\underline{R(\zeta)}
\cup P
\right)\ge c_0.
\]

\medskip
\noindent\textbf{Step 3: Recover the full arithmetic strings.}
Let \(x\in\underline{S^-(\zeta)}\). If
\(x\in\underline{L(\zeta)}\), then \(x\) is already on the negative side.
Otherwise \(\operatorname{Re}x<-B\), so the strip bound gives
\[
x\in D^-_{\widehat\Gamma(\zeta)},
\qquad
\operatorname{dist}\bigl(x,\widehat\Gamma(\zeta)\bigr)\ge\kappa.
\]
Similarly, every
\(y\in\underline{S^+(\zeta)}\setminus\underline{R(\zeta)}\) satisfies
\(\operatorname{Re}y>B\), and hence
\[
y\in D^+_{\widehat\Gamma(\zeta)},
\qquad
\operatorname{dist}\bigl(y,\widehat\Gamma(\zeta)\bigr)\ge\kappa.
\]

Finally, if \(h\in H\setminus P\), then
\(|\operatorname{Re}h|>B\), and therefore
\[
\operatorname{dist}\bigl(h,\widehat\Gamma(\zeta)\bigr)\ge\kappa.
\]
Consequently, with
\[
c:=\min\{c_0,\kappa\},
\qquad
C:=C_0,
\]
we obtain
\[
\underline{S^-(\zeta)}
\subset D^-_{\widehat\Gamma(\zeta)},
\qquad
\underline{S^+(\zeta)}
\subset D^+_{\widehat\Gamma(\zeta)},
\]
and
\[
\operatorname{dist}\left(
\widehat\Gamma(\zeta),
\underline{S^-(\zeta)}
\cup
\underline{S^+(\zeta)}
\cup H
\right)\ge c.
\]
The required bounds, Borel measurability, and derivative-representative
property follow from the finite separator claim.
\end{proof}

The preceding lemma provides contours with uniform geometry, even when the
pole strings vary measurably with earlier integration variables. We next
record the deformation principle that makes the resulting integral
independent of which such separator is chosen.

\begin{lemma}[Residue comparison for Bromwich contours]
\label{S-ct:lem3}
Suppose
\[
S\subset
\bigcup_{j=1}^m\bigl(a_j+h_j\mathbb N_0\bigr),
\qquad
a_j\in\mathbb C,\quad
h_j\in\mathbb R\setminus\{0\}.
\]
Let \(f\) be meromorphic on \(\mathbb C\), with all its poles contained in
\(S\). Assume that, for every \(B>0\), there exist \(C,M,\eta>0\) such that
\[
|f(x+\mathrm i y)|
\le C(1+|y|)^M e^{-\eta y^2}
\]
whenever \(|x|\le B\) and \(|y|\) is sufficiently large.

Let \(\gamma,\gamma'\) be parametrized Bromwich separators with images
\(\Gamma,\Gamma'\) disjoint from \(S\), and define
\[
D(\Gamma,\Gamma')
:=
\left\{
q\in S:
\mathbf 1_{D^-_\Gamma}(q)
\ne
\mathbf 1_{D^-_{\Gamma'}}(q)
\right\}.
\]
Then \(D(\Gamma,\Gamma')\) is finite, both contour integrals converge
absolutely, and
\[
\int_\Gamma f(z)\,dz-\int_{\Gamma'}f(z)\,dz
=
2\pi\mathrm i
\sum_{q\in D(\Gamma,\Gamma')}
\left(
\mathbf 1_{D^-_\Gamma}(q)
-
\mathbf 1_{D^-_{\Gamma'}}(q)
\right)
\operatorname*{Res}_{z=q}f(z).
\]
Here the contour integrals are taken along the given parametrizations and
as improper limits at both ends.
\end{lemma}

\begin{proof}
We divide the proof into three steps.

\medskip
\noindent\textbf{Step 1: Finiteness and absolute convergence.}
Since the middle parts of \(\Gamma\) and \(\Gamma'\) are compact and their
tails are vertical, there exists \(B>0\) such that
\[
\Gamma\cup\Gamma'\subset\{z:|\operatorname{Re}z|<B\}.
\]
Consequently,
\[
\{\operatorname{Re}z<-B\}
\subset D^-_\Gamma\cap D^-_{\Gamma'},
\qquad
\{\operatorname{Re}z>B\}
\subset D^+_\Gamma\cap D^+_{\Gamma'}.
\]
It follows that
\[
D(\Gamma,\Gamma')
\subset
S_B:=S\cap\{z:|\operatorname{Re}z|\le B\}.
\]
The set \(S_B\) is finite: each progression
\(a_j+h_j\mathbb N_0\), with \(h_j\ne0\) real, contains only finitely many
points in a fixed vertical strip. Hence \(D(\Gamma,\Gamma')\) is finite.

On each compact part of either contour, \(f\) is bounded and the contour has
finite length. On a vertical tail, the Gaussian assumption gives
\[
|f(x+\mathrm i s)|
\le C(1+|s|)^M e^{-\eta s^2},
\]
which is integrable in \(s\). Thus both contour integrals converge
absolutely.

\medskip
\noindent\textbf{Step 2: Apply the residue theorem to truncated contours.}
Write the tails of \(\gamma\) and \(\gamma'\) as
\[
\gamma(s)=x_-+\mathrm i s,\qquad
\gamma'(s)=x'_-+\mathrm i s
\quad(s\ll0),
\]
and
\[
\gamma(s)=x_++\mathrm i s,\qquad
\gamma'(s)=x'_++\mathrm i s
\quad(s\gg0).
\]
Choose \(T\) sufficiently large that the nonvertical parts of both contours
and every point of \(S_B\) lie in \(\{|\operatorname{Im}z|<T\}\). Define
the closed chain
\[
C_T
:=
\gamma|_{[-T,T]}
+
[x_++\mathrm iT,x'_++\mathrm iT]
-
\gamma'|_{[-T,T]}
+
[x'_- -\mathrm iT,x_- -\mathrm iT].
\]
This chain avoids all poles of \(f\).

For a closed chain \(C\), let \(\operatorname{Ind}(C,q)\) denote its winding
number about \(q\). We claim that
\begin{equation}
\label{S-ct:eq:index-side-difference}
\operatorname{Ind}(C_T,q)
=
\mathbf 1_{D^-_\Gamma}(q)
-
\mathbf 1_{D^-_{\Gamma'}}(q),
\qquad q\in S_B.
\end{equation}
Indeed, close each truncated contour separately by horizontal segments and
a common vertical segment \(\{\operatorname{Re}z=-R\}\), with \(R>B\).
By the Jordan curve theorem, the resulting left closure of \(\Gamma\) has
winding number \(1\) precisely on \(D^-_\Gamma\), and similarly for
\(\Gamma'\). Subtracting the two closures cancels their common far-left
segment and gives \(C_T\), proving
\eqref{S-ct:eq:index-side-difference}.

The residue theorem for closed chains now gives
\[
\int_{C_T}f(z)\,dz
=
2\pi\mathrm i
\sum_{q\in S_B}
\operatorname{Ind}(C_T,q)
\operatorname*{Res}_{z=q}f(z).
\]
Using \eqref{S-ct:eq:index-side-difference}, and discarding the terms for which
the two indicators agree, this becomes
\begin{align*}
&\int_{\gamma|_{[-T,T]}}f(z)\,dz
-\int_{\gamma'|_{[-T,T]}}f(z)\,dz\\
&\quad
+\int_{[x_++\mathrm iT,x'_++\mathrm iT]}f(z)\,dz
+\int_{[x'_- -\mathrm iT,x_- -\mathrm iT]}f(z)\,dz\\
&=
2\pi\mathrm i
\sum_{q\in D(\Gamma,\Gamma')}
\left(
\mathbf 1_{D^-_\Gamma}(q)
-
\mathbf 1_{D^-_{\Gamma'}}(q)
\right)
\operatorname*{Res}_{z=q}f(z).
\end{align*}

\medskip
\noindent\textbf{Step 3: Remove the horizontal closing segments.}
The lengths of the two horizontal segments are independent of \(T\), and
both lie in the fixed strip \(\{|\operatorname{Re}z|\le B\}\). Therefore
the Gaussian bound implies
\[
\left|
\int_{[x_++\mathrm iT,x'_++\mathrm iT]}f(z)\,dz
\right|
+
\left|
\int_{[x'_- -\mathrm iT,x_- -\mathrm iT]}f(z)\,dz
\right|
\le
C'(1+T)^M e^{-\eta T^2},
\]
which tends to zero. Letting \(T\to\infty\) and using absolute convergence
of the two contour integrals proves the formula.
\end{proof}

Together, Lemmas~\ref{S-ct:lem2} and~\ref{S-ct:lem3} complete the geometric and
one-variable analytic ingredients used in Lemma~\ref{S-ct:lem1}. The probabilistic calculation identifying the holomorphic function on
the initial real parameter chamber is given in Section~\ref{sec:contour}.


\section{The termwise limit of the Askey--Wilson integrand}
\label{S-sec:supp-dictionary}
The goal of this supplement is to prove
Theorem~\ref{thm:main-dictionary}(iii): after an explicit factor which does
not depend on the integration variables, the integrand of the finite-size
formula \eqref{eq:intro-aw-J} converges to the integrand of the
regularized Barnes integral. The proof is a bookkeeping of $q$-Gamma
functions. We write every factor attached to a positive root or to a tilt
through $\Gamma_q$, every factor attached to a negative root through the
asymptotics of $(-q^z;q)_\infty$, and the eigenvalue factor through a
Taylor expansion. The main point is that all powers of $(q;q)_\infty$
cancel exactly, that the powers of $1-q$ and of $2$ combine into a factor
that depends only on $u+v$, and that the exponentially large factors
cancel.

We first collect the three inputs (Lemma~\ref{S-lem:supp-dict-inputs}) and
then prove the theorem. Throughout, $q=e^{-\eps}$, and the parameters are
as in Theorem~\ref{thm:main-dictionary}: $(A,B,C,D)=(q^v,-q^s,q^u,-q^r)$,
$t_i=e^{\eps\lambda_i/2}$, $z_i=e^{\eps w_i/2}$, and $\delta_i=\lambda_i-\lambda_{i+1}$.

\begin{lemma}[Three inputs]\label{S-lem:supp-dict-inputs}
\begin{enumerate}[label=(\alph*)]
\item For $x\in\CC$,
\begin{equation}\label{S-eq:supp-qGamma}
 (q^x;q)_\infty=\frac{(q;q)_\infty(1-q)^{1-x}}{\Gamma_q(x)},
\end{equation}
where $1/\Gamma_q$ is entire. As $\eps\downarrow0$, $1/\Gamma_q\to1/\Gamma$
locally uniformly on $\CC$, and $\Gamma_q\to\Gamma$ locally uniformly on
compact subsets of $\CC\setminus(-\Nzero)$.
\item Locally uniformly for $z$ in compact subsets of $\CC$,
\begin{equation}\label{S-eq:supp-negative-root}
 (-q^z;q)_\infty=2^{\frac12-z}e^{\pi^2/(12\eps)}(1+O(\eps)).
\end{equation}
\item Let $\Lambda_t(z)=(1+tz)(1+t/z)$. Locally uniformly for
$(\lambda,w)$ in compact subsets of $\CC^2$,
\begin{equation}\label{S-eq:supp-Lambda}
 \log\Lambda_{e^{\eps\lambda/2}}(e^{\eps w/2})
 =\log4+\frac{\eps\lambda}2+\frac{\eps^2(\lambda^2+w^2)}{16}+O(\eps^4),
\end{equation}
with the principal branch of the logarithm.
\end{enumerate}
\end{lemma}

\begin{proof}
Part (a) is the definition of the $q$-Gamma function, written as a
statement about the entire function $1/\Gamma_q$, together with the
classical limit $\Gamma_q\to\Gamma$; see~\cite[Section~1.10]{GasperRahman2004}.
Part (b) is the second line of Lemma~\ref{S-sb:lem:I2-qPoch-boundary}. For
(c), put $a=\eps(\lambda+w)/2$ and $b=\eps(\lambda-w)/2$, so that
$\Lambda_t(z)=(1+e^a)(1+e^b)$. The function $f(a)=\log((1+e^a)/2)$ is
analytic for $|a|<\pi$, and $f(a)-a/2=\log\cosh(a/2)$ is even, with
$\log\cosh(a/2)=a^2/8+O(a^4)$. Hence
$\log\Lambda_t(z)=2\log2+(a+b)/2+(a^2+b^2)/8+O(|a|^4+|b|^4)$, and
$(a+b)/2=\eps\lambda/2$, $(a^2+b^2)/8=\eps^2(\lambda^2+w^2)/16$.
\end{proof}

\begin{proof}[Proof of Theorem~\ref{thm:main-dictionary}(iii)]
In the variables $w_i$ we have $z_i^{\pm2}=q^{\mp w_i}$ and
$\dd z_i/z_i=(\eps/2)\dd w_i$, so
$\varrho_q(z_i)\,\dd z_i=(q,q^{w_i},q^{-w_i};q)_\infty\,\eps\,\dd w_i/(8\pi i)$.
The integrand $F_\eps$ of \eqref{eq:intro-aw-J} is therefore the product of
the following factors.
\begin{enumerate}[label=(F\arabic*)]
\item The prefactor $(AC,AD,BC,BD;q)_\infty/(ABCD;q)_\infty$.
\item The left wavefunction $(CD/t_1^2;q)_\infty/((C/t_1)z_1^{\pm1},(D/t_1)z_1^{\pm1};q)_\infty$.
\item The right wavefunction $(ABt_d^2;q)_\infty/((At_d)z_d^{\pm1},(Bt_d)z_d^{\pm1};q)_\infty$.
\item For $i<d$, the vertex $(t_i^2/t_{i+1}^2;q)_\infty/((t_i/t_{i+1})z_i^{\pm1}z_{i+1}^{\pm1};q)_\infty$.
\item The eigenvalue factors $\prod_i\Lambda_{t_i}(z_i)^{m_i}$.
\item The measures $\prod_i(q,q^{w_i},q^{-w_i};q)_\infty\,\eps/(8\pi i)$.
\end{enumerate}
We now express each factor. The arguments attached to the positive roots
and to the tilts are positive powers of $q$:
\[
 AC=q^{u+v},\qquad BD=q^{r+s},\qquad ABCD=q^{u+v+r+s},
\]
\[
 (C/t_1)z_1^{\pm1}=q^{u+(\lambda_1\mp w_1)/2},\qquad
 (At_d)z_d^{\pm1}=q^{v-(\lambda_d\pm w_d)/2},
\]
\[
 t_i^2/t_{i+1}^2=q^{-\delta_i},\qquad
 (t_i/t_{i+1})z_i^{\pm1}z_{i+1}^{\pm1}=q^{(-\delta_i\mp w_i\mp w_{i+1})/2}.
\]
The arguments attached to the negative roots are of the form $-q^x$:
\[
 AD=-q^{v+r},\qquad BC=-q^{u+s},\qquad
 CD/t_1^2=-q^{u+r+\lambda_1},\qquad ABt_d^2=-q^{v+s-\lambda_d},
\]
\[
 (D/t_1)z_1^{\pm1}=-q^{r+(\lambda_1\mp w_1)/2},\qquad
 (Bt_d)z_d^{\pm1}=-q^{s-(\lambda_d\pm w_d)/2}.
\]

\emph{Positive roots and tilts.} Apply \eqref{S-eq:supp-qGamma} to each
factor of the first kind. We count the powers of $(q;q)_\infty$: the
prefactor gives $1+1-1=1$ (from $AC$, $BD$ and $ABCD$), the two
wavefunctions give $-2-2$, the vertices give $(d-1)-4(d-1)$, and the
measures give $3d$. The total is $0$. We count the powers of $1-q$: the
prefactor gives $(1-u-v)+(1-r-s)-(1-u-v-r-s)=1$; the left wavefunction
gives $2u+\lambda_1-2$ and the right one $2v-\lambda_d-2$; the $i$-th
vertex gives $(1+\delta_i)+(-2\delta_i-4)=-\delta_i-3$; and each measure
gives $2$. Since $\sum_{i<d}\delta_i=\lambda_1-\lambda_d$, the total is
\[
 1+(2u+\lambda_1-2)+(2v-\lambda_d-2)-(\lambda_1-\lambda_d)-3(d-1)+2d
 =2(u+v)-d .
\]
The $q$-Gamma functions that remain are
\begin{multline*}
 \frac{\Gamma_q(u+v+r+s)}{\Gamma_q(u+v)\Gamma_q(r+s)}
 \prod_{i<d}\frac1{\Gamma_q(-\delta_i)}
 \prod_{i=1}^d\frac1{\Gamma_q(\pm w_i)}\\
 \times\Gamma_q\!\left(u+\tfrac{\lambda_1\pm w_1}{2}\right)
 \prod_{i<d}\Gamma_q\!\left(\tfrac{-\delta_i\pm w_i\pm w_{i+1}}{2}\right)
 \Gamma_q\!\left(v-\tfrac{\lambda_d\pm w_d}{2}\right).
\end{multline*}

\emph{Negative roots.} Apply \eqref{S-eq:supp-negative-root}. The four
numerator factors give
\[
 2^{2-(v+r)-(u+s)-(u+r+\lambda_1)-(v+s-\lambda_d)}e^{\pi^2/(3\eps)}(1+O(\eps)),
\]
and the two pairs of denominator factors give
$2^{(2r+\lambda_1-1)+(2s-\lambda_d-1)}e^{-\pi^2/(3\eps)}(1+O(\eps))$, since
the exponents $r+(\lambda_1\mp w_1)/2$ add up to $2r+\lambda_1$ and the
exponents $s-(\lambda_d\pm w_d)/2$ add up to $2s-\lambda_d$. The exponential
factors cancel, and the powers of $2$ combine into $2^{-2(u+v)}$. In
particular the dependence on $\lambda$ and on $w$ cancels at leading order.

\emph{Eigenvalues.} By \eqref{S-eq:supp-Lambda}, and since $\eps^2m_i\to4\tau_i$
and $m_i\eps^4=O(\eps^2)$,
\[
 \prod_i\Lambda_{t_i}(z_i)^{m_i}
 =4^ne^{\frac\eps2\sum_i\lambda_im_i}
 \exp\Bigl\{\frac14\sum_i\tau_i(\lambda_i^2+w_i^2)\Bigr\}(1+o(1)).
\]

\emph{Conclusion.} Collecting the factors, and writing the measures'
factor $\eps^d$ as $(\eps/(1-q))^d(1-q)^d$, we obtain
\begin{multline*}
 F_\eps(w)=4^ne^{\frac\eps2\sum_i\lambda_im_i}\,
 \frac{(1-q)^{2(u+v)}}{4^{u+v}}
 \Bigl(\frac{\eps}{1-q}\Bigr)^d
 \frac{\Gamma_q(u+v+r+s)}{\Gamma_q(r+s)}\\
 \times\frac{(8\pi i)^{-d}}{\Gamma_q(u+v)}
 \prod_{i<d}\frac1{\Gamma_q(-\delta_i)}\,
 \Xi^{(d)}_{u,v,q}(w;\lambda,x)\,(1+o(1)),
\end{multline*}
where $\Xi^{(d)}_{u,v,q}$ is \eqref{eq:contour-Xi} with every $\Gamma$
replaced by $\Gamma_q$. The error terms are locally uniform in $w$. Divide
by $4^ne^{\frac\eps2\sum\lambda_im_i}K_\eps$ and let $\eps\downarrow0$. We
have $\eps/(1-q)\to1$.

To retain cancellations at Gamma poles, put
$\mathcal E_\eps(z)=\Gamma_q(z)/\Gamma(z)$, initially away from the poles.
On a fixed bounded open set $U\subset\CC$, choose an integer $M\ge0$
so that $\Re(z+M)>0$ on $\overline U$. The two Gamma recurrences give
\[
 \mathcal E_\eps(z)=\mathcal E_\eps(z+M)
 \prod_{j=0}^{M-1}\frac{(z+j)(1-q)}{1-q^{z+j}}.
\]
The factor with $z+j=0$ has removable value $(1-q)/\eps$.
All other denominator zeros have imaginary part $2\pi k/\eps$,
$k\in\ZZ\setminus\{0\}$, and leave $\overline U$ as $\eps\downarrow0$.
Thus, for sufficiently small $\eps$, $\mathcal E_\eps$ extends to a
holomorphic nowhere-zero function on a neighborhood of $\overline U$.
The shifted quotient tends uniformly to one by
Lemma~\ref{S-lem:supp-dict-inputs}(a), and each displayed elementary
factor does likewise. Hence both $\mathcal E_\eps$ and
$\mathcal E_\eps^{-1}$ tend locally uniformly to one, including across
the ordinary Gamma poles.

The finitely many affine Gamma arguments in $\Xi^{(d)}_{u,v}$ take
compact sets of $w$ to bounded sets. Applying the preceding argument to
each argument yields a holomorphic nowhere-zero multiplier $R_\eps(w)$,
with $R_\eps\to1$ locally uniformly, such that
$\Xi^{(d)}_{u,v,q}=R_\eps\Xi^{(d)}_{u,v}$ as meromorphic functions near
any fixed compact set. Consequently the complete integrands, with all
removable singularities filled in, converge locally uniformly wherever
$\Xi^{(d)}_{u,v}$ is holomorphic. The reciprocal factors
$1/\Gamma_q(u+v)$ and $1/\Gamma_q(-\delta_i)$ converge by the entire
reciprocal-Gamma assertion of Lemma~\ref{S-lem:supp-dict-inputs}(a).
Finally,
$[\Gamma_q(u+v+r+s)/\Gamma_q(r+s)]/[\Gamma(u+v+r+s)/\Gamma(r+s)]$
tends to one because $u+v+r+s\notin-\Nzero$ and $r+s>0$.
This proves \eqref{eq:intro-integrand-limit}.
\end{proof}


\section{Bessel time change and the variational problem}\label{S-sec:supp-length}
The goal of this supplement is to complete the two longer calculations
behind Section~\ref{sec:length}: the exact killed Bessel kernel and the
independent constrained variational limit. This completes Steps~2 and~3
of Part~IV of Subsection~\ref{subsec:proof-ideas}. Neither argument uses a
conjectural Schwarzian length distribution. In
Subsection~\ref{S-subsec:supp-laplace} we derive the killed Bessel kernel
and the weighted joint density, with every factor of $2$, $\pi$ and
$\sigma^2$ explicit. In Subsection~\ref{S-subsec:supp-variational} we solve
the variational problem, and in Subsection~\ref{S-subsec:supp-calibration}
we prove the uniqueness of the half-line minimizer.

\subsection{An exact conditional Laplace transform}\label{S-subsec:supp-laplace}

The following calculation is a rescaled version of the joint
exponential-functional formula in
\cite[Theorem~8.1]{MatsumotoYor2005}. We give a Bessel-process derivation
in order to keep the factors of $2$, $\pi$, and $\sigma^2$ explicit.

\begin{lemma}[Bessel harmonic-oscillator kernel]
\label{S-sl:lem:LL-Bessel-kernel}
Let $R$ be a Bessel process of dimension two, started from $r>0$, and set
\[
 T_a=\int_0^a\frac{ds}{R_s^2},\qquad
 S_a=\int_0^a R_s^2\,ds.
\]
For $a,\omega>0$ and $\nu\ge0$,
\begin{align}
 &\EE_r\!\left[
 e^{-\nu^2 T_a/2-\omega^2 S_a/2};\ R_a\in dy\right]
 \notag\\
 &\quad=
 \frac{\omega y}{\sinh(\omega a)}
 \exp\!\left\{-\frac{\omega}{2}\coth(\omega a)(r^2+y^2)\right\}
 I_\nu\!\left(\frac{\omega r y}{\sinh(\omega a)}\right)dy.
 \label{S-sl:eq:LL-Bessel-kernel}
\end{align}
Consequently the joint measure, with the $S_a$-weight retained, is
\begin{align}
 &\EE_r\!\left[e^{-\omega^2 S_a/2};\ T_a\in dt,R_a\in dy\right]
 \notag\\
 &\quad=
 \frac{\omega y}{\sinh(\omega a)}
 \exp\!\left\{-\frac{\omega}{2}\coth(\omega a)(r^2+y^2)\right\}
 \vartheta\!\left(\frac{\omega r y}{\sinh(\omega a)},t\right)dt\,dy.
 \label{S-sl:eq:LL-Bessel-joint}
\end{align}
\end{lemma}

\begin{proof}
The Bessel generator is
$\mathcal L_0=\tfrac12\partial_r^2+\tfrac1{2r}\partial_r$.
For
\[
 g(r)=r^\nu e^{-\omega r^2/2},\qquad
 V(r)=\frac{\nu^2}{2r^2}+\frac{\omega^2r^2}{2},
\]
a direct differentiation gives
\[
 (\mathcal L_0-V)g=-\omega(\nu+1)g.
\]
The $g$-transform of the killed generator is therefore
\[
 \frac12\partial_r^2+
 \left(\frac{\nu+1/2}{r}-\omega r\right)\partial_r.
\]
Its diffusion is the radial Ornstein--Uhlenbeck process of Bessel index
$\nu$. More explicitly, if $R^{(\nu)}$ is a Bessel process of index
$\nu$, then
\[
 \widetilde R_a=e^{-\omega a}R^{(\nu)}_{\tau_a},\qquad
 \tau_a=\frac{e^{2\omega a}-1}{2\omega},
\]
has this generator. The Bessel transition density is
\[
 p_\nu(t;r,y)=\frac{y}{t}\left(\frac yr\right)^\nu
 e^{-(r^2+y^2)/(2t)}I_\nu(ry/t).
\]
This follows either from the radial heat kernel or from the Bessel
transition formula in \cite[Section~2]{MatsumotoYor2005}. Scaling this
density by $y\mapsto e^{\omega a}y$, then undoing the $g$-transform,
gives
\[
 e^{-\omega(\nu+1)a}\frac{g(r)}{g(y)}
 e^{\omega a}p_\nu(\tau_a;r,e^{\omega a}y).
\]
Simplifying this expression proves \eqref{S-sl:eq:LL-Bessel-kernel}.
The transformation can be justified first up to exit from
$[\delta,\delta^{-1}]$ and then by exhaustion. Equivalently,
$e^{\omega(\nu+1)a-\int_0^aV(R_s)ds}g(R_a)/g(r)$ is the positive
$g$-transform martingale; on bounded time intervals its localized
versions are bounded by a constant because $g$ is bounded. Dimension
two and all Bessel indices $\nu\ge0$ used here have inaccessible zero
when started at $r>0$.

Finally, take the Laplace transform of the asserted right-hand side of
\eqref{S-sl:eq:LL-Bessel-joint} in $t$. Formula
\eqref{eq:HW-Laplace} gives \eqref{S-sl:eq:LL-Bessel-kernel} for every
$\nu\ge0$. Both sides define finite positive measures, so uniqueness
of the Laplace transform proves \eqref{S-sl:eq:LL-Bessel-joint}.
\end{proof}

\begin{proposition}[Thermally weighted joint density]
\label{S-sl:prop:LL-joint-density}
Let $\tau=\sigma^2L/4$. The finite measure
\[
 \EE_{\sigma,L}\!\left[
 e^{-2\pi^2B/(\sigma^2A^2)};
 A\in da,\ \eta(L)\in dx\right]
\]
has the density
\begin{equation}\label{S-sl:eq:LL-joint-density}
 k_L(a,x)=\frac{\pi}{2a\sinh\pi}
 \exp\!\left\{-\frac{2\pi\coth\pi}{\sigma^2a}(1+e^x)\right\}
 \vartheta\!\left(
       \frac{4\pi e^{x/2}}{\sigma^2a\sinh\pi},\tau\right),
 \quad a>0,\ x\in\RR.
\end{equation}
\end{proposition}

\begin{proof}
Let $\beta$ be standard Brownian motion, and write
\[
 U_t=\int_0^t e^{2\beta_s}\,ds,\qquad
 V_t=\int_0^t e^{4\beta_s}\,ds.
\]
By the Lamperti time change, $R_a=e^{\beta_{T_a}}$ is a Bessel process
of dimension two started from $1$, with inverse clock
$T_a=\int_0^aR_s^{-2}ds$. Moreover,
\[
 U_{T_a}=a,\qquad V_{T_a}=S_a,\qquad dT_a=R_a^{-2}da.
\]
For a nonnegative test function $F$, change variables pathwise from
$t$ to $a=U_t$ in
\[
 \int_0^\infty
 F(t,U_t,\beta_t)e^{-\omega^2V_t/2}\,dt.
\]
Taking expectations and using \eqref{S-sl:eq:LL-Bessel-joint}, with $r=1$,
shows that
\begin{align}
 &\EE\!\left[e^{-\omega^2 V_t/2};\ U_t\in da,\ \beta_t\in db\right]
 \notag\\
 &\quad=
 \frac{\omega}{\sinh(\omega a)}
 \exp\!\left\{-\frac{\omega}{2}\coth(\omega a)(1+e^{2b})\right\}
 \vartheta\!\left(\frac{\omega e^b}{\sinh(\omega a)},t\right)da\,db.
 \label{S-sl:eq:LL-standard-joint}
\end{align}
The factor $R_a^{-2}$ and the Jacobian $dy=e^bdb$ cancel the factor
$y$ in \eqref{S-sl:eq:LL-Bessel-joint}. This is where the normalization in
\eqref{S-sl:eq:LL-standard-joint} is fixed. The identity first holds for
almost every $t$ by the occupation calculation; continuity of both
sides tested against compactly supported functions gives every $t>0$.

The conditional Laplace identity in \eqref{S-sl:eq:LL-standard-joint} can
be used with a coefficient depending on the conditioned area. To
justify this without a parameter-dependent exceptional set, establish
it simultaneously for a countable dense collection of $\omega>0$;
continuity of conditional Laplace transforms then supplies a common
version for every $\omega>0$.

Brownian scaling gives, at $t=\tau$,
\[
 \eta(L)=2\beta_\tau,\qquad
 A=\frac4{\sigma^2}U_\tau,\qquad
 B=\frac4{\sigma^2}V_\tau.
\]
On the event $U_\tau=a_0$, the required thermal factor is
$\exp\{-\pi^2V_\tau/(2a_0^2)\}$. In
\eqref{S-sl:eq:LL-standard-joint} take $\omega=\pi/a_0$, and then set
$a_0=\sigma^2a/4$, $b=x/2$. The Jacobian is
$da_0\,db=(\sigma^2/8)da\,dx$. Since $\omega a_0=\pi$,
this gives exactly \eqref{S-sl:eq:LL-joint-density}.
\end{proof}

\begin{remark}[Reference-density check]
\label{S-sl:rem:LL-zero-thermal}
Replacing $\pi$ in the thermal strength by a parameter $\alpha>0$
replaces every hyperbolic $\pi$ in \eqref{S-sl:eq:LL-joint-density} by
$\alpha$. Sending $\alpha$ to zero yields the reference joint density
\begin{equation}\label{S-sl:eq:LL-reference-joint}
 p_L(a,x)=\frac1{2a}
 \exp\!\left\{-\frac{2(1+e^x)}{\sigma^2a}\right\}
 \vartheta\!\left(\frac{4e^{x/2}}{\sigma^2a},\tau\right).
\end{equation}
This is precisely Brownian scaling of
\cite[Theorem~4.1]{MatsumotoYor2005}. In particular the factors in
\eqref{S-sl:eq:LL-joint-density} agree with the untilted probability density,
not merely with an unspecified multiple of it.
\end{remark}


\subsection{Independent solution of the variational problem}
\label{S-subsec:supp-variational}

The preceding density proof does not rely on a variational approximation.
We now solve the limiting variational problem independently, thereby
providing an independent evaluation of \eqref{eq:variational-problem} itself.

\begin{theorem}[Exact value of the variational constant]
\label{S-sl:thm:LL-variational}
Interpret the infimum in \eqref{eq:variational-problem} over absolutely
continuous paths with square-integrable derivative. For every fixed
$L>0$,
\begin{equation}\label{S-sl:eq:LL-variational-limit}
 \lim_{a\downarrow0}aJ_{\sup}(a)=2\pi\coth\pi.
\end{equation}
The limiting half-line minimizer is
\begin{equation}\label{S-sl:eq:LL-profile}
 e^{f_*(t)}=
 \frac{1}{1+2\pi\coth\pi\,t+\pi^2\operatorname{csch}^2\pi\,t^2},
 \qquad t\ge0,
\end{equation}
which satisfies $f_*(0)=0$ and $\int_0^\infty e^{f_*}=1$.
\end{theorem}

\begin{proof}
Put $T=L/a$ and $f(t)=\eta(at)$. Then
\begin{equation}\label{S-sl:eq:LL-scaled-var}
 aJ_{\sup}(a)=\mathcal J_T:=
 \inf\left\{\int_0^T\left(\tfrac12f'^2+2\pi^2e^{2f}\right)dt:
       f(0)=0,\ \int_0^T e^fdt=1\right\}.
\end{equation}
Set
\[
 \kappa_*=2\pi^2\operatorname{csch}^2\pi,\qquad
 H(z)=\sqrt{4\pi^2e^{2z}+2\kappa_*e^z}.
\]
The elementary square inequality gives
\begin{equation}\label{S-sl:eq:LL-calibration}
 \tfrac12f'^2+2\pi^2e^{2f}+\kappa_*e^f
 \ge |f'|H(f).
\end{equation}
For an admissible $f$ on $[0,T]$, continuity and the area constraint
provide a point $t_0$ with $e^{f(t_0)}\le T^{-1}$. If $T>1$, integrate
\eqref{S-sl:eq:LL-calibration} and use the total variation of an
antiderivative of $H$ between $0$ and $t_0$. This yields
\[
 \mathcal J_T\ge
 \int_{1/T}^{1}\sqrt{4\pi^2+\frac{2\kappa_*}{y}}\,dy-\kappa_*.
\]
An elementary integration shows
\[
 \int_0^1\sqrt{4\pi^2+\frac{2\kappa}{y}}\,dy
 =\sqrt{4\pi^2+2\kappa}
   +\frac{\kappa}{\pi}
        \operatorname{arsinh}\sqrt{\frac{2\pi^2}{\kappa}}.
\]
At $\kappa=\kappa_*$ the last inverse hyperbolic sine is $\pi$ and
$\sqrt{4\pi^2+2\kappa_*}=2\pi\coth\pi$. Since the omitted integral
over $(0,1/T)$ tends to zero, this proves
\[
 \liminf_{T\to\infty}\mathcal J_T\ge2\pi\coth\pi.
\]

For the upper bound, for $\kappa\ge0$ define
\[
 y_\kappa(t)=
 \left(1+\sqrt{4\pi^2+2\kappa}\,t+\tfrac\kappa2t^2\right)^{-1},
 \qquad f_\kappa=\log y_\kappa.
\]
For $\kappa>0$,
\[
 \int_0^\infty y_\kappa(t)dt
 =\frac1\pi\operatorname{arsinh}\sqrt{\frac{2\pi^2}{\kappa}}.
\]
It equals $1$ exactly at $\kappa_*$. For all sufficiently large $T$,
$\int_0^T y_0(t)dt=(2\pi)^{-1}\log(1+2\pi T)>1$, whereas
$\int_0^T y_{\kappa_*}(t)dt<1$. Pointwise strict monotonicity in
$\kappa$ and continuity give a unique $\kappa_T\in(0,\kappa_*)$ with
$\int_0^T y_{\kappa_T}=1$. For each fixed $\kappa<\kappa_*$ the
half-line integral is larger than $1$, so $\kappa_T\to\kappa_*$.

The paths $f_{\kappa_T}$ are admissible in
\eqref{S-sl:eq:LL-scaled-var}. They satisfy
\[
 f_\kappa'^2=4\pi^2e^{2f_\kappa}+2\kappa e^{f_\kappa},
\]
and direct integration gives
\[
 \int_0^T\left(\tfrac12f_\kappa'^2+2\pi^2e^{2f_\kappa}\right)dt
 =\sqrt{4\pi^2+2\kappa}
   -\sqrt{4\pi^2y_\kappa(T)^2+2\kappa y_\kappa(T)}.
\]
Using $\kappa_T\to\kappa_*$ in this display proves the matching upper
bound. At $\kappa_*$ the square inequality is an equality for the
monotone decreasing half-line path. The same calibration applied to
any half-line competitor of unit area proves its minimality; equality
forces $f'=-H(f)$, whose solution with $f(0)=0$ is
\eqref{S-sl:eq:LL-profile}. This completes the proof.
\end{proof}

\begin{remark}[The reference constant]
\label{S-sl:rem:LL-reference-constant}
Without the thermal term, the same argument shows that
$aJ_{\mathrm{ref}}(a)$ tends to $2$, with half-line profile
$e^{f(t)}=(1+t)^{-2}$. This half-line profile is not the exact
finite-$L$ constrained minimizer: its truncation does not have the
prescribed area and does not satisfy the free terminal boundary
condition. The reference assertion is the
limit, not an exact identity $J_{\mathrm{ref}}(a)=2/a$ at finite $L$.
\end{remark}


\subsection{Equality in the half-line calibration}
\label{S-subsec:supp-calibration}
To make the uniqueness statement in Theorem~\ref{thm:variational}
explicit, let $f$ be a half-line competitor with finite energy and
$\int_0^\infty e^f=1$. There is a sequence $T_j\to\infty$ with
$f(T_j)\to-\infty$, since otherwise the area would be infinite.
Set $F(z)=\int_{-\infty}^z H(w)\dd w$. It is finite on finite
intervals and $F(-\infty)=0$. The calibration gives
\[
 E(f)+\kappa_*
 \ge\int_0^\infty |(F\circ f)'|\dd t\ge F(0).
\]
If $E(f)=2\pi\coth\pi$, both inequalities are equalities. The first
then gives $|f'|=H(f)$ almost everywhere, because its pointwise defect
is $\tfrac12(|f'|-H(f))^2$. The second says that the total variation
of $F\circ f$ equals its net decrease from $F(0)$ to zero; hence it
has no increasing variation. Since $F'>0$, $f'=-H(f)$ almost
everywhere. Local uniqueness for this smooth autonomous equation,
with $f(0)=0$, gives the profile \eqref{eq:variational-profile} on
every finite interval, and hence on the half-line.


\section{Separating cycles and the finite-size formula at all rates}
\label{S-sec:supp-cycles}
The goal of this supplement and of the next five is to prove
Theorem~\ref{thm:asep-limit-all} and Proposition~\ref{prop:residue-evaluation}
of the main text. In this supplement we state, and in
Supplement~\ref{S-sec:supp-cycles-proof} we prove, a contour formula for the
stationary block generating function of open ASEP that holds for all
boundary rates and all $0\le q<1$. It is a second form of
Theorem~\ref{thm:main-qcontour}. The contours are separating cycles
instead of nested Jordan contours, the inner integrals are polynomials
divided by explicit $q$-Pochhammer symbols, and the excluded parameters are
removable. Supplement~\ref{S-sec:supp-unitlimit} computes the weakly
asymmetric limit on the real chamber, Supplement~\ref{S-sec:supp-walk}
introduces the Enaud--Derrida walk and proves the uniform bounds,
Supplement~\ref{S-sec:supp-walk-proof} completes the proof of
Theorem~\ref{thm:asep-limit-all}, and Supplement~\ref{S-sec:supp-residues}
proves the residue formulas.

In Supplements~\ref{S-sec:supp-cycles}--\ref{S-sec:supp-residues} we use a
notation that is adapted to the block generating function. The number of
sites in the $j$-th block is $n_j$, or $m_j$ in the scaling limit, which
are the numbers $m_i$ of the main text. The square roots of the fugacities
are $t_j$, so that $t_j^2$ is the generating variable of the $j$-th block,
as in Theorem~\ref{thm:main-qcontour}, and the lengths of the intervals
of the partition are $\ell_j=x_j-x_{j-1}$. The stationary measure is
$\pi_N$, the occupation variables are $\eta_i$, and the second coordinate
of the random walk, called $S'$ in Subsection~\ref{subsec:asep-walk}, is
called $T$. The contour integral is denoted $I_q$; by
Theorem~\ref{S-w-th:asep} and Theorem~\ref{thm:main-qcontour}, the
normalized ratios of $I_q$ and of $\Jq$ are the same function wherever both
are defined.

\subsection{Conventions}
We write $\NN_0=\{0,1,2,\dots\}$ and $\CC^*=\CC\setminus\{0\}$. For $q\in[0,1)$, $a\in\CC$ and $k\in\NN_0\cup\{\infty\}$ we put
\[
(a;q)_k=\prod_{l=0}^{k-1}(1-aq^l),\qquad (a_1,\dots,a_m;q)_k=\prod_{i=1}^m(a_i;q)_k ,
\]
with the convention $q^0=1$, so that $(a;0)_\infty=1-a$. A symbol $\pm$ (or $z^{\pm1}$) inside a $q$-Pochhammer symbol or a product of Gamma functions denotes the product over both signs, the signs in different occurrences being chosen independently; for instance $(az^{\pm1}w^{\pm1};q)_\infty$ is a product of four factors. We set
\[
\wLq=\{q^{-k}:k\in\NN_0\}\quad(0<q<1),\qquad \Lambda_0=\{1\}.
\]
For $0<q<1$, Jackson's $q$-Gamma function is the meromorphic function $\Gamma_q(x)=(q;q)_\infty(1-q)^{1-x}/(q^x;q)_\infty$, and $[x]_q=(1-q^x)/(1-q)$. Complex powers of positive numbers are defined with the real logarithm. Contour integrals over cycles are taken with the orientation of the cycle; $\wInd_\Gamma(\zeta)$ denotes the winding number of a cycle $\Gamma$ about $\zeta\notin\Gamma$.

\subsection{The setting and the statement}
Let $N\ge1$. Open ASEP on $\{1,\dots,N\}$ is the continuous-time Markov chain on $\{0,1\}^N$ in which a particle at site $i<N$ jumps to $i+1$ at rate $1$ and a particle at site $i>1$ jumps to $i-1$ at rate $q\in[0,1)$, each jump being suppressed if the target site is occupied; at site $1$ particles are created at rate $\alpha$ and annihilated at rate $\gamma$, and at site $N$ they are created at rate $\delta$ and annihilated at rate $\beta$. Throughout, $\alpha,\beta>0$ and $\gamma,\delta\ge0$. The chain is irreducible (from every configuration the empty one is reached by moving particles to the right and removing them at site $N$, and every configuration is reached from the empty one by injecting at site $1$ and moving particles to the right), so it has a unique stationary law $\pi_N$. Put
\[
\kappa_\pm(x,y)=\frac{1-q-x+y\pm\sqrt{(1-q-x+y)^2+4xy}}{2x}\qquad(x>0,\ y\ge0),
\]
and
\begin{equation}\label{S-w-eq:ABCD}
A=\kappa_+(\beta,\delta),\quad B=\kappa_-(\beta,\delta),\quad C=\kappa_+(\alpha,\gamma),\quad D=\kappa_-(\alpha,\gamma).
\end{equation}

\begin{lemma}\label{S-w-lem:param}
$A,C\ge0$, $B,D\in(-1,0]$, and
\begin{equation}\label{S-w-eq:rates}
\alpha=\frac{1-q}{(1+C)(1+D)},\qquad \gamma=-CD\alpha,\qquad \beta=\frac{1-q}{(1+A)(1+B)},\qquad \delta=-AB\beta .
\end{equation}
Conversely, for $(C,D)\in(0,\infty)\times(-1,0)$ the right-hand sides of \eqref{S-w-eq:rates} define $\alpha,\gamma>0$ whose image under \eqref{S-w-eq:ABCD} is $(C,D)$; the map $(\alpha,\gamma)\mapsto(C,D)$ is a real-analytic diffeomorphism of $(0,\infty)^2$ onto $(0,\infty)\times(-1,0)$, and similarly for $(\beta,\delta)\mapsto(A,B)$.
\end{lemma}

\begin{proof}
For $x>0$, $y\ge0$ the numbers $\kappa_\pm(x,y)$ are the roots of $f(\kappa)=x\kappa^2-(1-q-x+y)\kappa-y$. Since $f(0)=-y\le0$, $f(-1)=1-q>0$ and $x>0$, one root lies in $(-1,0]$ and the other in $[0,\infty)$; as $\sqrt{\cdot}\ge0$, these are $\kappa_-$ and $\kappa_+$ respectively. From $C+D=(1-q-\alpha+\gamma)/\alpha$ and $CD=-\gamma/\alpha$ we get $(1+C)(1+D)=(1-q)/\alpha$, which gives \eqref{S-w-eq:rates}; the same holds for $(A,B)$. Conversely, if $C>0>D>-1$ then $\alpha,\gamma$ defined by \eqref{S-w-eq:rates} are positive, and $C,D$ are the roots of $\alpha\kappa^2-(1-q-\alpha+\gamma)\kappa-\gamma$ with $C>0>D$, so they are $\kappa_+(\alpha,\gamma),\kappa_-(\alpha,\gamma)$. When $\gamma>0$ the discriminant is positive, so $(\alpha,\gamma)\mapsto(C,D)$ is real-analytic, with real-analytic inverse \eqref{S-w-eq:rates}.
\end{proof}

Let $n_1,\dots,n_d\ge1$ with $n_1+\dots+n_d=N$, let $\mathsf B_j=\{n_1+\dots+n_{j-1}+1,\dots,n_1+\dots+n_j\}$ be the $j$-th block, and let $\sigma_j(\eta)=\sum_{i\in\mathsf B_j}\eta_i$. For $\wby\in\CC^d$ put
\[
G_N(\wby)=\EE_{\pi_N}\prod_{j=1}^d y_j^{\sigma_j}\qquad(0^0=1),
\]
a polynomial of degree at most $n_j$ in $y_j$. Let $\wbt\in(\CC^*)^d$, $r_j=t_j/t_{j+1}$ $(1\le j<d)$ and $g_t(z)=(1+tz)(1+t/z)$. Define
\begin{align}
c_q(\wbt)&=\frac{(q;q)_\infty^d\,(ABt_d^2,AC,AD,BC,BD,CD/t_1^2;q)_\infty}{(ABCD;q)_\infty}\prod_{j<d}(r_j^2;q)_\infty,\label{S-w-eq:prefactor}\\
F_{\wbn,\wbt}(z_1,\dots,z_d)&=\frac{\prod_{j=1}^d g_{t_j}(z_j)^{n_j}(z_j^{\pm2};q)_\infty}{(Cz_1^{\pm1}/t_1,Dz_1^{\pm1}/t_1,At_dz_d^{\pm1},Bt_dz_d^{\pm1};q)_\infty\prod_{j<d}(r_jz_j^{\pm1}z_{j+1}^{\pm1};q)_\infty}.\label{S-w-eq:integrand}
\end{align}
The contours are prescribed by the following quartets of parameters:
\begin{equation}\label{S-w-eq:quartets}
p^{(1)}=\Big(At_1,Bt_1,\frac{C}{t_1},\frac{D}{t_1}\Big),\qquad p^{(j)}(z)=\Big(At_j,Bt_j,r_{j-1}z,\frac{r_{j-1}}{z}\Big)\quad(2\le j\le d,\ z\in\CC^*).
\end{equation}

\begin{definition}\label{S-w-def:separating}
For $p=(p_1,\dots,p_4)\in\CC^4$ let
\[
\wKin(p)=\{0\}\cup\{p_aq^k:1\le a\le4,\ k\in\NN_0\},\qquad \wKout(p)=\{(p_aq^k)^{-1}: p_aq^k\neq0\}.
\]
The quartet $p$ is \emph{regular} if $p_ap_b\notin\wLq$ for all $1\le a\le b\le4$; equivalently, $\wKin(p)\cap\wKout(p)=\emptyset$. A \emph{separating cycle} for a regular $p$ is a cycle $\Gamma$ (a finite formal sum of oriented closed piecewise-$C^1$ curves) in $\CC\setminus(\wKin(p)\cup\wKout(p))$ with $\wInd_\Gamma=1$ on $\wKin(p)$ and $\wInd_\Gamma=0$ on $\wKout(p)$.
\end{definition}

(The equivalence holds because $p_aq^k=(p_bq^l)^{-1}$ means $p_ap_b=q^{-k-l}$, and $0\notin\wKout(p)$.)

\begin{definition}\label{S-w-def:admissible}
Let $\wbt\in(\CC^*)^d$. An \emph{admissible contour family} for $\wbt$ consists of a separating cycle $\Gamma_1$ for $p^{(1)}$ and, for $2\le j\le d$, an assignment $z\mapsto\Gamma_j(z)$, defined for $z$ in the set $Z_{j-1}$ of points of the cycles of the previous level ($Z_1$ is the trace of $\Gamma_1$, and $Z_j$ is the union of the traces of the cycles $\Gamma_j(z)$, $z\in Z_{j-1}$), such that $p^{(j)}(z)$ is regular and $\Gamma_j(z)$ is a separating cycle for $p^{(j)}(z)$. No measurability in $z$ is required, since the inner integrals turn out not to depend on the cycles. For such a family we put
\begin{equation}\label{S-w-eq:Iq}
I_q(\wbn;\wbt)=c_q(\wbt)\oint_{\Gamma_1}\frac{\dd z_1}{4\pi\wii z_1}\oint_{\Gamma_2(z_1)}\frac{\dd z_2}{4\pi\wii z_2}\cdots\oint_{\Gamma_d(z_{d-1})}\frac{\dd z_d}{4\pi\wii z_d}\,F_{\wbn,\wbt}(z_1,\dots,z_d).
\end{equation}
\end{definition}

It is part of Theorem~\ref{S-w-th:asep} below that the iterated integrals in \eqref{S-w-eq:Iq} are well defined (each inner integral is the restriction of a meromorphic function of the outer variable which is holomorphic near the outer cycle) and do not depend on the admissible family.

\begin{definition}\label{S-w-def:regular}
Fix $q\in[0,1)$ and $(A,B,C,D)\in\CC^4$. Let $\wcR_q=\wcR_q(A,B,C,D;d)$ be the set of $\wbt\in(\CC^*)^d$ such that $ABCD\notin\wLq$, the quartet $p^{(1)}$ is regular, and $A^2t_j^2$, $B^2t_j^2$, $ABt_j^2$, $r_{j-1}^2\notin\wLq$ for $2\le j\le d$. We call $\wbt$ \emph{regular} if $\wbt\in\wcR_q$.
\end{definition}

All conditions in Definition~\ref{S-w-def:regular} involve $\wbt$ only through $t_1^2,\dots,t_d^2$. For $d=1$ and $\wbt=(1)$ the condition reads: $(A,B,C,D)$ is a regular quartet and $ABCD\notin\wLq$. We write $\wcR_q^{(1)}$ for the set of $(A,B,C,D)\in\CC^4$ satisfying it.

Finally let $R_0$ be the rates corresponding through \eqref{S-w-eq:rates} to $(A,B,C,D)=(\tfrac12,-\tfrac12,\tfrac12,-\tfrac12)$, and let $D_N(R)=\sum_\eta T_\eta(R)$, where $T_\eta(R)$ is the sum, over the spanning trees of the transition graph of the chain with rates $R=(\alpha,\beta,\gamma,\delta)$ that are directed towards $\eta$, of the products of the rates of their edges (see Section~\ref{S-w-sec:interp}); $D_N(R)>0$ for all admissible rates.

\begin{theorem}[Open ASEP generating function]\label{S-w-th:asep}
Let $N\ge1$, $q\in[0,1)$, $\alpha,\beta>0$, $\gamma,\delta\ge0$, and let $A,B,C,D$ be given by \eqref{S-w-eq:ABCD}.
\begin{enumerate}[label=\textup{(\alph*)},leftmargin=2em]
\item\label{S-w-it:chamber} \emph{Unit circles.} Suppose $\max(|A|,|B|,|C|,|D|)<1$ and $\max(|C|,|D|)<|t_1|<|t_2|<\dots<|t_d|<1/\max(|A|,|B|)$ (with $1/0=\infty$). Then all quartets in \eqref{S-w-eq:quartets} with $|z|=1$, and the quartet $(A,B,C,D)$, have entries of modulus less than one; positively oriented unit circles form admissible contour families for $\wbt$ and for $(N);(1)$; $I_q((N);(1))>0$; and
\begin{equation}\label{S-w-eq:asep-identity}
G_N(t_1^2,\dots,t_d^2)=\frac{I_q(\wbn;\wbt)}{I_q((N);(1))}.
\end{equation}
\item\label{S-w-it:regular} \emph{Separating contours.} Let $\wbt\in\wcR_q$. Then admissible contour families for $\wbt$ exist, the iterated integrals in \eqref{S-w-eq:Iq} are well defined, and $I_q(\wbn;\wbt)$ does not depend on the choice of the family. If moreover $(A,B,C,D)\in\wcR_q^{(1)}$ and $I_q((N);(1))\neq0$, then \eqref{S-w-eq:asep-identity} holds.
\item\label{S-w-it:removable} \emph{Collisions and zero fugacities.} Let $\mathcal X=\{(R,\wby):R=(\alpha,\beta,\gamma,\delta)\in(0,\infty)^2\times[0,\infty)^2,\ \wby\in\CC^d\}$ and let $\cD_q\subset\mathcal X$ be the set of points with $y_j\ne0$ for all $j$, $(A,B,C,D)\in\wcR^{(1)}_q$, $I_q((N);(1))\neq0$ and $\wbt\in\wcR_q$ for some (equivalently, every) choice of $t_j$ with $t_j^2=y_j$. Then $\cD_q$ is dense in $\mathcal X$, the quotient $I_q(\wbn;\wbt)/I_q((N);(1))$ on $\cD_q$ does not depend on the choice of the square roots, and for every $(R_*,\wby_*)\in\mathcal X$
\[
\lim_{\substack{(R,\wby)\to(R_*,\wby_*)\\(R,\wby)\in\cD_q}}\frac{I_q(\wbn;\wbt)}{I_q((N);(1))}=G_N(\wby_*)\Big|_{\text{rates }R_*}.
\]
Thus at a pole collision or a zero fugacity the right side of \eqref{S-w-eq:asep-identity} has a unique removable value, which equals $G_N$.
\item\label{S-w-it:interpolation} \emph{Interpolation by unit circles.} Let $(R,\wby)\in\mathcal X$. Fix $1<t_{0,1}<\dots<t_{0,d}<\tfrac32$, put $y_{0,j}=t_{0,j}^2$ and $R(w)=(1-w)R_0+wR$, $\wby(w)=(1-w)\wby_0+w\wby$. There is $w_*\in(0,1)$ such that for $w\in[0,w_*]$ the rates $R(w)$ and the square roots $t_j(w)$ of $y_j(w)$ continuous in $w$ with $t_j(0)=t_{0,j}$ satisfy the hypotheses of \ref{S-w-it:chamber}. Let $K_N=2^N-1+N$, let $w_0,\dots,w_{K_N}\in(0,w_*]$ be distinct, and let $C_l$ be the right side of \eqref{S-w-eq:asep-identity} at rates $R(w_l)$ and $\wbt(w_l)$, computed with unit circles. Then
\begin{equation}\label{S-w-eq:finiteinterpolate}
G_N(\wby)=\frac{1}{D_N(R)}\sum_{l=0}^{K_N}D_N(R(w_l))\,C_l\prod_{h\neq l}\frac{1-w_h}{w_l-w_h}.
\end{equation}
\end{enumerate}
\end{theorem}

Taking $d=N$ and $n_j=1$ gives the full joint generating function of the occupation variables. Formula \eqref{S-w-eq:finiteinterpolate} is an exact identity; as a numerical procedure it is badly conditioned, because it extrapolates a polynomial of degree $K_N$ from nodes in $(0,w_*]$ to $w=1$.

\subsection{Analytic preliminaries}\label{S-w-sec:prelim}

\subsubsection{Several complex variables}

\begin{lemma}\label{S-w-lem:scv}
Let $\Omega\subset\CC^m$ be a connected open set.
\begin{enumerate}[label=\textup{(\roman*)},leftmargin=2em]
\item If $f$ is holomorphic on $\Omega$ and vanishes on a nonempty open subset of $\Omega\cap\RR^m$, then $f\equiv0$.
\item Let $Z\subset\Omega$ be closed, and suppose every point of $\Omega$ has a connected open neighborhood $U\subset\Omega$ and a holomorphic $h_U\not\equiv0$ on $U$ with $Z\cap U\subset\{h_U=0\}$. Then $\Omega\setminus Z$ is connected and dense in $\Omega$. This applies in particular when $Z$ is a locally finite union of zero sets of holomorphic functions on $\Omega$ none of which vanishes identically.
\item \textup{(Montel)} A sequence of holomorphic functions on an open set of $\CC^m$ that is uniformly bounded on compact subsets has a subsequence converging uniformly on compact subsets; the limit is holomorphic.
\end{enumerate}
\end{lemma}

\begin{proof}
(i) At a point $x_0$ of the open real set, every complex partial derivative of $f$ equals the corresponding real partial derivative, which vanishes; so the Taylor series of $f$ at $x_0$ is zero, $f$ vanishes near $x_0$, and $f\equiv0$ by the identity theorem \cite[Section~2.2]{Hormander1990}.
(ii) Shrinking the connected neighborhoods we may take them to be balls; by the identity theorem, the restriction of each $h_U$ to such a ball is still not identically zero. On a ball $B$ with $Z\cap B\subset\{h=0\}$, $h\not\equiv0$ holomorphic on $B$, the identity theorem shows that $\{h=0\}$, hence $Z\cap B$, has empty interior. Let $x',y'\in B$ with $h(x')h(y')\ne0$. The function $\zeta\mapsto h(x'+\zeta(y'-x'))$ is holomorphic on the convex open set $\{\zeta\in\CC:x'+\zeta(y'-x')\in B\}\ni0,1$ and nonzero at $\zeta=0$, so its zeros are isolated, and the segment $[0,1]$ can be replaced by a polygonal path in that set avoiding them; hence $B\setminus\{h=0\}\subset B\setminus Z$ is path-connected. If $x\in B\setminus Z$, a small ball around $x$ misses the closed set $Z$ and contains a point $x'$ with $h(x')\ne0$, joined to $x$ by a segment inside that ball; therefore $B\setminus Z$ is path-connected. Given $x,y\in\Omega\setminus Z$, join them by a path in $\Omega$ and cover it by finitely many such balls $B_1,\dots,B_k$ with $B_i\cap B_{i+1}\neq\emptyset$; since $Z$ has empty interior, each $B_i\cap B_{i+1}$ contains a point outside $Z$, and chaining paths in the $B_i\setminus Z$ joins $x$ to $y$. Density follows since $Z$ has empty interior. For a locally finite union of zero sets, near each point only finitely many of them occur and their product is a single function $h_U$.
(iii) See \cite[Section~2.2]{Hormander1990}: by the Cauchy estimates the sequence is equicontinuous on compact sets, so Arzel\`a--Ascoli applies, and locally uniform limits of holomorphic functions are holomorphic.
\end{proof}

We shall also use without comment that a function $\int_\Gamma f(z,u)\,\mu(\dd z)$ is holomorphic in $u\in U\subset\CC^m$ when $f$ is jointly measurable, holomorphic in $u$ for each $z$, and $|f(z,u)|\le g(z)$ with $\int g\,\dd|\mu|<\infty$ locally uniformly in $u$ (differentiate under the integral, or use Morera's theorem in each variable and Hartogs' theorem).

\subsubsection{The \texorpdfstring{$q$}{q}-Gamma function}

\begin{lemma}\label{S-w-lem:qgamma}
Let $0<q<1$ and $\kappa=-\log q$.
\begin{enumerate}[label=\textup{(\roman*)},leftmargin=2em]
\item $1/\Gamma_q$ is entire, its zeros are simple and located at $x\in-\NN_0+2\pi\wii\kappa^{-1}\ZZ$, $\Gamma_q(x+1)=[x]_q\Gamma_q(x)$ and $\Gamma_q(1)=\Gamma_q(2)=1$.
\item For $b>0$ and $t\in\RR$,
\[
1\le\frac{\Gamma_q(b)}{|\Gamma_q(b+\wii t)|}=\prod_{k\ge0}\Big(1+\frac{\sin^2(\kappa t/2)}{\sinh^2(\kappa(b+k)/2)}\Big)^{1/2}\le\prod_{k\ge0}\Big(1+\frac{t^2}{(b+k)^2}\Big)^{1/2}=\frac{\Gamma(b)}{|\Gamma(b+\wii t)|}.
\]
\item For $t\in\RR$, $|1/\Gamma_q(\wii t)|\le \kappa|t|\,(1-q)^{-1}|\Gamma_q(1+\wii t)|^{-1}\le\kappa|t|\,(1-q)^{-1}|\Gamma(1+\wii t)|^{-1}$.
\item As $q\uparrow1$, $1/\Gamma_q\to1/\Gamma$ uniformly on compact subsets of $\CC$, and $\Gamma_q\to\Gamma$ uniformly on compact subsets of $\CC\setminus(-\NN_0)$.
\item For $b\in\CC$, $(-q^b;q)_\infty=\dfrac{(q^2;q^2)_\infty}{(q;q)_\infty}(1+q)^{1-b}\dfrac{\Gamma_q(b)}{\Gamma_{q^2}(b)}$, where $\Gamma_{q^2}$ is the $q$-Gamma function with base $q^2$.
\end{enumerate}
\end{lemma}

\begin{proof}
(i) $1/\Gamma_q(x)=(q^x;q)_\infty(1-q)^{x-1}/(q;q)_\infty$ is entire, and $(q^x;q)_\infty=0$ exactly when $q^{x+k}=1$ for some $k\in\NN_0$, i.e.\ $x\in-k+2\pi\wii\kappa^{-1}\ZZ$; distinct $k$ give distinct points and each zero of $1-q^{x+k}$ is simple. The recurrence follows from $(q^x;q)_\infty=(1-q^x)(q^{x+1};q)_\infty$, and $\Gamma_q(1)=1$, $\Gamma_q(2)=[1]_q\Gamma_q(1)=1$.
(ii) $\Gamma_q(b)/|\Gamma_q(b+\wii t)|=|(q^{b+\wii t};q)_\infty|/(q^b;q)_\infty=\prod_k|1-r_ke^{-\wii\kappa t}|/(1-r_k)$ with $r_k=e^{-\kappa(b+k)}$, and $|1-re^{\wii\phi}|^2=(1-r)^2+4r\sin^2(\phi/2)$, $4r/(1-r)^2=\sinh^{-2}(\kappa(b+k)/2)$ for $r=e^{-\kappa(b+k)}$. The upper bound follows from $|\sin y|\le|y|\le|\sinh y|$, and the last equality is the classical product $|\Gamma(b)/\Gamma(b+\wii t)|^2=\prod_k(1+t^2/(b+k)^2)$ \cite[5.8.3]{DLMF}.
(iii) By (i), $1/\Gamma_q(\wii t)=[\wii t]_q/\Gamma_q(1+\wii t)$ and $|[\wii t]_q|=|1-e^{-\wii\kappa t}|/(1-q)=2|\sin(\kappa t/2)|/(1-q)\le\kappa|t|/(1-q)$; then apply (ii) with $b=1$.
(iv) $\log\Gamma_q(x)=\log(q;q)_\infty+(1-x)\log(1-q)-\sum_{k\ge0}\log(1-q^{x+k})$ has second derivative $\sum_k\kappa^2q^{x+k}(1-q^{x+k})^{-2}>0$ on $(0,\infty)$, so $\log\Gamma_q$ is convex there. Since $\Gamma_q(x)\to\Gamma(x)$ for every $x>0$ \cite[5.18.10]{DLMF}, \cite[Appendix~B]{Koornwinder1990}, the convergence $\log\Gamma_q\to\log\Gamma$ is uniform on compact subsets of $(0,\infty)$ \cite[Theorem~10.8]{Rockafellar1970}. By (ii), on $\{\sigma_1\le\wre s\le\sigma_2,\ |\wim s|\le T\}$ with $0<\sigma_1$ we have $|1/\Gamma_q(s)|\le\Gamma(\wre s)/(\Gamma_q(\wre s)|\Gamma(s)|)$, which is bounded uniformly for $q$ close to $1$. For general $s$ use $1/\Gamma_q(s)=[s]_q[s+1]_q\cdots[s+r-1]_q/\Gamma_q(s+r)$ and $|[w]_q|=|1-e^{-\kappa w}|/(1-q)\le\kappa|w|e^{\kappa|w|}/(1-q)$, where $\kappa/(1-q)\to1$. Hence $\{1/\Gamma_q\}_{q\in[q_0,1)}$ is uniformly bounded on compact subsets of $\CC$. If $q_k\uparrow1$, Lemma~\ref{S-w-lem:scv}(iii) gives a subsequence along which $1/\Gamma_{q_k}$ converges locally uniformly to an entire $f$; $f=1/\Gamma$ on $(0,\infty)$, hence everywhere. So $1/\Gamma_q\to1/\Gamma$ locally uniformly. On a compact $K\subset\CC\setminus(-\NN_0)$, $|1/\Gamma|\ge c>0$, hence $|1/\Gamma_q|\ge c/2$ on $K$ for $q$ near $1$, and $\Gamma_q\to\Gamma$ uniformly on $K$.
(v) $(-q^b;q)_\infty=(q^{2b};q^2)_\infty/(q^b;q)_\infty$, and by definition $(q^{2b};q^2)_\infty=(q^2;q^2)_\infty(1-q^2)^{1-b}/\Gamma_{q^2}(b)$, $(q^b;q)_\infty=(q;q)_\infty(1-q)^{1-b}/\Gamma_q(b)$.
\end{proof}

\subsubsection{Separating cycles and the Askey--Wilson functional}
For $p\in\CC^4$ let
\[
w_p(z)=\frac{(z^{\pm2};q)_\infty}{\prod_{a=1}^4(p_az^{\pm1};q)_\infty},
\]
a meromorphic function on $\CC^*$ whose poles lie in $(\wKin(p)\cup\wKout(p))\setminus\{0\}$; it is invariant under $z\mapsto1/z$ and under permutations of $p$. Let $\cP$ be the space of Laurent polynomials $f$ with $f(z)=f(1/z)$, i.e.\ polynomials in $z+z^{-1}$. For $\alpha\in\CC$ and $k\in\NN_0$ put $P_k(z;\alpha)=(\alpha z,\alpha/z;q)_k\in\cP$.

\begin{lemma}\label{S-w-lem:cycles}
Let $q\in[0,1)$ and let $p$ be a regular quartet.
\begin{enumerate}[label=\textup{(\roman*)},leftmargin=2em]
\item Separating cycles for $p$ exist. Given a set $E\subset\CC^*$ that is closed and discrete in $\CC^*$, a separating cycle can be chosen disjoint from $E$.
\item If $f$ is holomorphic on $\CC\setminus(\wKin(p)\cup\wKout(p))$, then $\oint_\Gamma f$ is the same for all separating cycles $\Gamma$ of $p$.
\item Let $U\subset\CC^m$ be open, $p:U\to\CC^4$ holomorphic with $p(\pi)$ regular for $\pi\in U$, and $\Gamma$ a separating cycle for $p(\pi_0)$. Then $\Gamma$ is a separating cycle for $p(\pi)$ for all $\pi$ in a neighborhood $U_0$ of $\pi_0$. Consequently, if $f(z,\pi)$ is holomorphic in $(z,\pi)$ on $\{(z,\pi):\pi\in U,\ z\notin\wKin(p(\pi))\cup\wKout(p(\pi))\}$, then $\pi\mapsto\oint_{\Gamma_\pi}f(z,\pi)\dd z$, with $\Gamma_\pi$ any separating cycle for $p(\pi)$, is holomorphic on $U$.
\item \textup{(Askey--Wilson integral)} For every separating cycle $\Gamma$ of $p$,
\begin{equation}\label{S-w-eq:AW}
\oint_\Gamma w_p(z)\frac{\dd z}{4\pi\wii z}=\frac{(p_1p_2p_3p_4;q)_\infty}{(q;q)_\infty\prod_{a<b}(p_ap_b;q)_\infty}.
\end{equation}
\item Suppose in addition $p_1p_2p_3p_4\notin\wLq$, and put $\mathsf N(p)=(q;q)_\infty\prod_{a<b}(p_ap_b;q)_\infty/(p_1p_2p_3p_4;q)_\infty$ and
\[
\wLsf_p(f)=\mathsf N(p)\oint_\Gamma f(z)w_p(z)\frac{\dd z}{4\pi\wii z}\qquad(f\in\cP),
\]
which by (ii) does not depend on $\Gamma$. Then $\wLsf_p(1)=1$ and, for $1\le a\le4$ and $k\in\NN_0$,
\begin{equation}\label{S-w-eq:AWmoment}
\wLsf_p\big(P_k(\cdot;p_a)\big)=\frac{\prod_{b\ne a}(p_ap_b;q)_k}{(p_1p_2p_3p_4;q)_k}.
\end{equation}
\end{enumerate}
\end{lemma}

\begin{proof}
(i) $\wKin(p)$ is compact (its points $p_aq^k$ accumulate only at $0\in\wKin(p)$, and it is finite if $q=0$), $\wKout(p)$ is closed, and they are disjoint. Apply the construction in the proof of \cite[Theorem~13.5]{Rudin1987} to the compact set $\wKin(p)$ in the open set $\CC\setminus\wKout(p)$: it produces a cycle $\Gamma$, the oriented boundary of a finite union of closed grid squares contained in $\CC\setminus\wKout(p)$ and covering $\wKin(p)$, with $\wInd_\Gamma=1$ on $\wKin(p)$ and $\wInd_\Gamma=0$ off the union of the squares, in particular on $\wKout(p)$. Translating the grid by a generic vector we may assume that $\Gamma$ meets no point of the countable set $E$.
(ii) For separating cycles $\Gamma,\Gamma'$, the cycle $\Gamma-\Gamma'$ lies in the open set $V=\CC\setminus(\wKin(p)\cup\wKout(p))$ and has index $0$ at every point of $\CC\setminus V$; Cauchy's theorem \cite[Theorem~10.35]{Rudin1987} gives $\oint_{\Gamma-\Gamma'}f=0$.
(iii) Let $\rho>0$ be the distance from the compact trace of $\Gamma$ to the closed set $\wKin(p(\pi_0))\cup\wKout(p(\pi_0))$. Choose $0<r<R$ with $\{|z|\le r\}\cap\Gamma=\emptyset$ and $\Gamma\subset\{|z|<R\}$; then $\wInd_\Gamma=1$ on $\{|z|\le r\}$ and $\wInd_\Gamma=0$ on $\{|z|\ge R\}$. If $p_a(\pi_0)=0$, then for $\pi$ near $\pi_0$ all points $p_a(\pi)q^k$ lie in $\{|z|<r\}$ and all their inverses (when defined) in $\{|z|>R\}$. If $q>0$, fix $k_0$ with $q^{k_0}(\sup_{U_1}|p_a|+1)<r$ for all $a$, on a compact neighborhood $U_1$ of $\pi_0$; then $p_a(\pi)q^k$ lies in $\{|z|<r\}$ for $k\ge k_0$, and similarly $(p_a(\pi)q^k)^{-1}$ lies in $\{|z|>R\}$ for $k$ large, uniformly on $U_1$. (If $q=0$, only $k=0$ occurs.) The finitely many remaining points are continuous functions of $\pi$ and move by less than $\rho/2$ for $\pi$ close to $\pi_0$, so they stay off $\Gamma$ in the same components of $\CC\setminus\Gamma$, whose index is constant. The holomorphy statement follows since $f$ is continuous on $\Gamma\times U_0$ and holomorphic in $\pi$.
(iv) The set $\mathcal Q$ of regular quartets is the complement in $\CC^4$ of the locally finite union of the hypersurfaces $\{p_ap_b=\lambda\}$, $\lambda\in\wLq$, so it is open and connected by Lemma~\ref{S-w-lem:scv}(ii). By (iii) applied to $f=w_p(z)/(4\pi\wii z)$, the left side of \eqref{S-w-eq:AW} is holomorphic on $\mathcal Q$; the right side is holomorphic on $\mathcal Q$ since $(p_ap_b;q)_\infty\neq0$ there. For $q\in(0,1)$ and $\max_a|p_a|<1$ the unit circle is a separating cycle and \eqref{S-w-eq:AW} is the Askey--Wilson integral \cite[Theorem~2.1]{AskeyWilson1985} (written with $z=e^{\wii\theta}$ and the symmetry $\theta\mapsto-\theta$). For $q=0$ and $\max_a|p_a|<1$, \eqref{S-w-eq:AW} on the unit circle follows by letting $q\downarrow0$ in the case $q>0$: the integrand converges uniformly on the unit circle. By Lemma~\ref{S-w-lem:scv}(i) and connectedness, \eqref{S-w-eq:AW} holds on $\mathcal Q$.
(v) $\wLsf_p(1)=1$ is \eqref{S-w-eq:AW}. By symmetry take $a=1$. Since $(p_1z^{\pm1};q)_k/(p_1z^{\pm1};q)_\infty=1/(p_1q^kz^{\pm1};q)_\infty$, we have $P_k(z;p_1)w_p(z)=w_{p'}(z)$ with $p'=(p_1q^k,p_2,p_3,p_4)$. The strings of $p'$ are contained in those of $p$, so $p'$ is regular and $\Gamma$ separates $p'$; and $p'_1p'_2p'_3p'_4=q^kp_1p_2p_3p_4\notin\wLq$. Hence $\wLsf_p(P_k(\cdot;p_1))=\mathsf N(p)/\mathsf N(p')$, which is the right side of \eqref{S-w-eq:AWmoment}.
\end{proof}

\begin{lemma}\label{S-w-lem:transition}
Let $0<q<1$, let $\alpha_1,\alpha_2\in\CC$, $\rho\in\CC^*$ with $\alpha_1^2,\alpha_2^2,\alpha_1\alpha_2,\rho^2,\alpha_1\alpha_2\rho^2\notin\wLq$, and $p(z)=(\alpha_1,\alpha_2,\rho z,\rho/z)$; then $p(z)$ is regular for all $z$ outside a closed discrete subset of $\CC^*$. For every $f\in\cP$ there is $Q\in\cP$ with $\deg_{z+z^{-1}}Q\le\deg_{z+z^{-1}}f$ such that $\wLsf_{p(z)}(f)=Q(z)$ for every $z\in\CC^*$ for which $p(z)$ is regular. If $\alpha_1,\alpha_2,\rho$ and the coefficients of $f$ depend holomorphically on a parameter $\pi$ in an open set where these conditions hold, then so do the coefficients of $Q$.
\end{lemma}

\begin{proof}
For $\alpha\in\CC^*$ put $Y=\alpha x$, $x=z+z^{-1}$. Then $P_k(z;\alpha)=\prod_{l<k}(1+\alpha^2q^{2l}-q^lY)$ is a polynomial of degree $k$ in $Y$ with coefficients in $\CC[\alpha^2]$ and leading coefficient $(-1)^kq^{k(k-1)/2}\ne0$. Inverting this triangular change of basis gives $Y^m=\sum_{k\le m}\hat c_{m,k}(\alpha^2)P_k(z;\alpha)$ with $\hat c_{m,k}\in\CC[\alpha^2]$, hence $x^m=\sum_{k\le m}c_{m,k}(\alpha)P_k(z;\alpha)$ with $c_{m,k}(\alpha)=\alpha^{-m}\hat c_{m,k}(\alpha^2)$. Writing $f(w)=\sum_{m\le\deg f} f_m(w+w^{-1})^m$ and taking $\alpha=\rho z$ gives $f=\sum_k\phi_k(z)P_k(\cdot;\rho z)$ with $\phi_k(z)=\sum_mf_mc_{m,k}(\rho z)$, a Laurent polynomial in $z$ containing no power below $z^{-\deg f}$. If $p(z)$ is regular, \eqref{S-w-eq:AWmoment} with $p_a=\rho z$ (note $p_1p_2p_3p_4=\alpha_1\alpha_2\rho^2$) gives
\[
\wLsf_{p(z)}(f)=\sum_k\phi_k(z)\frac{(\alpha_1\rho z,\alpha_2\rho z,\rho^2;q)_k}{(\alpha_1\alpha_2\rho^2;q)_k}=:\tilde Q(z),
\]
a Laurent polynomial in $z$ with no power below $z^{-\deg f}$ (the $q$-Pochhammer factors are polynomials in $z$), whose coefficients are polynomials in $\alpha_1,\alpha_2,\rho^{\pm1}$ and the $f_m$ divided by products of $(\alpha_1\alpha_2\rho^2;q)_k$. Put $Q(z)=\frac12(\tilde Q(z)+\tilde Q(1/z))\in\cP$. The pairwise products of the entries of $p(z)$ are $\alpha_1^2,\alpha_2^2,\alpha_1\alpha_2,\rho^2$ and $\alpha_iz^{\pm1}\rho$, $\rho^2z^{\pm2}$, so under our assumptions $p(z)$ fails to be regular only on a closed discrete subset of $\CC^*$. Since $p(1/z)$ is a permutation of $p(z)$, $\tilde Q(1/z)=\tilde Q(z)$ at every $z$ with $p(z)$ regular, hence identically; so $Q=\tilde Q$, and having no power below $z^{-\deg f}$, $\tilde Q$ has none above $z^{\deg f}$; thus $\deg_{z+z^{-1}}Q\le\deg f$. The holomorphic dependence is visible from the formula.
\end{proof}

\subsubsection{The Barnes integral}

\begin{lemma}\label{S-w-lem:barnes}
The integral in \eqref{S-w-eq:maincontour} converges absolutely and uniformly on compact subsets of the chamber, and $\cH_d$ is holomorphic there.
\end{lemma}

\begin{proof}
For $\wre w>0$, $|\Gamma(w)|\le\Gamma(\wre w)$, by the Euler integral. With $z_j=\wii y_j$, every Gamma factor in the numerator of the integrand has an argument with real part $\wre a/2$, $\wre c/2$ or $\wre b_j/2$, which is bounded below by a positive constant on a compact subset of the chamber. Further $|e^{\ell_jz_j^2/4}|=e^{-\ell_jy_j^2/4}$ and $|\Gamma(\wii y)\Gamma(-\wii y)|^{-1}=|y|\sinh(\pi|y|)/\pi$ \cite[5.4.3]{DLMF}. Hence the integrand is bounded by a constant times $\prod_j|y_j|e^{\pi|y_j|-\ell_jy_j^2/4}$, uniformly on compact subsets, and the integrand is holomorphic in the parameters.
\end{proof}

\section{Proof of the separating-cycle formula}\label{S-sec:supp-cycles-proof}\label{S-w-sec:finite-asep}

Throughout this section $N$, $q$, the block sizes $\wbn$ and the rates are fixed unless said otherwise.

\subsection{Nested Askey--Wilson functionals}
For $z\in\CC^*$ with $p^{(j)}(z)$ regular, the pairwise products of the entries of $p^{(j)}(z)$ are $ABt_j^2$, $At_{j-1}z^{\pm1}$, $Bt_{j-1}z^{\pm1}$, $r_{j-1}^2$, and the product of all four entries is $ABt_{j-1}^2$. Hence, whenever $ABt_{j-1}^2\notin\wLq$,
\begin{equation}\label{S-w-eq:Ntrans}
\frac1{\mathsf N(p^{(j)}(z))}=\frac{(ABt_{j-1}^2;q)_\infty}{(q;q)_\infty\,(ABt_j^2,At_{j-1}z^{\pm1},Bt_{j-1}z^{\pm1},r_{j-1}^2;q)_\infty}.
\end{equation}
Given an admissible family, define functions $\Psi_j$ recursively by
\[
\Psi_{d+1}(w)=\frac1{(At_dw^{\pm1},Bt_dw^{\pm1};q)_\infty},
\]
and, for $2\le j\le d$ and $z\in Z_{j-1}$,
\[
\Psi_j(z)=\oint_{\Gamma_j(z)}\frac{(w^{\pm2};q)_\infty\,g_{t_j}(w)^{n_j}\,\Psi_{j+1}(w)}{(r_{j-1}z^{\pm1}w^{\pm1};q)_\infty}\,\frac{\dd w}{4\pi\wii w}.
\]
By \eqref{S-w-eq:integrand}, the iterated integral \eqref{S-w-eq:Iq} equals
\begin{equation}\label{S-w-eq:outer}
I_q(\wbn;\wbt)=c_q(\wbt)\oint_{\Gamma_1}\frac{(z^{\pm2};q)_\infty\,g_{t_1}(z)^{n_1}\,\Psi_2(z)}{(Cz^{\pm1}/t_1,Dz^{\pm1}/t_1;q)_\infty}\,\frac{\dd z}{4\pi\wii z},
\end{equation}
provided the inner integrals are well defined; this is the content of the next lemma. Put
\[
\mathfrak m_{d+1}=1,\qquad \mathfrak m_j=\prod_{i=j}^d\frac{(ABt_{i-1}^2;q)_\infty}{(q;q)_\infty\,(ABt_i^2,r_{i-1}^2;q)_\infty}\quad(2\le j\le d).
\]

\begin{lemma}\label{S-w-lem:nested}
Let $0<q<1$ and $\wbt\in\wcR_q$. Then admissible contour families exist. There are $Q_{d+1}=1,Q_d,\dots,Q_2\in\cP$, with $\deg_{z+z^{-1}}Q_j\le n_j+\dots+n_d$, such that, for every $2\le j\le d$, every $z$ with $p^{(j)}(z)$ regular, and every choice of a separating cycle $\Gamma_j(z)$ for $p^{(j)}(z)$ avoiding $E_j$ (defined below; void if $j=d$) followed by an admissible choice of the cycles of the later levels, the integral defining $\Psi_j(z)$ does not depend on these choices and
\begin{equation}\label{S-w-eq:Psi}
\Psi_j(z)=\frac{\mathfrak m_j\,Q_j(z)}{(At_{j-1}z^{\pm1},Bt_{j-1}z^{\pm1};q)_\infty};
\end{equation}
in fact $Q_j(z)=\wLsf_{p^{(j)}(z)}(g_{t_j}^{n_j}Q_{j+1})$ in the sense of Lemma~\ref{S-w-lem:transition}. Moreover
\begin{equation}\label{S-w-eq:Inested}
I_q(\wbn;\wbt)=\wLsf_{p^{(1)}}\big(g_{t_1}^{n_1}Q_2\big)
\end{equation}
for every admissible family. The coefficients of $Q_j$ are holomorphic functions of $(A,B,C,D,\wbt)$ on the set where $\wbt\in\wcR_q(A,B,C,D)$.
\end{lemma}

\begin{proof}
\emph{Existence.} For $1\le j<d$ let $E_j$ be the set of $z\in\CC^*$ for which $p^{(j+1)}(z)$ is not regular. Since $A^2t_{j+1}^2,B^2t_{j+1}^2,ABt_{j+1}^2,r_j^2\notin\wLq$, $E_j$ consists of the $z$ with $At_jz^{\pm1}$, $Bt_jz^{\pm1}$ or $r_j^2z^{\pm2}$ in $\wLq$, a set that is closed and discrete in $\CC^*$. By Lemma~\ref{S-w-lem:cycles}(i) we may choose $\Gamma_1$ separating for $p^{(1)}$ and avoiding $E_1$, then for each $z\in Z_1$ a cycle $\Gamma_2(z)$ separating for $p^{(2)}(z)$ and avoiding $E_2$, and so on.

\emph{Recursion.} Formula \eqref{S-w-eq:Psi} holds for $j=d+1$ by definition. Let $2\le j\le d$, assume \eqref{S-w-eq:Psi} for $j+1$ (so $\Psi_{j+1}$ is a meromorphic function on $\CC^*$ whose poles lie in the strings of $At_j$ and $Bt_j$), and let $p^{(j)}(z)$ be regular. Then the integrand defining $\Psi_j(z)$ equals $\mathfrak m_{j+1}w_{p^{(j)}(z)}(w)\,g_{t_j}(w)^{n_j}Q_{j+1}(w)/(4\pi\wii w)$, which is holomorphic off $\wKin(p^{(j)}(z))\cup\wKout(p^{(j)}(z))$. By Lemma~\ref{S-w-lem:cycles}(ii),(v) the integral does not depend on the separating cycle and equals $\mathfrak m_{j+1}\wLsf_{p^{(j)}(z)}(g_{t_j}^{n_j}Q_{j+1})/\mathsf N(p^{(j)}(z))$; here $ABt_{j-1}^2\notin\wLq$ by the definition of $\wcR_q$ (for $j=2$ because $p^{(1)}$ is regular). By Lemma~\ref{S-w-lem:transition} with $(\alpha_1,\alpha_2,\rho)=(At_j,Bt_j,r_{j-1})$, whose hypotheses hold on $\wcR_q$, $\wLsf_{p^{(j)}(z)}(g_{t_j}^{n_j}Q_{j+1})=Q_j(z)$ for some $Q_j\in\cP$ of degree at most $n_j+\deg Q_{j+1}$, independent of $z$, with coefficients holomorphic in the parameters. Inserting \eqref{S-w-eq:Ntrans} (note $(ABt_j^2;q)_\infty(r_{j-1}^2;q)_\infty\ne0$ on $\wcR_q$) gives \eqref{S-w-eq:Psi} for $j$.

\emph{Outer integral.} By \eqref{S-w-eq:Psi} for $j=2$, the integrand in \eqref{S-w-eq:outer} equals $\mathfrak m_2\,w_{p^{(1)}}(z)g_{t_1}(z)^{n_1}Q_2(z)/(4\pi\wii z)$, so
\[
I_q(\wbn;\wbt)=c_q(\wbt)\,\mathfrak m_2\,\wLsf_{p^{(1)}}(g_{t_1}^{n_1}Q_2)/\mathsf N(p^{(1)}).
\]
Finally,
\[
\mathsf N(p^{(1)})=\frac{(q;q)_\infty(ABt_1^2,AC,AD,BC,BD,CD/t_1^2;q)_\infty}{(ABCD;q)_\infty}
\]
and $\prod_{i=2}^d(ABt_{i-1}^2;q)_\infty/(ABt_i^2;q)_\infty=(ABt_1^2;q)_\infty/(ABt_d^2;q)_\infty$, whence $c_q(\wbt)\mathfrak m_2=\mathsf N(p^{(1)})$.
\end{proof}

\begin{remark}\label{S-w-rem:product-measure}
For $0<q<1$, \eqref{S-w-eq:Inested} says that $I_q(\wbn;\wbt)$ is obtained by integrating $\prod_jg_{t_j}(z_j)^{n_j}$ against the ``marginal'' $\wLsf_{p^{(1)}}$ followed by the ``transitions'' $\wLsf_{p^{(j)}(z_{j-1})}$. In the unit-circle situation of Theorem~\ref{S-w-th:asep}\ref{S-w-it:chamber} with real $A,B,C,D$ and positive $\wbt$, these are the Askey--Wilson laws (in the variable $(z+z^{-1})/2$) of the marginal at time $t_1^2$ and of the transitions from time $t_{j-1}^2$ to $t_j^2$ of the Askey--Wilson process of \cite{BrycWesolowski2010}, see \cite[Section~1.4]{BrycWesolowski2017}.
\end{remark}

\subsection{The chamber at positive times}

\begin{lemma}\label{S-w-lem:BW}
Let $0<q<1$, let the rates be such that $A,C\in[0,1)$, and let $0<t_1<\dots<t_d$ be real with $\max(C,|D|)<t_1$ and $t_d<1/\max(A,|B|)$. Then \eqref{S-w-eq:asep-identity} holds with unit circles.
\end{lemma}

\begin{proof}
Here $AC<1$, so \cite[Theorem~1]{BrycWesolowski2017} applies: for nondecreasing positive $\tau_1\le\dots\le\tau_N$,
\[
\EE_{\pi_N}\prod_{i=1}^N\tau_i^{\eta_i}=\frac{\EE\prod_{i=1}^N\big(1+\tau_i+2\sqrt{\tau_i}\,Y_{\tau_i}\big)}{2^N\,\EE\big((1+Y_1)^N\big)},
\]
where $(Y_s)_{s>0}$ is the Askey--Wilson process with parameters $(A,B,C,D,q)$; in \cite{BrycWesolowski2017} this is written with $Z_s=2\sqrt sY_s/\sqrt{1-q}$. The process $Y$ is Markov, $Y_s$ has the Askey--Wilson law with parameters $(A\sqrt s,B\sqrt s,C/\sqrt s,D/\sqrt s)$, and the transition from $Y_s=\cos\theta$ to time $s'>s$ is the Askey--Wilson law with parameters $(A\sqrt{s'},B\sqrt{s'},\sqrt{s/s'}e^{\wii\theta},\sqrt{s/s'}e^{-\wii\theta})$ \cite[Section~1.4]{BrycWesolowski2017}, \cite[Section~3]{BrycWesolowski2010}. Take $\tau_i=t_j^2$ for $i\in\mathsf B_j$. All parameters of the laws involved (times $t_1^2,\dots,t_d^2$, and time $1$) have modulus less than one, so these laws are absolutely continuous, and for such a quartet $p$ and a polynomial $f$, $\EE f(Y)=\wLsf_p(\tilde f)$ with $\tilde f(z)=f((z+z^{-1})/2)$ and the unit circle as contour \cite[Theorem~2.1]{AskeyWilson1985}, \cite[(2.3)--(2.5)]{BrycWesolowski2010}. Since $1+\tau+2\sqrt\tau\cos\theta=g_{\sqrt\tau}(e^{\wii\theta})$, the numerator equals the nested functional on the right of \eqref{S-w-eq:Inested} and the denominator equals $\wLsf_{(A,B,C,D)}(g_1^N)=I_q((N);(1))$. The unit circles are admissible because all quartets have entries of modulus less than one, and Lemma~\ref{S-w-lem:nested} identifies the nested functional with $I_q(\wbn;\wbt)$.
\end{proof}

\subsection{Separating contours for \texorpdfstring{$0<q<1$}{0<q<1}}
Let $\mathbb V=\{(A,B,C,D)\in\CC^4:(1+A)(1+B)(1+C)(1+D)\neq0\}$. On $\mathbb V$, \eqref{S-w-eq:rates} defines holomorphic ``rates'' $R(A,B,C,D)$. For $\eta\in\{0,1\}^N$ let $T_\eta(R)$ be the sum, over the spanning trees of the transition graph of the chain directed towards $\eta$, of the products of the rates of their edges, and $D_N(R)=\sum_\eta T_\eta(R)$; these are polynomials in the rates. By the Markov chain tree theorem \cite{AnantharamTsoucas1989}, for admissible rates $D_N(R)>0$ and $\pi_N(\eta)=T_\eta(R)/D_N(R)$. Hence
\[
\mathfrak G(A,B,C,D,\wby)=\frac{\sum_\eta T_\eta(R(A,B,C,D))\prod_jy_j^{\sigma_j(\eta)}}{D_N(R(A,B,C,D))}
\]
is holomorphic on $\mathbb G\times\CC^d$, $\mathbb G=\{(A,B,C,D)\in\mathbb V:D_N(R(A,B,C,D))\neq0\}$, and equals $G_N(\wby)$ at every point coming from admissible rates.

\begin{proof}[Proof of Theorem~\ref{S-w-th:asep}\ref{S-w-it:regular} for $0<q<1$]
Let $\Omega$ be the set of $(A,B,C,D,\wbt)\in\mathbb G\times(\CC^*)^d$ with $\wbt\in\wcR_q(A,B,C,D)$ and $(A,B,C,D)\in\wcR^{(1)}_q$. It is the complement in the connected manifold $\mathbb V\times(\CC^*)^d$ of the zero set of $D_N\circ R$ (which does not vanish identically) and of the sets $\{m=\lambda\}$, where $\lambda\in\wLq$ and $m$ runs over the finitely many monomials in $A,B,C,D,t_j^{\pm1}$ occurring in Definition~\ref{S-w-def:regular} and in the regularity of $(A,B,C,D)$; this union is locally finite because each $m$ is bounded on compact sets. By Lemma~\ref{S-w-lem:scv}(ii), $\Omega$ is connected.

On $\Omega$ define $\Phi=\wLsf_{p^{(1)}}(g_{t_1}^{n_1}Q_2)$ and $\Phi_1=\wLsf_{(A,B,C,D)}(g_1^N)$. By Lemma~\ref{S-w-lem:nested} the coefficients of $g_{t_1}^{n_1}Q_2$ are holomorphic; $\mathsf N(p^{(1)})$ is holomorphic since $ABCD\notin\wLq$; and $\oint_\Gamma f\,w_{p^{(1)}}\,\dd z/z$ is holomorphic by Lemma~\ref{S-w-lem:cycles}(iii). So $\Phi$ and $\Phi_1$ are holomorphic on $\Omega$. By Lemma~\ref{S-w-lem:nested}, $\Phi=I_q(\wbn;\wbt)$ and $\Phi_1=I_q((N);(1))$ for any admissible families.

Let $\mathrm{Ch}\subset\RR^{4+d}$ be the set of real $(A,B,C,D,\wbt)$ with $A,C\in(0,1)$, $B,D\in(-1,0)$ and $\max(C,|D|)<t_1<\dots<t_d<1/\max(A,|B|)$. It is open and nonempty, it lies in $\Omega$, and by Lemma~\ref{S-w-lem:param} each of its points comes from admissible rates (with $\gamma,\delta>0$). By Lemma~\ref{S-w-lem:BW}, $\Phi=\mathfrak G(\cdot,\wbt^2)\,\Phi_1$ on $\mathrm{Ch}$. By Lemma~\ref{S-w-lem:scv}(i), $\Phi=\mathfrak G(\cdot,\wbt^2)\Phi_1$ on $\Omega$. A point as in \ref{S-w-it:regular} with admissible rates and $(A,B,C,D)\in\wcR_q^{(1)}$ lies in $\Omega$ (admissible rates give $B,D>-1$, $A,C\ge0$ and $D_N>0$), so $I_q(\wbn;\wbt)=G_N(\wbt^2)\,I_q((N);(1))$ there, and \eqref{S-w-eq:asep-identity} follows when $I_q((N);(1))\ne0$. Existence of admissible families and independence of the choice are in Lemma~\ref{S-w-lem:nested}.
\end{proof}

\begin{proof}[Proof of Theorem~\ref{S-w-th:asep}\ref{S-w-it:chamber}]
All entries of $p^{(1)}$ have modulus less than one because $|At_1|\le|At_d|<1$, $|Bt_1|<1$, $|C/t_1|<1$, $|D/t_1|<1$; for $|z|=1$ the entries of $p^{(j)}(z)$ have moduli $|At_j|,|Bt_j|<1$ and $|r_{j-1}|<1$. A quartet with entries of modulus less than one is regular (all products have modulus less than one, while $\wLq\subset[1,\infty)$), and the unit circle separates it ($\wKin$ lies in the open unit disk, $\wKout$ outside the closed disk). The same applies to $(A,B,C,D)$. The remaining conditions of Definition~\ref{S-w-def:regular} hold because all monomials involved have modulus less than one. Hence $\wbt\in\wcR_q$, $(A,B,C,D)\in\wcR_q^{(1)}$, and unit circles form admissible families. Since $A,B,C,D$ are real, $w_{(A,B,C,D)}(e^{\wii\theta})=|(e^{2\wii\theta};q)_\infty|^2/\prod_a|(p_ae^{\wii\theta};q)_\infty|^2\ge0$ with equality only at finitely many $\theta$, and $\mathsf N(A,B,C,D)>0$; hence $I_q((N);(1))=\mathsf N\cdot(4\pi)^{-1}\int_{-\pi}^{\pi}(2+2\cos\theta)^Nw(e^{\wii\theta})\dd\theta>0$. Now \eqref{S-w-eq:asep-identity} follows from part~\ref{S-w-it:regular} (for $q=0$, from the case $q=0$ of part~\ref{S-w-it:regular} proved below).
\end{proof}

\subsection{The case \texorpdfstring{$q=0$}{q=0}}

\begin{lemma}\label{S-w-lem:qzero}
Fix admissible rates, and for $q\in[0,1)$ let $A_q,B_q,C_q,D_q$ be given by \eqref{S-w-eq:ABCD}. Let $\wbt\in\wcR_0(A_0,B_0,C_0,D_0)$. Then $\wbt\in\wcR_q(A_q,B_q,C_q,D_q)$ for all sufficiently small $q>0$; the iterated integrals defining $I_0(\wbn;\wbt)$ are well defined and independent of the admissible family; and $I_q(\wbn;\wbt)\to I_0(\wbn;\wbt)$ as $q\downarrow0$. The same holds for the one-block denominator when $(A_0,B_0,C_0,D_0)\in\wcR^{(1)}_0$.
\end{lemma}

\begin{proof}
The parameters $A_q,\dots,D_q$ depend continuously on $q\in[0,1)$. Only finitely many monomials enter Definition~\ref{S-w-def:regular}; their values stay bounded as $q\downarrow0$, and for small $q>0$ the only point of $\wLq$ in a fixed bounded set is $1$. Hence $\wbt\in\wcR_q$ for small $q$.

We write $p^{(j)}_q(z)$, $\mathfrak m^{(q)}_j$, $Q^{(q)}_j$, $\Psi^{(q)}_j$ for the objects of Section~\ref{S-w-sec:finite-asep} formed with $(A_q,B_q,C_q,D_q)$ and $q$, and $E^{(0)}_j=\{w\in\CC^*:p_0^{(j+1)}(w)\text{ not regular}\}$ ($1\le j<d$). At $q=0$ the existence part of the proof of Lemma~\ref{S-w-lem:nested} applies verbatim: $E^{(0)}_j$ is finite, and Lemma~\ref{S-w-lem:cycles}(i) holds for $q=0$; so admissible families exist at $q=0$.

\emph{Cycles with $q$ as a parameter.} Let $1\le j\le d$, $z_0\in\CC^*$ with $p_0^{(j)}(z_0)$ regular (for $j=1$ there is no variable $z$), and let $\Gamma$ be a separating cycle for $p_0^{(j)}(z_0)$. We claim that $\Gamma$ is a separating cycle for $p_q^{(j)}(z)$ whenever $q\ge0$ and $|z-z_0|$ are small enough; in particular $p_q^{(j)}(z)$ is then regular (Definition~\ref{S-w-def:separating}). Let $\rho>0$ be the distance from the trace of $\Gamma$ to $\wKin(p_0^{(j)}(z_0))\cup\wKout(p_0^{(j)}(z_0))$, and choose $0<r<R$ with $\{|w|\le r\}\cap\Gamma=\emptyset$ and $\Gamma\subset\{|w|<R\}$, so that $\wInd_\Gamma=1$ on $\{|w|\le r\}$ (because $0\in\wKin$) and $\wInd_\Gamma=0$ on $\{|w|\ge R\}$. The entries $p_a(q,z)$ of $p^{(j)}_q(z)$ are continuous on $[0,1)\times\CC^*$; let $M$ bound them near $(0,z_0)$. For $q>0$ and $k\ge1$ we have $|p_a(q,z)q^k|\le qM<r$ and $|p_a(q,z)q^k|^{-1}\ge(qM)^{-1}>R$ once $qM<\min(r,R^{-1})$. If $p_a(0,z_0)\neq0$, then $p_a(q,z)$ and $p_a(q,z)^{-1}$ are within $\rho$ of $p_a(0,z_0)$ and $p_a(0,z_0)^{-1}$ for $(q,z)$ near $(0,z_0)$, so they lie in the same components of $\CC\setminus\Gamma$ as the latter points. If $p_a(0,z_0)=0$, then $|p_a(q,z)|<r$ and, when it is defined, $|p_a(q,z)^{-1}|>R$. Since $\wInd_\Gamma$ is constant on the components of $\CC\setminus\Gamma$, the claim follows.

\emph{Induction.} We show by backward induction on $j$ that the $Q_j^{(q)}$ converge coefficientwise, as $q\downarrow0$, to some $Q_j^{(0)}\in\cP$, and that for every $z$ with $p_0^{(j)}(z)$ regular, every separating cycle $\Gamma$ for $p_0^{(j)}(z)$ avoiding $E^{(0)}_j$ and every admissible choice of the cycles of the later levels, the $q=0$ integral $\Psi^{(0)}_j(z)$ satisfies \eqref{S-w-eq:Psi} with $q=0$, $\mathfrak m^{(0)}_j$ and $Q_j^{(0)}$. For $j=d+1$ there is nothing to prove. Let $2\le j\le d$, fix $z_0$ with $p_0^{(j)}(z_0)$ regular and a separating cycle $\Gamma$ for $p_0^{(j)}(z_0)$ avoiding $E^{(0)}_j$; since $E^{(0)}_j$ does not depend on $z$, by the claim (at $q=0$) the same $\Gamma$ is admissible at level $j$ for all $z$ near $z_0$. By the induction hypothesis, for $w$ on $\Gamma$ the function $\Psi^{(0)}_{j+1}(w)$ is given by \eqref{S-w-eq:Psi} at $q=0$, so the integrand of $\Psi^{(0)}_j(z_0)$ is $\mathfrak m^{(0)}_{j+1}w_{p_0^{(j)}(z_0)}(w)g_{t_j}(w)^{n_j}Q^{(0)}_{j+1}(w)/(4\pi\wii w)$. For $q>0$ small and $z$ near $z_0$, $\Gamma$ is separating for $p_q^{(j)}(z)$ by the claim, so by Lemma~\ref{S-w-lem:nested} and Lemma~\ref{S-w-lem:cycles}(ii), $\Psi^{(q)}_j(z)$ is the integral over $\Gamma$ of $\mathfrak m^{(q)}_{j+1}w_{p_q^{(j)}(z)}(w)g_{t_j}(w)^{n_j}Q^{(q)}_{j+1}(w)/(4\pi\wii w)$. As $q\downarrow0$ these integrands converge uniformly for $w$ on $\Gamma$ and $z$ near $z_0$ to the corresponding $q=0$ integrands: $(x;q)_\infty\to1-x$ uniformly for bounded $x$, the limiting denominators $\prod_a(1-p_a(0,z)w^{\pm1})$ do not vanish for $w$ on $\Gamma$, $\mathfrak m^{(q)}_{j+1}\to\mathfrak m^{(0)}_{j+1}$ (all Pochhammer symbols in it have limits $1-x$ with $x\neq1$, by regularity at $q=0$), and $Q^{(q)}_{j+1}\to Q^{(0)}_{j+1}$. Hence $\Psi^{(q)}_j(z)\to\Psi^{(0)}_j(z)$ uniformly near $z_0$, where $\Psi^{(0)}_j(z)$ is computed with $\Gamma$. Therefore $Q_j^{(q)}(z)=\Psi^{(q)}_j(z)(A_qt_{j-1}z^{\pm1},B_qt_{j-1}z^{\pm1};q)_\infty/\mathfrak m_j^{(q)}$ converges for $z$ near $z_0$ (the $\mathfrak m^{(q)}_j$ converge to $\mathfrak m^{(0)}_j\neq0$). The $Q^{(q)}_j$ are polynomials in $z+z^{-1}$ of degree at most $n_j+\dots+n_d$, so convergence at that many plus one distinct values of $z+z^{-1}$ implies coefficientwise convergence (Lagrange interpolation). The limit $Q_j^{(0)}$ does not depend on $z_0$ or $\Gamma$, and $\Psi^{(0)}_j(z_0)=\mathfrak m^{(0)}_jQ^{(0)}_j(z_0)/((1-A_0t_{j-1}z_0^{\pm1})(1-B_0t_{j-1}z_0^{\pm1}))$, the denominator being nonzero because $A_0t_{j-1}z_0^{\pm1}$ and $B_0t_{j-1}z_0^{\pm1}$ are products of two entries of the regular quartet $p_0^{(j)}(z_0)$.

\emph{Top level.} Let $\Gamma_1$ be the first cycle of an admissible family at $q=0$. By the claim with $j=1$, $\Gamma_1$ is separating for $p^{(1)}_q$ for small $q>0$, and by Lemma~\ref{S-w-lem:nested}, $I_q(\wbn;\wbt)=c_q(\wbt)\oint_{\Gamma_1}\mathfrak m^{(q)}_2w_{p^{(1)}_q}(z)g_{t_1}(z)^{n_1}Q^{(q)}_2(z)\frac{\dd z}{4\pi\wii z}$. By the induction, the integrand of the outermost integral of $I_0(\wbn;\wbt)$ is the same expression at $q=0$, whatever the later cycles. Since $c_q(\wbt)\to c_0(\wbt)$ (note $A_0B_0C_0D_0\neq1$), the integrals converge uniformly as before, and $I_q(\wbn;\wbt)\to I_0(\wbn;\wbt)$; in particular $I_0(\wbn;\wbt)$ does not depend on the admissible family. The one-block denominator is the case $d=1$, $\wbn=(N)$, $\wbt=(1)$.
\end{proof}

For the backward prescription of Remark~\ref{S-w-rem:backward} we also
need holomorphy in independent complex roots at $q=0$. The same proof works
with fixed complex roots in place of $A_q,B_q,C_q,D_q$. At each step choose
$n_j+\dots+n_d+1$ regular points with distinct values of $z+z^{-1}$.
Their separating cycles remain valid locally in the parameters. The
integrals at these points are holomorphic by induction, hence so are the
coefficients of $Q_j^{(0)}$ by interpolation and the outer integral by
the same fixed-cycle argument. Thus both prescriptions are holomorphic
on their respective regular sets also at $q=0$. Their common regular
set has dense intersection with the rate domain $\mathbb G\times(\CC^*)^d$,
since the additional exclusions are proper algebraic hypersurfaces.

\begin{proof}[Proof of Theorem~\ref{S-w-th:asep}\ref{S-w-it:regular} for $q=0$]
Let $\wbt\in\wcR_0$, $(A_0,B_0,C_0,D_0)\in\wcR_0^{(1)}$ and $I_0((N);(1))\ne0$. By Lemma~\ref{S-w-lem:qzero} and the case $q>0$, $I_q(\wbn;\wbt)=G_N^{(q)}(\wbt^2)I_q((N);(1))$ for small $q>0$. The generator depends affinely on $q$ and the tree weight at $q=0$ is positive, so $G^{(q)}_N\to G^{(0)}_N$; letting $q\downarrow0$ gives \eqref{S-w-eq:asep-identity} at $q=0$.
\end{proof}

\begin{remark}[The backward prescription]\label{S-w-rem:backward}
One may instead integrate from the left end: take a separating cycle $\Gamma'_d$ for $(C/t_d,D/t_d,At_d,Bt_d)$ and, for $j=d-1,\dots,1$ and $z$ on the cycles of the previous level, separating cycles $\Gamma'_j(z)$ for $(C/t_j,D/t_j,r_jz,r_j/z)$, and define $I'_q(\wbn;\wbt)=c_q(\wbt)\oint_{\Gamma'_d}\cdots\oint_{\Gamma'_1(z_2)}F_{\wbn,\wbt}\prod_j\frac{\dd z_j}{4\pi\wii z_j}$ (outermost integral in $z_d$). Under the relabeling $z_j\mapsto z_{d+1-j}$, $t_j\mapsto1/t_{d+1-j}$, $n_j\mapsto n_{d+1-j}$, $(A,B,C,D)\mapsto(C,D,A,B)$, the backward quartets become the forward quartets \eqref{S-w-eq:quartets}, $r_j\mapsto r_{d-j}$, the prefactor \eqref{S-w-eq:prefactor} is invariant, and $g_t(z)=t^2g_{1/t}(z)$. Hence $I'_q(\wbn;\wbt)$ equals $\prod_jt_j^{2n_j}$ times the forward integral $I_q$ at the relabeled parameters, so Lemma~\ref{S-w-lem:nested} (and, for $q=0$, Lemma~\ref{S-w-lem:qzero}) applies to it on the relabeled regular set, and $I'_q$ is holomorphic there in $(A,B,C,D,\wbt)$. In the unit-circle situation of part~\ref{S-w-it:chamber} both prescriptions are the same integral over the torus (Fubini). Since the intersection of the two regular sets, intersected with the connected domain $\Omega$ above, is again the complement of a locally finite union of hypersurfaces, Lemma~\ref{S-w-lem:scv} gives $I'_q=I_q$ wherever both are defined; so the two prescriptions agree, and parts \ref{S-w-it:regular}--\ref{S-w-it:removable} hold verbatim for the backward prescription.
\end{remark}

\subsection{Removable values}

\begin{proof}[Proof of Theorem~\ref{S-w-th:asep}\ref{S-w-it:removable}]
The regularity conditions depend on $\wbt$ only through $\wbt^2$, and on $\cD_q$ the quotient equals $G_N(\wby)$ by part~\ref{S-w-it:regular}; in particular it does not depend on the square roots. Since $G_N(\wby)$ is a polynomial in $\wby$ whose coefficients are continuous functions of the rates on the set $(0,\infty)^2\times[0,\infty)^2$ (by the tree theorem, with $D_N>0$), the limit statement follows once $\cD_q$ is dense in $\mathcal X$.

Let $\mathcal X_+=\{(R,\wby)\in\mathcal X:\gamma,\delta>0\}$, which is dense in $\mathcal X$. By Lemma~\ref{S-w-lem:param}, $R\mapsto(A,B,C,D)$ is a real-analytic diffeomorphism of $\{\gamma,\delta>0\}$ onto $\mathcal O=(0,\infty)\times(-1,0)\times(0,\infty)\times(-1,0)$. In these coordinates $\mathcal X_+=\mathcal O\times\CC^d$. Let $\mathcal M$ be the finite set of monomials in $A,B,C,D,y_1^{\pm1},\dots,y_d^{\pm1}$ occurring in Definition~\ref{S-w-def:regular} (with $t_j^2=y_j$) and in the regularity of $(A,B,C,D)$. Each $m\in\mathcal M$ is a nonconstant real-analytic function on the connected real-analytic manifold $\mathcal O\times(\CC^*)^d$, so each set $\{m=\lambda\}$, $\lambda\in\wLq$, is closed in $\mathcal O\times(\CC^*)^d$ with empty interior. Each $m$ is bounded on compact subsets of $\mathcal O\times(\CC^*)^d$ and $\wLq$ has only finitely many points in each bounded set, so the family of these sets is locally finite in $\mathcal O\times(\CC^*)^d$; hence its union $F_1$ is closed in $\mathcal O\times(\CC^*)^d$ and has empty interior (an open set contained in $F_1$ would, near each of its points, be contained in a finite union of closed sets with empty interior). Consequently $F=F_1\cup\{y_1\cdots y_d=0\}$ is closed in $\mathcal O\times\CC^d$ and has empty interior (if an open $U$ were contained in $F$, the nonempty open set $U\setminus\{y_1\cdots y_d=0\}$ would be contained in $F_1$). Off $F$ we have $(A,B,C,D)\in\wcR^{(1)}_q$ and $\wbt\in\wcR_q$, so $\mathcal X_+\setminus\cD_q\subset F\cup Z$ with $Z=\{(A,B,C,D,\wby)\in(\mathcal O\times\CC^d)\setminus F:\Phi_1(A,B,C,D)=0\}$. The function $\Phi_1=\wLsf_{(A,B,C,D)}(g_1^N)$, which equals $I_q((N);(1))$ on $\wcR^{(1)}_q$ (Lemma~\ref{S-w-lem:nested}, and Lemma~\ref{S-w-lem:qzero} if $q=0$, with $d=1$), is holomorphic on the connected open set $\wcR_q^{(1)}\subset\CC^4$ (Lemma~\ref{S-w-lem:scv}(ii), Lemma~\ref{S-w-lem:cycles}(iii)) and positive on the real points of $\wcR^{(1)}_q$ with $\max(|A|,|B|,|C|,|D|)<1$ (proof of part~\ref{S-w-it:chamber}), so by Lemma~\ref{S-w-lem:scv}(i) its zero set contains no nonempty open subset of $\RR^4$; hence $Z$ has empty interior (the projection to $\mathcal O$ of an open subset of $Z$ would be an open subset of $\RR^4$ on which $\Phi_1=0$), and $Z$ is closed in the complement of $F$. Therefore $F\cup Z$ is closed with empty interior: if an open $U$ were contained in $F\cup Z$, the nonempty open set $U\setminus F$ would be contained in $Z$. So $\cD_q$ is dense in $\mathcal X_+$, hence in $\mathcal X$.
\end{proof}

\subsection{Interpolation by unit circles}\label{S-w-sec:interp}

\begin{proof}[Proof of Theorem~\ref{S-w-th:asep}\ref{S-w-it:interpolation}]
At $w=0$ we have $A=C=\frac12$, $|B|=|D|=\frac12$ and $\frac12<1<t_{0,1}<\dots<t_{0,d}<\frac32<2$, so the strict inequalities of part~\ref{S-w-it:chamber} hold. The rates $R(w)$ are admissible for $w\in[0,1]$, $R\mapsto(A,B,C,D)$ is continuous, and $t_j(w)$ is continuous, so the inequalities persist on some $[0,w_*]$. For $w\in[0,1]$ let
\[
P(w)=\sum_{\eta\in\{0,1\}^N}T_\eta(R(w))\prod_jy_j(w)^{\sigma_j(\eta)}=D_N(R(w))\,G_N(\wby(w))\big|_{R(w)} .
\]
Each spanning tree has $2^N-1$ edges and each rate of $R(w)$ is affine in $w$ (the bulk rates $1$ and $q$ are constant), so $T_\eta(R(w))$ is a polynomial in $w$ of degree at most $2^N-1$; each $y_j(w)$ is affine and $\sum_j\sigma_j(\eta)\le N$. Thus $P$ is a polynomial of degree at most $K_N$, and Lagrange interpolation gives $P(1)=\sum_lP(w_l)\prod_{h\ne l}(1-w_h)/(w_l-w_h)$. By part~\ref{S-w-it:chamber}, $P(w_l)=D_N(R(w_l))C_l$, and $P(1)=D_N(R)G_N(\wby)$.
\end{proof}

\section{Weak asymmetry on the unit circles}\label{S-sec:supp-unitlimit}
In this supplement we state the all-parameter limit in the notation of
Supplement~\ref{S-sec:supp-cycles}, and we compute the limit on the real
chamber, where the unit circles are admissible contours. The function
$\cH_d$ below is defined by a Barnes integral over vertical lines; part
\ref{S-it:brownian} of Theorem~\ref{S-w-th:kpz} identifies it with the Brownian
numerator $N_L^{(d)}$ of \eqref{eq:intro-N}.

\subsection{The statement}
Fix a partition $0=x_0<x_1<\dots<x_d=L$, put $\ell_j=x_j-x_{j-1}$, $\Delta_jf=f(x_j)-f(x_{j-1})$, and let $\lambda=(\lambda_1,\dots,\lambda_d)\in\CC^d$. Set
\[
s=u+v,\qquad a=2u+\lambda_1,\qquad c=2v-\lambda_d,\qquad b_j=\lambda_{j+1}-\lambda_j\quad(1\le j<d),
\]
so that $a+c+b_1+\dots+b_{d-1}=2s$. Define
\begin{align*}
E_h(z)&=\Gamma\Big(\frac{h+z}2\Big)\Gamma\Big(\frac{h-z}2\Big),&
K_b(w,z)&=\frac{E_{b+w}(z)E_{b-w}(z)}{\Gamma(b)}=\frac{1}{\Gamma(b)}\Gamma\Big(\frac{b\pm w\pm z}{2}\Big),\\
G(\lambda)&=\exp\Big(\frac14\sum_{j=1}^d\ell_j\lambda_j^2\Big),&
\dd\nu_j(z)&=\frac{e^{\ell_jz^2/4}\,\dd z}{8\pi\wii\,\Gamma(z)\Gamma(-z)} .
\end{align*}
On the \emph{chamber} $\{\wre a>0,\ \wre c>0,\ \wre b_j>0\ (1\le j<d)\}\subset\CC^{d+2}$ (coordinates $(u,v,\lambda)$) define
\begin{equation}\label{S-w-eq:maincontour}
\cH_d(u,v;\lambda)=\frac{G(\lambda)}{\Gamma(s)}\int_{(\wii\RR)^d}E_a(z_1)E_c(z_d)\prod_{j=1}^{d-1}K_{b_j}(z_j,z_{j+1})\prod_{j=1}^d\dd\nu_j(z_j),
\end{equation}
every line oriented upward; for $d=1$ the integrand is $E_a(z_1)E_c(z_1)$. The integral converges absolutely and locally uniformly on the chamber (Lemma~\ref{S-w-lem:barnes}), and $\wre s>0$ there. The dependence on the partition is implicit.

In this theorem $n\ge1$ is a real parameter. Integrality of $n$ is unnecessary for the static arguments (the dynamical input will be applied only along the integer subsequence), and $n=N/L$ gives the scaling \eqref{eq:root-scaling} with $r=s=1$; then $h_n=H_N^{\rm step}$.

\begin{theorem}[Open KPZ stationary Laplace transform]\label{S-w-th:kpz}
Let $L>0$.
\begin{enumerate}[label=\textup{(\alph*)},leftmargin=2em]
\item\label{S-w-it:entire} $\cH_d$ extends uniquely to an entire function on $\CC^{d+2}$, and $\cH_1(u,v;0)>0$ for all real $u,v$. For every $\varpi\in\CC^{d+2}$ the value $\cH_d(\varpi)$ is given by the fixed-contour formula \eqref{S-w-eq:allparameters} below.
\item\label{S-w-it:asep-limit} For $n\ge1$ with $\lfloor nx_j\rfloor>\lfloor nx_{j-1}\rfloor$ for every $j$, let $\eps=n^{-1/2}$, $q=e^{-2\eps}$, $N=\lfloor nL\rfloor$, and consider open ASEP on $\{1,\dots,N\}$ with
\[
(A,B,C,D)=(q^v,-q,q^u,-q),\quad\text{i.e.}\quad \alpha=\frac1{1+q^u},\ \gamma=\frac{q^{u+1}}{1+q^u},\ \beta=\frac1{1+q^v},\ \delta=\frac{q^{v+1}}{1+q^v}.
\]
Let $h_n(x)=\eps\sum_{i=1}^{\lfloor nx\rfloor}(2\eta_i-1)$ for $x\in[0,L]$, where $\eta$ has law $\pi_N$. Then, locally uniformly in $(u,v,\lambda)\in\RR^2\times\CC^d$,
\begin{equation}\label{S-w-eq:jointlimit}
\lim_{n\to\infty}\EE_{\pi_N}\exp\Big(\sum_{j=1}^d\lambda_j\Delta_jh_n\Big)=\frac{\cH_d(u,v;\lambda)}{\cH_1(u,v;0)} .
\end{equation}
The left side is the normalized contour quotient of Theorem~\ref{S-w-th:asep} for the blocks $m_j=\lfloor nx_j\rfloor-\lfloor nx_{j-1}\rfloor$ and $t_j=e^{\eps\lambda_j}$, multiplied by $e^{-\eps\sum_jm_j\lambda_j}$.
\item\label{S-w-it:limit-law} The laws of the linear interpolations $\bar h_n\in C_0([0,L])$ of $h_n$ (see Section~\ref{S-w-sec:stat}) converge weakly to a probability measure $\mu^{\circ}_{L;u,v}$ on $C_0([0,L])$, and for every partition and every $\lambda\in\CC^d$
\begin{equation}\label{S-w-eq:maintransform}
\int\exp\Big(\sum_{j=1}^d\lambda_j\Delta_jh\Big)\,\mu^\circ_{L;u,v}(\dd h)=\frac{\cH_d(u,v;\lambda)}{\cH_1(u,v;0)} .
\end{equation}
\item\label{S-w-it:stationary} $\mu^\circ_{L;u,v}$ is invariant for the anchored open KPZ height on $[0,L]$ with the Cole--Hopf convention \eqref{eq:intro-Robin}.
\item\label{S-it:brownian} $\cH_d(u,v;\lambda)=N_L^{(d)}(u,v;\lambda)$ on $\CC^{d+2}$, and $\mu^\circ_{L;u,v}$ is the law of $B_1$ under \eqref{eq:intro-gap}.
\end{enumerate}
\end{theorem}

In the convention $\exp(-\sum_kp_kh(x_k))$ for height values one takes $\lambda_j=-\sum_{k\ge j}p_k$; adding partition points with zero coefficient handles any finite set of observation points.

\subsection{The limit on the real chamber}\label{S-w-sec:unitlimit}

Fix $L>0$ and a partition $0=x_0<\dots<x_d=L$. For $n\ge1$ let $\eps=n^{-1/2}$, $q=e^{-2\eps}$, $h_q=-\log q=2\eps$, $N=\lfloor nL\rfloor$ and $m_j=\lfloor nx_j\rfloor-\lfloor nx_{j-1}\rfloor$; for $n$ large all $m_j\ge1$, $\sum_jm_j=N$ and $m_j\eps^2\to\ell_j$. Take
\begin{equation}\label{S-w-eq:liggett}
A=q^v,\quad B=-q,\quad C=q^u,\quad D=-q,\quad t_j=e^{\eps\lambda_j}.
\end{equation}
By \eqref{S-w-eq:rates} these are the rates displayed in Theorem~\ref{S-w-th:kpz}\ref{S-w-it:asep-limit}. Note $e^{2\eps x}=q^{-x}$ and $e^{\wii\eps y}=q^{-\wii y/2}$. Put
\[
T_N(\lambda)=4^{-N}e^{-\eps\sum_jm_j\lambda_j}I_q(\wbm;\wbt),\qquad \wbm=(m_1,\dots,m_d),
\]
whenever $I_q(\wbm;\wbt)$ is defined. Since $h_n(x_j)-h_n(x_{j-1})=\eps\sum_{i\in\mathsf B_j}(2\eta_i-1)$, we have
\[
\exp\Big(\sum_j\lambda_j\Delta_jh_n\Big)=e^{-\eps\sum_jm_j\lambda_j}\prod_jt_j^{2\sigma_j},
\]
so wherever \eqref{S-w-eq:asep-identity} holds,
\begin{equation}\label{S-w-eq:TNratio}
\EE_{\pi_N}\exp\Big(\sum_j\lambda_j\Delta_jh_n\Big)=\frac{T_N(\lambda)}{4^{-N}I_q((N);(1))}.
\end{equation}

Let $\mathcal C_\RR$ be the set of real $(u,v,\lambda)$ with $u,v>0$, $-2<\lambda_1<\dots<\lambda_d<2$, $2u+\lambda_1>0$ and $2v-\lambda_d>0$. On $\mathcal C_\RR$ the hypotheses of Theorem~\ref{S-w-th:asep}\ref{S-w-it:chamber} hold: $|At_d|=e^{-\eps(2v-\lambda_d)}$, $|Bt_d|=e^{-\eps(2-\lambda_d)}$, $|C/t_1|=e^{-\eps(2u+\lambda_1)}$, $|D/t_1|=e^{-\eps(2+\lambda_1)}$, $|r_j|=e^{-\eps b_j}$, and $A,|B|,C,|D|<1$. Hence \eqref{S-w-eq:TNratio} holds on $\mathcal C_\RR$, with unit circles. For $y\in\RR^d$ let $\mathcal B(y)$ be the multiset of the $4d$ numbers
\[
u+\frac{\lambda_1\pm\wii y_1}{2},\qquad v-\frac{\lambda_d\pm\wii y_d}{2},\qquad \frac{b_j\pm\wii y_j\pm\wii y_{j+1}}{2}\quad(1\le j<d),
\]
all signs independent; on $\mathcal C_\RR$ every element of $\mathcal B(y)$ has positive real part.

\begin{proposition}\label{S-w-prop:chamber}
On $\mathcal C_\RR$,
\begin{equation}\label{S-w-eq:unitlimit}
\lim_{n\to\infty}\frac{T_N(\lambda)}{((1-q)/2)^{2s}\,\Gamma(s+2)/\Gamma(s)}=J^{(d)}_{u,v}(\lambda),
\end{equation}
where
\[
J^{(d)}_{u,v}(\lambda):=\frac1{(8\pi)^d\prod_{j<d}\Gamma(b_j)}\int_{\RR^d}e^{\frac14\sum_j\ell_j(\lambda_j^2-y_j^2)}\frac{\prod_{b\in\mathcal B(y)}\Gamma(b)}{\prod_j\Gamma(\wii y_j)\Gamma(-\wii y_j)}\dd y,
\]
and $J^{(d)}_{u,v}(\lambda)=\Gamma(s)\cH_d(u,v;\lambda)$. Moreover $J^{(1)}_{u,v}(0)>0$; hence, on $\mathcal C_\RR$, $\EE_{\pi_N}\exp(\sum_j\lambda_j\Delta_jh_n)\to\cH_d(u,v;\lambda)/\cH_1(u,v;0)$.
\end{proposition}

\begin{proof}
\emph{Substitution.} Put $z_j=e^{\wii\eps y_j}$ with $y_j\in I_\eps=[-\pi/\eps,\pi/\eps]$, so $\dd z_j/(4\pi\wii z_j)=\eps\,\dd y_j/(4\pi)$. Since $g_t(e^{\wii\theta})=1+t^2+2t\cos\theta$,
\[
4^{-m_j}e^{-\eps m_j\lambda_j}g_{t_j}(z_j)^{m_j}=P_j(y_j):=\Big(\frac{\cosh(\eps\lambda_j)+\cos(\eps y_j)}{2}\Big)^{m_j}.
\]
Every $q$-Pochhammer symbol in \eqref{S-w-eq:prefactor}--\eqref{S-w-eq:integrand} is of the form $(q^b;q)_\infty$ or $(-q^b;q)_\infty$. The ``positive'' ones are: in the prefactor $(AC,BD,ABCD,r_j^2)=(q^s,q^2,q^{s+2},q^{b_j})$; in the integrand $(z_j^{\pm2};q)_\infty=(q^{\mp\wii y_j};q)_\infty$ and the factors $(q^b;q)_\infty$, $b\in\mathcal B(y)$, coming from $Cz_1^{\pm1}/t_1$, $At_dz_d^{\pm1}$ and $r_jz_j^{\pm1}z_{j+1}^{\pm1}$. The ``negative'' ones are $(ABt_d^2,AD,BC,CD/t_1^2)=(-q^{1+v-\lambda_d},-q^{1+v},-q^{1+u},-q^{1+u+\lambda_1})$ in the prefactor and $(-q^b;q)_\infty$, $b\in \mathcal V(y)=\{1+\frac{\lambda_1\pm\wii y_1}2,\,1-\frac{\lambda_d\pm\wii y_d}2\}$, from $Dz_1^{\pm1}/t_1$ and $Bt_dz_d^{\pm1}$. Let $\mathcal U=\{1+v-\lambda_d,1+v,1+u,1+u+\lambda_1\}$ and $M_q(y)=\prod_{b\in \mathcal U}(-q^b;q)_\infty/\prod_{b\in \mathcal V(y)}(-q^b;q)_\infty$. Using $(q^b;q)_\infty=(q;q)_\infty(1-q)^{1-b}/\Gamma_q(b)$ for the positive factors (for $b=\pm\wii y$ as an identity of entire functions of $y$), one obtains
\begin{equation}\label{S-w-eq:TNexact}
T_N(\lambda)=\Big(\frac{\eps}{4\pi}\Big)^d(1-q)^{2s-d}\frac{\Gamma_q(s+2)}{\Gamma_q(s)\Gamma_q(2)\prod_{j<d}\Gamma_q(b_j)}\int_{I_\eps^d}\prod_jP_j(y_j)\,M_q(y)\,\frac{\prod_{b\in\mathcal B(y)}\Gamma_q(b)}{\prod_j\Gamma_q(\wii y_j)\Gamma_q(-\wii y_j)}\dd y .
\end{equation}
Indeed, the powers of $(q;q)_\infty$ are $d+1+1-1+(d-1)=2d$ from the prefactor and $2d-4d$ from the integrand. The power of $1-q$ from the prefactor is $(1-s)-1+(1+s)+\sum_{j<d}(1-b_j)=d-\lambda_d+\lambda_1$, and from the integrand it is $2d+\sum_{b\in\mathcal B(y)}(b-1)=-2d+2s+\lambda_d-\lambda_1$, because $\sum_{b\in\mathcal B(y)}b=(2u+\lambda_1)+(2v-\lambda_d)+2\sum_jb_j=2s+\lambda_d-\lambda_1$.

\emph{Pointwise limits.} Fix $y\in\RR^d$. Since $\log\frac{\cosh(\eps\lambda)+\cos(\eps y)}2=\frac{\eps^2(\lambda^2-y^2)}4+O(\eps^4)$ and $m_j\eps^2\to\ell_j$, $P_j(y_j)\to e^{\ell_j(\lambda_j^2-y_j^2)/4}$. By Lemma~\ref{S-w-lem:qgamma}(iv), $\Gamma_q(b)\to\Gamma(b)$ for $b\in\mathcal B(y)$, $1/\Gamma_q(\pm\wii y_j)\to1/\Gamma(\pm\wii y_j)$, $\Gamma_q(s+2)/\Gamma_q(s)\to\Gamma(s+2)/\Gamma(s)$ and $\Gamma_q(b_j)\to\Gamma(b_j)$. By Lemma~\ref{S-w-lem:qgamma}(v), since $|\mathcal U|=|\mathcal V(y)|=4$ and $\sum_{b\in \mathcal U}b-\sum_{b\in \mathcal V(y)}b=2s$,
\begin{equation}\label{S-w-eq:Mq}
M_q(y)=(1+q)^{-2s}\prod_{b\in \mathcal U}\frac{\Gamma_q(b)}{\Gamma_{q^2}(b)}\prod_{b\in \mathcal V(y)}\frac{\Gamma_{q^2}(b)}{\Gamma_q(b)}\longrightarrow2^{-2s},
\end{equation}
all elements of $\mathcal U\cup \mathcal V(y)$ having positive real part on $\mathcal C_\RR$ (for $1+v-\lambda_d$: if $v\ge1$ then $\lambda_d<2\le1+v$, and if $v<1$ then $\lambda_d<2v<1+v$; similarly for $1+u+\lambda_1$). Finally $\eps/(1-q)\to\frac12$, so $(\eps/4\pi)^d(1-q)^{2s-d}/((1-q)/2)^{2s}\to(8\pi)^{-d}2^{2s}$, and $\Gamma_q(2)=1$. Hence the integrand of \eqref{S-w-eq:TNexact}, multiplied by the prefactor and divided by $((1-q)/2)^{2s}\Gamma(s+2)/\Gamma(s)$, converges pointwise to the integrand of \eqref{S-w-eq:unitlimit}.

\emph{Domination.} In this paragraph $c_*$ denotes a constant depending only on $u,v,\lambda$ and the partition, whose value may change from line to line. Let $y\in I_\eps^d$ and $n$ large. Since $|\eps\lambda_j|\le1$, $\cosh(\eps\lambda_j)-1\le\eps^2\lambda_j^2$, and since $|\eps y_j/2|\le\pi/2$, $\sin^2(\eps y_j/2)\ge\eps^2y_j^2/\pi^2$. Thus $0\le\frac{\cosh(\eps\lambda_j)+\cos(\eps y_j)}2=1+\frac{\cosh(\eps\lambda_j)-1}2-\sin^2\frac{\eps y_j}2\le\exp(\eps^2\lambda_j^2-\eps^2y_j^2/\pi^2)$ and $0\le P_j(y_j)\le c_*e^{-\ell_jy_j^2/(2\pi^2)}$. For $b\in\mathcal B(y)$, Lemma~\ref{S-w-lem:qgamma}(ii) gives $|\Gamma_q(b)|\le\Gamma_q(\wre b)$, which is bounded because $\wre b$ takes finitely many positive values. By Lemma~\ref{S-w-lem:qgamma}(iii) and $|\Gamma(1+\wii y)|^{-2}=\sinh(\pi y)/(\pi y)$ \cite[5.4.3]{DLMF}, $|\Gamma_q(\wii y)\Gamma_q(-\wii y)|^{-1}\le c_*(1+|y|)e^{\pi|y|}$. In \eqref{S-w-eq:Mq}, the factors with $b\in \mathcal U$ are bounded; for $b=\beta\pm\wii y/2\in \mathcal V(y)$ ($\beta>0$), Lemma~\ref{S-w-lem:qgamma}(ii) (with base $q^2$ and with base $q$) gives $|\Gamma_{q^2}(b)|\le\Gamma_{q^2}(\beta)\le c_*$ and $|\Gamma_q(b)|^{-1}\le\Gamma(\beta)/(\Gamma_q(\beta)|\Gamma(b)|)\le c_*(1+|y|)^{c_*}e^{\pi|y|/4}$ by Stirling's formula \cite[5.11.9]{DLMF}. Altogether the integrand of \eqref{S-w-eq:TNexact}, normalized as above, is bounded on $I_\eps^d$ by $c_*(1+\sum_j|y_j|)^{c_*}e^{c_*\sum_j|y_j|}\prod_je^{-\ell_jy_j^2/(2\pi^2)}$, uniformly in large $n$. Dominated convergence gives \eqref{S-w-eq:unitlimit}.

\emph{Identification.} Substitute $z_j=\wii y_j$ (upward lines) in \eqref{S-w-eq:maincontour}. Then
\[
\dd\nu_j(\wii y_j)=\frac{e^{-\ell_jy_j^2/4}\dd y_j}{8\pi\Gamma(\wii y_j)\Gamma(-\wii y_j)},\qquad E_a(\wii y_1)=\Gamma\Big(u+\frac{\lambda_1\pm\wii y_1}2\Big),\qquad E_c(\wii y_d)=\Gamma\Big(v-\frac{\lambda_d\pm\wii y_d}2\Big),
\]
and $K_{b_j}(\wii y_j,\wii y_{j+1})=\Gamma(\frac{b_j\pm\wii y_j\pm\wii y_{j+1}}2)/\Gamma(b_j)$. Hence $J^{(d)}_{u,v}(\lambda)=\Gamma(s)\cH_d(u,v;\lambda)$. For $d=1$ and $\lambda=0$ the integrand is $e^{-Ly^2/4}|\Gamma(u+\frac{\wii y}2)|^2|\Gamma(v+\frac{\wii y}2)|^2\,y\sinh(\pi y)/\pi$, which is positive for $y\ne0$, so $J^{(1)}_{u,v}(0)>0$. The last assertion follows from \eqref{S-w-eq:TNratio}, since $4^{-N}I_q((N);(1))$ is $T_N(0)$ for the one-block decomposition, to which \eqref{S-w-eq:unitlimit} applies with $d=1$.
\end{proof}

\section{Continuation of the microscopic limit}\label{S-sec:supp-walk}\label{S-w-sec:normal}

We keep the notation of Section~\ref{S-w-sec:unitlimit}: $\eps=n^{-1/2}$, $q=e^{-2\eps}$, $h_q=2\eps$, \eqref{S-w-eq:liggett}, so that $\alpha=(1+q^u)^{-1}$, $\gamma=q(1-\alpha)$, $\beta=(1+q^v)^{-1}$, $\delta=q(1-\beta)$.

\subsection{The Enaud--Derrida representation}
Let $[j]_q=(1-q^j)/(1-q)$, so $[0]_q=0$ and $[j+1]_q-q[j]_q=1$. On sequences indexed by $j\ge1$ define the matrices and vectors with nonzero entries
\[
\wsD_{j,j}=\wsD_{j,j+1}=[j]_q,\qquad \wsE_{j,j}=\wsE_{j,j-1}=[j]_q,\qquad W_j=q^{uj},\qquad V_j=q^{vj}[j]_q\qquad(j\ge1),
\]
the entry $\wsE_{1,0}$ being omitted. These are the Enaud--Derrida matrices \cite{EnaudDerrida2004} in the form used in \cite{BarraquandLeDoussal2023}.

\begin{lemma}\label{S-w-lem:DEHP}
For real $u,v$ with $s=u+v>0$ every product $WX_1\cdots X_kV$ with $k\ge0$ and $X_i\in\{\wsD,\wsE\}$ converges absolutely, all such products are positive, and
\[
\wsD\wsE-q\wsE\wsD=\wsD+\wsE,\qquad W(\alpha\wsE-\gamma\wsD)=W,\qquad (\beta\wsD-\delta\wsE)V=V,
\]
entrywise (with absolutely convergent sums). Moreover $WV=\sum_{j\ge1}q^{sj}[j]_q=q^s/((1-q^s)(1-q^{s+1}))$.
\end{lemma}

\begin{proof}
An entry $(X_1\cdots X_k)_{j_0,j_k}$ is a sum over at most $3^k$ index paths $j_0,j_1,\dots,j_k$ with $|j_i-j_{i-1}|\le1$ of products of $k$ entries, each bounded by $(1-q)^{-1}$, and $V_{j_k}\le q^{vj_k}/(1-q)\le q^{vj_0-|v|k}/(1-q)$; so $\sum_{j_0,j_k}W_{j_0}|(X_1\cdots X_k)_{j_0,j_k}|V_{j_k}\le3^k(1-q)^{-k-1}q^{-|v|k}\sum_{j_0\ge1}q^{sj_0}<\infty$ for $s>0$. The same bound shows that all sums occurring in the products below (with $\wsD\wsE$, $\wsE\wsD$, $W\wsE$, $W\wsD$, $\wsD V$, $\wsE V$ inserted) converge absolutely. All entries are nonnegative and the diagonal entries $\wsD_{jj},\wsE_{jj}$, $W_j$, $V_j$ are positive, so the products are positive. For the bulk relation, a direct computation gives, for $j\ge1$ (with $[0]_q=0$),
\[
(\wsD\wsE)_{j,j-1}=[j]^2_q,\ (\wsD\wsE)_{j,j}=[j]_q^2+[j]_q[j+1]_q,\ (\wsD\wsE)_{j,j+1}=[j]_q[j+1]_q,
\]
\[
(\wsE\wsD)_{j,j-1}=[j]_q[j-1]_q,\ (\wsE\wsD)_{j,j}=[j]_q^2+[j]_q[j-1]_q,\ (\wsE\wsD)_{j,j+1}=[j]_q^2,
\]
all other entries vanishing; with $[j+1]_q-q[j]_q=1$ this gives $(\wsD\wsE-q\wsE\wsD)_{j,j-1}=[j]_q=\wsE_{j,j-1}$, $(\wsD\wsE-q\wsE\wsD)_{j,j}=2[j]_q=(\wsD+\wsE)_{j,j}$ and $(\wsD\wsE-q\wsE\wsD)_{j,j+1}=[j]_q=\wsD_{j,j+1}$. Next $(W\wsE)_k=q^{uk}([k]_q+q^u[k+1]_q)$ and $(W\wsD)_k=q^{uk}([k]_q+q^{-u}[k-1]_q)$, so
\[
(W(\alpha\wsE-\gamma\wsD))_k=\frac{q^{uk}}{1+q^u}\Big([k]_q+q^u[k+1]_q-q^{u+1}[k]_q-q[k-1]_q\Big)=q^{uk},
\]
using $\gamma=q^{u+1}/(1+q^u)$. Similarly $(\wsD V)_j=[j]_q(q^{vj}[j]_q+q^{v(j+1)}[j+1]_q)$, $(\wsE V)_j=[j]_q(q^{vj}[j]_q+q^{v(j-1)}[j-1]_q)$ and $((\beta\wsD-\delta\wsE)V)_j=V_j$. Finally $\sum_jq^{sj}[j]_q=(1-q)^{-1}\big(\frac{q^s}{1-q^s}-\frac{q^{s+1}}{1-q^{s+1}}\big)=\frac{q^s}{(1-q^s)(1-q^{s+1})}$.
\end{proof}

\begin{lemma}[Matrix product ansatz]\label{S-w-lem:mpa}
For real $u,v$ with $s>0$ and $\eta\in\{0,1\}^N$ put $f(\eta)=WX_{\eta_1}\cdots X_{\eta_N}V$ with $X_1=\wsD$, $X_0=\wsE$. Then $\pi_N(\eta)=f(\eta)/\sum_{\eta'}f(\eta')$. Consequently, for $\wby\in\CC^d$,
\[
G_N(\wby)=\frac{W\prod_{j=1}^d(\wsE+y_j\wsD)^{m_j}V}{W(\wsD+\wsE)^NV}.
\]
\end{lemma}

\begin{proof}
This is the matrix product ansatz of \cite{DEHP1993} in the form of \cite{BlytheEvans2007}; we include the verification. Put $\hat x_1=-1$, $\hat x_0=1$. For a configuration $\eta$, the net probability flux into $\eta$ under the measure $f$ is a sum of local terms. For the bond $(i,i+1)$ the local term, as a function of $(\eta_i,\eta_{i+1})$, is $qX_0X_1-X_1X_0=-(\wsD+\wsE)$ for $(1,0)$, $X_1X_0-qX_0X_1=\wsD+\wsE$ for $(0,1)$, and $0$ otherwise; in each case it equals $\hat x_{\eta_i}X_{\eta_{i+1}}-X_{\eta_i}\hat x_{\eta_{i+1}}$, inserted between the remaining factors. For site $1$ the local term is $W(\alpha\wsE-\gamma\wsD)=W=-\hat x_1W$ if $\eta_1=1$ and $-W=-\hat x_0W$ if $\eta_1=0$; for site $N$ it is $(\delta\wsE-\beta\wsD)V=-V=\hat x_1V$ if $\eta_N=1$ and $V=\hat x_0V$ if $\eta_N=0$. Summing, the bulk terms telescope and the total is
\[
-\hat x_{\eta_1}WX_{\eta_2}\cdots X_{\eta_N}V+W\big(\hat x_{\eta_1}X_{\eta_2}\cdots X_{\eta_N}-X_{\eta_1}\cdots X_{\eta_{N-1}}\hat x_{\eta_N}\big)V+WX_{\eta_1}\cdots X_{\eta_{N-1}}\hat x_{\eta_N}V=0 .
\]
All manipulations involve finitely many absolutely convergent products (Lemma~\ref{S-w-lem:DEHP}). Hence $f$ is a positive stationary measure, and $\pi_N=f/\sum f$ by uniqueness. The formula for $G_N$ follows by expanding the product.
\end{proof}

\begin{lemma}[Absolute normalization]\label{S-w-lem:normalization}
Let $u,v>0$. For every block decomposition $\wbm$ and every $\wbt$ satisfying the hypotheses of Theorem~\ref{S-w-th:asep}\ref{S-w-it:chamber},
\[
I_q(\wbm;\wbt)=(1-q)^N\,\frac{W\prod_j(\wsE+t_j^2\wsD)^{m_j}V}{WV}.
\]
\end{lemma}

\begin{proof}
First let $d=1$ and $t$ real in the interval $J_1=(\max(C,q),1/\max(A,q))$, on which the hypotheses of Theorem~\ref{S-w-th:asep}\ref{S-w-it:chamber} hold. By Lemma~\ref{S-w-lem:nested} (with $d=1$, $Q_2=1$), $I_q((N);(t))=\wLsf_{p(t)}(g_t^N)$ with $p(t)=(At,Bt,C/t,D/t)$. Since $C/t\neq0$, write $g_t^N=\sum_{k\le N}c_k(t)P_k(\cdot;C/t)$ as in the proof of Lemma~\ref{S-w-lem:transition}; the $c_k$ are Laurent polynomials in $t$. By \eqref{S-w-eq:AWmoment} with $p_a=C/t$,
\[
I_q((N);(t))=\sum_{k\le N}c_k(t)\frac{(AC,BC,CD/t^2;q)_k}{(ABCD;q)_k}=:R_1(t),
\]
a rational function of $t$ (note $ABCD=q^{s+2}$, so $(ABCD;q)_k\ne0$). By Theorem~\ref{S-w-th:asep}\ref{S-w-it:chamber}, $R_1(t)=I_q((N);(1))G_N(t^2)$ on $J_1$, hence for all $t$ at which $R_1$ is finite, as an identity of rational functions. Take $t_*$ with $t_*^2=CD$. Then $(CD/t_*^2;q)_k=(1;q)_k=0$ for $k\ge1$, and evaluating $g_{t_*}^N=\sum_kc_kP_k(\cdot;C/t_*)$ at $z=C/t_*$, where $P_k(C/t_*;C/t_*)=((C/t_*)^2,1;q)_k=0$ for $k\ge1$, gives $c_0(t_*)=g_{t_*}(C/t_*)^N=((1+C)(1+D))^N=((1-q)/\alpha)^N$. Thus $I_q((N);(1))\,G_N(CD)=((1-q)/\alpha)^N$. On the other hand $CD=-\gamma/\alpha$, so $\wsE+CD\,\wsD=\alpha^{-1}(\alpha\wsE-\gamma\wsD)$ and Lemmas~\ref{S-w-lem:DEHP}--\ref{S-w-lem:mpa} give $G_N(CD)=\alpha^{-N}WV/W(\wsD+\wsE)^NV$. Therefore $I_q((N);(1))=(1-q)^NW(\wsD+\wsE)^NV/WV$. For general $\wbm,\wbt$, Theorem~\ref{S-w-th:asep}\ref{S-w-it:chamber} and Lemma~\ref{S-w-lem:mpa} give $I_q(\wbm;\wbt)=I_q((N);(1))G_N(\wbt^2)$, which is the claim.
\end{proof}

\subsection{The path expansion}
Let $(S_i,T_i)_{0\le i\le N}$ be the simple random walk on $\ZZ^2$ started at $(0,0)$, whose steps are uniform on $\{(\pm1,0),(0,\pm1)\}$; write $\EE$ for its expectation. Put
\[
\underline S=\min_{0\le i\le N}S_i,\qquad p_i=q^{S_i-\underline S}\in(0,1],\qquad P(\tau)=\prod_{i=0}^N(1-p_i\tau),\qquad M=\sum_{i=0}^Np_i\ge1,
\]
$J_P(s)=\sum_{k\ge0}q^{sk}P(q^k)$ for $\wre s>0$, and $H_n(x)=\eps(S_{\lfloor nx\rfloor}+T_{\lfloor nx\rfloor})$ for $x\in[0,L]$. The step $(\Delta S_i,\Delta T_i)$ determines an occupation variable by $2\eta_i-1=\Delta S_i+\Delta T_i$; under this map the steps $(1,0)$ and $(0,1)$ correspond to $\eta_i=1$, the steps $(-1,0)$ and $(0,-1)$ to $\eta_i=0$, and $S$ records the matrix index.

\begin{proposition}\label{S-w-prop:path}
Let $u,v$ be real with $s>0$. For every function $\Phi$ of the occupation word $\eta\in\{0,1\}^N$,
\begin{equation}\label{S-w-eq:pathgeneral}
\sum_{\eta}f(\eta)\Phi(\eta)=4^N(1-q)^{-N-1}\,\EE\big[q^{-s\underline S+vS_N}J_P(s)\,\Phi(\eta(S,T))\big].
\end{equation}
Consequently, for $(u,v,\lambda)\in\mathcal C_\RR$,
\begin{equation}\label{S-w-eq:pathTN}
T_N(\lambda)=\frac1{(1-q)WV}\,\EE\Big[q^{-s\underline S+vS_N}J_P(s)\exp\Big(\sum_j\lambda_j\Delta_jH_n\Big)\Big].
\end{equation}
\end{proposition}

\begin{proof}
Expanding the matrix product, $f(\eta)=\sum W_{j_0}\prod_{i=1}^N(X_{\eta_i})_{j_{i-1},j_i}V_{j_N}$ over index paths. Given $\eta$, a step with $\eta_i=1$ is either diagonal ($\wsD_{j,j}$) or up ($\wsD_{j,j+1}$), and a step with $\eta_i=0$ is diagonal ($\wsE_{j,j}$) or down ($\wsE_{j,j-1}$); in all cases the entry is $[j_{i-1}]_q$. Identifying up/down steps of the index with $(\pm1,0)$ and diagonal steps with $(0,\pm1)$ (the sign of $\Delta T_i$ being $2\eta_i-1$) gives a bijection between pairs (word, index path started at $j_0$) and pairs ($j_0$, walk $(S,T)$), with $j_i=j_0+S_i$. The weight of such a pair is $q^{uj_0}q^{v(j_0+S_N)}\prod_{i=0}^N[j_0+S_i]_q$, where the last factor $[j_N]_q$ comes from $V$. Paths that reach index $0$ have weight $0$ (because $[0]_q=0$ and the index moves by at most one per step), so we may sum over all $j_0\ge1$ and all walks, keeping only the nonzero terms, i.e.\ $j_0+\underline S\ge1$. Writing $j_0=k-\underline S$ with $k\ge1$, $\prod_{i=0}^N[k+S_i-\underline S]_q=(1-q)^{-N-1}P(q^k)$ and $q^{uj_0+v(j_0+S_N)}=q^{sk}q^{-s\underline S+vS_N}$. The term $k=0$ vanishes since some $p_i=1$. Summing over the $4^N$ walks gives \eqref{S-w-eq:pathgeneral}. For \eqref{S-w-eq:pathTN} take $\Phi(\eta)=\prod_jt_j^{2\sigma_j(\eta)}$ and use Lemma~\ref{S-w-lem:normalization}: $T_N(\lambda)=4^{-N}e^{-\eps\sum m_j\lambda_j}(1-q)^N\sum_\eta f(\eta)\Phi(\eta)/WV$, and $e^{-\eps\sum m_j\lambda_j}\prod_jt_j^{2\sigma_j}=\exp(\sum_j\lambda_j\Delta_jH_n)$ under the bijection.
\end{proof}

\subsection{A \texorpdfstring{$q$}{q}-Mellin lemma}

\begin{lemma}\label{S-w-lem:qparts}
Let $I$ be a finite index set, $P(\tau)=\prod_{i\in I}(1-p_i\tau)$ with $0<p_i\le1$, and $M=\sum_{i\in I}p_i\ge1$. Then $J_P(s)/\Gamma_q(s)$ extends to an entire function of $s$. For every compact $K\subset\CC$ there are $C_K<\infty$ and $q_K<1$ such that for $q\in[q_K,1)$
\[
\sup_{s\in K}h_qM^{\wre s}\,|J_P(s)/\Gamma_q(s)|\le C_K,
\]
with $C_K$ independent of $I$ and of the $p_i$.
\end{lemma}

\begin{proof}
Expanding $P(\tau)=\sum_{j=0}^{|I|}e_j\tau^j$ gives $J_P(s)=\sum_{j=0}^{|I|}e_j\,(1-q^{s+j})^{-1}$ for $\wre s>0$; each pole of $(1-q^{s+j})^{-1}$ is simple and is a zero of $1/\Gamma_q(s)$ (Lemma~\ref{S-w-lem:qgamma}(i)), and the poles for different $j$ are distinct. Hence $J_P/\Gamma_q$ is entire.

Let $P_0=P$ and $P_{j+1}(\tau)=(P_j(q\tau)-P_j(\tau))/((1-q)\tau)$. We claim that for $0\le\tau\le1$
\begin{equation}\label{S-w-eq:diffbound}
0\le P_j(\tau)\le e^jM^j\exp(-q^jM\tau).
\end{equation}
For a finite totally ordered index set $I'$ and $0\le a_l\le1$ ($l\in I'$),
\[
\frac{\prod_{l\in I'}(1-a_lq\tau)-\prod_{l\in I'}(1-a_l\tau)}{(1-q)\tau}=\sum_{i\in I'}a_i\prod_{l<i}(1-a_lq\tau)\prod_{l>i}(1-a_l\tau)
\]
(telescoping). Iterating from $a_l=p_l$, $P_j$ is a sum, over ordered $j$-tuples $(i_1,\dots,i_j)$ of distinct indices, of a coefficient $\prod_mp_{i_m}q^{e_m}$ ($0\le e_m<j$) times $\prod_{l\notin\{i_1,\dots,i_j\}}(1-p_lq^{e_l}\tau)$ with $0\le e_l\le j$. All factors lie in $[0,1]$ for $0\le\tau\le1$; the coefficients sum to at most $M^j$; and each remaining product is at most $\exp(-q^j\tau\sum_{l\notin\{i_m\}}p_l)\le\exp(-q^j\tau(M-j))$. This gives \eqref{S-w-eq:diffbound} (using $e^{q^j\tau j}\le e^j$), and $P_j=0$ for $j>|I|$.

Summation by parts gives, for $\wre s>0$,
\[
(1-q^s)J_{P_j}(s)=P_j(1)+\sum_{k\ge1}q^{sk}\big(P_j(q^k)-P_j(q^{k-1})\big)=P_j(1)+(1-q)q^sJ_{P_{j+1}}(s+1).
\]
Since $(1-q^s)\Gamma_q(s)=(1-q)\Gamma_q(s+1)$, iterating $r$ times yields
\begin{equation}\label{S-w-eq:sbp}
\frac{J_P(s)}{\Gamma_q(s)}=q^{rs+\binom r2}\frac{J_{P_r}(s+r)}{\Gamma_q(s+r)}+\frac1{1-q}\sum_{j=0}^{r-1}\frac{q^{js+\binom j2}P_j(1)}{\Gamma_q(s+j+1)}
\end{equation}
for $\wre s>0$, and by analytic continuation for $\wre s>-r$ (both sides being holomorphic there). Fix $r\ge1$ with $\inf_{s\in K}\wre(s+r)\ge\sigma_0>0$. By Lemma~\ref{S-w-lem:qgamma}(iv), $|1/\Gamma_q|$ is bounded on compact sets uniformly for $q$ near $1$, and $|q^{w}|\le q^{-|\wre w|}$ is bounded. By \eqref{S-w-eq:diffbound}, with $\sigma=\wre s$,
\[
h_qM^{\sigma}|J_{P_r}(s+r)|\le e^rh_q\sum_{k\ge0}(Mq^k)^{\sigma+r}e^{-q^rMq^k}.
\]
The points $\log(Mq^k)$ form an arithmetic progression of step $h_q$, and $F(y)=e^{by-ce^y}$, $b=\sigma+r\in[\sigma_0,\sigma_1]$, $c=q^r\in[\frac12,1]$, is unimodal on $\RR$; hence $h_q\sum_kF(\log(Mq^k))\le\int_\RR F+2h_q\max F=\Gamma(b)c^{-b}+2h_q(b/c)^be^{-b}$, which is bounded. (Points at distance at least $h_q$ to the right of the mode are bounded by the integral of $F$ over the preceding interval of length $h_q$, points at distance at least $h_q$ to the left by the integral over the following one; at most two points remain.) For the boundary terms in \eqref{S-w-eq:sbp}, $h_q/(1-q)\to1$ and $M^{\sigma}P_j(1)\le e^jM^{\sigma+j}e^{-q^jM}$, which is bounded for $M\ge1$ uniformly for $\sigma$ in compact sets and $q^j\ge\frac12$.
\end{proof}

\subsection{The entire limit}
For $(u,v,\lambda)\in\CC^{d+2}$ define
\begin{equation}\label{S-w-eq:Hnd}
\cH_{n,d}(u,v;\lambda)=h_qn^s\,\EE\Big[q^{-s\underline S+vS_N}\,\frac{J_P(s)}{\Gamma_q(s)}\,\exp\Big(\sum_j\lambda_j\Delta_jH_n\Big)\Big],
\end{equation}
with the entire extension of $J_P/\Gamma_q$ from Lemma~\ref{S-w-lem:qparts} (here $P$, and hence $M$, depend on the walk only through $S$, and $M\ge1$ because some $p_i=1$). This is a finite sum of entire functions, hence entire on $\CC^{d+2}$. By Proposition~\ref{S-w-prop:path}, Lemma~\ref{S-w-lem:DEHP} and $\Gamma_q(s+2)=[s+1]_q[s]_q\Gamma_q(s)$, on $\mathcal C_\RR$
\begin{equation}\label{S-w-eq:regularfinite}
\cH_{n,d}(u,v;\lambda)=\frac{h_q(nq)^s}{(1-q)\Gamma_q(s+2)}T_N(\lambda),
\end{equation}
because $1/((1-q)WV)=(1-q^s)(1-q^{s+1})q^{-s}/(1-q)$ and $(1-q^s)(1-q^{s+1})/((1-q)^2\Gamma_q(s+2))=1/\Gamma_q(s)$.

\begin{lemma}\label{S-w-lem:Utail}
Let $U=\eps\max_{0\le i\le N}(|S_i|\vee|T_i|)$. Then $\PP(U>z)\le4e^{-z^2/(2L)}$ for $z\ge0$; in particular $\sup_n\EE e^{\theta U}<\infty$ for every $\theta\ge0$.
\end{lemma}

\begin{proof}
The increments of $S$ are i.i.d., centered, bounded by $1$, so $\EE e^{\theta S_N}\le e^{N\theta^2/2}$, and Doob's maximal inequality for the submartingale $e^{\theta S_i}$ gives $\PP(\max_iS_i\ge a)\le e^{-\theta a+N\theta^2/2}=e^{-a^2/(2N)}$ for $\theta=a/N$. With $a=z\sqrt n$ and $N\le nL$ this is at most $e^{-z^2/(2L)}$; the same holds for $-S$, $T$, $-T$.
\end{proof}

\begin{proposition}\label{S-w-prop:entire}
The function $\cH_d$ of \eqref{S-w-eq:maincontour} extends uniquely to an entire function on $\CC^{d+2}$, again denoted $\cH_d$, and $\cH_{n,d}\to\cH_d$ uniformly on compact subsets of $\CC^{d+2}$.
\end{proposition}

\begin{proof}
Let $K\subset\CC^{d+2}$ be compact. Since $q^{\underline S}M=\sum_{i=0}^Nq^{S_i}$ and $|S_i|\le U/\eps$, we have $\frac{N+1}ne^{-2U}\le\frac1n\sum_iq^{S_i}\le\frac{N+1}ne^{2U}$. Write the weight in \eqref{S-w-eq:Hnd} as
\[
\Big[h_qM^s\frac{J_P(s)}{\Gamma_q(s)}\Big]\Big(\frac{n}{\sum_iq^{S_i}}\Big)^{s}q^{vS_N}\exp\Big(\sum_j\lambda_j\Delta_jH_n\Big).
\]
On $K$ the first factor is bounded by Lemma~\ref{S-w-lem:qparts}, the second by $Ce^{2|\wre s|U}$, the third by $e^{2|\wre v|U}$, and the last by $e^{4U\sum_j|\wre\lambda_j|}$ since $|H_n|\le2U$. By Lemma~\ref{S-w-lem:Utail}, $\sup_n\sup_K|\cH_{n,d}|<\infty$. By Lemma~\ref{S-w-lem:scv}(iii) every subsequence has a further subsequence converging locally uniformly to an entire function $\cH^\star$. On $\mathcal C_\RR$, by \eqref{S-w-eq:regularfinite} and Proposition~\ref{S-w-prop:chamber}, $\cH^\star=\lim\frac{h_q(nq)^s((1-q)/2)^{2s}\Gamma(s+2)}{(1-q)\Gamma_q(s+2)\Gamma(s)}\cdot\frac{T_N(\lambda)\Gamma(s)}{((1-q)/2)^{2s}\Gamma(s+2)}=J^{(d)}_{u,v}(\lambda)/\Gamma(s)=\cH_d(u,v;\lambda)$, since $h_q/(1-q)\to1$, $nq((1-q)/2)^2\to1$ and $\Gamma_q(s+2)\to\Gamma(s+2)$. By Lemma~\ref{S-w-lem:barnes}, $\cH_d$ is holomorphic on the complex chamber, which is convex (hence connected) and contains the open subset $\mathcal C_\RR$ of its real points; by Lemma~\ref{S-w-lem:scv}(i), $\cH^\star=\cH_d$ on the chamber. Thus $\cH^\star$ is an entire extension of \eqref{S-w-eq:maincontour}; it is unique by the identity theorem, so all subsequential limits coincide and the whole sequence converges.
\end{proof}

\begin{lemma}[Positivity of the normalizer]\label{S-w-lem:positive}
For each compact $K\subset\RR^2$ there are $c_K>0$ and $n_K$ such that $\cH_{n,1}(u,v;0)\ge c_K$ for $(u,v)\in K$ and $n\ge n_K$. Consequently $\cH_1(u,v;0)>0$ for all real $u,v$.
\end{lemma}

\begin{proof}
We first show that for real $s$ in a compact interval $I_0$, uniformly in the walk, $h_qM^sJ_P(s)/\Gamma_q(s)\ge c>0$ for $n$ large. If $S$ attains its minimum at time $i_0$, one of the two sides of $i_0$ contains at least $\lfloor N/2\rfloor$ steps, and at distance $j$ on that side $S_i-\underline S\le j$; so $M\ge\sum_{j=0}^{\lfloor N/2\rfloor}q^j\to\infty$ uniformly in the walk. Choose $r\ge1$ with $s+r\in[\sigma_0,\sigma_1]\subset(0,\infty)$ for $s\in I_0$. In \eqref{S-w-eq:sbp}, the boundary terms multiplied by $h_qM^s$ are $O(M^{s+j}e^{-q^jM})=o(1)$ uniformly, by \eqref{S-w-eq:diffbound}. For the first term, the expansion in the proof of \eqref{S-w-eq:diffbound} shows that $P_r(\tau)$ is a sum over ordered $r$-tuples of distinct indices of coefficients at least $q^{r^2}\prod_mp_{i_m}$ times products of factors $1-p_lq^{e_l}\tau\ge0$; each such product is at least $1-\tau\sum_lp_l\ge1-\tau M\ge\frac12$ when $\tau M\le\frac12$. Let $n$ be so large that $M\ge2r$ for every walk. Since $p_i\le1$, the sum of $\prod_mp_{i_m}$ over ordered $r$-tuples of distinct indices is at least $M(M-1)\cdots(M-r+1)\ge(M/2)^r$. Hence $P_r(\tau)\ge c_rM^r$ for $\frac14\le\tau M\le\frac12$. The number of integers $k\ge0$ with $\frac14\le Mq^k\le\frac12$ is at least $\log2/h_q-1$, and for them $M^sq^{(s+r)k}M^r=(Mq^k)^{s+r}\ge4^{-\sigma_1}$. Therefore $h_qM^sJ_{P_r}(s+r)\ge h_q(\log2/h_q-1)c_r4^{-\sigma_1}\ge c'>0$, while $q^{rs+\binom r2}/\Gamma_q(s+r)$ is bounded below by a positive constant (Lemma~\ref{S-w-lem:qgamma}(iv), $\Gamma_q\to\Gamma$ on $[\sigma_0,\sigma_1]$). This proves the claim; note that \eqref{S-w-eq:sbp} is an identity of entire functions, so the claim holds also where $\Gamma_q(s)$ has a pole.

At $\lambda=0$ the weight in \eqref{S-w-eq:Hnd} is $[h_qM^sJ_P(s)/\Gamma_q(s)]\cdot q^{vS_N}(n/\sum_iq^{S_i})^s$, a product of two positive factors, the second bounded below by $c_1e^{-c_2U}$ for $(u,v)\in K$, with constants $c_1,c_2>0$ depending on $K$. By Lemma~\ref{S-w-lem:Utail} there is $H$ with $\PP(U\le H)\ge\frac12$ for all $n$, and restricting the expectation to $\{U\le H\}$ gives $\cH_{n,1}(u,v;0)\ge\frac12c\,c_1e^{-c_2H}$. The last assertion follows from Proposition~\ref{S-w-prop:entire}.
\end{proof}

\subsection{A fixed-contour evaluation at arbitrary parameters}
Let $\varpi=(u,v,\lambda)\in\CC^{d+2}$, fix $\varpi_*$ in the complex chamber, and put $\varpi(w)=\varpi_*+w(\varpi-\varpi_*)$ for $w\in\CC$. Choose $\rho_0>0$ such that $\varpi(w)$ lies in the chamber for $|w|\le\rho_0$, and let $\mathcal I_d$ denote the right side of \eqref{S-w-eq:maincontour} there.

\begin{corollary}\label{S-w-cor:fixedcontour}
\begin{equation}\label{S-w-eq:allparameters}
\cH_d(\varpi)=\int_0^\infty e^{-r}\Big[\frac1{2\pi\wii}\oint_{|w|=\rho_0}e^{r/w}\,\mathcal I_d(\varpi(w))\frac{\dd w}w\Big]\dd r,
\end{equation}
with the circle oriented counterclockwise, the spectral integrals evaluated first, the circle second and the $r$-integral last; the $r$-integral converges absolutely.
\end{corollary}

\begin{proof}
The function $w\mapsto\cH_d(\varpi(w))=\sum_{k\ge0}c_kw^k$ is entire and equals $\mathcal I_d(\varpi(w))$ for $|w|\le\rho_0$. By the residue theorem the bracket is the coefficient of $w^0$ in $e^{r/w}\sum_kc_kw^k$, namely $\sum_kc_kr^k/k!$. By the Cauchy estimates, for any $R>1$ there is $c_R<\infty$ with $|c_k|\le c_RR^{-k}$, so that $\sum_k|c_k|r^k/k!\le c_Re^{r/R}$, and $\int_0^\infty e^{-r}\sum_k|c_k|r^k/k!\,\dd r=\sum_k|c_k|<\infty$. Integrating termwise, $\int_0^\infty e^{-r}r^k/k!\,\dd r=1$ gives $\sum_kc_k=\cH_d(\varpi(1))=\cH_d(\varpi)$.
\end{proof}

\section{Proof of the all-parameter stationary limit}\label{S-sec:supp-walk-proof}\label{S-w-sec:stat}

\subsection{\texorpdfstring{Part \ref{S-w-it:entire}}{Part (a)}}
The entire extension is Proposition~\ref{S-w-prop:entire}, positivity of $\cH_1(u,v;0)$ is Lemma~\ref{S-w-lem:positive}, and \eqref{S-w-eq:allparameters} is Corollary~\ref{S-w-cor:fixedcontour}.

\subsection{\texorpdfstring{Part \ref{S-w-it:asep-limit}}{Part (b)}}
Let $\Phi_n(u,v;\lambda)=\EE_{\pi_N}\exp(\sum_j\lambda_j\Delta_jh_n)$, for any $n>0$ with all $m_j\ge1$. The finite identities above apply also for $n<1$, since $0<q<1$ and the block lengths are positive. For fixed $n$ this is entire in $\lambda$ and, for fixed $\lambda$, real-analytic in $(u,v)\in\RR^2$: the rates are real-analytic functions of $(u,v)$ and $\pi_N(\eta)=T_\eta/D_N$ with $D_N>0$.

\begin{lemma}\label{S-w-lem:finite-n-identity}
For all $(u,v)\in\RR^2$ and $\lambda\in\CC^d$, $\Phi_n(u,v;\lambda)\,\cH_{n,1}(u,v;0)=\cH_{n,d}(u,v;\lambda)$.
\end{lemma}

\begin{proof}
On $\mathcal C_\RR$, \eqref{S-w-eq:regularfinite} for the partition and for the one-block partition (with $\lambda=0$), together with \eqref{S-w-eq:TNratio}, gives $\cH_{n,d}/\cH_{n,1}(\cdot;0)=T_N(\lambda)/(4^{-N}I_q((N);(1)))=\Phi_n$, the common factor $h_q(nq)^s/((1-q)\Gamma_q(s+2))$ being nonzero. Fix real $\lambda$ with $-2<\lambda_1<\dots<\lambda_d<2$; the set of $(u,v)$ with $(u,v,\lambda)\in\mathcal C_\RR$ is a nonempty open subset of $\RR^2$, and both sides of the identity are real-analytic on $\RR^2$ ($\cH_{n,d}$ being entire), so the identity holds on $\RR^2$. For fixed real $(u,v)$ both sides are entire in $\lambda$ and agree on a nonempty open subset of $\RR^d$, hence on $\CC^d$ by Lemma~\ref{S-w-lem:scv}(i).
\end{proof}

Let $K\subset\RR^2\times\CC^d$ be compact and $K'$ its projection to $\RR^2$. By Lemma~\ref{S-w-lem:positive}, $\cH_{n,1}(u,v;0)\ge c_{K'}>0$ on $K'$ for $n\ge n_{K'}$, so $\Phi_n=\cH_{n,d}/\cH_{n,1}(\cdot;0)$ on $K$, and by Proposition~\ref{S-w-prop:entire} and Lemma~\ref{S-w-lem:positive} this converges uniformly on $K$ to $\cH_d(u,v;\lambda)/\cH_1(u,v;0)$. This is \eqref{S-w-eq:jointlimit}. The identification of $\Phi_n$ with the normalized contour quotient is \eqref{S-w-eq:TNratio} together with Theorem~\ref{S-w-th:asep}\ref{S-w-it:removable}.

\subsection{\texorpdfstring{Part \ref{S-w-it:limit-law}}{Part (c)}}
Let $\bar h_n\in C_0([0,L])$ be the function that equals $h_n(i/n)=\eps\sum_{l\le i}(2\eta_l-1)$ at $x=i/n$, $0\le i\le N$, is linear on each $[\frac{i-1}n,\frac in]$, and is constant on $[N/n,L]$. Then $|\bar h_n(x)-h_n(x)|\le\eps$ for all $x\in[0,L]$, since $\bar h_n$ has slopes $\pm\eps n$ on intervals of length $1/n$.

\begin{lemma}\label{S-w-lem:domination}
For every compact $K'\subset\RR^2$ there are $C<\infty$ and $n_0$ such that for $(u,v)\in K'$, $n\ge n_0$ and every function $\Psi\ge0$ on $\{0,1\}^N$,
\[
\EE_{\pi_N}\Psi(\eta)\le C\,\EE\big[\Psi(\eta(S,T))\,e^{CU}\big],
\]
where on the right $(S,T)$ is the walk of Section~\ref{S-w-sec:normal}, $\eta(S,T)$ the associated word, and $U$ as in Lemma~\ref{S-w-lem:Utail}.
\end{lemma}

\begin{proof}
Let $\tilde w=h_qn^sq^{-s\underline S+vS_N}J_P(s)/\Gamma_q(s)$ (entire extension), so that $\EE\tilde w=\cH_{n,1}(u,v;0)$. For a word $\eta_0$, \eqref{S-w-eq:pathgeneral} with $\Phi=\Id_{\{\eta=\eta_0\}}$ and Lemma~\ref{S-w-lem:mpa} give $\pi_N(\eta_0)\EE\tilde w=\EE[\tilde w\Id_{\{\eta(S,T)=\eta_0\}}]$ for $s>0$; both sides are real-analytic in $(u,v)\in\RR^2$, so this holds on $\RR^2$. Summing against $\Psi(\eta_0)\ge0$ gives $\EE_{\pi_N}\Psi\cdot\cH_{n,1}(u,v;0)=\EE[\tilde w\,\Psi(\eta(S,T))]$. The proof of Proposition~\ref{S-w-prop:entire} (at $\lambda=0$) gives $|\tilde w|\le C_{K'}e^{C_{K'}U}$, and Lemma~\ref{S-w-lem:positive} gives $\cH_{n,1}(u,v;0)\ge c_{K'}$ for $n\ge n_{K'}$.
\end{proof}

Fix $u,v$. Under the bijection of Proposition~\ref{S-w-prop:path}, $h_n(i/n)=\eps(S_i+T_i)$, and $S+T$ is a simple symmetric random walk on $\ZZ$; let $\bar H_n$ be its interpolation, defined like $\bar h_n$. Then $\|\bar H_n\|_\infty\le2U$, so by Lemma~\ref{S-w-lem:domination} and Lemma~\ref{S-w-lem:Utail}, for every $\theta\ge0$,
\begin{equation}\label{S-w-eq:expmoment}
\sup_{n\ge n_0}\EE_{\pi_N}e^{\theta\|\bar h_n\|_\infty}\le C\sup_n\EE e^{(2\theta+C)U}<\infty .
\end{equation}
Let $\omega(f,\delta)=\sup_{|x-y|\le\delta}|f(x)-f(y)|$. By Donsker's theorem \cite[Theorem~8.2]{Billingsley1999} the laws of $\bar H_n$ (rescaled walks; the constant piece on $[N/n,L]$ has length $<1/n$) are tight in $C([0,L])$, so $\lim_{\delta\downarrow0}\sup_n\PP(\omega(\bar H_n,\delta)>\theta)=0$ for each $\theta>0$ \cite[Theorem~7.3]{Billingsley1999}. By Lemma~\ref{S-w-lem:domination} and the Cauchy--Schwarz inequality,
\[
\PP_{\pi_N}(\omega(\bar h_n,\delta)>\theta)\le C\big(\EE e^{2CU}\big)^{1/2}\PP(\omega(\bar H_n,\delta)>\theta)^{1/2},
\]
and $\bar h_n(0)=0$; hence the laws of $\bar h_n$ are tight in $C_0([0,L])$ \cite[Theorem~7.3]{Billingsley1999}.

\begin{remark}[Moment bounds]\label{S-w-rem:moments}
The same argument gives the moment bounds that serve as input to the dynamical convergence theorems (compare \cite[Proposition~3.2 and Proposition~4.2]{CorwinKnizel2021}): besides \eqref{S-w-eq:expmoment}, for every $p\ge1$ there is $C_p$ with $\EE_{\pi_N}|\bar h_n(x)-\bar h_n(y)|^p\le C_p|x-y|^{p/2}$ for all $x,y\in[0,L]$ and $n\ge n_0$. Indeed, by Lemma~\ref{S-w-lem:domination} and Cauchy--Schwarz the left side is at most $C(\EE e^{2CU})^{1/2}(\EE|\bar H_n(x)-\bar H_n(y)|^{2p})^{1/2}$; for $|x-y|\ge1/n$ the increment $\bar H_n(x)-\bar H_n(y)$ is $\eps$ times a sum of at most $n|x-y|+2$ independent fair signs (two of them weighted by coefficients in $[0,1]$), so its $2p$-th moment is at most $C_p|x-y|^p$ by Khintchine's inequality, and for $|x-y|<1/n$ it is bounded by $\sqrt n|x-y|\le|x-y|^{1/2}$. Consequently, by $|e^a-e^b|\le(e^a+e^b)|a-b|$ and Cauchy--Schwarz, the microscopic Hopf--Cole field $e^{\pm\bar h_n}$ satisfies the same type of moment and H\"older bounds. These bounds are not needed below, since Proposition~\ref{S-w-prop:CKHim} is applied as stated.
\end{remark}

Let $\mu^\star$ be a subsequential limit. For a partition and $\theta\in\RR^d$,
\[
\Big|\exp\Big(\wii\sum_j\theta_j\Delta_j\bar h_n\Big)-\exp\Big(\wii\sum_j\theta_j\Delta_jh_n\Big)\Big|\le2\eps\sum_j|\theta_j|,
\]
so by part~\ref{S-w-it:asep-limit} (with $\lambda=\wii\theta$) the characteristic function of $(\Delta_jh)_{j}$ under $\mu^\star$ is $\cH_d(u,v;\wii\theta)/\cH_1(u,v;0)$. Any finite set of points of $(0,L]$, together with $L$, defines a partition, and the increments determine the values since $h(0)=0$; so all finite-dimensional distributions of $\mu^\star$ are determined, and they determine $\mu^\star$ on $C_0([0,L])$, because the Borel $\sigma$-field of $C_0([0,L])$ is generated by the evaluation maps and the finite-dimensional cylinder sets form a $\pi$-system. Hence the laws of $\bar h_n$ converge to a single limit $\mu^\circ_{L;u,v}$. For $\lambda\in\CC^d$, \eqref{S-w-eq:expmoment} gives uniform integrability of $\exp(\sum_j\lambda_j\Delta_j\bar h_n)$ (its second moment is bounded by $\EE e^{4\sum_j|\wre\lambda_j|\,\|\bar h_n\|_\infty}$), and $|e^{w}-e^{w'}|\le(|e^w|+|e^{w'}|)|w-w'|$ with $|w-w'|\le2\eps\sum_j|\lambda_j|$ for $w=\sum_j\lambda_j\Delta_j\bar h_n$, $w'=\sum_j\lambda_j\Delta_jh_n$. Therefore
\[
\int e^{\sum_j\lambda_j\Delta_jh}\,\mu^\circ_{L;u,v}(\dd h)=\lim_n\EE_{\pi_N}e^{\sum_j\lambda_j\Delta_j\bar h_n}=\lim_n\EE_{\pi_N}e^{\sum_j\lambda_j\Delta_jh_n}=\frac{\cH_d(u,v;\lambda)}{\cH_1(u,v;0)} .
\]

\subsection{\texorpdfstring{Part \ref{S-w-it:stationary}}{Part (d)}}
We use the following result, which rests on the convergence of open ASEP to the open KPZ equation \cite[Theorem~2.18]{CorwinShen2018}, \cite[Theorem~1.1]{Parekh2019}.

\begin{proposition}[\cite{CorwinKnizel2021,HimwichED2025}]\label{S-w-prop:CKHim}
Let $L>0$ and $u,v\in\RR$, and let $n\to\infty$ through positive integers.
For sufficiently large $n$, put $N_n=\lfloor nL\rfloor\ge1$ and consider
open ASEP on $\{1,\dots,N_n\}$ with right jump rate $1$, left jump rate
$q=e^{-2/\sqrt n}$ and boundary rates given by
$(A,B,C,D)=(q^v,-q,q^u,-q)$ through \eqref{S-w-eq:rates}, started from its
stationary law. Linearly interpolate the rescaled height
$n^{-1/2}\sum_{i=1}^k(2\eta_i-1)$ at $x=k/n$, $0\le k\le N_n$, and make
it constant on $[N_n/n,L]$. Every subsequential weak limit of these
profiles in $C([0,L])$ is a stationary law of the anchored open KPZ
profile on $[0,L]$ with boundary parameters $u,v$.
\end{proposition}

For $L=1$ this is \cite[Theorem~1.2(1)]{CorwinKnizel2021}, whose proof
combines the convergence theorem \cite[Proposition~3.2]{CorwinKnizel2021}
with stationary moment bounds \cite[Proposition~4.2]{CorwinKnizel2021}.
For general $L$, use version~3 of
\cite[Assumption~2.2, Proposition~2.13 and Theorem~2.14]{HimwichED2025},
with its integer index renamed $n$. It has $N_n=\lfloor nL\rfloor$ sites,
$q=e^{-2/\sqrt n}$, the same boundary roots and height scale $n^{-1/2}$.
In \cite{HimwichED2025} the equation is normalized as
$\partial_tH=\partial_x^2H+(\partial_xH)^2+\sqrt2\xi$ with the same Robin
conditions; since $H(t,x)=h(2t,x)$ solves it when $h$ solves our equation
(and $2\xi(2t,x)$ is equal in law to $\sqrt2\,\xi(t,x)$), the stationary
laws are the same.

To compare spatial meshes, let $F_n$ be the unscaled height, linearly
interpolated on $[0,N_n]$. Its increments are $\pm1$, so it is
$1$-Lipschitz. The profile in the cited theorem is
$n^{-1/2}F_n(N_nx/L)$, whereas the interpolation used here is
$\bar h_n(x)=n^{-1/2}F_n(\min(nx,N_n))$. Since
\[
 \sup_{0\le x\le L}|\min(nx,N_n)-N_nx/L|
 =\frac{N_n(nL-N_n)}{nL}<1,
\]
the two continuous profiles differ by less than $\eps=n^{-1/2}$ in
supremum norm. A step-profile convention on one side changes this bound
to at most $2\eps$. Thus they have the same subsequential limits.

Part~\ref{S-w-it:limit-law} gives the single limit $\mu^\circ_{L;u,v}$
as the real parameter $n\to\infty$. Its subsequence with integer $n$ has
the same limit. Proposition~\ref{S-w-prop:CKHim}, applied to this
subsequence, therefore proves that $\mu^\circ_{L;u,v}$ is stationary.
This argument holds for every real $L>0$ and proves
part~\ref{S-w-it:stationary}.

\begin{remark}\label{S-w-rem:inputs}
Apart from classical analysis (one and several complex variables, the special functions of \cite{AskeyWilson1985,Koornwinder1990,DLMF}, the Markov chain tree theorem \cite{AnantharamTsoucas1989}, and weak convergence \cite{Billingsley1999}), the proof of Theorem~\ref{S-w-th:kpz} uses the following results:
\begin{enumerate}[label=\textup{(\arabic*)},leftmargin=2em]
\item \cite[Theorem~1]{BrycWesolowski2017}, together with the description of the Askey--Wilson process in \cite{BrycWesolowski2010,BrycWesolowski2017}, through Lemma~\ref{S-w-lem:BW};
\item Proposition~\ref{S-w-prop:CKHim}, in part~\ref{S-w-it:stationary} only; for $L=1$ it is \cite[Theorem~1.2(1)]{CorwinKnizel2021}, and for general $L$ it rests on \cite[Assumption~2.2, Proposition~2.13 and Theorem~2.14]{HimwichED2025}, where the proof of \cite[Proposition~3.2]{CorwinKnizel2021} is stated to carry over from $[0,1]$ to $[0,L]$;
\item the evaluation of the Barnes integral on the chamber, Proposition~\ref{prop:chamber-evaluation} and Theorem~\ref{thm:contour-complete}, in part~\ref{S-it:brownian} only.
\end{enumerate}
Parts \ref{S-w-it:entire}--\ref{S-w-it:limit-law} use neither the dynamics nor the uniqueness of the stationary law, and no part uses the invariance theorem of \cite{DunlapGuRosati2025}.
\end{remark}

\subsection{\texorpdfstring{Part \ref{S-it:brownian}}{Part (e)}}
The integral \eqref{S-w-eq:maincontour} is the Barnes integral \eqref{eq:intro-J} over vertical lines, divided by $\Gamma(s)$: with $z_j=w_j$, $a=2u+\lambda_1$, $c=2v-\lambda_d$ and $b_j=-\delta_j$, the integrands and the constants $(8\pi\wii)^{-d}\prod_{j<d}\Gamma(b_j)^{-1}$ agree, and on the chamber the imaginary axes are admissible contours. By Proposition~\ref{prop:chamber-evaluation} and Theorem~\ref{thm:contour-complete}, $\cH_d=\widehat{\mathcal J}^{(d)}=N_L^{(d)}$ on the chamber, hence on $\CC^{d+2}$ by part~\ref{S-w-it:entire}. In particular $\cH_1(u,v;0)=Z_L(u,v)$. For every partition and every $\lambda\in\CC^d$, by \eqref{eq:contour-all-real} and part~\ref{S-w-it:limit-law},
\[
\frac{\EE_{\BM}\big[A_L^{-u-v}e^{-vX(L)+\sum_j\lambda_j\Delta_jB_1}\big]}{Z_L(u,v)}=\frac{N_L^{(d)}(u,v;\lambda)}{Z_L(u,v)}=\frac{\cH_d(u,v;\lambda)}{\cH_1(u,v;0)}=\int e^{\sum_j\lambda_j\Delta_jh}\,\mu^\circ_{L;u,v}(\dd h).
\]
Taking $\lambda\in\wii\RR^d$, the finite-dimensional distributions of $B_1$ under \eqref{eq:intro-gap} coincide with those of $\mu^\circ_{L;u,v}$. Both are laws on $C_0([0,L])$, so they are equal. This completes the proof of Theorem~\ref{S-w-th:kpz}.

\section{A finite residue formula at real boundary parameters}\label{S-sec:supp-residues}\label{S-w-sec:prefix}

Throughout this section $u,v$ and the tilts are real and $\lambda_1<\dots<\lambda_d$, so all $b_j>0$. At a crossing where the hypotheses of Lemma~\ref{S-w-lem:crossing} hold, the singularity at $z_j=0$ contributed by the single factor $E_h(z_j)/[\Gamma(z_j)\Gamma(-z_j)]$ is removable; the other factors must be holomorphic in the crossing variable as required by that lemma. The bounds in Lemma~\ref{S-w-lem:crossing}(iii) then justify the continuous extension used in the corresponding integral. Simultaneous endpoint or transition collisions need not have this property. At nongeneric data the bilateral formulas are interpreted by the whole-expression limiting convention in Propositions~\ref{S-w-prop:denominator} and~\ref{S-w-prop:bilateral}, even when individual spectral integrals do not converge. For $h\in\RR$ the poles of $E_h(z)=\Gamma(\frac{h+z}2)\Gamma(\frac{h-z}2)$ are $z=-h-2m$ (``left family'') and $z=h+2m$ (``right family''), $m\in\NN_0$.

\subsection{The crossing lemma}

\begin{lemma}\label{S-w-lem:crossing}
Let $\theta\mapsto h(\theta)$ be real affine with $h'=-\kappa<0$, let $\theta_0\in\RR$ with $h(\theta_0)=-2m_0$, $m_0\in\NN_0$, and let $\ell>0$. Let $\Phi_\theta(z,z')$, $z\in\CC$, $z'\in(\wii\RR)^{p}$ ($p\ge0$), be holomorphic in $(\theta,z)\in\mathbb D\times S_\delta$ for each $z'$, where $\mathbb D$ is a complex disk around $\theta_0$ and $S_\delta=\{|\wre z|<\delta\}$, $0<\delta<1$, even in $z$, jointly continuous, and bounded by $Ce^{C(|z|+|z'|)}$ there. Let $\mu'$ be a measure on $(\wii\RR)^p$ with $\int e^{C|z'|}|\dd\mu'|<\infty$ for all $C$. For real $\theta$ near $\theta_0$ put
\[
\mathcal J(\theta)=\int_{(\wii\RR)^p}\int_{\wii\RR}E_{h(\theta)}(z)\Phi_\theta(z,z')\frac{e^{\ell z^2/4}\dd z}{8\pi\wii\Gamma(z)\Gamma(-z)}\,\mu'(\dd z').
\]
\begin{enumerate}[label=\textup{(\roman*)},leftmargin=2em]
\item $\mathcal J$ is real-analytic for $\theta\ne\theta_0$ near $\theta_0$, and continuous at $\theta_0$.
\item The restriction of $\mathcal J$ to $\theta<\theta_0$ (where $h(\theta)>-2m_0$) extends holomorphically to a neighborhood of $\theta_0$, and for $\theta>\theta_0$ the extension equals
\[
\mathcal J(\theta)+\frac{e^{\ell r^2/4}}{m_0!\,\Gamma(r)(1+r)_{m_0}}\int_{(\wii\RR)^p}\Phi_\theta(r,z')\,\mu'(\dd z'),\qquad r=r(\theta)=-h(\theta)-2m_0>0 .
\]
\item Near $(\theta,z)=(\theta_0,0)$, $|E_{h(\theta)}(\wii y)/(\Gamma(\wii y)\Gamma(-\wii y))|\le Cy^2/((h(\theta)+2m_0)^2+y^2)\le C$.
\end{enumerate}
\end{lemma}

\begin{proof}
For $\theta$ near $\theta_0$, the only poles of $E_{h(\theta)}$ in $\overline{S_{\delta}}$ are $z_L=-h(\theta)-2m_0$ and $z_R=h(\theta)+2m_0=-z_L$, both close to $0$; the others lie at distance at least $1$ from $\wii\RR$. On the line $\delta'+\wii\RR$, $0<\delta'<\delta$, the factor $E_{h(\theta)}$ is bounded (Stirling's formula \cite[5.11.9]{DLMF}; the arguments stay at positive distance from the poles of $\Gamma$), $|\Gamma(z)\Gamma(-z)|^{-1}=|z\sin\pi z|/\pi\le C(1+|y|)e^{\pi|y|}$, and $|e^{\ell z^2/4}|=e^{\ell(\delta'^2-y^2)/4}$. Hence the integrals on this shifted line converge absolutely, locally uniformly in complex $\theta\in\mathbb D$ after shrinking $\mathbb D$, and are holomorphic in $\theta$.

(iii) With $w=(h+\wii y)/2$, $|\Gamma(w)|=|\Gamma(w+m_0+1)|/\prod_{i=0}^{m_0}|w+i|$, the factor $|w+m_0|^2=((h+2m_0)^2+y^2)/4$ is the only one that can vanish, and $|\Gamma(\wii y)\Gamma(-\wii y)|^{-1}=|y|\sinh(\pi|y|)/\pi\le Cy^2$ near $0$.

(i) Away from $\theta_0$ the integrand on $\wii\RR$ is holomorphic in $\theta$ near the real axis and dominated as above, so $\mathcal J$ is real-analytic. At $\theta_0$, (iii) and dominated convergence give continuity.

(ii) Fix $z'$ and $0<\delta'<\delta$ with $|z_L|,|z_R|<\delta'$ for $\theta\in\mathbb D$ (shrink $\mathbb D$). Let
\[
f_\theta(z)=\frac{E_{h(\theta)}(z)\,\Phi_\theta(z,z')\,e^{\ell z^2/4}}{8\pi\wii\,\Gamma(z)\Gamma(-z)} .
\]
Since the integrals over $\wii\RR$ and over $\delta'+\wii\RR$ (both upward) differ by $2\pi\wii$ times the sum of the residues in $\{0<\wre z<\delta'\}$, for real $\theta<\theta_0$ (where $z_R\in(0,\delta')$, $z_L<0$)
\[
\int_{\wii\RR}f_\theta=\int_{\delta'+\wii\RR}f_\theta-2\pi\wii\Res_{z=z_R}f_\theta=:\Xi(\theta).
\]
The right side is holomorphic in $\theta\in\mathbb D$: the line integral by the first paragraph, and the residue because $\Res_{z=z_R}f_\theta=-\frac{2(-1)^{m_0}}{m_0!}\Gamma(h+m_0)\Phi_\theta(z_R,z')e^{\ell z_R^2/4}/(8\pi\wii\Gamma(z_R)\Gamma(-z_R))$, where $\Gamma(h+m_0)=\Gamma(z_R-m_0)$ has a simple pole at $z_R=0$ while $1/(\Gamma(z_R)\Gamma(-z_R))$ has a double zero there. For real $\theta>\theta_0$ we have $z_L\in(0,\delta')$, $z_R<0$, hence $\int_{\wii\RR}f_\theta=\int_{\delta'+\wii\RR}f_\theta-2\pi\wii\Res_{z_L}f_\theta$, and so
\[
\Xi(\theta)=\int_{\wii\RR}f_\theta+2\pi\wii\Res_{z_L}f_\theta-2\pi\wii\Res_{z_R}f_\theta=\int_{\wii\RR}f_\theta+4\pi\wii\Res_{z=r}f_\theta,
\]
because $f_\theta$ is even and $z_R=-z_L$, $z_L=r$. Now $\Res_{z=r}\Gamma(\frac{h+z}2)=\frac{2(-1)^{m_0}}{m_0!}$, the other factor of $E_h$ at $z=r$ is $\Gamma(\frac{h-r}2)=\Gamma(-r-m_0)$, and $(-1)^{m_0}\Gamma(-r-m_0)/\Gamma(-r)=1/(1+r)_{m_0}$; hence
\[
4\pi\wii\Res_{z=r}f_\theta=\frac{e^{\ell r^2/4}\,\Phi_\theta(r,z')}{m_0!\,\Gamma(r)(1+r)_{m_0}} .
\]
Integrating over $z'$ (all bounds being uniform in $\theta\in\mathbb D$) proves (ii).
\end{proof}

\subsection{The unilateral formula}
For $\lambda_d<2v$ (i.e.\ $c>0$) define the \emph{left prefixes}: the empty prefix ($k=0$), and for $1\le k\le d$ the tuples $\wbn=(n_1,\dots,n_k)\in\NN_0^k$ with
\[
r_1=-a-2n_1>0,\qquad r_j=r_{j-1}-b_{j-1}-2n_j>0\quad(2\le j\le k).
\]
There are finitely many. Put $D_\emptyset=1$ and
\[
D_\wbn=\prod_{j=1}^k\frac{e^{\ell_jr_j^2/4}}{n_j!\,\Gamma(r_j)(1+r_j)_{n_j}}\prod_{j=2}^k\frac{\Gamma(r_{j-1}-n_j)\Gamma(b_{j-1}+n_j)}{\Gamma(b_{j-1})}
\]
(note $r_{j-1}-n_j>r_j+n_j>0$). With $U_0=E_a$ and $U_k(z)=K_{b_k}(r_k,z)$ for $1\le k<d$, put, for $k<d$,
\[
P_\wbn=\frac{D_\wbn}{\Gamma(s)}\int_{(\wii\RR)^{d-k}}U_k(z_{k+1})E_c(z_d)\prod_{j=k+1}^{d-1}K_{b_j}(z_j,z_{j+1})\prod_{j=k+1}^d\dd\nu_j(z_j)
\]
(for $k=d-1$ the integrand is $U_{d-1}(z_d)E_c(z_d)$), and for $k=d$, with $|\wbn|=n_1+\dots+n_d$,
\[
P_\wbn=D_\wbn\,\Gamma\Big(\frac{c+r_d}2\Big)(s)_{|\wbn|}.
\]

\begin{proposition}\label{S-w-prop:prefix}
Let $u,v\in\RR$ and $\lambda_1<\dots<\lambda_d<2v$. Then $\cH_d(u,v;\lambda)=G(\lambda)\sum_\wbn P_\wbn$, the sum running over all left prefixes, including the empty one. In particular, at every real $(u,v)$ the law $\mu^\circ_{L;u,v}$ is determined by this formula, since \eqref{S-w-eq:maintransform} on the nonempty open set $\{\lambda_1<\dots<\lambda_d<2v\}\subset\RR^d$ determines the entire function $\lambda\mapsto\cH_d(u,v;\lambda)$.
\end{proposition}

\begin{proof}
Fix $v$ and $\lambda$, and regard all quantities as functions of $u$; as $u$ decreases, $a$ decreases and every $r_j$ increases with slope $2$. In $P_\wbn$ with $k<d$, the prefactor $D_\wbn/\Gamma(s)$ depends real-analytically on $u$ as long as all $r_j>0$, and among the integrand factors only $U_k(z_{k+1})$ depends on $u$; its moving poles are those of $E_{h_k}$ with $h_0=a$ and $h_k=b_k-r_k$ for $k\ge1$ (the other factor $E_{b_k+r_k}$ of $U_k$ has no poles in $\{|\wre z|<b_k\}$). Call $u_0$ a \emph{crossing value} if $h_k(u_0)\in-2\NN_0$ for some prefix of length $k<d$ existing at $u_0$. Crossing values are isolated, and the set of prefixes is constant on each interval between them: a new prefix $(\wbn,m)$ of length $k+1$ appears exactly when $r_{k+1}=-h_k-2m$ becomes positive, and no prefix disappears.

Let $\Sigma(u)=G\sum_\wbn P_\wbn$. For $u$ so large that $a>0$ there is only the empty prefix, and $\Sigma=\cH_d$ by \eqref{S-w-eq:maincontour}. On an interval between crossing values each $D_\wbn$ is real-analytic (all $r_j>0$), and each integral is real-analytic: for $u$ in a small complex neighborhood of a point $u_1$ of the interval, the moving poles stay at positive distance from $\wii\RR$, so the integrand is holomorphic in $u$ and, by the bounds in the first paragraph of the proof of Lemma~\ref{S-w-lem:crossing} (Stirling's formula for $E_{h_k}$, $|\Gamma(w)|\le\Gamma(\wre w)$ for the other Gamma factors, and the Gaussian factors of $\dd\nu_j$), dominated by an integrable function independent of $u$. So $\Sigma$ is real-analytic there. At a crossing value $u_0$, apply Lemma~\ref{S-w-lem:crossing} to each $P_\wbn$ whose $h_k$ equals $-2m_0$ at $u_0$, with $\theta=-u$, $z=z_{k+1}$, $z'=(z_{k+2},\dots,z_d)$, $\mu'=\prod_{j>k+1}\dd\nu_j$, and $\Phi(z,z')=\tilde E(z)R(z,z')$, where $\tilde E=1$ if $k=0$, $\tilde E=E_{b_k+r_k}/\Gamma(b_k)$ if $k\ge1$, and $R(z,z')=K_{b_{k+1}}(z,z_{k+2})\prod_{j>k+1}K_{b_j}(z_j,z_{j+1})E_c(z_d)$ (or $R=E_c(z)$ if $k=d-1$). The hypotheses hold for any $\delta\in(0,1)$ smaller than $c$, than $b_k$ if $k\ge1$, and than $b_{k+1}$ if $k+1<d$: the poles of $K_{b_{k+1}}(z,z_{k+2})$, $z_{k+2}\in\wii\RR$, have $|\wre z|\ge b_{k+1}$, those of $E_c$ have $|\wre z|\ge c$; on the strip all these Gamma factors have arguments with real part bounded below by a positive constant, so $|\Gamma(w)|\le\Gamma(\wre w)$ bounds them; $\Phi$ is even in $z$; and the factors $\dd\nu_j$ provide Gaussian decay. By Lemma~\ref{S-w-lem:crossing}(ii) the analytic continuation of $P_\wbn$ across $u_0$ is $P_\wbn$ plus $\frac{D_\wbn}{\Gamma(s)}\frac{e^{\ell_{k+1}r^2/4}}{m_0!\Gamma(r)(1+r)_{m_0}}\int\tilde E(r)R(r,z')\mu'(\dd z')$ with $r=r_{k+1}$. For $k\ge1$, $\tilde E(r_{k+1})=\Gamma(\frac{b_k+r_k+r_{k+1}}2)\Gamma(\frac{b_k+r_k-r_{k+1}}2)/\Gamma(b_k)=\Gamma(r_k-m_0)\Gamma(b_k+m_0)/\Gamma(b_k)$, since $r_{k+1}=r_k-b_k-2m_0$. Thus the extra term is $P_{(\wbn,m_0)}$ when $k+1<d$, because $R(r_{k+1},z')$ then contains $K_{b_{k+1}}(r_{k+1},z_{k+2})=U_{k+1}(z_{k+2})$. When $k+1=d$ it equals $\frac{D_{(\wbn,m_0)}}{\Gamma(s)}E_c(r_d)=D_{(\wbn,m_0)}\Gamma(\frac{c+r_d}2)\frac{\Gamma(\frac{c-r_d}2)}{\Gamma(s)}$, and $\frac{c-r_d}2=s+|(\wbn,m_0)|$ because $r_d=-a-\sum_{j<d}b_j-2|(\wbn,m_0)|$ and $a+c+\sum_jb_j=2s$; this is $P_{(\wbn,m_0)}$ (as entire functions, $\Gamma(s+N)/\Gamma(s)=(s)_N$). Prefixes not crossing at $u_0$ continue to themselves. Hence the analytic continuation of $\Sigma$ from the interval on the right of $u_0$ coincides with $\Sigma$ on the interval on the left. Since $\cH_d$ is entire, induction over the finitely many crossing values in a compact $u$-interval shows $\Sigma=\cH_d$ off the crossing values. At a crossing value, $\Sigma$ is continuous by Lemma~\ref{S-w-lem:crossing}(i), and a newly created prefix contributes $0$ in the limit $r_{k+1}\downarrow0$ because $1/\Gamma(r)\to0$ while the other factors stay bounded; so $\Sigma=\cH_d$ everywhere.
\end{proof}

\begin{corollary}[Resonances]\label{S-w-cor:resonance}
Let $\lambda_1<\dots<\lambda_d<2v$ and $s=-m$ with $m\in\NN_0$. Then all prefixes of length $k<d$ contribute $0$, and $\cH_d=G\sum_{|\wbn|\le m}D_\wbn\Gamma(\frac{c+r_d}2)(-m)_{|\wbn|}$, a finite sum over complete prefixes with no spectral integral. For $s=0$ the only contribution is $\wbn=(0,\dots,0)$, and $\cH_d(u,-u;\lambda)/\cH_1(u,-u;0)=\exp\big(\sum_j\ell_j(u\lambda_j+\lambda_j^2/2)\big)$, the transform of Brownian motion with drift $u$.
\end{corollary}

\begin{proof}
$1/\Gamma(-m)=0$ and $(-m)_N=0$ for $N>m$. For $s=0$ and $\wbn=0$: $r_j=2v-\lambda_j$, $c=r_d$, and $D_\wbn=\prod_je^{\ell_jr_j^2/4}/\Gamma(r_d)$, so, with $G(\lambda)=\prod_je^{\ell_j\lambda_j^2/4}$, $\cH_d=\prod_je^{\ell_j(\lambda_j^2+(2v-\lambda_j)^2)/4}=\prod_je^{\ell_j(\lambda_j^2/2-v\lambda_j+v^2)}$. On the other hand, by Theorem~\ref{S-w-th:kpz}\ref{S-it:brownian}, $\cH_1(-v,v;0)=Z_L(-v,v)=\EE_{\BM}e^{-vX(L)}=e^{Lv^2}$ for every real $v$, since $X(L)$ is centered Gaussian with variance $2L$. Dividing, and using $u=-v$ and $\sum_j\ell_j=L$, gives the claim.
\end{proof}

\subsection{The one-block denominator at all real boundary parameters}

\begin{proposition}\label{S-w-prop:denominator}
Let $u,v\in\RR$, $a=2u$, $c=2v$, $s=u+v$, and call $(u,v)$ generic if $a,c\notin-2\NN_0$ and every term below is finite. Then, at generic points,
\begin{equation}\label{S-w-eq:denominator}
\cH_1(u,v;0)=\frac1{\Gamma(s)}\int_{\wii\RR}E_a(z)E_c(z)\,\dd\nu_1(z)+\sum_{(h,h')}\ \sum_{\substack{n\ge0\\ r=-h-2n>0}}\frac{e^{Lr^2/4}\,\Gamma(\frac{h'+r}2)\,(s)_n}{n!\,\Gamma(r)(1+r)_n},
\end{equation}
where $(h,h')$ runs over the two ordered pairs $(a,c)$ and $(c,a)$ (counted twice if $a=c$) and $\ell_1=L$. At non-generic points $\cH_1(u,v;0)$ is the limit of the right side along generic points.
\end{proposition}

\begin{proof}
If $c>0$, this is Proposition~\ref{S-w-prop:prefix} with $d=1$, $\lambda=0$ (the pair $(c,a)$ contributes nothing). Fix $a\notin-2\NN_0$ and decrease $c$ (that is, $v$, at fixed $u$). The right side $\Sigma(c)$ is a sum of the integral, which is holomorphic in $c$ in a complex neighborhood of every real interval free of $-2\NN_0$ (the poles of $E_a$ stay off $\wii\RR$ since $a\notin-2\NN_0$), and of finitely many terms meromorphic in $c$ (the set of terms with $(h,h')=(c,a)$ is constant between consecutive points of $-2\NN_0$). On such an interval, if $\Sigma=\cH_1$ on a nonempty open subinterval, then $\Sigma=\cH_1$ as meromorphic functions on the whole interval, by the identity theorem; in particular $\Sigma$ has only removable singularities there. At $c_0=-2m_0$, apply Lemma~\ref{S-w-lem:crossing} to the integral with $\theta=-c$, $h=c$, $p=0$ and $\Phi(z)=E_a(z)/\Gamma(s)$ (holomorphic in a strip about $\wii\RR$ since $a\notin-2\NN_0$, even, and $1/\Gamma(s)$ is entire in $c$): the continuation of the integral across $c_0$ is the integral plus $\frac{e^{Lr^2/4}E_a(r)}{m_0!\Gamma(r)(1+r)_{m_0}\Gamma(s)}$ with $r=-c-2m_0$, and $E_a(r)/\Gamma(s)=\Gamma(\frac{a+r}2)(s)_{m_0}$ because $\frac{a-r}2=s+m_0$. This is the new term with $(h,h')=(c,a)$, $n=m_0$; the meromorphic terms continue to themselves. Hence $\Sigma=\cH_1$ at all generic points with $a\notin-2\NN_0$. For $a\in-2\NN_0$, or other non-generic points, $\cH_1$ is continuous and generic points are dense, which gives the last statement.
\end{proof}

\subsection{Both endpoint families}
For arbitrary real $\lambda_1<\dots<\lambda_d$ define left prefixes and $D_\wbn$ as above, and \emph{right prefixes} by the same construction with the order of the sites reversed: $\wbn^{\rm R}=(n'_1,\dots,n'_l)$ with
\[
\tilde r_d=-c-2n'_1>0,\qquad \tilde r_{d-i}=\tilde r_{d-i+1}-b_{d-i}-2n'_{i+1}>0\quad(1\le i<l),
\]
frozen values $\tilde r_{d-l+1},\dots,\tilde r_d$, and
\[
D^{\rm R}_{\wbn^{\rm R}}=\prod_{i=1}^l\frac{e^{\ell_{d+1-i}\tilde r_{d+1-i}^2/4}}{n'_i!\,\Gamma(\tilde r_{d+1-i})(1+\tilde r_{d+1-i})_{n'_i}}\prod_{i=2}^l\frac{\Gamma(\tilde r_{d+2-i}-n'_i)\Gamma(b_{d+1-i}+n'_i)}{\Gamma(b_{d+1-i})},\qquad D^{\rm R}_\emptyset=1 .
\]
Let $V_0=E_c$ and $V_l(z)=K_{b_{d-l}}(z,\tilde r_{d-l+1})$ for $1\le l<d$. For a left prefix of length $k$ and a right prefix of length $l$ with $k+l\le d$ define the contribution $P_{\wbn,\wbn^{\rm R}}$ as follows: if $k+l<d$,
\[
P_{\wbn,\wbn^{\rm R}}=\frac{D_\wbn D^{\rm R}_{\wbn^{\rm R}}}{\Gamma(s)}\int_{(\wii\RR)^{d-k-l}}U_k(z_{k+1})V_l(z_{d-l})\prod_{j=k+1}^{d-l-1}K_{b_j}(z_j,z_{j+1})\prod_{j=k+1}^{d-l}\dd\nu_j(z_j)
\]
(if $k+l=d-1$ the integrand is $U_k(z_{k+1})V_l(z_{k+1})$); if $k+l=d$ with $k,l>0$,
\begin{equation}\label{S-w-eq:mixed}
P_{\wbn,\wbn^{\rm R}}=\frac{D_\wbn D^{\rm R}_{\wbn^{\rm R}}}{\Gamma(b_k)}\,\Gamma\Big(\frac{b_k+r_k+\tilde r_{k+1}}2\Big)\Gamma\Big(\frac{b_k+r_k-\tilde r_{k+1}}2\Big)\Gamma\Big(\frac{b_k-r_k+\tilde r_{k+1}}2\Big)\,(s)_{|\wbn|+|\wbn^{\rm R}|};
\end{equation}
if $k=d$, $l=0$, $P_{\wbn,\emptyset}=P_\wbn$ as before; and if $k=0$, $l=d$, $P_{\emptyset,\wbn^{\rm R}}=D^{\rm R}_{\wbn^{\rm R}}\Gamma(\frac{a+\tilde r_1}2)(s)_{|\wbn^{\rm R}|}$. Since $r_k=-a-\sum_{j<k}b_j-2|\wbn|$ and $\tilde r_{k+1}=-c-\sum_{j>k}b_j-2|\wbn^{\rm R}|$, we have $\frac{b_k-r_k-\tilde r_{k+1}}2=s+|\wbn|+|\wbn^{\rm R}|$, so for $s\notin-\NN_0$ the term \eqref{S-w-eq:mixed} equals $D_\wbn D^{\rm R}_{\wbn^{\rm R}}K_{b_k}(r_k,\tilde r_{k+1})/\Gamma(s)$; the form \eqref{S-w-eq:mixed} replaces the quotient $\Gamma(s+|\wbn|+|\wbn^{\rm R}|)/\Gamma(s)$ by its polynomial continuation; other nongeneric Gamma collisions are handled by the whole-expression limiting convention of Proposition~\ref{S-w-prop:bilateral}. Call the data \emph{generic} if $a\notin-2\NN_0$, $b_k-r_k\notin-2\NN_0$ for all left prefixes of length $1\le k<d$, $c\notin-2\NN_0$, $b_{d-l}-\tilde r_{d-l+1}\notin-2\NN_0$ for all right prefixes of length $1\le l<d$, and all terms are finite.

\begin{proposition}\label{S-w-prop:bilateral}
For generic real data with $\lambda_1<\dots<\lambda_d$, $\cH_d(u,v;\lambda)=G(\lambda)\sum P_{\wbn,\wbn^{\rm R}}$, summed over all pairs of a left and a right prefix with $k+l\le d$. At non-generic data $\cH_d$ is the limit of the right side along generic data. For $d=1$ this is Proposition~\ref{S-w-prop:denominator}. At generic points of the resonance hyperplane $s=-m$, $m\in\NN_0$, the contributions with $k+l<d$ vanish and the remaining ones vanish unless $|\wbn|+|\wbn^{\rm R}|\le m$, so $\cH_d$ is a finite sum without spectral integrals. At nongeneric points of this hyperplane, take the limit of the complete finite sum along generic data with $s=-m$, in accordance with the whole-expression convention above; individual summands or integrals need not admit a termwise specialization.
\end{proposition}

\begin{proof}
Fix $u$ and $\lambda$ with generic left data (a condition not involving $v$), and decrease $v$ from a value with $c>0$, where only $l=0$ occurs and the claim is Proposition~\ref{S-w-prop:prefix}. As $v$ decreases, $c$ decreases, all $\tilde r_i$ increase, and the left data do not change. In a contribution with $k+l<d$ only the factor $V_l(z_{d-l})$ moves; its moving poles are those of $E_{h}$ with $h=c$ ($l=0$) or $h=b_{d-l}-\tilde r_{d-l+1}$ ($l\ge1$), the factor $E_{b_{d-l}+\tilde r_{d-l+1}}$ having no poles in $\{|\wre z|<b_{d-l}\}$. The other factor carrying $z_{d-l}$ is $K_{b_{d-l-1}}(z_{d-l-1},z_{d-l})$ if $d-l-1\ge k+1$, holomorphic for $|\wre z_{d-l}|<b_{d-l-1}$, or $U_k(z_{d-l})$ if $d-l-1=k$, holomorphic in a strip about $\wii\RR$ by genericity of the left data. Hence Lemma~\ref{S-w-lem:crossing} applies at each crossing value of $v$ (with $\theta=-v$ and $z=z_{d-l}$, after relabeling the variables in reverse order). Exactly as in the proof of Proposition~\ref{S-w-prop:prefix}, with the roles of the two ends exchanged, Lemma~\ref{S-w-lem:crossing}(ii) is applied with $\Phi(z,z')=\tilde E(z)R(z,z')$, where $\tilde E=1$ if $l=0$, $\tilde E=E_{b_{d-l}+\tilde r_{d-l+1}}/\Gamma(b_{d-l})$ if $l\ge1$, and $R$ is the product of the factors of the integrand other than $V_l(z_{d-l})=\tilde E(z_{d-l})E_h(z_{d-l})$ and $\dd\nu_{d-l}(z_{d-l})$. The new frozen value is $\tilde r_{d-l}=-h-2m_0$, and, as in Proposition~\ref{S-w-prop:prefix}, $\tilde E(\tilde r_{d-l})=\Gamma(\tilde r_{d-l+1}-m_0)\Gamma(b_{d-l}+m_0)/\Gamma(b_{d-l})$ for $l\ge1$. Comparing with the definition of $D^{\rm R}$, the correction created at the crossing is
\[
\frac{D_\wbn D^{\rm R}_{\wbn^{\rm R}}}{\Gamma(s)}\cdot\frac{e^{\ell_{d-l}\tilde r_{d-l}^2/4}\,\tilde E(\tilde r_{d-l})}{m_0!\,\Gamma(\tilde r_{d-l})(1+\tilde r_{d-l})_{m_0}}\int R(\tilde r_{d-l},z')\,\mu'(\dd z')=\frac{D_\wbn D^{\rm R}_{(\wbn^{\rm R},m_0)}}{\Gamma(s)}\int R(\tilde r_{d-l},z')\,\mu'(\dd z'),
\]
where the integral is absent if no free variable remains. If $k+l+1<d$, this is the contribution of the pair $(\wbn,(\wbn^{\rm R},m_0))$, the factor $K_{b_{d-l-1}}(z_{d-l-1},\tilde r_{d-l})$ of $R$ being $V_{l+1}(z_{d-l-1})$. If $k+l+1=d$ with $k>0$, then $R(\tilde r_{k+1})=U_k(\tilde r_{k+1})=K_{b_k}(r_k,\tilde r_{k+1})$, and the correction is $D_\wbn D^{\rm R}_{(\wbn^{\rm R},m_0)}K_{b_k}(r_k,\tilde r_{k+1})/\Gamma(s)$, which is \eqref{S-w-eq:mixed} for the pair $(\wbn,(\wbn^{\rm R},m_0))$ by the identity $\frac{b_k-r_k-\tilde r_{k+1}}2=s+|\wbn|+|\wbn^{\rm R}|+m_0$ (as entire functions of $s$, $\Gamma(s+N)/\Gamma(s)=(s)_N$). If $k=0$ and $l+1=d$, then $R(\tilde r_1)=U_0(\tilde r_1)=E_a(\tilde r_1)$, and the correction is $D^{\rm R}_{(\wbn^{\rm R},m_0)}E_a(\tilde r_1)/\Gamma(s)=D^{\rm R}_{(\wbn^{\rm R},m_0)}\Gamma(\frac{a+\tilde r_1}2)(s)_{|\wbn^{\rm R}|+m_0}$, since $\frac{a-\tilde r_1}2=s+|\wbn^{\rm R}|+m_0$ by the mirror image of the computation in Proposition~\ref{S-w-prop:prefix}. Contributions without free variables (those with $k+l=d$) are meromorphic in $v$ between crossing values. As in the proof of Proposition~\ref{S-w-prop:denominator}, on each interval between crossing values the right side is meromorphic in $v$ in a complex neighborhood of the interval and agrees with the entire function $\cH_d$ on a nonempty open subinterval adjacent to one end, hence everywhere on the interval as meromorphic functions; and at a crossing value the analytic continuation of the integrals is given by Lemma~\ref{S-w-lem:crossing}(ii), while the meromorphic terms continue to themselves. Induction over the finitely many crossing values gives the formula at generic data, and continuity of $\cH_d$ together with density of generic data gives the last statement.
\end{proof}

\section*{Statement on the use of AI.}
This project began at the workshop ``Algebraic and combinatorial structures
in exactly solvable models'' at the American Institute of Mathematics (AIM)
in June 2026. There PG, CM and ZZ obtained preliminary versions of
Theorems~\ref{thm:main-amplitude}, \ref{thm:main-transfer},
\ref{thm:main-length} and~\ref{thm:main-circle}, and of part of
Theorem~\ref{thm:main-dictionary}, following the ideas of MW
in~\cite{Watanabe2025}. PG, ZY and ZZ then worked on the contour integral
formulas, namely Theorem~\ref{thm:main-contour} and part of
Theorem~\ref{thm:main-dictionary}. This took place at the summer school on
integrable probability at the Simons Center for Geometry and Physics (SCGP) in July
2026, and again at the AIM workshop ``Gibbsian line ensembles'' in August
2026. Over the following months the preliminary calculations were completed
and written out, with MW joining the project. ChatGPT~5.6 sol, Astra~6, 6.1 and
Claude Opus~5.5 were used extensively to write the long proofs and to
organize and present the article. AxiomProver, provided by Axiom Math, was used
to autoformalize the content of this paper in Lean~4. The formal statements, proof sources and instructions for
checking the proofs are available at:
\begin{center}
\url{https://github.com/AxiomMath/kpz-jt-gravity}.
\end{center}

\section*{Acknowledgement}
PG thanks the organizers of the workshop ``Random Geometry in Math and Physics'' at the Simons Center for Geometry and Physics (SCGP) in April 2026,
where some of the initial ideas of this work were explored. The authors also thank the organizers of the AIM workshops and of the SCGP summer school
mentioned above. PG gratefully acknowledges Guillaume Remy, who formalized this
paper in Lean~4 using AxiomProver, provided by Axiom Math. PG's research was
partially supported by NSF CAREER award DMS-2542899. 
MW is supported by a Grant-in-Aid for JSPS Fellows No.~22KJ1777, a Grant-in-Aid for Early-Career Scientists No.~25K17387, and by a MEXT KAKENHI Grant No.~24H00957.
ZY's research was partially supported by the Miller Institute for Basic Research in Science at the University of California, Berkeley.

\end{document}